\documentclass{amsart}
\usepackage{amssymb,amsmath,mathtools,enumitem,esint}
\usepackage{colortbl}
\usepackage[pdfpagemode=UseNone,bookmarks=false]{hyperref}
\makeatletter
\@namedef{subjclassname@2020}{\textup{2020} Mathematics Subject Classification}
\makeatother
\newtheorem{theorem}{Theorem}[section]
\newtheorem{lemma}[theorem]{Lemma}

\theoremstyle{definition}

\theoremstyle{remark}
\newtheorem{remark}[theorem]{Remark}
\numberwithin{equation}{section}
\newcommand{\R}{\mathbb R}
\newcommand{\Tail}{\operatorname{Tail}}
\newcommand{\Lip}{\operatorname{Lip}}
\newcommand{\supp}{\operatorname{supp}}
\newcommand{\osc}{\operatorname{osc}}
\allowdisplaybreaks[2]
\hypersetup{pdftitle={Interior gradient regularity for fractional p-harmonic functions},pdfsubject={Local estimates for weak solutions of the fractional p-Laplace equation},pdfkeywords={fractional p-Laplacian, gradient regularity, weak solution}}
\title[]{$C^{1,\alpha}$-regularity of weak solutions to the fractional $p$-Laplace equation in the full parameter range}

\author[H.-S. Lee]{Ho-Sik Lee}
\address{June E Huh Center for Mathematical Challenges, Korea Institute for Advanced Study, Seoul 02455, Republic of Korea}
\email{hosiklee@kias.re.kr}

\author[J. Ok]{Jihoon Ok}
\address{Department of Mathematics, Institute for Mathematical and Data Science,
Sogang University, Seoul 04107, Republic of Korea}
\email{jihoonok@sogang.ac.kr}

\author[K. Song]{Kyeong Song}
\address{School of Mathematics, Korea Institute for Advanced Study, Seoul 02455, Republic of Korea}
\email{kyeongsong@kias.re.kr}

\date{}

\begin{document}
\begin{abstract}
We prove local Lipschitz and $C^{1,\alpha}$ estimates for local weak solutions of the homogeneous $s$-fractional $p$-Laplace equation for every $0<s<1$ and $1<p<\infty$ in any dimension $n\ge1$. 
The estimates involve a local $L^p$ integral and the usual $(p-1)$-tail of the weak solution, with constants and the exponent depending only on $n,p,s$. 
In particular, if $sp\le p-2$, one may take $\alpha=\min\{p-2,1\}$, and this exponent is optimal when $2<p<3$.
\end{abstract}
\maketitle

\section{Introduction}

In this paper we study the regularity of local weak solutions to the fractional $p$-Laplace equation
\begin{equation}\label{eq:equation}
 (-\Delta_p)^s u=0\qquad\text{in }\ \Omega\subset \R^n
 \qquad \text{with}\ \ n\ge 1,  \quad  0<s<1,\quad 1<p<\infty,
\end{equation}
where the fractional $p$-Laplace operator of order $s$ is  given by
\[
 (-\Delta_p)^s u(x)=\mathrm{P.V.}\int_{\R^n} \frac{|u(x)-u(y)|^{p-2}(u(x)-u(y))}{|x-y|^{n+sp}}\,dy,
\]
and $\Omega$ is an open set.
Equation~\eqref{eq:equation} is the Euler--Lagrange equation of the fractional Sobolev energy 
\[
\iint_{\R^n \times\R^n} \frac{|u(x)-u(y)|^p}{|x-y|^{n+sp}}\,dy\,d x.
\]
By a local weak solution of \eqref{eq:equation} (also called a fractional $p$-harmonic function), we mean a function $u\in W^{s,p}_{\rm loc}(\Omega)\cap L^{p-1}_{sp}(\R^n)$ satisfying the weak formulation~\eqref{eq:weak}; see Section~\ref{sec:prelim}. 

In the local setting, for $p$-harmonic functions, namely, weak solutions of the $p$-Laplace equation
$-\operatorname{div}(|Du|^{p-2}Du)=0$,
the H\"older continuity of the gradient is classical. 
It was proved by Ural'tseva~\cite{Uraltseva} for $p\ge2$ (see also Evans~\cite{Evans}), and by Lewis~\cite{Lewis}, DiBenedetto~\cite{DiBenedetto} and Tolksdorf~\cite{Tolksdorf} for every $p>1$. 
See also Uhlenbeck~\cite{Uhlenbeck} for the $p$-Laplace system.  
In the nonlocal setting, whether  weak solutions of~\eqref{eq:equation} enjoy the same regularity has been a well-known open problem; see, for instance, \cite{Cozzi,BLS,BDLMS,BT} and the discussion in~\cite{GJS}. 
Our main result answers this question in the full range of the parameters $n$,  $s$ and $p$.

\subsection{Main results}

\begin{theorem}[Gradient H\"older estimate]\label{thm:uniform}
Let $n\ge1$, $0<s<1$ and $1<p<\infty$. There exist $c\ge1$ and
$\alpha\in(0,1)$, depending only on $n,p,s$, such that every local weak solution $u$ of~\eqref{eq:equation} is in $C^{1,\alpha}_{\rm loc}(\Omega)$ and
\begin{equation}\label{eq:main-structural}
\begin{aligned}
&r\|Du\|_{L^\infty(B_r(x_0))}+r^{1+\alpha}[Du]_{C^{0,\alpha}(B_r(x_0))}\notag\\
&\qquad\le c\left[\left(\fint_{B_{8r}(x_0)}|u-u_{0}|^p\,dx\right)^{1/p}+\Tail(u-u_{0};x_0,8r)\right]
\end{aligned}\end{equation}
whenever $B_{8r}(x_0)\Subset\Omega$ and $u_0\in\R$, where the tail is defined in~\eqref{eq:tail}. 
Moreover, if $sp\le p-2$, then the same conclusion holds with
\begin{equation}\label{eq:main-low-exp}
 \alpha=\min\{p-2,1\}.
\end{equation}
In particular, if $sp\le p-2$ and $p\ge3$, then $u\in C^{1,1}_{\rm loc}(\Omega)$.
\end{theorem}

For $2<p<3$ and $0<sp\le p-2$, the exponent $\alpha=p-2$ in~\eqref{eq:main-low-exp} is optimal; see Lemma~\ref{rem:sharpness}.
The proof of Theorem~\ref{thm:uniform} begins with an interior Lipschitz bound. 
Although this bound is contained in~\eqref{eq:main-structural}, we state it separately, since it is established without assuming any continuity of the gradient and serves as the starting point for the gradient H\"older estimates in both regimes $sp>p-2$ and $sp\le p-2$.

\begin{theorem}[Lipschitz estimate]\label{thm:thm:main-lip}
Let $n\ge1$, $0<s<1$ and $1<p<\infty$. Every local weak solution $u$
of~\eqref{eq:equation} is locally Lipschitz in $\Omega$. Moreover, there is
$c=c(n,p,s)\ge1$ such that
\begin{equation}\label{pl:eq:main-lip}
 r\|Du\|_{L^\infty(B_r(x_0))}
 \le c\left[\left(\fint_{B_{8r}(x_0)}|u-u_{0}|^p\,dx\right)^{1/p}
       +\Tail(u-u_{0};x_0,8r)\right]
\end{equation}
whenever $B_{8r}(x_0)\Subset\Omega$ and $u_{0}\in\R$.
\end{theorem}

For $sp>p-2$, a Lipschitz bound was obtained in~\cite{BS} by viscosity methods. 
For $sp\le p-2$, Theorem~\ref{thm:thm:main-lip} is new to the best of our knowledge; it shows that Lipschitz regularity persists at and beyond the threshold $p=2/(1-s)$, where it was not expected in~\cite[Section~1.2]{GJS}, although no counterexample with zero right-hand side was known.

\subsection{Previous regularity results and novelty}

Local boundedness, H\"older continuity and Harnack inequalities for solutions of~\eqref{eq:equation} and of more general equations with measurable kernels were proved by
Di~Castro, Kuusi and Palatucci~\cite{DKPH,DKP}, who introduced the tail term to control long-range interactions.
We also refer to~\cite{Cozzi,KMS,KKP} for De Giorgi-type, self-improving and potential-theoretic results, to~\cite{KMS2} for equations with measure data, to~\cite{Lindgren} for viscosity solutions, and to earlier works of the authors and their collaborators~\cite{BKO,BDOR,OS,LOS} for regularity
results for more general nonlocal equations.

Higher regularity was obtained by finite-difference methods
in the weak formulation. Brasco and Lindgren~\cite{BL} proved higher Sobolev regularity for $p\ge2$, while local $C^{0,\gamma}$-regularity for every $\gamma<\min\{1,sp/(p-1)\}$ was established in~\cite{BLS} for $p\ge2$ and in~\cite{GL} for $1<p<2$.
Further results on Sobolev and H\"older regularity can be found in~\cite{BDLMS,BDLMSsing}.
In particular, local $W^{1,q}$-regularity for every $q<\infty$ was established in~\cite{BDLMS} for $p\ge2$ and $sp>p-2$.
We refer to~\cite{DKLN,BDLM} for higher differentiability and gradient estimates for the fractional $p$-Laplace equation, and to~\cite{DKLN2} for gradient H\"older regularity and potential estimates for nonlinear nonlocal equations with uniformly elliptic nonlinearities.

Lipschitz and gradient H\"older estimates are more recent.
Biswas and Topp~\cite{BT} proved local Lipschitz bounds for $(-\Delta_p)^su=f$ with bounded $f$ when $sp>p-1$, and with H\"older continuous $f$ when $sp=p-1$.
For the homogeneous equation~\eqref{eq:equation}, Biswas and Sen~\cite{BS} extended these bounds to $sp>p-2$.
Both proofs rely on the Ishii--Lions method~\cite{IL,BCI} for viscosity solutions and the equivalence between weak and viscosity solutions~\cite{KKL}.
Starting from these bounds, Giovagnoli, Jesus and Silvestre~\cite{GJS} proved the first interior $C^{1,\alpha}$ estimate for~\eqref{eq:equation} with the usual tail in the range $2\le p<2/(1-s)$, or equivalently, $p\ge2$ and $sp>p-2$.
In the singular range, Zhang~\cite{Zhang} proved $C^{1,\alpha}$ estimates for globally bounded weak solutions when $n\ge2$, $1<p<2$ and $sp>p-1$, by an affine approximation argument starting from the Lipschitz bound of~\cite{BT}.
Gradient H\"older estimates were also obtained in~\cite{GJPoisson} for the nonhomogeneous equation with $p\ge2$ and $sp>p-2$, under optimal conditions relating the parameters to the regularity of the right-hand side.
In the parabolic setting, gradient H\"older regularity was established in~\cite{GJScaloric}, following the Lipschitz estimates in~\cite{JSU,Prasad}.

Thus, all previous gradient H\"older estimates for~\eqref{eq:equation} require $sp>p-2$, with the additional restrictions $sp>p-1$, $n\ge2$ and global boundedness in the singular case $1<p<2$.
For $sp\le p-2$, even local Lipschitz regularity was previously unknown.
To the best of our knowledge, Theorem~\ref{thm:uniform} provides the first gradient H\"older estimate in the full singular range without additional assumptions,
while Theorems~\ref{thm:uniform} and~\ref{thm:thm:main-lip} provide the first gradient estimates in the regime $sp\le p-2$.

Another distinctive feature of our approach is that it relies entirely on weak methods. Viscosity arguments enter the proofs in~\cite{GJS,Zhang} through the Lipschitz bounds of~\cite{BT,BS} and the Ishii--Lions argument in~\cite{GJS}.
Moreover, the level-set estimates in~\cite{GJS} are first derived for smooth solutions of a regularized equation; see~\cite[Section~9]{GJS}. 
In contrast, all our estimates are derived directly from the weak formulation of~\eqref{eq:equation} and the equations satisfied by finite differences of the solution.
We use neither viscosity solutions nor regularized equations.

\subsection{Strategy of the proof}

The distinction between the two parameter ranges $sp>p-2$ and $sp\le p-2$ arises naturally from the structure of the equations satisfied by finite differences of the solution.
More precisely, viewing these equations as linear equations, we write the kernel (see~\eqref{fd:translation-linear}) as
\[
\begin{aligned}
\mathcal A_h(x,y)K(x,y)&=\frac{p-1}{|x-y|^{n+sp}}
\int_0^1|u_{t,h}(x)-u_{t,h}(y)|^{p-2}\,dt\\
&=\frac{p-1}{|x-y|^{n+\sigma}}\int_0^1 \left|\frac{u_{t,h}(x)-u_{t,h}(y)}{|x-y|}\right|^{p-2} \,dt,
\end{aligned}
\]
where $u_{t,h}(x)=(1-t)u(x)+tu(x+he)$ and
\begin{equation*}
\sigma:=sp-p+2.
\end{equation*}
The sign of $\sigma$ plays a crucial role in both the Lipschitz and gradient H\"older estimates.
When $\sigma>0$, we exploit the positive fractional order of the nonlocal interactions to improve the regularity of the solution.
When $\sigma\le0$, we rely instead on the monotonicity of the exterior integral, which produces a nonnegative reaction term in the equations for finite differences.
The main ideas of the proofs in the two ranges are outlined below.

In both ranges, we use finite differences along ordinary or localized translations $x\mapsto x+h\eta(x)e$.
For localized translations, we use a change of variables in the weak formulation to derive the corresponding equations (Lemma~\ref{lem:weak-difference-transforms}).
In these equations, we retain part of the exterior integral as $F(x,u(x))$.
Since $F(x,t)$ is nondecreasing in $t$, the equations for finite differences contain a zeroth-order term with a nonnegative coefficient.
We first establish uniform H\"older bounds for difference
quotients under suitable conditions.
To obtain the desired estimates without imposing these conditions, we use an iteration over smaller balls, controlling the tails at each scale; see Theorem~\ref{common:iteration}.

\smallskip\noindent\textit{The case $sp>p-2$.}
The Lipschitz bound is proved by Moser iterations.
For $1<p\le2$, we test the equation for localized differences with their powers, using the higher H\"older estimates of~\cite{GL,BLS} to control the error of the change of variables.
For $p>2$, starting from the gradient integrability of~\cite{BDLMS}, we average energy inequalities for directional differences and obtain a gain of integrability through a fractional Sobolev inequality for the gradient.

The gradient H\"older estimate rests on a degenerate and nondegenerate alternative on successively smaller balls (Lemma~\ref{pos:stop}).
Two density estimates either reduce the size of the gradient or ensure that $Du\cdot e\ge1/2$ on a smaller ball for some
unit vector $e$ (Lemmas~\ref{pl:lem:local-cap} and~\ref{dn:lower}).
In the latter case, the kernels are bounded below on a double cone and satisfy an integral upper bound.
Using the H\"older regularity theory for weak solutions of linear nonlocal equations~\cite{DydaKassmann}, we obtain uniform H\"older bounds for difference quotients (Lemma~\ref{dn:nondegenerate}).

For $p>2$, our argument shares with~\cite{GJS} the use of De Giorgi-type level-set estimates to reduce the gradient on successively smaller balls and of the H\"older regularity for linear equations with kernels nondegenerate on cones~\cite{ChS,DydaKassmann,KS,SchwabSilvestre,ImbertSilvestreWeak}.
While~\cite{GJS} relies on the Lipschitz bounds of~\cite{BT,BS} and derives the level-set estimates for smooth solutions of regularized equations, we establish
both estimates directly within the weak formulation.
In particular, we replace the compactness and Ishii--Lions arguments of~\cite{GJS} by a second density estimate for localized finite differences.
Our nondegenerate estimate requires only $Du\cdot e\ge\kappa>0$, rather than the closeness of $Du$ to $e$.
Our approach also covers the singular range $1<p<2$, not treated in~\cite{GJS}, where we handle the singular coefficients by estimates along lines and by treating the coefficient of the zeroth-order term as a measure satisfying a growth condition (Lemma~\ref{dn:linear-measure}).

\smallskip\noindent\textit{The case $sp\le p-2$.}
Here $p>2$, and we rely on the monotonicity of the exterior
integral
\[
 H(x,t)=\int_{\R^n\setminus B}
 A_p(t-u(y))|x-y|^{-n-sp}\,dy
\]
(see \eqref{eq:scalar-power-map} for the definition of $A_p$) rather than on fractional Sobolev estimates of positive order.
At a scale where the iteration stops, we enlarge the exterior part of the equation so that it gives a positive zeroth-order coefficient (Lemma~\ref{low:lip-stop}).
Power and truncation tests in the equations for localized
differences, together with Morrey's inequality, then yield
the Lipschitz bound (Lemma~\ref{lem:regional-lip}).
These tests follow the finite-difference method
of~\cite{BL,BLS,GL}, but the reaction term absorbs the errors
uniformly in the size of $\partial_tH$.

For the gradient, we obtain H\"older estimates by absorption
whenever the reaction dominates the near interactions
(Lemmas~\ref{lem:reaction-global} and~\ref{lem:reaction-local}).
The main difficulty, particularly when $sp=p-2$, is to find
a radius bounded below independently of the normalized
solution at which this condition holds.
Choosing a suitable scale among many disjoint annuli, we obtain such a radius (Lemma~\ref{low:stop}).
This argument treats $sp=p-2$ and $sp<p-2$ together
and uses no limiting equation.
Finally, differentiating the equation for difference quotients once more, we obtain the endpoint exponent~\eqref{eq:main-low-exp} (Lemma~\ref{low:endpoint}), which is optimal when $2<p<3$; see Lemma~\ref{rem:sharpness}.

\smallskip\noindent\textit{Organization.} Section~\ref{sec:prelim} contains the preliminaries, the linear estimates, the weak equations for finite differences and the iteration of the values.
Sections~\ref{sec:positive} and~\ref{sec:nonpositive} prove Theorems~\ref{thm:thm:main-lip} and~\ref{thm:uniform} for $n\ge2$ when $sp>p-2$ and $sp\le p-2$, respectively.
In Section~\ref{sec:dimension-one} the case $n=1$ is reduced to $n=2$ by regarding $(x,z)\mapsto u(x)$ as a solution in $\Omega\times\R$ (Lemma~\ref{subsec:dimension-lift}).
Appendix~\ref{subsec:technical} collects two technical lemmas, and Appendix~\ref{app:sharpness} gives the sharpness example for $2<p<3$ and $sp\le p-2$.

\section{Preliminaries}\label{sec:prelim}

In this section we fix notation and collect the tools used in Sections~\ref{sec:positive} and~\ref{sec:nonpositive}.

\smallskip\noindent\textit{General notation.}
For $p>1$ and $a,b\in\R$, we write
\begin{equation}\label{eq:scalar-power-map}
 A_p(a):=|a|^{p-2}a 
\qquad\text{and}\qquad
\mathcal D_p(a,b):=A_p(a)-A_p(b)
\end{equation}
We write $B_\varrho(x_0)$ for the open ball with center $x_0$ and radius $\varrho$, and $B_\varrho=B_\varrho(0)$.
For a measurable set $E$ with $0<|E|<\infty$, we write $\fint_E v\,dx=|E|^{-1}\int_E v\,dx$.
Unless otherwise indicated, the integrals $\int$ and $\iint$ are taken over $\R^n$ and $\R^n\times\R^n$, respectively.
The symbols $c$ and $\underline c$ denote positive constants whose values may change from line to line.
Without a step subscript, $D$ denotes differentiation.
Open sets are denoted by $\mathcal O$, $\mathcal U$, $\mathcal V$ and related calligraphic symbols.

\smallskip\noindent\textit{Function spaces.}
For $0<s<1$ and $1<p<\infty$, the fractional Sobolev seminorm is
\[
 [v]_{W^{s,p}(\mathcal O)}^p =\iint_{\mathcal O\times\mathcal O}\frac{|v(x)-v(y)|^p}{|x-y|^{n+sp}}\,dx\,dy,
\]
and $W^{s,p}(\mathcal O)$ consists of the functions $v\in L^p(\mathcal O)$ with $[v]_{W^{s,p}(\mathcal O)}<\infty$, normed by $\|v\|_{W^{s,p}(\mathcal O)}=\|v\|_{L^p(\mathcal O)}+[v]_{W^{s,p}(\mathcal O)}$.
We write $v\in W^{s,p}_{\rm loc}(\mathcal O)$ if $v\in W^{s,p}(\mathcal V)$ for every open set $\mathcal V\Subset\mathcal O$, and $H^s=W^{s,2}$.
For test functions we use the spaces
\[
\begin{aligned}
 W^{s,p}_0(\mathcal O)&:=\text{the closure of }C_c^\infty(\mathcal O)\text{ in }W^{s,p}(\R^n),\\
 W^{s,p}_c(\mathcal O)&:=\bigl\{\varphi\in W^{s,p}(\R^n):\ \supp\varphi\ \text{is a compact subset of}\ \mathcal O\bigr\}.
\end{aligned}
\]
In particular, we have $W^{s,p}_c(\mathcal O)\subset W^{s,p}_0(\mathcal O)$.
Conversely, $W^{s,p}_0(\mathcal V)\subset W^{s,p}_c(\mathcal O)$ whenever $\mathcal V\Subset\mathcal O$.
If $B$ is a ball, then every function in $W^{s,p}(\R^n)$ vanishing almost everywhere outside $B$ belongs to $W^{s,p}_0(B)$, as one sees by dilating about the center of $B$ and mollifying.

\smallskip\noindent\textit{Difference quotients.}
For a fixed direction $e\in\mathbb S^{n-1}$ and $h\in \R \setminus\{0\}$, we use $D_h u$ for the ordinary directional difference quotient and $\widetilde D_h u$ for the centered quotient, given by
\begin{equation}\label{def:Dhu}
 D_h u :=\frac{d_h u}{h}
 \quad \text{and}\quad
 \widetilde D_h u:=\frac{d_h u-d_{-h}u}{2h},
\end{equation}
where
\begin{equation}\label{def:uh}
u_h(x):= u(x+he)
\quad \text{and}\quad
d_h u:=u_h-u.
\end{equation}
The same notation is used for translations and differences of other functions in the specified direction.
For a localized translation with $\eta\in C^\infty_c(\R^n)$, we write
\begin{equation}\label{def:hatDhu}
 \widehat d_h u=\widehat u_h-u \ \ \text{and}\ \  \widehat D_h u=\frac{\widehat d_h u}{h},
 \ \ \text{where}\ \ \widehat u_h=u\circ T_h  \ \ \text{with}\ \ T_h(x)=x+h\eta(x)e.
\end{equation}
For comparison with transformed kernels, we write
\begin{equation*}
 K(x,y):=|x-y|^{-n-sp}.
\end{equation*}

\smallskip\noindent\textit{Weak solutions.}
The usual tail and its ambient space are
\begin{equation}\label{eq:tail}
 \begin{split}
 \Tail(v;x_0,r)&=
 \left(r^{sp}\int_{\R^n\setminus B_r(x_0)}
       \frac{|v(y)|^{p-1}}{|y-x_0|^{n+sp}}\,dy\right)^{1/(p-1)},\\
 L^{p-1}_{sp}(\R^n)&=
 \left\{v\in L^{p-1}_{\mathrm{loc}}(\R^n):
       \int_{\R^n}\frac{|v(y)|^{p-1}}{(1+|y|)^{n+sp}}\,dy<\infty\right\}.
 \end{split}
\end{equation}
A function $u\in W^{s,p}_{\rm loc}(\Omega)\cap L^{p-1}_{sp}(\R^n)$ is a local weak solution of~\eqref{eq:equation} if
\begin{equation}\label{eq:weak}
 \frac12\iint A_p(u(x)-u(y))\bigl(\varphi(x)-\varphi(y)\bigr) K(x,y)\,dx\,dy=0
\end{equation}
for every $\varphi\in W^{s,p}_0(\mathcal O)$ and every bounded open set $\mathcal O\Subset\Omega$.
We often use the following standard estimate.
Let $\mathcal U\subset\mathcal O$ be open sets, let $w$ be a measurable function on $\mathcal O$ with $w\in W^{s,p}_{\rm loc}(\mathcal U)$ and $\int_{\mathcal O}|w(y)|^{p-1}(1+|y|)^{-n-sp}\,dy<\infty$, and let $\mathcal C\subset\mathcal U$ be compact.
Then there is a constant $c$, depending on $n,p,s,\mathcal C,\mathcal U$ and $w$, such that
\begin{equation}\label{eq:test-continuity}
 \iint_{\mathcal O\times\mathcal O}|w(x)-w(y)|^{p-1}|\varphi(x)-\varphi(y)|K(x,y)\,dx\,dy
 \le c\|\varphi\|_{W^{s,p}(\R^n)}
\end{equation}
for every $\varphi\in W^{s,p}(\R^n)$ with $\supp\varphi\subset\mathcal C$.
Indeed, let $\mathcal V\Subset\mathcal U$ be a neighborhood of $\mathcal C$.
On $\mathcal V\times\mathcal V$ we use H\"older's inequality, and for $x\in\mathcal C$ and $y\in\mathcal O\setminus\mathcal V$ we use $|x-y|\ge c^{-1}(1+|y|)$.
Applying~\eqref{eq:test-continuity} with $\mathcal O=\R^n$, $\mathcal U=\Omega$ and $w=u$, we see that~\eqref{eq:weak} holds for every $\varphi\in W^{s,p}_c(\Omega)$, and that it suffices to verify~\eqref{eq:weak} for $\varphi\in C_c^\infty(\Omega)$.
In particular, every Lipschitz function with compact support in $\Omega$ is an admissible test function.

\subsection{Known estimates}

We first recall local boundedness.
Let $u$ be a local weak solution of~\eqref{eq:equation}, let $u_0\in\R$, and let $B_{8r}(x_0)\Subset\Omega$.
Applying the local boundedness estimate for weak subsolutions in~\cite[Theorem~4]{KKP} to $u-u_0$ and $u_0-u$, and covering $B_{3r}(x_0)$ by finitely many balls of radius $r$ centered in $B_{3r}(x_0)$, we obtain
\begin{align}\label{eq:local-bound}
 &\|u-u_{0}\|_{L^\infty(B_{3r}(x_0))}+\Tail(u-u_{0};x_0,3r)\notag\\
 &\qquad\le c(n,p,s)\left[
 \left(\fint_{B_{8r}(x_0)}|u-u_{0}|^p\,dx\right)^{1/p}
 +\Tail(u-u_{0};x_0,8r)\right].
\end{align}
Here the tails with respect to the smaller balls are estimated by splitting the integrals at $B_{8r}(x_0)$.
Outside $B_{8r}(x_0)$ the distances to the centers are comparable to $|y-x_0|$, and on $B_{8r}(x_0)$ we use H\"older's inequality.

We also use the following consequence of the Caccioppoli estimate with tail in~\cite[Theorem~1.4]{DKP}.

\begin{lemma}[Caccioppoli estimate]\label{lem:caccioppoli}
Let $n\ge1$, $1<p<\infty$, $0<s<1$, and $0<\theta<1$.
Let $u$ be a local weak solution of~\eqref{eq:equation}, and suppose that $B_r(x_0)\Subset\Omega$.
Then, for every $u_0\in\R$,
\begin{equation*}
 r^{s-n/p}[u]_{W^{s,p}(B_{\theta r}(x_0))}
 \le c\left[
 \left(\fint_{B_r(x_0)}|u-u_0|^p\,dx\right)^{1/p}
 +\Tail(u-u_0;x_0,r)
 \right],
\end{equation*}
where $c=c(n,p,s,\theta)$.
\end{lemma}

The estimate follows from~\cite[Theorem~1.4]{DKP}, applied to $(u-u_0)_+$ and $(u-u_0)_-$ with a cutoff function which is equal to one on $B_{\theta r}(x_0)$ and supported in $B_{(1+\theta)r/2}(x_0)$.
Although~\cite[Theorem~1.4]{DKP} is stated for functions in $W^{s,p}(\R^n)$, its proof uses only the local energy and the tail when the cutoff function has compact support, and hence it applies to local weak solutions.

We next record the H\"older estimates for weak solutions in the form used below.

\begin{lemma}[Local H\"older estimates]\label{lem:weak-holder}
Let $n\ge1$, $1<p<\infty$, $0<s<1$, and $0<\xi<\min\{1,sp/(p-1)\}$.
If $v$ is a local weak solution of $(-\Delta_p)^s v=0$ in $B_5$, $v\in L^\infty(B_5)$, and $v$ has finite usual tail, then
\begin{equation}\label{eq:initial-homogeneous}
 [v]_{C^{0,\xi}(B_4)}
 \le c\bigl(\|v\|_{L^\infty(B_5)}+\Tail(v;0,5)\bigr).
\end{equation}
If $p\ge2$, $v\in L^\infty(\R^n)$ is a local weak solution of $(-\Delta_p)^s v=f$ in $B_5$, and $f\in L^\infty(B_5)$, then
\begin{equation}\label{eq:initial-forced}
 [v]_{C^{0,\xi}(B_4)}
 \le c\bigl(\|v\|_{L^\infty(\R^n)}
              +\|f\|_{L^\infty(B_5)}^{1/(p-1)}\bigr).
\end{equation}
In both estimates, $c$ depends only on $n,p,s,\xi$.
\end{lemma}

\begin{proof}
For the homogeneous equation, we apply~\cite[Theorem~1.1]{GL} when $1<p<2$ and~\cite[Theorem~1.4]{BLS} with zero right-hand side when $p\ge2$; for the second assertion, we apply~\cite[Theorem~1.4]{BLS} with $q=\infty$.
These results are proved directly from the weak formulation and give H\"older estimates on concentric balls.
To obtain the stated radii, we fix $\varrho\in(0,1/8)$ and apply them on the balls $B_{4\varrho}(z)$ with $z\in\overline B_4$.
Splitting the tail at $B_5$ and using $|y-z|\ge|y|/5$ for $|y|\ge5$, we have $\Tail(v;z,\varrho)\le c(\|v\|_{L^\infty(B_5)}+\Tail(v;0,5))$.
Pairs of points in $B_4$ at distance at least $\varrho$ are controlled by the supremum bound.
This proves~\eqref{eq:initial-homogeneous}, and the same argument with $\Tail(v;z,\varrho)\le c\|v\|_{L^\infty(\R^n)}$ proves~\eqref{eq:initial-forced}.
\end{proof}

We use~\eqref{eq:initial-forced} for a function set equal to zero outside $B_8$; no global boundedness is imposed on the original solution.

The following lemma follows by scaling from the fractional Poincar\'e inequality in~\cite[Lemma~4.7]{Cozzi}, the zero-extension estimate in~\cite[Lemma~5.1]{DNPV}, and the Sobolev embeddings in~\cite[Theorems~6.7, 6.10 and~8.2]{DNPV}.

\begin{lemma}[Fractional Sobolev--Poincar\'e inequality]
\label{lem:fractional-sobolev-poincare}
Let $n\ge1$, $0<t<1$, and $r>0$. Set
\[
 \kappa_1=
 \begin{cases}
 \displaystyle\frac{n}{n-2t},&2t<n,\\[2mm]
 2,&2t\ge n.
 \end{cases}
\]
Suppose that $v\in W^{t,2}(B_{3r})$ and $v=0$ almost everywhere on $B_{3r}\setminus B_{2r}$.
Let $v_{\mathrm{ext}}$ denote its zero extension to $\R^n$.
Then $v_{\mathrm{ext}}\in W^{t,2}(\R^n)$ and
\begin{equation*}
 r^{-2t}\|v\|_{L^2(B_{3r})}^2
 +[v_{\mathrm{ext}}]_{W^{t,2}(\R^n)}^2
 \le c[v]_{W^{t,2}(B_{3r})}^2.
\end{equation*}
Moreover,
\begin{equation}\label{eq:fractional-sobolev-poincare}
 \|v\|_{L^{2\kappa_1}(B_{3r})}^2
 \le c r^{2t+n/\kappa_1-n}[v]_{W^{t,2}(B_{3r})}^2,
\end{equation}
where $c$ depends only on $n,t$.
\end{lemma}

Finally, we use the following numerical form of the De Giorgi iteration; see~\cite[Lemma~7.1]{Giusti}.

\begin{lemma}\label{lem:dg-iteration}
Let $C>0$, $b>1$, and $\theta>0$. Suppose that $Y_j\ge0$ and $Y_{j+1}\le Cb^jY_j^{1+\theta}$ for $j=0,1,\ldots$.
If $Y_0\le C^{-1/\theta}b^{-1/\theta^2}$, then
\[
 Y_j\le C^{-1/\theta}b^{-1/\theta^2-j/\theta}
 \longrightarrow0.
\]
\end{lemma}

\subsection{Difference quotients in the weak formulation}
\label{subsec:weak-finite-differences}

We derive the weak equations satisfied by finite differences of a solution, along localized translations $x\mapsto x+h\eta(x)e$ and along ordinary translations $x\mapsto x+he$.
For localized translations we change variables in the weak formulation, while for ordinary translations we translate the test function.
In both cases the resulting identities hold for test functions in fractional Sobolev spaces.

\smallskip\noindent\textit{Localized translations.}
Let $p>1$ and $0<s<1$, let $\mathcal O$ be a ball or $\R^n$, and let $\mathcal U\Subset\mathcal O$ be open.
Fix a direction $e\in\mathbb S^{n-1}$ and a function $\eta\in C_c^\infty(\mathcal U)$, extended by zero outside $\mathcal U$, and choose $h>0$ so that $h\|D\eta\|_\infty\le1/2$.
With $T_h$ and the localized differences in~\eqref{def:hatDhu}, we set
\begin{equation}\label{fd:notation}
 J_h(x)=\det DT_h(x)=1+hD_e\eta(x),\qquad
 K_h(x,y)=\frac{J_h(x)J_h(y)}{|T_h(x)-T_h(y)|^{n+sp}}.
\end{equation}

\begin{lemma}[Localized translations]\label{lem:localized-translation}
Let $\mathcal O$, $\mathcal U$, $\eta$, $e$ and $h$ be as above.
\begin{enumerate}[label=\textup{(\roman*)}]
\item $T_h$ is a smooth diffeomorphism of $\R^n$ which is the identity outside $\supp\eta$ and satisfies $T_h(\mathcal U)=\mathcal U$ and $T_h(\mathcal O)=\mathcal O$.
Moreover, $1/2\le J_h\le3/2$ and $\frac12|x-y|\le|T_h(x)-T_h(y)|\le\frac32|x-y|$ for $x,y\in\R^n$; in particular, $K_h\le cK$ with $c=c(n,p,s)$.
\item For every ball $B$ and all $x,y\in B$ with $x\ne y$, we have
\begin{equation}\label{eq:KhK}
 |K_h(x,y)-K(x,y)|
 \le ch\|D\eta\|_{L^\infty(B)}K(x,y)
\end{equation}
and
\begin{equation}\label{fd:local-kernel-errors}
\begin{aligned}
 \frac1h\left|2K-
       \left(\frac1{J_h(x)}+\frac1{J_h(y)}\right)K_h\right|
 &\le c\|D\eta\|_{L^\infty(B)}K,\\
 \frac1h\left|\frac1{J_h(x)}-\frac1{J_h(y)}\right|K_h
 &\le c\|D^2\eta\|_{L^\infty(B)}|x-y|K,
\end{aligned}
\end{equation}
where the kernels are evaluated at $(x,y)$ and $c=c(n,p,s)$.
\item If $\varphi\in W^{s,p}_c(\mathcal U)$, then $\varphi\circ T_h^{-1}$ and $\varphi/J_h$ belong to $W^{s,p}_c(\mathcal U)$, and $\varphi\mapsto\varphi/J_h$ is a bounded linear map on $W^{s,p}(\R^n)$.
If $w\in W^{s,p}_{\rm loc}(\mathcal U)\cap L^\infty_{\rm loc}(\mathcal U)$, then also $w\circ T_h\in W^{s,p}_{\rm loc}(\mathcal U)\cap L^\infty_{\rm loc}(\mathcal U)$.
\end{enumerate}
\end{lemma}

\begin{proof}
(i) For each $X\in\R^n$, the map $x\mapsto X-h\eta(x)e$ is a contraction with Lipschitz constant at most $1/2$, so that $T_h(x)=X$ has a unique solution.
Since $J_h=1+hD_e\eta\in[1/2,3/2]$, the inverse $T_h^{-1}$ is smooth.
As $T_h$ is the identity outside $\supp\eta\subset\mathcal U\subset\mathcal O$, it maps $\R^n\setminus\mathcal U$ and $\R^n\setminus\mathcal O$ onto themselves, and hence also $\mathcal U$ and $\mathcal O$.
The two-sided bound follows from $|T_h(x)-T_h(y)-(x-y)|=h|\eta(x)-\eta(y)|\le\frac12|x-y|$.

(ii) Let $x,y\in B$. Since $B$ is convex, $|T_h(x)-T_h(y)-(x-y)|\le h\|D\eta\|_{L^\infty(B)}|x-y|$, and $|J_h(x)-1|\le h\|D\eta\|_{L^\infty(B)}$.
Since $|T_h(x)-T_h(y)|\ge|x-y|/2$, the mean value theorem for $t\mapsto t^{-n-sp}$ gives~\eqref{eq:KhK}.
The first estimate in~\eqref{fd:local-kernel-errors} follows in the same way from $\bigl(\frac1{J_h(x)}+\frac1{J_h(y)}\bigr)K_h(x,y)=(J_h(x)+J_h(y))|T_h(x)-T_h(y)|^{-n-sp}$.
The second one follows from $\bigl|\frac1{J_h(x)}-\frac1{J_h(y)}\bigr|K_h(x,y)=|J_h(x)-J_h(y)|\,|T_h(x)-T_h(y)|^{-n-sp}$ and $|J_h(x)-J_h(y)|\le h\|D^2\eta\|_{L^\infty(B)}|x-y|$.

(iii) This follows by changing variables in the seminorms, since $T_h$ and $T_h^{-1}$ are bi-Lipschitz with Jacobians between $1/2$ and $2$ and map compact subsets of $\mathcal U$ onto compact subsets of $\mathcal U$, and since $1/J_h$ is smooth and bounded with bounded gradient.
\end{proof}

We apply this change of variables to a regional form of the weak equation.
Let $u$ be a measurable function on $\mathcal O$ such that
\begin{equation}\label{fd:regional-assumptions}
 u\in W^{s,p}_{\rm loc}(\mathcal U)\cap L^\infty_{\rm loc}(\mathcal U)
 \quad\text{and}\quad
 \int_{\mathcal O}\frac{|u(y)|^{p-1}}{(1+|y|)^{n+sp}}\,dy<\infty,
\end{equation}
and let $F\in C(\mathcal U\times\R)$. We consider the equation
\begin{equation}\label{fd:regional-equation}
 \frac12\iint_{\mathcal O\times\mathcal O}
 A_p(u(x)-u(y))(\varphi(x)-\varphi(y))K(x,y)\,dx\,dy
 +\int_{\mathcal U}F(x,u(x))\varphi(x)\,dx=0 .
\end{equation}
The term $F(x,u(x))$ allows us to retain the exterior integral when working on a ball.
By~\eqref{eq:test-continuity} with $w=u$, and since $F(x,u(x))$ is bounded on compact subsets of $\mathcal U$, both integrals in~\eqref{fd:regional-equation} converge absolutely for every $\varphi\in W^{s,p}_c(\mathcal U)$, and they depend continuously on $\varphi$ as long as the supports stay in a fixed compact subset of $\mathcal U$.
Hence, if~\eqref{fd:regional-equation} holds for every $\varphi\in C_c^\infty(\mathcal U)$, then it holds for every $\varphi\in W^{s,p}_c(\mathcal U)$.
For instance, if $u$ is a local weak solution of~\eqref{eq:equation} in $\Omega$ and $\mathcal U\Subset\Omega$, then~\eqref{fd:regional-assumptions} and~\eqref{fd:regional-equation} hold with $\mathcal O=\R^n$ and $F=0$, by~\eqref{eq:weak} and~\eqref{eq:local-bound}.

\begin{lemma}\label{lem:weak-difference-transforms}
Let $\mathcal O$, $\mathcal U$, $\eta$, $e$, $h$, $u$ and $F$ be as above, and suppose that~\eqref{fd:regional-equation} holds for every $\varphi\in C_c^\infty(\mathcal U)$.
Then $T_h$ is a smooth diffeomorphism of $\R^n$ which is the identity outside $\supp\eta$ and satisfies $T_h(\mathcal U)=\mathcal U$, $T_h(\mathcal O)=\mathcal O$ and $1/2\le J_h\le3/2$.
Moreover, for every $\varphi\in W^{s,p}_c(\mathcal U)$ we have
\begin{equation}\label{fd:standard-difference}
\begin{aligned}
 &\frac12\iint_{\mathcal O\times\mathcal O}
 \mathcal D_p(\widehat u_h(x)-\widehat u_h(y),u(x)-u(y))
 (\varphi(x)-\varphi(y))K(x,y)\,dx\,dy\\
 &\quad+\int_{\mathcal U}
       \bigl(F(x,\widehat u_h(x))-F(x,u(x))\bigr)\varphi(x)\,dx\\
 &=\frac12\iint_{\mathcal O\times\mathcal O}
 A_p(\widehat u_h(x)-\widehat u_h(y))
 (\varphi(x)-\varphi(y))(K-K_h)(x,y)\,dx\,dy\\
 &\quad+\int_{\mathcal U}
       \bigl(F(x,\widehat u_h(x))-J_h(x)F(T_h(x),\widehat u_h(x))\bigr)
       \varphi(x)\,dx
\end{aligned}
\end{equation}
and
\begin{equation}\label{fd:compensated-identity}
\begin{aligned}
 &\frac12\iint_{\mathcal O\times\mathcal O}
 A_p(\widehat u_h(x)-\widehat u_h(y))
 \left(\frac{\varphi(x)}{J_h(x)}-\frac{\varphi(y)}{J_h(y)}\right)
 K_h(x,y)\,dx\,dy\\
 &\qquad+\int_{\mathcal U}F(T_h(x),\widehat u_h(x))\varphi(x)\,dx=0,
\end{aligned}
\end{equation}
where all integrals converge absolutely.
\end{lemma}

\begin{proof}
The properties of $T_h$ are contained in Lemma~\ref{lem:localized-translation}(i).
We first consider $\varphi\in C_c^\infty(\mathcal U)$, so that also $\varphi\circ T_h^{-1}\in C_c^\infty(\mathcal U)$.
We test~\eqref{fd:regional-equation} with $\varphi\circ T_h^{-1}$ and change variables $X=T_h(x)$ and $Y=T_h(y)$, which is justified by absolute convergence.
Since $T_h(\mathcal O)=\mathcal O$, $T_h(\mathcal U)=\mathcal U$ and $dX=J_h(x)\,dx$, we obtain
\begin{equation}\label{fd:pullback}
\begin{aligned}
 &\frac12\iint_{\mathcal O\times\mathcal O}
 A_p(\widehat u_h(x)-\widehat u_h(y))
 (\varphi(x)-\varphi(y))K_h(x,y)\,dx\,dy\\
 &\qquad+\int_{\mathcal U}J_h(x)F(T_h(x),\widehat u_h(x))\varphi(x)\,dx=0.
\end{aligned}
\end{equation}
We subtract~\eqref{fd:regional-equation} from~\eqref{fd:pullback}, and add and subtract $A_p(\widehat u_h(x)-\widehat u_h(y))K(x,y)$ in the double integral and $F(x,\widehat u_h(x))$ in the single integral.
This gives~\eqref{fd:standard-difference}.
Replacing $\varphi$ by $\varphi/J_h\in C_c^\infty(\mathcal U)$ in~\eqref{fd:pullback} gives~\eqref{fd:compensated-identity}.

Finally, we extend both identities to $\varphi\in W^{s,p}_c(\mathcal U)$ by approximation with mollifications.
Since $\widehat u_h=u$ outside $\supp\eta$, Lemma~\ref{lem:localized-translation} shows that $\widehat u_h$ satisfies~\eqref{fd:regional-assumptions}.
Moreover, $K_h\le cK$, the map $\varphi\mapsto\varphi/J_h$ is bounded on $W^{s,p}(\R^n)$, and the functions $F(x,u(x))$, $F(x,\widehat u_h(x))$ and $F(T_h(x),\widehat u_h(x))$ are bounded on compact subsets of $\mathcal U$.
Hence, by~\eqref{eq:test-continuity} applied with $w=u$ and with $w=\widehat u_h$, all integrals in~\eqref{fd:standard-difference} and~\eqref{fd:compensated-identity} converge absolutely and depend continuously on $\varphi$ with respect to the norm of $W^{s,p}(\R^n)$, as long as the supports stay in a fixed compact subset of $\mathcal U$.
\end{proof}
\smallskip\noindent\textit{Ordinary translations.}
For ordinary translations the kernel is unchanged, and we may also restrict the interactions to short distances.
Let $\mathcal U\subset\R^n$ be open, let $\chi\in C_c^\infty(\R^n)$ be even, let $F\in C(\mathcal U\times\R)$, and let $u$ be measurable on $\R^n$.
Let $\mathcal X(\mathcal U)$ denote either $C_c^\infty(\mathcal U)$ or $W^{s,p}_0(\mathcal U)$, and suppose that
\begin{equation}\label{fd:truncated-equation}
 \frac12\iint \chi(x-y)A_p(u(x)-u(y))
       (\varphi(x)-\varphi(y))K(x,y)\,dx\,dy
 +\int_{\mathcal U} F(x,u(x))\varphi(x)\,dx=0
\end{equation}
holds, with absolutely convergent integrals, for every $\varphi\in\mathcal X(\mathcal U)$.
We use the translation $u_h$ of~\eqref{def:uh} in a direction $e\in\mathbb S^{n-1}$.
Let $\mathcal U'\subset\mathcal U$ be open, and let $h\ne0$ satisfy $\mathcal U'+the\subset\mathcal U$ for $0\le t\le1$.
For $\varphi\in\mathcal X(\mathcal U')$, both $\varphi$ and its translate $\varphi_{-h}=\varphi(\cdot-he)$ belong to $\mathcal X(\mathcal U)$.
Testing~\eqref{fd:truncated-equation} with $\varphi_{-h}$, translating both variables by $he$, and subtracting~\eqref{fd:truncated-equation}, we obtain, for every $\varphi\in\mathcal X(\mathcal U')$,
\begin{equation}\label{fd:translation-weak}
\begin{aligned}
 &\frac1{2h}\iint \chi(x-y)
 \mathcal D_p(u_h(x)-u_h(y),u(x)-u(y))\\
 &\hspace{35mm}\times
       (\varphi(x)-\varphi(y))K(x,y)\,dx\,dy\\
 &\qquad=-\int
 \frac{F(x+he,u_h(x))-F(x,u(x))}{h}\varphi(x)\,dx .
\end{aligned}
\end{equation}
Here we used that $\chi(x-y)$ and $K(x,y)$ are invariant under the translation $(x,y)\mapsto(x+he,y+he)$.

To express this identity in terms of $D_hu$ from~\eqref{def:Dhu}, suppose in addition that $F$ is continuously differentiable in $x$ and locally absolutely continuous in its scalar argument.
Put $u_{t,h}(x)=(1-t)u(x)+tu_h(x)$ and set
\begin{equation}\label{fd:translation-coefficients}
\begin{aligned}
 \mathcal A_h(x,y)
 &=(p-1)\int_0^1|u_{t,h}(x)-u_{t,h}(y)|^{p-2}\,dt,\\
 \mathcal B_h(x)
 &=\int_0^1\partial_tF(x+he,u_{t,h}(x))\,dt,\\
 \mathcal F_h(x)
 &=\int_0^1D_xF(x+the,u(x))\cdot e\,dt .
\end{aligned}
\end{equation}
Splitting the difference of $F$ at $F(x+he,u(x))$ gives, for $x\in\mathcal U'$,
\[
 \frac{F(x+he,u_h(x))-F(x,u(x))}{h}
 =\mathcal B_h(x)D_h u(x)+\mathcal F_h(x),
\]
and~\eqref{eq:deiffernece} gives
\[
 \mathcal D_p(u_h(x)-u_h(y),u(x)-u(y))
 =h\mathcal A_h(x,y)(D_hu(x)-D_hu(y)).
\]
In these identities and in~\eqref{fd:translation-linear} below, we use the convention that the products $\mathcal A_h(x,y)(D_hu(x)-D_hu(y))$ and $\mathcal B_h(x)D_hu(x)$ vanish where the difference quotients vanish.
Thus, for every $\varphi\in\mathcal X(\mathcal U')$ with $\mathcal F_h\varphi\in L^1(\R^n)$, for instance when $\mathcal F_h$ is bounded on $\mathcal U'$, the identity~\eqref{fd:translation-weak} becomes
\begin{equation}\label{fd:translation-linear}
\begin{aligned}
 &\frac12\iint \chi(x-y)\mathcal A_h(x,y)
 (D_h u(x)-D_h u(y))
 (\varphi(x)-\varphi(y))K(x,y)\,dx\,dy\\
 &\qquad+\int\mathcal B_hD_h u\varphi\,dx
 =-\int\mathcal F_h\varphi\,dx ,
\end{aligned}
\end{equation}
and all integrals in~\eqref{fd:translation-linear} converge absolutely.
For $1<p<2$, the coefficient $\mathcal A_h$ may be unbounded, and we verify the integrability of the coefficients when applying~\eqref{fd:translation-linear}.

\subsection{Linear equations with kernels nondegenerate on cones}
\label{subsec:weak-linear-inputs}

For a measurable kernel $\mathcal K:\R^n\times\R^n\to[0,\infty]$ with $\mathcal K(x,y)=\mathcal K(y,x)$, we write
\[
 \mathcal E_{\mathcal K}(v,\varphi)
 =\frac12\iint_{\R^n\times\R^n}
 (v(x)-v(y))(\varphi(x)-\varphi(y))\mathcal K(x,y)\,dx\,dy
\]
whenever the integral converges absolutely.
All suprema concerning measurable kernels are understood as essential suprema.
We first record an identity for truncations, which holds for every such kernel.

\begin{lemma}[Caccioppoli identity for truncations]\label{lem:truncation-caccioppoli}
Let $\mathcal K$ be a nonnegative symmetric kernel, $k\in\R$, and $0\le\eta\le1$.
Write $v_k^+=(v-k)_+$ and $v_k^-=(k-v)_+$.
Whenever the integrals below are finite, we have
\begin{equation}\label{eq:truncation-caccioppoli}
\begin{aligned}
 &\mathcal E_{\mathcal K}(\eta v_k^+,\eta v_k^+)
   +\iint \eta(x)^2 v_k^+(x)v_k^-(y)\mathcal K(x,y)\,dx\,dy\\
 &=\mathcal E_{\mathcal K}(v,\eta^2v_k^+)
   +\frac12\iint |\eta(x)-\eta(y)|^2
        v_k^+(x)v_k^+(y)\mathcal K(x,y)\,dx\,dy .
\end{aligned}
\end{equation}
If $\eta^2v_k^+$ is an admissible test function, the weak equation gives the first term on the right.
For the lower truncation, we replace $(v,k)$ by $(-v,-k)$ and use the test function $-\eta^2v_k^-$ in the equation for $v$.
\end{lemma}

\begin{proof}
Since $v-k=v_k^+-v_k^-$ and $v_k^+v_k^-=0$, we have
\begin{equation}\label{eq:truncation-product}
\begin{aligned}
 &(v(x)-v(y))\bigl(\eta(x)^2v_k^+(x)-\eta(y)^2v_k^+(y)\bigr)\\
 &=|\eta(x)v_k^+(x)-\eta(y)v_k^+(y)|^2
   -|\eta(x)-\eta(y)|^2v_k^+(x)v_k^+(y)\\
 &\qquad+\eta(x)^2v_k^+(x)v_k^-(y)
        +\eta(y)^2v_k^+(y)v_k^-(x).
\end{aligned}
\end{equation}
We integrate this identity against $\frac12\mathcal K(x,y)\,dx\,dy$ and interchange $x$ and $y$ in the last term.
\end{proof}

In the rest of this subsection we assume that $n\ge2$ and $0<\sigma<2$.
We consider kernels which are bounded below on a double cone and satisfy only an integral upper bound.
For a unit vector $e$ and $0<\vartheta<1$, put
\[
 \Gamma_e=\left\{z\ne0:
 \min\left\{\left|\frac z{|z|}-e\right|,
             \left|\frac z{|z|}+e\right|\right\}<\vartheta\right\}.
\]
We assume that $\mathcal K$ is a measurable nonnegative symmetric kernel and that, for some $\lambda,\Lambda>0$,
\begin{equation}\label{dn:linear-kernel}
 \begin{aligned}
 \mathcal K(x,y)&\ge
 \lambda\mathbf1_{\Gamma_e}(x-y)|x-y|^{-n-\sigma},\\
 \sup_{x\in\R^n}\int_{\R^n\setminus B_\rho(x)}
       \mathcal K(x,y)\,dy&\le\Lambda\rho^{-\sigma}
       \qquad(\rho>0).
 \end{aligned}
\end{equation}
Such kernels arise in the equations for difference quotients when one directional derivative of the solution is positive; see Lemma~\ref{dn:nondegenerate}.
We do not assume a pointwise upper bound for $\mathcal K$, since such a bound is not available in the singular case $1<p<2$.

\begin{lemma}[Energy comparison]\label{lem:local-energy}
Assume~\eqref{dn:linear-kernel}.
For every ball $B$ and every $v\in H^{\sigma/2}(B)$,
\begin{equation}\label{eq:local-energy-ball}
 c^{-1}[v]_{H^{\sigma/2}(B)}^2
 \le\iint_{B\times B}|v(x)-v(y)|^2\mathcal K(x,y)\,dx\,dy
 \le c[v]_{H^{\sigma/2}(B)}^2,
\end{equation}
and consequently
\begin{equation}\label{dn:linear-energy}
 c^{-1}[\varphi]_{H^{\sigma/2}(\R^n)}^2
 \le\mathcal E_{\mathcal K}(\varphi,\varphi)
 \le c[\varphi]_{H^{\sigma/2}(\R^n)}^2
 \qquad(\varphi\in H^{\sigma/2}(\R^n)).
\end{equation}
Moreover, for every $\rho>0$,
\begin{equation}\label{eq:local-energy-cutoff}
 \sup_{x\in\R^n}\int\min\left\{1,\frac{|x-y|^2}{\rho^2}\right\}\mathcal K(x,y)\,dy
 \le c\rho^{-\sigma}.
\end{equation}
Here $c$ depends only on $n,\sigma,\lambda,\Lambda,\vartheta$.
\end{lemma}

\begin{proof}
\textit{Proof of~\eqref{eq:local-energy-cutoff}.}
Splitting $B_\rho(x)$ into the annuli $B_{2^{-k}\rho}(x)\setminus B_{2^{-k-1}\rho}(x)$, $k\ge0$, and using the second inequality in~\eqref{dn:linear-kernel} on each annulus, we obtain
\[
 \int_{B_\rho(x)}|x-y|^2\mathcal K(x,y)\,dy
 \le\sum_{k=0}^\infty(2^{-k}\rho)^2\Lambda(2^{-k-1}\rho)^{-\sigma}
 =c(\sigma)\Lambda\rho^{2-\sigma},
\]
since $\sigma<2$. Together with the second inequality in~\eqref{dn:linear-kernel}, this proves~\eqref{eq:local-energy-cutoff}.

\medskip\noindent\textit{Lower bound in~\eqref{eq:local-energy-ball}.}
Let $\Gamma=\{z\ne0:|z\cdot e|\ge(1-\vartheta^2/4)|z|\}$.
Since $|\omega\mp e|^2=2\mp2\,\omega\cdot e$ for $\omega\in\mathbb S^{n-1}$, we have $\Gamma\subset\Gamma_e$, and hence $\mathcal K(x,y)\ge k_*(x-y)$ with $k_*(z)=\lambda\mathbf1_{\Gamma}(z)|z|^{-n-\sigma}$.
The family of measures $k_*(y-x)\,dy$, $x\in\R^n$, is symmetric, since $k_*$ is even, and it satisfies the assumptions of~\cite[Theorem~1.5]{DydaKassmann} with $\alpha=\sigma$: condition~(T) holds with $\nu_*=\nu^*=k_*(z)\,dz$, condition~(ND) holds with the single subspace $\R^n$, and conditions~(U) and~(S) follow from the homogeneity of $k_*$; see also~\cite[Example~3]{DydaKassmann}.
Hence there is $A\ge1$, depending only on $n,\sigma,\lambda,\vartheta$, such that
\[
 (2-\sigma)[w]_{H^{\sigma/2}(B)}^2
 \le A\iint_{B\times B}|w(x)-w(y)|^2k_*(x-y)\,dx\,dy
\]
for every ball $B=B_\varrho(z)$ with $\varrho\in(0,1)$ and $z\in B_1$, and every $w\in H^{\sigma/2}(B)$.
Both sides are invariant under translations and change by the same factor under dilations, so this inequality holds for every ball.
Since $k_*(x-y)\le\mathcal K(x,y)$, the first inequality in~\eqref{eq:local-energy-ball} follows.

\medskip\noindent\textit{Upper bound in~\eqref{eq:local-energy-ball}.}
Let $B=B_R(x_0)$. For $x\in B$ and $0<r\le R$, the set $B_r(x)\cap B$ contains a ball of radius $r/2$, and hence $|B_r(x)\cap B|\ge c^{-1}r^n$.
For $r=2^{-k}R$, $k\ge0$, put
\[
 I_r=\iint_{\{x,y\in B:\ r<|x-y|\le2r\}}|v(x)-v(y)|^2\mathcal K(x,y)\,dx\,dy .
\]
Averaging $|v(x)-v(y)|^2\le2|v(x)-v(z)|^2+2|v(z)-v(y)|^2$ over $z\in B_r(x)\cap B$, we obtain
\[
 |v(x)-v(y)|^2
 \le cr^{-n}\int_{B_r(x)\cap B}\bigl(|v(x)-v(z)|^2+|v(z)-v(y)|^2\bigr)\,dz .
\]
We insert this inequality into $I_r$.
In the term with $|v(x)-v(z)|^2$, we integrate first in $y$ and use the second inequality in~\eqref{dn:linear-kernel}.
In the term with $|v(z)-v(y)|^2$, we integrate first in $x$ and use the same inequality together with the symmetry of $\mathcal K$, noting that $|y-z|<3r$. Therefore,
\begin{equation}\label{eq:local-energy-dyadic}
 I_r\le c\Lambda r^{-n-\sigma}
 \iint_{\{x,z\in B:\ |x-z|<3r\}}|v(x)-v(z)|^2\,dx\,dz .
\end{equation}
Since $|x-y|<2R$ for $x,y\in B$, the integral in~\eqref{eq:local-energy-ball} equals $\sum_{k\ge0}I_{2^{-k}R}$.
Summing~\eqref{eq:local-energy-dyadic} and using
\[
 \sum_{k\ge0:\ 2^{-k}R>|x-z|/3}(2^{-k}R)^{-n-\sigma}\le2\cdot3^{n+\sigma}|x-z|^{-n-\sigma},
\]
we obtain the second inequality in~\eqref{eq:local-energy-ball}.

\medskip\noindent\textit{Proof of~\eqref{dn:linear-energy}.}
We apply~\eqref{eq:local-energy-ball} with $B=B_R$ and let $R\to\infty$.
\end{proof}

Let $\mathcal O\subset\R^n$ be open, let $v\in H^{\sigma/2}(\R^n)$, and let $\mu$ be a signed measure on $\mathcal O$ which is absolutely continuous with respect to the Lebesgue measure and satisfies $|\mu|(\mathcal C)<\infty$ for every compact set $\mathcal C\subset\mathcal O$.
We say that $L_{\mathcal K}v=\mu$ weakly in $\mathcal O$ if
\begin{equation}\label{dn:weak-linear}
 \mathcal E_{\mathcal K}(v,\varphi)=\int_{\mathcal O}\varphi\,d\mu
 \qquad\text{for every }\varphi\in H^{\sigma/2}_c(\mathcal O)\cap L^\infty(\R^n).
\end{equation}
If $d\mu=f\,dx$, we write $L_{\mathcal K}v=f$.
By~\eqref{dn:linear-energy}, $\mathcal E_{\mathcal K}$ is a bounded bilinear form on $H^{\sigma/2}(\R^n)$.
Hence, approximating $\varphi$ by mollifications and using the dominated convergence theorem, we see that it suffices to verify~\eqref{dn:weak-linear} for $\varphi\in C_c^\infty(\mathcal O)$.
Moreover, if $\mu=0$, then~\eqref{dn:weak-linear} holds for every $\varphi\in H^{\sigma/2}_0(\mathcal O)$, by density.

\begin{lemma}\label{dn:linear-holder}
Assume~\eqref{dn:linear-kernel}.
There are $\gamma\in(0,1)$ and $c\ge1$, depending only on $n,\sigma,\lambda,\Lambda,\vartheta$, such that every weak solution $v\in H^{\sigma/2}(\R^n)\cap L^\infty(\R^n)$ of $L_{\mathcal K}v=0$ in $B_r(x_0)$ satisfies
\begin{equation}\label{dn:linear-holder-estimate}
 \osc_{B_\rho(x_0)}v
 \le c(\rho/r)^\gamma\|v\|_{L^\infty(\R^n)}
 \qquad(0<\rho\le r/2).
\end{equation}
\end{lemma}

\begin{proof}
We use the H\"older estimate of Dyda and Kassmann~\cite[Theorem~1.2]{DydaKassmann}.
The assumptions~\eqref{dn:linear-kernel} are invariant under the rescaling $\mathcal K\mapsto r^{n+\sigma}\mathcal K(x_0+r\,\cdot\,,x_0+r\,\cdot\,)$, since $\Gamma_e$ is a cone, and $v(x_0+r\,\cdot\,)$ is a weak solution in $B_1$ for the rescaled kernel.
Hence we may assume $x_0=0$ and $r=1$.

We apply~\cite[Theorem~1.2]{DydaKassmann} with $d=n$, $\alpha_0=\alpha=\sigma$ and the family of measures $\mu_{\mathcal K}(x,dy)=\mathcal K(x,y)\,dy$, which is compared with $(2-\sigma)|x-y|^{-n-\sigma}\,dy$.
The symmetry condition~\cite[(1.2)]{DydaKassmann} follows from $\mathcal K(x,y)=\mathcal K(y,x)$, and the integrability condition~\cite[(1.3)]{DydaKassmann} is~\eqref{eq:local-energy-cutoff} with $\rho=1$.
Condition~(A) of~\cite{DydaKassmann} requires that $\iint_{B\times B}|w(x)-w(y)|^2\mathcal K(x,y)\,dx\,dy$ and $(2-\sigma)[w]_{H^{\sigma/2}(B)}^2$ are comparable for $w\in H^{\sigma/2}(B)$ and all balls $B=B_\varrho(z)$ with $\varrho\in(0,1)$ and $z\in B_1$; this is~\eqref{eq:local-energy-ball}.
Condition~(B) requires, for $0<\varrho\le R\le1$ and $z\in B_1$, a function $\tau$ with $0\le\tau\le1$, $\tau=1$ on $B_R(z)$ and $\tau=0$ outside $B_{R+\varrho}(z)$ such that
\[
 \sup_{x\in\R^n}\int(\tau(x)-\tau(y))^2\mathcal K(x,y)\,dy
 \le c\varrho^{-\sigma}.
\]
The function $\tau(x)=\min\{1,\varrho^{-1}(R+\varrho-|x-z|)_+\}$ satisfies $|\tau(x)-\tau(y)|\le\min\{1,|x-y|/\varrho\}$, and hence this follows from~\eqref{eq:local-energy-cutoff}.
Condition~(D) requires
\[
 \int_{\R^n\setminus B_{2^j\varrho}(x)}\mathcal K(x,y)\,dy
 \le C\varrho^{-\sigma}\chi_0^{-j}
 \qquad(x\in B_1,\ 0<\varrho\le1,\ j=0,1,2,\ldots)
\]
for some $\chi_0>1$ and $C\ge1$. By~\eqref{dn:linear-kernel}, it holds with $\chi_0=2^\sigma$ and $C=\max\{1,\Lambda\}$.

By~\eqref{dn:linear-energy}, $v$ has finite energy with respect to $\mathcal K$, and the test functions in~\cite[Theorem~1.2]{DydaKassmann}, namely the functions in $L^2(\R^n)$ which have finite energy and vanish almost everywhere outside $B_1$, are the functions in $H^{\sigma/2}(\R^n)$ vanishing almost everywhere outside $B_1$.
These functions belong to $H^{\sigma/2}_0(B_1)$, since $B_1$ is a ball, and hence $\mathcal E_{\mathcal K}(v,\varphi)=0$ for all of them.
Therefore~\cite[Theorem~1.2]{DydaKassmann} gives $\gamma\in(0,1)$ and $c\ge1$, depending only on $n$, $\sigma$ and the constants in~(A), (B) and~(D), hence only on $n,\sigma,\lambda,\Lambda,\vartheta$, such that
\[
 |v(x)-v(y)|\le c\|v\|_{L^\infty(\R^n)}|x-y|^\gamma
 \qquad\text{for almost every }x,y\in B_{1/2}.
\]
This implies~\eqref{dn:linear-holder-estimate} for $x_0=0$ and $r=1$.
\end{proof}

Next, we treat a measure on the right-hand side.
The measure of a level set is controlled by the following trace inequality.

\begin{lemma}\label{dn:trace}
Let $0\le a<\sigma$, and let $\mu$ be a positive measure on $\R^n$ which is absolutely continuous with respect to the Lebesgue measure and satisfies
\[
 \mu(B_\rho(x))\le M\rho^{n-a}
 \qquad(x\in\R^n,\ \rho>0).
\]
Put $\theta=(\sigma-a)/(n-a)\in(0,1)$.
For every measurable set $E$ with $\mu(E)<\infty$ and every $\varphi\in H^{\sigma/2}(\R^n)$,
\begin{equation*}
 \int_E|\varphi|^2\,d\mu
 \le cM^{1-\theta}\mu(E)^\theta
                 [\varphi]_{H^{\sigma/2}(\R^n)}^2,
\end{equation*}
where $c$ depends only on $n,\sigma,a$.
\end{lemma}

\begin{proof}
We may assume $\mu(E)>0$. Put $\nu=\mu\restriction E$ and $\rho_0=(\mu(E)/M)^{1/(n-a)}$.
Since $\sigma<n$, the layer cake formula and the growth assumption give, for every $x\in\R^n$,
\[
\begin{aligned}
 \int|x-y|^{\sigma-n}\,d\nu(y)
 &=(n-\sigma)\int_0^\infty t^{\sigma-n-1}\nu(B_t(x))\,dt\\
 &\le cM\rho_0^{\sigma-a}+\rho_0^{\sigma-n}\mu(E)
 =cM^{1-\theta}\mu(E)^\theta.
\end{aligned}
\]
Let $I_{\sigma/2}=(-\Delta)^{-\sigma/4}$ be the Riesz potential of order $\sigma/2$.
Since $I_{\sigma/2}I_{\sigma/2}=I_\sigma$ and $I_\sigma$ has the kernel $c|x-y|^{\sigma-n}$, Schur's test applied to the adjoint of $I_{\sigma/2}:L^2(\R^n)\to L^2(d\nu)$ yields
\[
 \|I_{\sigma/2}g\|_{L^2(d\nu)}^2
 \le c\Bigl(\sup_x\int|x-y|^{\sigma-n}\,d\nu(y)\Bigr)
       \|g\|_{L^2(\R^n)}^2 .
\]
For $\varphi\in C_c^\infty(\R^n)$, we apply this with $g=(-\Delta)^{\sigma/4}\varphi$, so that $\varphi=I_{\sigma/2}g$ and $\|g\|_{L^2}^2=c[\varphi]_{H^{\sigma/2}(\R^n)}^2$.
For general $\varphi$, we approximate $\varphi$ in $H^{\sigma/2}(\R^n)$ and almost everywhere by functions in $C_c^\infty(\R^n)$, and use Fatou's lemma; here we use that $\mu$ is absolutely continuous.
\end{proof}

\begin{lemma}\label{dn:linear-measure}
Assume~\eqref{dn:linear-kernel} and let $0\le a<\sigma$.
Suppose that $v\in H^{\sigma/2}(\R^n)\cap L^\infty(\R^n)$ satisfies $L_{\mathcal K}v=\mu$ weakly in $B_1$, where $\mu$ is a signed measure on $B_1$ which is absolutely continuous with respect to the Lebesgue measure and satisfies
\begin{equation*}
 |\mu|(B_\rho(x))\le M\rho^{n-a}
 \qquad(B_\rho(x)\subset B_1).
\end{equation*}
Then, with $\gamma$ from Lemma~\ref{dn:linear-holder} and $\beta=\gamma(\sigma-a)/(\gamma+\sigma-a)>0$,
\begin{equation}\label{dn:linear-measure-estimate}
 [v]_{C^{0,\beta}(B_{1/2})}
 \le c\bigl(\|v\|_{L^\infty(\R^n)}+M\bigr).
\end{equation}
The constants depend only on $n,\sigma,a,\lambda,\Lambda,\vartheta$.
\end{lemma}

\begin{proof}
Fix $x_0\in B_{1/2}$ and $0<r\le1/8$, let $\mu_r$ be the restriction of $\mu$ to $B_r(x_0)$, and put $\theta=(\sigma-a)/(n-a)$.
Balls of radius $\varrho\le r$ which meet $B_r(x_0)$ lie in $B_{3r}(x_0)\subset B_1$, and $|\mu|(B_r(x_0))\le Mr^{n-a}$.
Hence $|\mu_r|(B_\varrho(x))\le M\varrho^{n-a}$ for all $x\in\R^n$ and $\varrho>0$, and Lemma~\ref{dn:trace} and the Cauchy--Schwarz inequality give
\begin{equation}\label{dn:trace-local}
 \int_E|\varphi|\,d|\mu|
 \le cM^{(1-\theta)/2}|\mu|(E)^{(1+\theta)/2}[\varphi]_{H^{\sigma/2}(\R^n)}
\end{equation}
for every measurable set $E\subset B_r(x_0)$ and every $\varphi\in H^{\sigma/2}(\R^n)$.

\medskip\noindent\textit{Step 1. A correction.}
For $\varphi\in H^{\sigma/2}(\R^n)$ vanishing outside $B_r(x_0)$, we have $\|\varphi\|_{L^2(\R^n)}^2\le cr^\sigma[\varphi]_{H^{\sigma/2}(\R^n)}^2$, as one sees by restricting the double integral to $x\in B_r(x_0)$ and $y\notin B_{3r}(x)$.
Hence $H^{\sigma/2}_0(B_r(x_0))$ is a Hilbert space with the norm $[\,\cdot\,]_{H^{\sigma/2}(\R^n)}$.
By~\eqref{dn:linear-energy}, \eqref{dn:trace-local} and the Lax--Milgram theorem, there is a unique $w_r\in H^{\sigma/2}_0(B_r(x_0))$ such that
\begin{equation}\label{dn:correction-equation}
 \mathcal E_{\mathcal K}(w_r,\varphi)
 =\int_{B_r(x_0)}\varphi\,d\mu
 \qquad(\varphi\in H^{\sigma/2}_0(B_r(x_0))).
\end{equation}

\medskip\noindent\textit{Step 2. Bound for the correction.}
For $k\ge0$, the function $(w_r-k)_+$ vanishes outside the ball $B_r(x_0)$, and hence it belongs to $H^{\sigma/2}_0(B_r(x_0))$.
Testing~\eqref{dn:correction-equation} with $(w_r-k)_+$ and using $(a_1-a_2)((a_1-k)_+-(a_2-k)_+)\ge((a_1-k)_+-(a_2-k)_+)^2$, we obtain
\[
 \mathcal E_k:=\mathcal E_{\mathcal K}((w_r-k)_+,(w_r-k)_+)
 \le\int(w_r-k)_+\,d|\mu_r| .
\]
Let $m_k=|\mu|(B_r(x_0)\cap\{w_r>k\})$.
By~\eqref{dn:trace-local} and~\eqref{dn:linear-energy}, $\mathcal E_k\le cM^{1-\theta}m_k^{1+\theta}$.
For $l>k$, Lemma~\ref{dn:trace} and~\eqref{dn:linear-energy} then yield
\[
 (l-k)^2m_l
 \le\int_{B_r(x_0)\cap\{w_r>k\}}(w_r-k)_+^2\,d|\mu|
 \le cM^{1-\theta}m_k^{\theta}\mathcal E_k
 \le cM^{2(1-\theta)}m_k^{1+2\theta}.
\]
We apply Lemma~\ref{lem:dg-iteration} to $Y_j=m_{k_j}$ with $k_j=k_*(1-2^{-j})$.
It follows that $m_{k_*}=0$ if $k_*\ge cM^{1-\theta}m_0^\theta$.
Since $m_0\le Mr^{n-a}$ and $(n-a)\theta=\sigma-a$, we may take $k_*=cMr^{\sigma-a}$.
Then $\mathcal E_{k_*}=0$, and hence $w_r\le k_*$.
The same argument applied to $-w_r$ gives
\begin{equation}\label{dn:correction-bound}
 \|w_r\|_{L^\infty(\R^n)}\le cMr^{\sigma-a}.
\end{equation}

\medskip\noindent\textit{Step 3. H\"older estimate.}
By~\eqref{dn:weak-linear} and~\eqref{dn:correction-equation}, $v-w_r$ is a bounded weak solution of $L_{\mathcal K}(v-w_r)=0$ in $B_r(x_0)$.
Lemma~\ref{dn:linear-holder} and~\eqref{dn:correction-bound} imply
\[
 \osc_{B_\rho(x_0)}v
 \le c(\rho/r)^\gamma\|v\|_{L^\infty(\R^n)}
       +cMr^{\sigma-a}
 \qquad(0<\rho\le r/2).
\]
We choose $r=\rho^{\gamma/(\gamma+\sigma-a)}$, which satisfies $r\le1/8$ and $2\rho\le r$ when $\rho\le\rho_0$ for some $\rho_0=\rho_0(\gamma,\sigma,a)\in(0,1)$.
Then $(\rho/r)^\gamma=r^{\sigma-a}=\rho^\beta$, and hence
\[
 \osc_{B_\rho(x_0)}v\le c\rho^\beta\bigl(\|v\|_{L^\infty(\R^n)}+M\bigr)
 \qquad(x_0\in B_{1/2},\ 0<\rho\le\rho_0).
\]
Since $|v(x)-v(y)|\le2\|v\|_{L^\infty(\R^n)}$ for $|x-y|\ge\rho_0/2$, this proves~\eqref{dn:linear-measure-estimate}.
\end{proof}

\subsection{Iteration of the values}\label{subsec:iteration}

Fix $\rho=1/64$.
We normalize solutions at the origin after subtracting the value of the continuous representative there, which exists by the local H\"older estimate for weak solutions~\cite{DKP}.
For integers $N\ge1$, let
\begin{equation}\label{common:moment}
 \mathcal T_N(v;r)=\int_{\R^n\setminus B_r}
              \frac{|v(y)|^{p-1}}{|y|^{n+sp+N}}\,dy,\qquad r>0 .
\end{equation}
The weight $|y|^{-N}$ is used only in the proof; the datum in Theorem~\ref{thm:uniform} is the usual tail in~\eqref{eq:tail}.

\begin{theorem}\label{common:iteration}
Let $0\le\alpha<1$, $N\ge1$, and put $\sigma=sp-p+2$. Suppose that $N-1+\sigma-(p-1)\alpha>0$.
There is a number $M_0=M_0(n,p,s,N,\alpha)$ with the following property.
Fix $M\ge M_0$, and assume that every local weak solution $v$ of~\eqref{eq:equation} in $B_{16}$ satisfying
\begin{equation}\label{common:unit}
 v(0)=0,\qquad \|v\|_{L^\infty(B_{16})}\le1,\qquad
 \mathcal T_N(v;16)\le M
\end{equation}
has the following implication with a common constant $c_0$:
\begin{equation}\label{common:test}
 \sup_{B_{16\rho}}|v|>\rho^{1+\alpha}
 \quad\Longrightarrow\quad
 \begin{gathered}
 \text{there is a vector } P\in\R^n,\quad |P|\le c_0,\\
 |v(y)-P\cdot y|\le c_0|y|^{1+\alpha}\quad (y\in B_1).
 \end{gathered}
\end{equation}
If $\alpha>0$, then every local weak solution satisfies~\eqref{eq:main-structural} with this exponent.
If $\alpha=0$, then every local weak solution satisfies the Lipschitz estimate~\eqref{pl:eq:main-lip}.
In both cases the constant depends only on $n,p,s,N,\alpha,M,c_0$.
\end{theorem}

\begin{proof}
\medskip\noindent\textit{Step 1. One step of the iteration.}
Fix a function $v$ as in~\eqref{common:unit}, and suppose that $\sup_{B_{16\rho}}|v|\le\rho^{1+\alpha}$.
Set $v_1(x)=v(\rho x)/\rho^{1+\alpha}$.
Then $v_1(0)=0$ and $\|v_1\|_{L^\infty(B_{16})}\le1$, and $v_1$ is again a local weak solution in $B_{16}$, by a change of variables in~\eqref{eq:weak}.
A change of variables in~\eqref{common:moment} and the bound $|v|\le1$ on the added annulus give
\begin{align}
 \mathcal T_N(v_1;16)
 &=\rho^{sp+N-(p-1)(1+\alpha)}
   \int_{|y|>16\rho}\frac{|v(y)|^{p-1}}{|y|^{n+sp+N}}\,dy\notag\\
 &\le\rho^{N-1+\sigma-(p-1)\alpha}\mathcal T_N(v;16)
      +\frac{|\mathbb S^{n-1}|\,16^{-sp-N}}{sp+N}
                          \rho^{-(p-1)(1+\alpha)} .\label{common:contract}
\end{align}
We choose $M_0\ge1$ so large that $(1-\rho^{N-1+\sigma-(p-1)\alpha})M_0$ is at least the last summand in~\eqref{common:contract}.
Then~\eqref{common:unit} is preserved.

\medskip\noindent\textit{Step 2. The stopping calculation.}
After $i$ such steps, the function is $v_i(x)=v(\rho^i x)/\rho^{i(1+\alpha)}$.
If the premise in~\eqref{common:test} first holds at $i=j$, let $P_j$ be the vector in~\eqref{common:test} for $v_j$, and put $P=\rho^{j\alpha}P_j$.
For $|h|\le\rho^j$, we directly obtain $|v(h)-P\cdot h|\le c_0|h|^{1+\alpha}$.
If $\rho^{i+1}<|h|\le\rho^i$ with $i<j$, the value bound at step $i$ gives
\[
 |v(h)-P\cdot h|
 \le\rho^{i(1+\alpha)}+c_0\rho^{j\alpha}|h|
 \le(\rho^{-1-\alpha}+c_0\rho^{-\alpha})|h|^{1+\alpha}.
\]
If the premise never holds, the same estimate follows with $P=0$.
We shall also use this calculation in the positive-order estimate.
It applies to any radius ratio $0<\varrho<1$ when the running bounds on $B_{\varrho^i}$ are $c\varrho^iq^i$, the slope at the first stopping scale $j$ has size at most $cq^j$ in the initial coordinates, and the normalized error at that scale is at most $c|h|^{1+\eta}$.
Indeed, for $\alpha\le\eta$ and $q\le\varrho^\alpha$, on $|h|\le\varrho^j$ the rescaled error is bounded by $cq^j\varrho^{-j\eta}|h|^{1+\eta}\le c|h|^{1+\alpha}$, and the bounds on larger distances follow from the preceding annular calculation with $\varrho$ in place of $\rho$.

\medskip\noindent\textit{Step 3. Proof of the estimates.}
For the original estimate, we scale the given ball to $B_8$, subtract $u_0$, and divide by the right-hand side of the estimate without its constant.
If this datum vanishes, the assertion is immediate.
Local boundedness~\eqref{eq:local-bound} controls the supremum on $B_3$.
For every $x\in B_1$, let $\varrho_*=1/32$ and $v(X)=(u(x+\varrho_*X)-u(x))/L$, with a fixed sufficiently large $L$.
Then~\eqref{common:unit} holds. Indeed, $B_{16\varrho_*}(x)\subset B_3$, and
\[
 \mathcal T_N(v;16)=\frac{\varrho_*^{sp+N}}{L^{p-1}}
 \int_{|y-x|>1/2}\frac{|u(y)-u(x)|^{p-1}}{|y-x|^{n+sp+N}}\,dy.
\]
Inside $B_8$, this integral is bounded by the normalized local $p$-mean and $|u(x)|$, since the distances are at least $1/2$.
Outside $B_8$, the kernel is bounded by $c|y|^{-n-sp}$.
Undoing this fixed normalization, we obtain for each $x\in B_1$ a vector $P_x$ with $|P_x|\le c$ and
\[
 |u(x+h)-u(x)-P_x\cdot h|\le c|h|^{1+\alpha}\quad (|h|\le \varrho_*).
\]
If $\alpha=0$, this gives
\[
 |u(x+h)-u(x)|\le (|P_x|+c)|h|\le c|h|
 \qquad(|h|\le\varrho_*).
\]
Partitioning the segment joining two points of the convex ball $B_1$ into pieces of length at most $\varrho_*$ gives $|u(x)-u(z)|\le c|x-z|$.
Rescaling proves~\eqref{pl:eq:main-lip}.

If $\alpha>0$, then $Du(x)=P_x$.
For $x,z\in B_1$ with $\ell=|x-z|\le\varrho_*/2$, we evaluate the two affine functions at $z$ and at $z+\ell e_i$.
The distance of either evaluation point from either center is at most $2\ell$, and subtraction gives $\ell|(P_x-P_z)\cdot e_i|\le c\ell^{1+\alpha}$.
For larger distances we use the uniform slope bound.
Undoing the original normalization and scaling proves the desired estimate.
\end{proof}

\section{Gradient estimates when $sp>p-2$}\label{sec:positive}
Throughout this section we assume $n \ge 2$ and $\sigma=sp-p+2\in(0,2)$. 
We first prove the local Lipschitz estimate and then the gradient H\"older estimate. 

\subsection{The Lipschitz bound for $1<p\le 2$} \label{pl:sec:positive-lip}

In this case, we obtain the local Lipschitz estimate directly from the weak formulation by estimating localized difference quotients and applying a Moser iteration. 

\begin{proof}[Proof of Theorem~\ref{thm:thm:main-lip} when $n\ge2$ and $1<p\le2$]
By the local boundedness result \eqref{eq:local-bound} and scaling, it suffices to consider the case when $B_{8r}(x_0) \equiv B_8$ and
\[
 \|u\|_{L^\infty(B_5)}+\Tail(u;0,5)\le1.
\]
We choose $\gamma:=\tfrac12\bigl(s+\min\{sp/(p-1),1\}\bigr)$, so that $s<\gamma<\min\{sp/(p-1),1\}$.
Lemma~\ref{lem:weak-holder}  gives
\begin{equation}\label{eq:small-p-holder}
 [u]_{C^{0,\gamma}(B_4)}\le c.
\end{equation}
Take $\eta\in C_c^\infty(B_2)$ with $0 \le \eta \le 1$ and $\eta \equiv1$ on $B_{3/2}$. 
Fix $e=e_i$, $i=1,\ldots,n$, and choose $0<h<1/4$ with $h\|D\eta\|_{\infty} \le 1/2$. 
Then, for $T_h$ given in \eqref{def:hatDhu}
, we have that $T_h(B_3)=B_3$ and $T_h$ is the identity outside $B_2$.
Lemma~\ref{lem:weak-difference-transforms}, with $F=0$, gives
\begin{equation}\label{eq:small-p-pullback}
\begin{aligned}
 &\frac12\iint
 \Bigl[\mathcal D_p(\widehat u_h(x)-\widehat u_h(y),u(x)-u(y))\Bigr]
 (\varphi(x)-\varphi(y))K(x,y)\,dx\,dy\\
 &=\frac12\iint A_p(\widehat u_h(x)-\widehat u_h(y))(\varphi(x)-\varphi(y))(K-K_h)(x,y)\,dx\,dy
 =:I_1+I_2,
\end{aligned}
\end{equation}
where $I_1$ is the integral over $B_3\times B_3$, and $I_2$
is the sum of the integrals over $B_3\times(\mathbb R^n\setminus B_3)$ and $(\mathbb R^n\setminus B_3)\times B_3$.  By \eqref{eq:KhK}, $|K_h-K|\le chK$ for a constant $c>0$ depending
only on $n,p,s$ and the fixed cutoff.

We first estimate $I_1$. 
The localized difference $\widehat d_h u$ from \eqref{def:hatDhu} is bounded, vanishes outside $B_2$,
and belongs to $W^{s,p}(\mathbb R^n)$. Moreover, for $q\ge2$, since 
\begin{equation}\label{eq:testfunction}
\begin{aligned}
 \bigl|\mathcal D_q(\widehat d_h u(x),\widehat d_h u(y))\bigr| 
 &\le(q-1)(|\widehat d_h u(x)|^{q-2}+|\widehat d_h u(y)|^{q-2})|\widehat d_h u(x)-\widehat d_h u(y)|\\
 &\le2(q-1)\|\widehat d_h u\|_{L^\infty}^{q-2}|\widehat d_h u(x)-\widehat d_h u(y)|,
\end{aligned}
\end{equation}
we have $A_q(\widehat d_h u) \in W^{s,p}_0(B_3)$. 
We can therefore choose $\varphi=A_q(\widehat d_h u)$ as a test function in  \eqref{eq:small-p-pullback}. 
Since $|K_h-K|\le chK$, we apply \eqref{eq:difference-test-young}
with $a=\widehat u_h(x)-\widehat u_h(y)$, $b=u(x)-u(y)$,
$\lambda=\varphi(x)$, $\mu=\varphi(y)$ and $\omega=ch$.
Here we may consider the case $0 \ne a-b=\widehat d_h u(x)-\widehat d_h u(y)$ only, so \eqref{eq:testfunction} bounds $(\lambda-\mu)/(a-b)$. 
Thus
\[
\begin{aligned}
 |I_1| &\le \frac14\int_{B_3}\int_{B_3} \mathcal D_p(\widehat u_h(x)-\widehat u_h(y),u(x)-u(y)) (\varphi(x)-\varphi(y))K(x,y)\,dx\,dy\\
 &\quad+ch^2(q-1)\int_{B_3}\int_{B_3}\bigl(|\widehat u_h(x)-\widehat u_h(y)|+|u(x)-u(y)|\bigr)^p\\
 &\ \qquad\qquad\qquad\qquad\qquad\times\bigl(|\widehat d_h u(x)|^{q-2}+|\widehat d_h u(y)|^{q-2}\bigr) K(x,y)\,dx\,dy.
\end{aligned}
\]
In the above display, the first term on the right-hand side can be absorbed into the left-hand side of \eqref{eq:small-p-pullback}. 
For the second term, note that $T_h(B_3)=B_3$ and $|T_h(x)-T_h(y)|\le\frac32|x-y|$. 
Thus \eqref{eq:small-p-holder} implies
\[
 |\widehat u_h(x)-\widehat u_h(y)|+|u(x)-u(y)| \le c|x-y|^\gamma
 \qquad\text{for }\ x,y\in B_3.
\]
Since $\gamma>s$, it follows that
\[
\sup_{x\in B_3}\int_{B_3}\frac{\bigl(|\widehat u_h(x)-\widehat u_h(y)|+|u(x)-u(y)|\bigr)^p}{|x-y|^{n+sp}}\,dy
\le c\int_0^6\varrho^{p\gamma-sp-1}\,d\varrho \le c.
\]
By symmetry in $x$ and $y$, the remaining term is consequently
bounded by
\[
 ch^2(q-1)\int_{B_3}|\widehat d_h u|^{q-2}\,dx.
\]

For $I_2$, since $\supp \varphi=\supp \widehat d_h u \subset B_2$, $\widehat u_h=u$ in $\R^n\setminus B_3$, using \eqref{eq:KhK} and $|x-y|\ge |y|-|x|\ge |y|/3$ for $x\in B_2$ and $y\in \R^n\setminus B_3$, we have
\[
\begin{aligned}
|I_2| &\le c h\left(\int_{B_2}|\widehat d_h u|^{q-1}\,dx\right) \sup_{x\in B_2}\int_{\mathbb R^n\setminus B_3}\frac{|\widehat u_h(x)-u(y)|^{p-1}}{|y|^{n+sp}}\,dy\\
 &\le ch\left(\int_{B_2}|\widehat d_h u|^{q-1}\,dx\right)\left( \|u\|_{L^\infty(B_3)}^{p-1} +\Tail(u;0,3)^{p-1}\right)\\
 &\le ch\int_{B_2}|\widehat d_h u|^{q-1}\,dx.
\end{aligned}
\]
Inserting the estimates for $I_1$ and $I_2$ into \eqref{eq:small-p-pullback}, and then recalling \eqref{eq:deiffernece}, we obtain
\[
\begin{aligned}
 &\int_{B_3}\int_{B_3} \mathcal D_p(\widehat u_h(x)-\widehat u_h(y), u(x)-u(y))  \mathcal D_q(\widehat d_h u(x),\widehat d_h u(y)) K(x,y)\,dx\,dy\\
 &\le  ch^2(q-1)\int_{B_3}|\widehat d_h u|^{q-2}\,dx + ch\int_{B_2}|\widehat d_h u|^{q-1}\,dx.
\end{aligned}
\]

Suppose $\widehat d_h u(x)- \widehat d_h u(y) = \widehat u_h(x)-\widehat u_h(y) - (u(x)-u(y)) \ge 0$. Since $1<p\le2$ and $u$ and $\widehat u_h$ are bounded in $B_3$, 
\eqref{eq:deiffernece-comparison} yields
\[
\begin{aligned}
&\mathcal D_p(\widehat u_h(x)-\widehat u_h(y), u(x)-u(y)) \\
&\ge \frac{1}{c} (|\widehat u_h(x)-\widehat u_h(y)|+|u(x)-u(y)|)^{p-2}   (\widehat d_h u(x)-\widehat d_h u(y)) \ge \frac{1}{c}(\widehat d_h u(x)-\widehat d_h u(y)) ,
\end{aligned}
\]
and \eqref{eq:power-difference} yields
\[
\begin{aligned}
 &(\widehat d_h u(x)-\widehat d_h u(y)) \mathcal D_q(\widehat d_h u(x),\widehat d_h u(y))\\
 &\quad\ge \frac{q-1}{c q^2} \left||\widehat d_h u(x)|^{q/2-1}\widehat d_h u(x)-|\widehat d_h u(y)|^{q/2-1}\widehat d_h u(y)\right|^2.
\end{aligned}
\]
By symmetry, the above inequality is valid in the case $\widehat d_h u(x)- \widehat d_h u(y) < 0$ as well. Therefore, using \eqref{def:hatDhu}, 
we obtain
\begin{equation}\label{eq:small-p-power-energy}
 \big[|\widehat D_h u|^{q/2-1}\widehat D_h u\big]_{H^{sp/2}(B_3)}^2
 \le cq^2\left(\int_{B_3}|\widehat D_h u|^{q-2}\,dx+\int_{B_3}|\widehat D_h u|^{q-1}\,dx\right).
\end{equation}
Note that the constant $c$ is independent of $q$ and $h$.
Since $\widehat D_h u=0$ outside $B_2$, we may apply Lemma~\ref{lem:fractional-sobolev-poincare} with $t=sp/2$, $r=1$, and $v=|\widehat D_h u|^{q/2-1}\widehat D_h u$.
Then, with $\kappa_1 = n/(n-sp)>1$,  \eqref{eq:fractional-sobolev-poincare} and \eqref{eq:small-p-power-energy} imply
\[
\begin{aligned}
 \|\widehat D_h u\|_{L^{q\kappa_1}(B_3)}^q
 &=\bigl\||\widehat D_h u|^{q/2-1}\widehat D_h u\bigr\|_{L^{2\kappa_1}(B_3)}^2\\
 &\le c\bigl[|\widehat D_h u|^{q/2-1}\widehat D_h u\bigr]_{H^{sp/2}(B_3)}^2\\
 &\le cq^2 \left( \int_{B_3}|\widehat D_h u|^{q-2}\,dx +\int_{B_3}|\widehat D_h u|^{q-1}\,dx \right).
\end{aligned}
\]

For $q=2$, the preceding estimate reads as
\[
 \|\widehat D_h u\|_{L^2(B_3)}^2
 \le c+c\|\widehat D_h u\|_{L^1(B_3)}
 \le c+c\|\widehat D_h u\|_{L^2(B_3)},
\]
which together with Young's inequality yields
\[
 \|\widehat D_h u\|_{L^2(B_3)}\le c.
\]
For every $q\ge2$, H\"older's inequality gives
\[
 \int_{B_3}|\widehat D_h u|^{q-2}\,dx
 +\int_{B_3}|\widehat D_h u|^{q-1}\,dx
 \le c\max\{1,\|\widehat D_h u\|_{L^q(B_3)}^q\}.
\]
Hence, increasing $c\ge1$ if necessary, we obtain
\[
 \max\{1,\|\widehat D_h u\|_{L^{q\kappa_1}(B_3)}\}
 \le(cq^2)^{1/q}
       \max\{1,\|\widehat D_h u\|_{L^q(B_3)}\}.
\]

Set $q_j=2\kappa_1^j$. Iterating the above inequality yields
\[
 \max\{1,\|\widehat D_h u\|_{L^{q_{j+1}}(B_3)}\}
 \le \left(\prod_{i=0}^j(cq_i^2)^{1/q_i}\right) \max\{1,\|\widehat D_h u\|_{L^2(B_3)}\} \le c \prod_{i=0}^j(cq_i^2)^{1/q_i},
\]
where the product on the right-hand side is uniformly bounded since $\sum_{i=0}^\infty\frac{\log(cq_i^2)}{q_i}<\infty$.
Thus, letting $j\to\infty$, we find
\[
 \|\widehat D_h u\|_{L^\infty(B_3)}\le c,
\]
and, since $\eta =1$ on $B_1$, 
\[ 
\|D_h u \|_{L^{\infty}(B_1)} \le c.
\]
Note that both estimates hold uniformly with respect to sufficiently small $h>0$.  
We now let $h \searrow 0$ in the last estimate. Then, since $D_h u$ converges to $\partial_i u$ in the sense of distributions, a duality argument implies 
\[
 \|\partial_i u\|_{L^\infty(B_1)}\le c,
 \qquad i=1,\ldots,n.
\]
Scaling back to $B_{8r}$ and then applying \eqref{eq:local-bound}, we conclude with \eqref{pl:eq:main-lip}. 
\end{proof}

\subsection{The Lipschitz bound for $p> 2$} \label{lipnew:section}
In this case we use the 
almost Lipschitz regularity result in \cite{BDLMS}, test directional finite differences by their powers, and average the limiting energy inequalities over directions. 
A comparison along line segments and a Sobolev estimate for centered
differences give an iteration. 

\subsubsection{Two estimates for Sobolev functions}
The proof for $p>2$ uses the following two estimates. The first compares two weighted integrals of differences of the gradient. The second gives an integrability gain for the gradient. 

\begin{lemma}\label{lipnew:segment}
Let $n\ge2$, $p>2$, $0<s<1$, $q\ge3$, and $m=p+q-2$.
Let $\mathcal O\subset\mathbb R^n$ be a bounded convex open set and
$u\in W^{1,m}(\mathcal O)$. Then
\begin{equation} \label{lipnew:segment-comparison}
\begin{aligned}
&\int_{\mathcal O}\int_{\mathcal O} \frac{|u(x)-u(y)|^{p+q-4}|Du(x)-Du(y)|^2} {|x-y|^{n+sp+q-2}}\,dx\,dy \\
&\le c \int_{\mathcal O}\int_{\mathcal O} \frac{|u(x)-u(y)|^{p-2}|Du(x)-Du(y)|^2}{|x-y|^{n+sp}} \bigl(|Du(x)|^{q-2}+|Du(y)|^{q-2}\bigr)\,dx\,dy
\end{aligned}\end{equation}
whenever the right-hand side is finite, where $c = c(n,p,s)>0$ is independent of $q$.
\end{lemma}

\begin{proof}
Fix $(x,y)\in \mathcal O\times \mathcal O$, and write $z_t=(1-t)x+ty$. We first observe that for $\tau_1<\tau_2$ and $\theta>0$,
\[
\begin{aligned}
\int_{\tau_1}^{\tau_2}\min\{|\tau-\tau_1|,|\tau-\tau_2|\}^{\theta}\,d\tau
&=\int_{\tau_1}^{(\tau_1+\tau_2)/2}(\tau-\tau_1)^\theta\,d\tau
 +\int_{(\tau_1+\tau_2)/2}^{\tau_2}(\tau_2-\tau)^\theta\,d\tau\\
&=\int_0^{(\tau_2-\tau_1)/2}\rho^\theta\,d\rho
 +\int_0^{(\tau_2-\tau_1)/2}\rho^\theta\,d\rho\\
&=2\int_0^{(\tau_2-\tau_1)/2}\rho^\theta\,d\rho = \frac{1}{(\theta+1)2^\theta}(\tau_2-\tau_1)^{\theta+1}.
\end{aligned}
\]
Using this with symmetry and substituting $\tau=u(z_t)$, we have 
\[
\begin{aligned}
&\frac{2^{-\frac{p-2}{q-2}}}{1+\frac{p-2}{q-2}}|u(x)-u(y)|^{1+\frac{p-2}{q-2}}
=\left|\int_{u(x)}^{u(y)}\min\{|\tau-u(x)|,|\tau-u(y)|\}^{\frac{p-2}{q-2}}\,d\tau\right|\\
&\qquad= \left|\int_0^1\min\{|u(z_t)-u(x)|,|u(z_t)-u(y)|\}^{\frac{p-2}{q-2}}Du(z_t)\cdot(y-x)\,dt\right|\\ 
&\qquad\le  |x-y|\int_0^1 \min\{|u(z_t)-u(x)|,|u(z_t)-u(y)|\}^{\frac{p-2}{q-2}}|Du(z_t)|\,dt .
\end{aligned}
\]
We then apply H\"older's inequality with the exponent $q-2\ge1$ to the right-hand side, which gives
\[
\begin{aligned} &\frac{|u(x)-u(y)|^{p+q-4}}{|x-y|^{q-2}}\\
 &\le 2^{p-2}\left(\tfrac{p+q-4}{q-2}\right)^{q-2}\int_0^1\min\{|u(x)-u(z_t)|,|u(z_t)-u(y)|\}^{p-2}|Du(z_t)|^{q-2}\,dt\\
 &\le(2\mathrm{e})^{p-2}\int_0^1 \min\{|u(x)-u(z_t)|,|u(z_t)-u(y)|\}^{p-2}|Du(z_t)|^{q-2}\,dt .
\end{aligned}
\]
Here we have also used $\left(\frac{p+q-4}{q-2}\right)^{q-2}\le \mathrm{e}^{p-2}$ for the last inequality. 
Subsequently, multiplying both sides of the above inequality by $|Du(x)-Du(y)|^2/|x-y|^{n+sp}$, using $|Du(x)-Du(y)|^2 \le2|Du(x)-Du(z_t)|^2+2|Du(z_t)-Du(y)|^2$, and then integrating over $\mathcal O\times \mathcal O$, we obtain
\begin{equation}\label{lipnew:segment-split}\begin{aligned}
 &\int_{\mathcal O}\int_{\mathcal O} \frac{|u(x)-u(y)|^{p+q-4}|Du(x)-Du(y)|^2}{|x-y|^{n+sp+q-2}}\,dx\,dy\\
 &\le c \int_0^1\int_{\mathcal O}\int_{\mathcal O} \frac{|u(x)-u(z_t)|^{p-2}|Du(z_t)|^{q-2} |Du(x)-Du(z_t)|^2}{|x-y|^{n+sp}}\,dx\,dy\,dt\\
 &\quad+c \int_0^1\int_{\mathcal O}\int_{\mathcal O} \frac{|u(y)-u(z_t)|^{p-2}|Du(z_t)|^{q-2} |Du(y)-Du(z_t)|^2}{|x-y|^{n+sp}}\,dx\,dy\,dt.
\end{aligned} 
\end{equation}

For the first integral on the right-hand side of \eqref{lipnew:segment-split}, fix $x$ and $t$ and change variables from $y$ to $z=x+t(y-x) = z_t$. Then $dy=t^{-n}\,dz$ and
$|x-y|=|x-z|/t$. By convexity, $x+t(\mathcal O-x)\subset \mathcal O$. Thus it is bounded by
\begin{equation} \label{lipnew:segment-first}\begin{aligned}
 & \int_0^1t^{sp}\int_{\mathcal O}\int_{x+t(\mathcal O-x)} \hspace{-0.4cm} \frac{|u(x)-u(z)|^{p-2}|Du(z)|^{q-2}
 |Du(x)-Du(z)|^2} {|x-z|^{n+sp}}\,dz\,dx\,dt \\
 &\le\frac1{sp+1} \int_{\mathcal O}\int_{\mathcal O} \frac{|u(x)-u(y)|^{p-2}|Du(y)|^{q-2}|Du(x)-Du(y)|^2} {|x-y|^{n+sp}}\,dx\,dy.
\end{aligned}\end{equation}
The second integral on the right-hand side of \eqref{lipnew:segment-split} equals the first under the transformation $(x,y,t)\mapsto(y,x,1-t)$. 
Exchanging $x$ and $y$ in the last integral of \eqref{lipnew:segment-first} therefore gives its bound with $|Du(x)|^{q-2}$ in place of $|Du(y)|^{q-2}$.
Connecting these bounds to \eqref{lipnew:segment-split} proves \eqref{lipnew:segment-comparison}.
\end{proof}

For $m\ge2$ and $z\in\mathbb R$, write
\[
 V_m(z)=|z|^{(m-2)/2}z.
\]
The next lemma estimates the gradient in terms of an integral of differences of the gradient, weighted by differences of the function. 

\begin{lemma}\label{lipnew:sobolev}
Let $0<\sigma<2$, $m\ge3$, and $1\le \rho <r \le2$. Suppose
that $u\in W^{1,m}(B_r)$. With $\kappa_2:=1+\sigma/(2n)>1$, we have
\begin{equation}\label{lipnew:eq:gradient-sobolev}
\begin{aligned}
 \|Du\|_{L^{m\kappa_2}(B_\rho)}^m
 &\le c m^{(n+3)/2}
 \int_{B_r} \int_{B_r}\frac{|u(x)-u(y)|^{m-2}|Du(x)-Du(y)|^2}{|x-y|^{n+\sigma+m-2}}\,dx\,dy\\
 &\quad+\frac{c m^{(n+3)/2}}{(r-\rho)^\sigma}\int_{B_r}|Du|^m\,dx
\end{aligned}\end{equation}
whenever the right-hand side is finite, where $c=c(n,\sigma)>0$ is independent of $m$.
\end{lemma}

\begin{proof}
Throughout the proof, $c$ denotes a positive constant depending only on $n$ and $\sigma$. Choose a cutoff function $\xi\in C_c^\infty(B_{\rho+(r-\rho)/4})$ such that $0\le\xi\le1$, $\xi=1$ on $B_\rho$, and $|D\xi|\le c/(r-\rho)$.
For $e\in\mathbb S^{n-1}$ and $0<h<\ell:=(r-\rho)/4$, we use the centered difference quotient $\widetilde D_h u$ in \eqref{def:Dhu}, which satisfies
\[  \widetilde D_h u(x) =\frac12\int_{-1}^1Du(x+\theta he)\cdot e\,d\theta, \]
and define $Z_h$ as
\[  Z_h(x) := \xi(x)V_m(\widetilde D_h u(x)). \]
The function $Z_h$ is extended by zero outside the support of $\xi$.

Jensen's inequality yields
\begin{equation}\label{lipnew:eq:centered-average-bound}
 \int_{\operatorname{supp}\xi+B_h}|\widetilde D_h u|^m\,dx
 \le\int_{B_r}|Du|^m\,dx.
\end{equation}
In particular,
\[
 \int_{\R^n}|Z_h|^2\,dx 
 =\int_{\R^n}\xi^2|\widetilde D_h u|^m\,dx
 \le\int_{B_r}|Du|^m\,dx.
\]
For each fixed $h>0$, we have $D(\widetilde D_h u) =\frac{1}{2h}(Du_h-Du_{-h})\in L^m(\supp\xi)$
and hence $DZ_h =D\xi\,V_m(\widetilde D_h u)+\frac m2\xi|\widetilde D_h u|^{m/2-1}D(\widetilde D_h u) \in L^2(\R^n)$. Indeed, the second assertion follows from $|V_m(\widetilde D_h u)|^2=|\widetilde D_h u|^m$ and
\[
 \begin{aligned}
 &\int_{\operatorname{supp}\xi}|\widetilde D_h u|^{m-2}|D(\widetilde D_h u)|^2\,dx\\
 &\quad\le
 \left(\int_{\operatorname{supp}\xi}|\widetilde D_h u|^m\,dx\right)^{(m-2)/m}
 \left(\int_{\operatorname{supp}\xi}|D(\widetilde D_h u)|^m\,dx\right)^{2/m}.
 \end{aligned}
\]
Thus $Z_h\in H^1(\mathbb R^n)$. Moreover,
\begin{equation}\label{lipnew:eq:average-gradient-energy}
\begin{aligned}
 \int_0^\ell\int_{\R^n} h^{1-\sigma} |DZ_h|^2\,dx \,dh
 &\le cm^2\int_0^\ell  \int_{\R^n} h^{1-\sigma}\xi^2|\widetilde D_h u|^{m-2} |D(\widetilde D_h u)|^2\,dx\,dh \\
 &\quad+ \frac{c}{(r-\rho)^2}\left(\int_0^{\ell}h^{1-\sigma}\,dh\right)\left(\int_{B_r}|Du|^m\,dx\right)\\
 &\le cm^2\int_0^\ell \int_{\R^n} h^{1-\sigma} \xi^2|\widetilde D_h u|^{m-2} |D(\widetilde D_h u)|^2\,dx\,dh \\
 &\quad+ \frac{c}{(r-\rho)^\sigma}\int_{B_r}|Du|^m\,dx .
\end{aligned}\end{equation}
We show that the first term on the right-hand side of \eqref{lipnew:eq:average-gradient-energy} is finite for almost every $e\in \mathbb S^{n-1}$. Integrating with respect to $e$ over $\mathbb S^{n-1}$ and  substituting $z= x+he$ and $y=x-he$, we have
\begin{equation}\label{lipnew:eq:centered-polar}
\begin{aligned}
 &\int_{\mathbb S^{n-1}}\int_0^\ell\int_{\mathbb R^n}
       \xi(x)^2|u_h(x)-u_{-h}(x)|^{m-2}\frac{|Du_h(x)-Du_{-h}(x)|^2}{2^m h^{m+\sigma-1}}
       \,dx\,dh\,de\\
 &\quad\le c \int_{B_r}\int_{B_r}\frac{|u(z)-u(y)|^{m-2}|Du(z)-Du(y)|^2}{|z-y|^{n+\sigma+m-2}}\,dz\,dy<\infty.
\end{aligned}
\end{equation}
Here we also have used the fact that $y,z\in B_r$ whenever
$x\in\operatorname{supp}\xi$ and $0<h<\ell$.
By \eqref{lipnew:eq:average-gradient-energy} and
\eqref{lipnew:eq:centered-polar},
\[
 \int_0^\ell h^{1-\sigma}\|DZ_h\|_2^2\,dh<\infty
 \qquad\text{for a.e. }e\in\mathbb S^{n-1}.
\]
Fix such a direction $e$. 

For $0<h<\ell/2$, we have
\[
 \widetilde D_{2h} u(x)
 =\frac{\widetilde D_h(u_h)(x)+\widetilde D_h(u_{-h})(x)}2.
\]
Since $V_m$ is increasing for $m\ge 3$, $V_m(\widetilde D_{2h}u(x))$ lies between $V_m(\widetilde D_h(u_h)(x))$ and $V_m(\widetilde D_h(u_{-h})(x))$. Hence
\[
\begin{aligned}
 &|V_m(\widetilde D_{2h} u(x))-V_m(\widetilde D_h u(x))|\\
 &\quad\le |V_m(\widetilde D_h(u_h)(x))-V_m(\widetilde D_h u(x))| +|V_m(\widetilde D_h(u_{-h})(x))-V_m(\widetilde D_h u(x))|.
\end{aligned}
\]
Multiplying by $\xi(x)$ and recalling $Z_h=\xi V_m(\widetilde D_h u)$,
we obtain, for  $x \in \operatorname{supp}\xi$,
\[
\begin{aligned}
&|Z_{2h}(x)-Z_h(x)|\\
&\le  |\xi(x)|  |V_m(\widetilde D_h(u_h)(x))-V_m(\widetilde D_h u(x))|  +  |\xi(x)| |V_m(\widetilde D_h(u_{-h})(x))-V_m(\widetilde D_h u(x))| \\
  &\le |d_h Z_h(x)|+|d_{-h} Z_h(x)| +|d_h\xi(x)|\,|\widetilde D_h(u_h)(x)|^{m/2}+|d_{-h}\xi(x)|\,|\widetilde D_h(u_{-h})(x)|^{m/2}\\
 &= h\left|\int_0^1DZ_h(x+the)\cdot e \, dt\right|
       +h\left|\int_0^1DZ_h(x-the)\cdot e \, dt\right|\\
 &\quad+|d_h\xi(x)|\,\left|\int_0^1Du(x+2the)\cdot e \, dt \right|^{m/2} +|d_{-h}\xi(x)|\,\left|\int_0^1 Du(x-2the)\cdot e \, dt \right|^{m/2}.
\end{aligned}
\]
Squaring and integrating, and using
\eqref{lipnew:eq:centered-average-bound} and
$|D\xi|\le c/(r-\rho)$, gives
\begin{equation}\label{lipnew:eq:two-radius-difference}
 \int_{\R^n}|Z_{2h}-Z_h|^2\,dx
 \le ch^2\left(\int_{\R^n}|DZ_h|^2\,dx+\frac1{(r-\rho)^2}\int_{B_r}|Du|^m\,dx\right).
\end{equation}

Set
\[
 f_e:=\xi V_m(Du\cdot e).
\]
Then it follows that
\begin{equation}\label{lipnew:eq:directional-limit}
 \int_{\R^n} |f_e|^2\,dx = \int_{B_r}\xi^2 |Du\cdot e|^m\,dx \le \int_{B_r}|Du|^m\,dx.
\end{equation}
Since
\[
 \widetilde D_h u(x)-Du(x)\cdot e =\frac12\int_{-1}^1 \bigl(Du(x+the)-Du(x)\bigr)\cdot e\,dt,
\]
Jensen's inequality implies
\begin{equation}\label{eq:convergence_difference quotient}
 \begin{aligned}
 \|\widetilde D_h u-Du\cdot e\|_{L^m(\operatorname{supp}\xi)}^m
 &\le\frac12\int_{-1}^1\int_{\operatorname{supp}\xi}|Du(x+the)-Du(x)|^m\,dx\,dt\\
 &\le\sup_{|z|\le h}\int_{\operatorname{supp}\xi}|Du(x+z)-Du(x)|^m\,dx \longrightarrow0
 \end{aligned}
\end{equation}
as $h\to 0$. Here the last convergence follows from continuity
of translations in $L^m$, after extending $Du$ by zero
outside $B_r$.
Moreover, by \eqref{eq:deiffernece-comparison} with $p=m/2$
and H\"older's inequality, we have
\[
 \begin{aligned}
 \|Z_h-f_e\|_{L^2(\mathbb R^n)}
 &\le c_m
 \left(
 \|\widetilde D_h u\|_{L^m(\operatorname{supp}\xi)}
 +\|Du\cdot e\|_{L^m(\operatorname{supp}\xi)}
 \right)^{(m-2)/2}\\
 &\qquad\times
 \|\widetilde D_h u-Du\cdot e\|_{L^m(\operatorname{supp}\xi)}
 \longrightarrow0
 \qquad\text{as }\ h\to0.
 \end{aligned}
\]
For any integer $N\ge1$, we split 
\[
 Z_{2^{-N}h}-Z_h =\sum_{j=0}^{N-1} \bigl(Z_{2^{-j-1}h}-Z_{2^{-j}h}\bigr).
\]
The triangle inequality and the substitution
$\tau=2^{-j-1}h$ yield
\[
\begin{aligned}
\left( \int_0^\ell \frac{\|Z_{2^{-N}h}-Z_h\|_2^2}{h^{1+\sigma}}\,dh \right)^{1/2}
&\le \sum_{j=0}^{N-1} \left( \int_0^\ell \frac{\|Z_{2^{-j-1}h}-Z_{2^{-j}h}\|_2^2}{h^{1+\sigma}}\,dh \right)^{1/2}\\
&= \sum_{j=0}^{N-1}2^{-(j+1)\sigma/2} \left(\int_0^{2^{-j-1}\ell}\frac{\|Z_\tau-Z_{2\tau}\|_2^2}{\tau^{1+\sigma}}\,d\tau \right)^{1/2}\\
&\le c\left(\int_0^{\ell/2}\frac{\|Z_\tau-Z_{2\tau}\|_2^2}{\tau^{1+\sigma}}\,d\tau \right)^{1/2},
\end{aligned}
\]
where $\|\cdot\|_2:= \|\cdot\|_{L^2(\R^n)}$.
By \eqref{lipnew:eq:two-radius-difference}, the last integral is estimated as
\[ 
\int_0^{\ell/2}\frac{\|Z_\tau-Z_{2\tau}\|_2^2}{\tau^{1+\sigma}}\,d\tau
\le c\int_0^{\ell/2}\tau^{1-\sigma}\|DZ_\tau\|_2^2\,d\tau+\frac{c}{(r-\rho)^\sigma}\int_{B_r}|Du|^m\,dx .
\]
Combining the above two displays, letting $N\to\infty$ and then applying Fatou's lemma, we conclude that
\begin{equation}\label{lipnew:eq:continuous-limit-error}
 \int_0^\ell \frac{\|f_e-Z_h\|_2^2}{h^{1+\sigma}}\,dh
 \le c\int_0^\ell h^{1-\sigma}\|DZ_h\|_2^2\,dh +\frac{c}{(r-\rho)^\sigma} \int_{B_r}|Du|^m\,dx.
\end{equation}

We observe that, by the change of variables $y=x+z$,
\[
[f_e]_{H^{\sigma/2}(\mathbb R^n)}^2
=\int_{\mathbb R^n}\int_{\mathbb R^n}\frac{|f_e(y)-f_e(x)|^2}{|y-x|^{n+\sigma}}\,dx\,dy 
=\int_{\mathbb R^n}\frac{\|f_e(\cdot+z)-f_e\|_2^2}{|z|^{n+\sigma}}\,dz.
\]
For $|z|=h<\ell$,
since
\[
 f_e(x+z)-f_e(x)  = f_e(x+z)-Z_h(x+z) +Z_h(x+z)-Z_h(x)+ Z_h(x)-f_e(x),
\]
we have
\[
 \|f_e(\cdot+z)-f_e\|_2^2 \le 6 \|f_e-Z_h\|_2^2+3 h^2\|DZ_h\|_2^2,
\]
and hence 
\[
 \int_{|z|<\ell}\frac{\|f_e(\cdot+z)-f_e\|_2^2}{|z|^{n+\sigma}}\,dz
\le c \int_0^\ell \frac{\|f_e-Z_h\|_2^2}{h^{1+\sigma}}\,dh + c \int_0^\ell h^{1-\sigma}\|DZ_h\|_2^2\,dh.
\]
For $|z|\ge\ell$, since  $\|f_e(\cdot+z)-f_e\|_2^2\le4\|f_e\|_2^2$, 
\[
\int_{|z|\ge\ell} \frac{\|f_e(\cdot+z)-f_e\|_2^2}{|z|^{n+\sigma}}\,dz
\le c \|f_e\|_2^2 \int_\ell^\infty h^{-1-\sigma}\,dh 
\le c  \ell^{-\sigma}\|f_e\|_2^2.
\]
Combining these estimates, we obtain
\[
[f_e]_{H^{\sigma/2}(\mathbb R^n)}^2
\le c\int_0^\ell \frac{\|f_e-Z_h\|_2^2}{h^{1+\sigma}}\,dh+c \int_0^\ell h^{1-\sigma}\|DZ_h\|_2^2\,dh + c\ell^{-\sigma}\|f_e\|_2^2.
\]
Using \eqref{lipnew:eq:directional-limit},
\eqref{lipnew:eq:continuous-limit-error} and recalling $\ell=(r-\rho)/4$, we get
\begin{equation}\label{lipnew:eq:directional-seminorm}
 [f_e]_{H^{\sigma/2}(\mathbb R^n)}^2
 \le c\int_0^\ell h^{1-\sigma}\|DZ_h\|_2^2\,dh
       +\frac{c}{(r-\rho)^\sigma}\int_{B_r}|Du|^m\,dx.
\end{equation}
Since $\operatorname{supp}f_e\subset B_2$, we use
Lemma~\ref{lem:fractional-sobolev-poincare}
with $t=\sigma/2$ and radius $1$.
The exponent $\kappa_1$ therein satisfies
$\kappa_2=1+\sigma/(2n)\le n/(n-\sigma) = \kappa_1$.
Thus, by H\"older's inequality and \eqref{eq:fractional-sobolev-poincare}, 
\[
 \|f_e\|_{L^{2\kappa_2}(\mathbb R^n)}^2 =\|f_e\|_{L^{2\kappa_2}(B_3)}^2 
 \le c  \|f_e\|_{L^{2\kappa_1}(B_3)}^2 \le c[f_e]_{H^{\sigma/2}(B_3)}^2 \le c [f_e]_{H^{\sigma/2}(\mathbb R^n)}^2.
\]
Since $\xi=1$ on $B_\rho$,
the preceding inequality, \eqref{lipnew:eq:directional-seminorm}  and \eqref{lipnew:eq:average-gradient-energy} imply
\begin{equation*}
\begin{aligned}
 \|Du\cdot e\|_{L^{m\kappa_2}(B_\rho)}^m
 &\le cm^2\int_0^\ell\int_{\mathbb R^n}
       h^{1-\sigma}\xi^2|\widetilde D_h u|^{m-2}|D(\widetilde D_h u)|^2\,dx\,dh\\
 &\quad+\frac{c}{(r-\rho)^\sigma}\int_{B_r}|Du|^m\,dx.
\end{aligned}
\end{equation*}

We now integrate the above inequality with respect to $e \in \mathbb{S}^{n-1}$. Then, applying Minkowski's inequality and \eqref{lipnew:eq:centered-polar} to the left-hand side and the right-hand side of the resulting estimate, respectively, we have 
\[
\begin{aligned}
&\left\|\int_{\mathbb S^{n-1}}|Du\cdot e|^m\,de \right\|_{L^{\kappa_2}(B_\rho)}
\le\int_{\mathbb S^{n-1}}\|Du\cdot e\|_{L^{m\kappa_2}(B_\rho)}^m\,de\\
&\le cm^2 \int_{B_r}\int_{B_r}\frac{|u(x)-u(y)|^{m-2}|Du(x)-Du(y)|^2}{|x-y|^{n+\sigma+m-2}}\,dx\,dy+\frac{c}{(r-\rho)^\sigma}\int_{B_r}|Du|^m\,dx.
\end{aligned}
\]
Moreover, 
rotational invariance and Lemma \ref{lem:spherical-integrals} imply
\[\begin{aligned}
\left\|\int_{\mathbb S^{n-1}}|Du\cdot e|^m\,de \right\|_{L^{\kappa_2}(B_\rho)} 
&= \left\| |Du|^m\int_{\mathbb S^{n-1}}\left|\frac{Du}{|Du|} \cdot e\right|^m\,de \right\|_{L^{\kappa_2}(B_\rho)} \\
&= \left(\int_{\mathbb S^{n-1}}|e_1 \cdot e |^m\,de\right) \| Du \|^m_{L^{m\kappa_2}(B_\rho)}\\
&=\kappa_{n,m}\|Du\|_{L^{m\kappa_2}(B_\rho)}^m.
\end{aligned}\]
Combining the last two displays and applying  \eqref{eq:spherical-cap-bound}, we arrive at
\[\begin{aligned}
 \|Du\|_{L^{m\kappa_2}(B_\rho)}^m
 &\le cm^{(n+3)/2} \int_{B_r}\int_{B_r} \frac{|u(x)-u(y)|^{m-2}|Du(x)-Du(y)|^2}{|x-y|^{n+\sigma+m-2}}\,dx\,dy\\
 &\quad+ \frac{cm^{(n-1)/2}}{(r-\rho)^\sigma}\int_{B_r}|Du|^m\,dx.
\end{aligned}\]
Since $m\ge3$, this proves \eqref{lipnew:eq:gradient-sobolev}.
\end{proof}

\subsubsection{An energy estimate from directional finite differences}

Here we use \cite[Theorem~1.4]{BDLMS} to obtain finite gradient
integrability, and test the difference equation before taking
a limit. Averaging the resulting directional estimates over
the sphere then gives an estimate for the full gradient.

Suppose that $u$ is a local weak solution of
\eqref{eq:equation} in $B_8$ and
\begin{equation}\label{lipnew:normalization}
 \|u\|_{L^\infty(B_6)}+\Tail(u;0,6)\le1.
\end{equation}
For $n\ge2$, $p>2$ and $sp>p-2$, local boundedness and
\cite[Theorem~1.4]{BDLMS} give
\begin{equation}\label{lipnew:finite-gradients}
 u\in W^{1,t}_{\mathrm{loc}}(B_8)
 \qquad\text{for every }\ t\ge p.
\end{equation}

To obtain the initial gradient bound, we apply Lemma~\ref{lem:caccioppoli} with
$B_{r}(x_0)=B_6$, $\theta=2/3$, and $u_0=0$. 
This along with \eqref{lipnew:normalization} implies
\[
 [u]_{W^{s,p}(B_4)}
 \le c\left[
 \left(\fint_{B_6}|u|^p\,dx\right)^{1/p}
 +\Tail(u;0,6)
 \right]
 \le c.
\]
Moreover, splitting the tail at radius $6$ yields
\[
 \begin{aligned}
 \Tail(u;0,4)^{p-1}
 &=4^{sp}\int_{B_6\setminus B_4}
       \frac{|u(y)|^{p-1}}{|y|^{n+sp}}\,dy
   +\left(\frac46\right)^{sp}\Tail(u;0,6)^{p-1}\\
 &\le c\|u\|_{L^\infty(B_6)}^{p-1}
       +\Tail(u;0,6)^{p-1}
 \le c.
 \end{aligned}
\]
We then apply the quantitative estimate in
\cite[Theorem~1.4]{BDLMS}, corresponding to \eqref{lipnew:finite-gradients}, to $B_4$ with exponent $t = p+1$ in order to get
\begin{equation}\label{lipnew:initial-gradient}
 \|Du\|_{L^{p+1}(B_2)}
 \le c\left(
 [u]_{W^{s,p}(B_4)}
 +\|u\|_{L^\infty(B_4)}
 +\Tail(u;0,4)
 \right) \le  c.
\end{equation}
We will use this bound to start the iteration. 

For $0<\ell \le1/8$, choose an even function $\xi_\ell\in C_c^\infty(B_{2\ell})$ such that  $0\le\xi_\ell\le1$, $\xi_\ell=1$ on $B_\ell$ and $|D\xi_\ell|\le c(n)/\ell$.
For $x\in B_4$ and $|t|\le1$, set
\begin{equation}\label{lipnew:exterior-function}
 F_\ell (x,t)=\int_{\mathbb R^n}(1-\xi_\ell(x-y))
 \frac{A_p(t-u(y))}{|x-y|^{n+sp}}\,dy.
\end{equation}
Then by \eqref{lipnew:normalization}, $F_\ell$ is well-defined and
\begin{equation}\label{lipnew:exterior-bounds}
 \begin{cases}
 |F_\ell(x,t)|\le c\ell^{-sp},\\
 0\le\partial_tF_\ell(x,t) =(p-1)\int_{\mathbb R^n}(1-\xi_\ell(x-y)) \frac{|t-u(y)|^{p-2}}{|x-y|^{n+sp}}\,dy\le c\ell^{-sp},\\
  |D_xF_\ell(x,t)| =\bigg| \int_{\mathbb R^n}\Bigl(D\xi_\ell(x-y)+\frac{(n+sp)(1-\xi_\ell(x-y))(x-y)}{|x-y|^{2}}\Bigr) \frac{A_p(t-u(y))}{|x-y|^{n+sp}}\,dy \bigg|\\
\ \quad\qquad\qquad\le c\ell^{-sp-1}.
 \end{cases}
\end{equation}
Moreover, for any $\varphi\in W^{s,p}_0(B_4)$, the weak formulation \eqref{eq:weak} can be rewritten as
\begin{equation}\label{lipnew:near-equation}
 \begin{aligned}
 \frac12\int_{B_5}\int_{B_5}\xi_\ell(x-y) \frac{A_p(u(x)-u(y))(\varphi(x)-\varphi(y))}{|x-y|^{n+sp}}&\,dx\,dy\\
 &\hspace{-2.5cm}=-\int_{B_4}F_\ell(x,u(x))\varphi(x)\,dx.
 \end{aligned}
\end{equation}

With the help of \eqref{lipnew:finite-gradients}, we next derive an energy-type estimate involving the gradient by testing the equation for directional finite differences and averaging over the directions.
\begin{lemma}\label{lipnew:energy}
Assume that $p>2$, $0<s<1$, and $sp>p-2$.
Let $u$ be a local weak solution of \eqref{eq:equation} in $B_8$ satisfying \eqref{lipnew:normalization}.  
For $1\le\rho<r\le2$, $q\ge3$, and $m=q+p-2$, we have
\begin{equation}\label{lipnew:energy-estimate}
 \begin{aligned}
 &\int_{B_{\frac{\rho+r}{2}}}\int_{B_{\frac{\rho+r}{2}}}
 \frac{|u(x)-u(y)|^{p-2}|Du(x)-Du(y)|^2}{|x-y|^{n+sp}}
       \bigl(|Du(x)|^{q-2}+|Du(y)|^{q-2}\bigr)\,dx\,dy\\
 &\le\frac{cq^{(n+1)/2}}{(r-\rho)^{sp+1}}
       \int_{B_r}(1+|Du|^m)\,dx
 \end{aligned}
\end{equation}
for some $c(n,p,s)>0$.
\end{lemma}
\begin{proof}
Here we put $\ell:=(r-\rho)/16 \in (0,1/16]$ and consider the function $\xi_\ell$ defined as above.  
Fix $e\in\mathbb S^{n-1}$ and $0<|h|<\ell$, and consider $D_h u$, the difference quotient in direction $e$, defined in \eqref{def:Dhu}. 
Applying \eqref{fd:translation-linear} to \eqref{lipnew:near-equation}, we obtain
\begin{equation}\label{lipnew:translated-equation}
 \begin{aligned}
 &\frac12\int_{B_5}\int_{B_5}\xi_\ell(x-y) \mathcal{A}_{h}(x,y)
 \frac{( D_h u(x)- D_h u(y))
       (\varphi(x)-\varphi(y))}{|x-y|^{n+sp}}\,dx\,dy\\
 &\qquad+\int_{B_3}  \mathcal{B}_{h}(x) D_h u(x)\varphi(x)\,dx
 =-\int_{B_3}   \mathcal{F}_{h}(x)\varphi(x)\,dx
 \end{aligned}
\end{equation}
for any $\varphi\in W_0^{s,p}(B_3)$, where $\mathcal A_h$, $\mathcal B_h$ and $\mathcal F_h$ are given by \eqref{fd:translation-coefficients} with $F=F_\ell$.
By \eqref{eq:deiffernece-comparison} and \eqref{lipnew:exterior-bounds},
we have, uniformly in $e$ and $h$,
\begin{equation}\label{lipnew:translated-coefficients}
 \begin{cases}
  \begin{aligned}
  c^{-1}|u(x)-u(y)|^{p-2}&\le\mathcal A_h(x,y),\\
  \mathcal A_h(x,y)&\le c\bigl(|u(x)-u(y)|^{p-2} +|u_h(x)-u_h(y)|^{p-2}\bigr), \\
  0 & \le \mathcal{B}_{h}(x), \\
  |\mathcal{F}_h| & \le c\ell^{-sp-1}
  \end{aligned}
 \end{cases}
\end{equation}
for some $c\ge 1$.

We next set $B_*:=B_{(\rho+r)/2+4\ell}$ and choose $\eta\in C_c^\infty(B_{(\rho+r)/2+2\ell})$ such that $0\le\eta\le1$, $\eta=1$ on $B_{(\rho+r)/2}$, and $|D\eta|\le c(n)/\ell$. 
Note that if $\xi_\ell(x-y)\ne0$ and $\eta(x)+\eta(y)>0$, then $x,y\in B_*$.
Moreover, $B_*+B_{4\ell}\subset B_r$. 
By \eqref{lipnew:normalization}, $|D_h u|\le2/|h|$ on $B_3$.
Since $D_h u\in W^{s,p}(B_3)$, the same argument as in 
\eqref{eq:testfunction} shows $\eta^2A_q(D_h u)\in W^{s,p}_0(B_3)$.
Taking this as a test function in \eqref{lipnew:translated-equation}, we use \eqref{eq:power-difference-cutoff} with $a=D_h u(x)$, $b=D_h u(y)$, $\lambda=\eta(x)$ and $\mu=\eta(y)$.
Then, by the third and fourth inequalities in \eqref{lipnew:translated-coefficients}, we obtain
\begin{equation}\label{lipnew:power-caccioppoli}
 \begin{aligned}
 &\int_{B_*}\int_{B_*}\xi_\ell(x-y) \mathcal{A}_{h}(x,y)
 \frac{| D_h u(x)- D_h u(y)|^2}{|x-y|^{n+sp}}\\
 &\qquad\quad\quad\times(\eta(x)^2+\eta(y)^2)
       (| D_h u(x)|^{q-2}+| D_h u(y)|^{q-2})\,dx\,dy\\
 & \le c\int_{B_*}\int_{B_*}\xi_\ell(x-y) \mathcal{A}_{h}(x,y)
 \frac{|\eta(x)-\eta(y)|^2
       (| D_h u(x)|^q+| D_h u(y)|^q)}{|x-y|^{n+sp}}\,dx\,dy\\
 & \quad+c\ell^{-sp-1}\int_{B_*}| D_h u|^{q-1}\,dx\\
 &  =: I_3+I_4.
 \end{aligned}
\end{equation}
To estimate $I_3$, we use \eqref{lipnew:translated-coefficients}, $|\eta(x)-\eta(y)|\le c|x-y|/\ell$, and $m=p-2+q$. Applying Young's inequality with conjugate exponents $m/(p-2)$ and $m/q$, and then substituting $z=y-x$, we arrive at
\begin{equation*}
\begin{aligned}
 &I_3\le\frac{c}{\ell^2}
 \iint_{\substack{x,y\in B_* \\|x-y|<2\ell}} \bigg(\left|\frac{u(x)-u(y)}{|x-y|}\right|^{p-2} +\left|\frac{u_h(x)-u_h(y)}{|x-y|}\right|^{p-2} \bigg)\\
 & \hspace{75mm}\times\frac{| D_h u(x)|^q+| D_h u(y)|^q}{|x-y|^{n+sp-p}}\,dx\, dy\\
 &\le\frac{c}{\ell^2} \iint_{\substack{x,y\in B_* \\|x-y|<2\ell}}  \biggl( \left|\frac{u(x)-u(y)}{|x-y|}\right|^m+\left|\frac{u_h(x)-u_h(y)}{|x-y|}\right|^m\\
 &\hspace{50mm}+| D_h u(x)|^m+| D_h u(y)|^m\biggr) \frac{1}{|x-y|^{n+sp-p}}\,dx\,dy\\
  &\le\frac{c}{\ell^2} \int_{B_{2\ell}}\biggl(\int_{B_*}   \left|\frac{u(x+z)-u(x)}{|z|}\right|^m+\left|\frac{u_h(x+z)-u_h(x)}{|z|}\right|^m\\
 &\hspace{75mm}+ | D_h u(x)|^m \,dx \biggr)\frac{1}{|z|^{n+sp-p}}\,dz\\
 &\le \frac{c}{\ell^{sp-p+2}} \int_{B_r}|Du|^m\,dx,
\end{aligned}
\end{equation*}
where, in the last inequality, we have used the following estimates 
\[\begin{aligned}
 &\int_{B_*}
 \left( \left|\frac{u(x+z)-u(x)}{|z|}\right|^m
 +\left|\frac{u_h(x+z)-u_h(x)}{|z|}\right|^m
 \right)\,dx\\
 &\quad\le\int_0^1\int_{B_*}
 \bigl(|Du(x+tz)|^m+|Du_h(x+tz)|^m\bigr)\,dx\,dt \le2\int_{B_r}|Du|^m\,dx
\end{aligned}
\]
and 
\[
 \int_{B_*}| D_h u|^m\,dx
 \le\int_0^1\int_{B_*}|Du(x+the)\cdot e|^m\,dx\,dt
 \le\int_{B_r}|Du|^m\,dx.
\]
For $I_4$, since $q-1<m$,
\[
 I_4 = c\ell^{-sp-1}\int_{B_*}| D_h u|^{q-1}\,dx
 \le c\ell^{-sp-1}\int_{B_r}(1+|Du|^m)\,dx.
\]

As in \eqref{eq:convergence_difference quotient}, continuity of translations in $L^m$ implies $D_h u\to Du\cdot e$ in $L^m(B_*)$ as $h\to0$. 
Up to a subsequence, we also have $D_h u \to Du \cdot e$ almost everywhere in $B_*$. After connecting the estimates found for $I_3$ and $I_4$ to   \eqref{lipnew:power-caccioppoli}, we further apply the first inequality in \eqref{lipnew:translated-coefficients}, $\eta=1$ on $B_{(\rho+r)/2}$ and $\xi_\ell \equiv 1$ on $B_\ell$ to the left-hand side. In turn, Fatou's lemma implies
\begin{equation}\label{lipnew:directional-energy}
\begin{aligned}&\iint_{\substack{x,y\in B_{(\rho+r)/2}\\|x-y|<\ell}}
 \frac{|u(x)-u(y)|^{p-2}|Du(x)\cdot e-Du(y)\cdot e|^2}{|x-y|^{n+sp}}
 \\
 &\qquad\times(|Du(x)\cdot e|^{q-2}+|Du(y)\cdot e|^{q-2})\,dx\,dy
 \le\frac{c}{\ell^{sp+1}}\int_{B_r}(1+|Du|^m)\,dx,
 \end{aligned}
\end{equation}
where we have also used $\ell<1$ and $sp-p+2<sp+1$. 
On the other hand, since $|u(x)-u(y)|\le2$, we obtain
\[
 \begin{aligned}
 &\iint_{\substack{x,y\in B_{(\rho+r)/2}\\|x-y|\ge\ell}}
 \frac{|u(x)-u(y)|^{p-2}
       |Du(x)\cdot e-Du(y)\cdot e|^2}
      {|x-y|^{n+sp}}\\
 &\qquad\qquad\times
 \bigl(|Du(x)\cdot e|^{q-2}
       +|Du(y)\cdot e|^{q-2}\bigr)\,dx\,dy\\
&\quad\le
c\iint_{\substack{x,y\in B_{(\rho+r)/2}\\|x-y|\ge\ell}}
\frac{|Du(x)|^q+|Du(y)|^q}{|x-y|^{n+sp}}\,dx\,dy\\
&\quad\le  c\left(\int_{B_r}|Du|^q\,dx \right)      \int_{\mathbb R^n\setminus B_\ell}|z|^{-n-sp}\,dz\\
&\quad\le c\ell^{-sp}\int_{B_r}|Du|^q\,dx
       \le c\ell^{-sp-1} \int_{B_r}(1+|Du|^m)\,dx.
 \end{aligned}
\]
Combining this estimate with \eqref{lipnew:directional-energy}, we arrive at
\begin{equation}\label{lipnew:directional-energy2}
\begin{aligned}&\int_{ B_{(\rho+r)/2} }\int_{B_{(\rho+r)/2}}
 \frac{|u(x)-u(y)|^{p-2}|Du(x)\cdot e-Du(y)\cdot e|^2}{|x-y|^{n+sp}}
 \\
 &\qquad\times(|Du(x)\cdot e|^{q-2}+|Du(y)\cdot e|^{q-2})\,dx\,dy
 \le\frac{c}{\ell^{sp+1}}\int_{B_r}(1+|Du|^m)\,dx.
 \end{aligned}
\end{equation}

It remains to integrate over $e\in\mathbb S^{n-1}$.
Applying \eqref{eq:spherical-directional-bound} with
$m=q$, we have
\[
 \begin{aligned}
 &\int_{\mathbb S^{n-1}}
 \bigl(|Du(x)\cdot e|^{q-2}+|Du(y)\cdot e|^{q-2}\bigr)
 |Du(x)\cdot e-Du(y)\cdot e|^2\,de\\
 &\quad\ge
 c(n)^{-1}q^{-(n+1)/2}
 \bigl(|Du(x)|^{q-2}+|Du(y)|^{q-2}\bigr)
 |Du(x)-Du(y)|^2.
 \end{aligned}
\]
Therefore,  integrating \eqref{lipnew:directional-energy2} over the sphere proves \eqref{lipnew:energy-estimate},
since $\ell=(r-\rho)/16$.
\end{proof}

\subsubsection{Proof of the Lipschitz estimate when $p>2$}

\begin{proof}[Proof of Theorem~\ref{thm:thm:main-lip} when $n\ge2$, $p>2$ and $sp>p-2$]
By subtracting $u_0$ and scaling, we may assume that $u_0=0$, $B_{8r}(x_0)=B_8$, and \eqref{lipnew:normalization} is in force.

Fix $1\le\rho<r\le2$, $m\ge p+1$, and put $q=m-p+2\ge3$.
Since $m-2=p+q-4$ and $n+\sigma+m-2=n+sp+q-2$,
Lemmas~\ref{lipnew:segment} and \ref{lipnew:energy} give
\[
 \begin{aligned}
 &\int_{B_{(\rho+r)/2}}\int_{B_{(\rho+r)/2}}
 \frac{|u(x)-u(y)|^{m-2}|Du(x)-Du(y)|^2}
      {|x-y|^{n+\sigma+m-2}}\,dx\,dy\\
 &\quad\le
 c\int_{B_{(\rho+r)/2}}\int_{B_{(\rho+r)/2}}
 \frac{|u(x)-u(y)|^{p-2}|Du(x)-Du(y)|^2}
      {|x-y|^{n+sp}}\\
 &\qquad\qquad\qquad\qquad\qquad\qquad\times
 \bigl(|Du(x)|^{q-2}+|Du(y)|^{q-2}\bigr)\,dx\,dy\\
 &\quad\le
 \frac{cq^{(n+1)/2}}{(r-\rho)^{sp+1}}
 \int_{B_r}(1+|Du|^m)\,dx<\infty.
 \end{aligned}
\]
Applying Lemma~\ref{lipnew:sobolev} to the concentric balls $B_\rho$ and
$B_{(\rho+r)/2}$ and then using the preceding estimate, we obtain
\[
  \|Du\|_{L^{m\kappa_2}(B_\rho)}^m
 \le \frac{cm^{n+2}}{(r-\rho)^{sp+1}} \int_{B_r}(1+|Du|^m)\,dx,
 \qquad \kappa_2=1+\frac{\sigma}{2n}>1.
\]
We have also used $q\le m$, $r-\rho\le1$, $\sigma<sp+1$, and
$(n+3)/2+(n+1)/2=n+2$. This implies
\begin{equation}\label{lipnew:iteration}
 \max\{1,\|Du\|_{L^{m\kappa_2}(B_\rho)}\}
 \le
 \left(\frac{cm^{n+2}}{(r-\rho)^{sp+1}}\right)^{1/m}
 \max\{1,\|Du\|_{L^m(B_r)}\}.
\end{equation}
For $j=0,1,2,\dots$, we set $m_j=(p+1)\kappa_2^j$ and $r_j=1+2^{-j}$.
Applying \eqref{lipnew:iteration} successively with $m=m_j$, $\rho=r_{j+1}$ and $r=r_j$, we find
\[
 \max\{1,\|Du\|_{L^{m_{j+1}}(B_{r_{j+1}})}\}  
 \le \prod_{i=0}^{j} \bigl(cm_i^{n+2}2^{(sp+1)(i+1)}\bigr)^{1/m_i} \max\{1,\|Du\|_{L^{p+1}(B_2)}\}.
\]
The product on the right-hand side is bounded uniformly with respect to $j$, since
$\sum_{i=0}^{\infty}\frac{1+i+\log m_i}{m_i}<\infty$. Thus, letting $j\to\infty$ and using \eqref{lipnew:initial-gradient}, we arrive at
\begin{equation*}
 \|Du\|_{L^\infty(B_1)}\le c.
\end{equation*}
%
In the general case, the estimate \eqref{pl:eq:main-lip} follows by scaling back.  
\end{proof}

\subsection{Density estimates for directional derivatives}
\label{subsec:directional-density}
In this subsection we prove two density lemmas. 
The first one (Lemma~\ref{pl:lem:local-cap}) gives an improved upper bound for $Du\cdot e$ in $B_{1/2}$ when $Du$ stays away from $e$ on a set of prescribed measure in $B_1$. The second one (Lemma~\ref{dn:lower}) gives a positive lower bound for $Du\cdot e$ in $B_{1/4}$ when $Du\cdot e\ge 7/8$ on most of $B_1$.  

For $v \in L^{p-1}_{sp}(\mathbb{R}^n)$ and $r>0$, we recall from \eqref{common:moment} that
\begin{equation}\label{pl:eq:data-tails}
 \mathcal T_1(v;r)
 =\int_{|y|>r}\frac{|v(y)|^{p-1}}{|y|^{n+sp+1}}\,dy.
\end{equation}
This quantity satisfies
\[
 \mathcal T_1(v;r)\le r^{-sp-1}\Tail(v;0,r)^{p-1}.
\]
For $x\ne y$, write
\begin{equation}\label{pl:lc:common-kernel-definition}
 \begin{aligned}\mathcal K_*(x,y)
 &:= \frac{1}{|x-y|^{n+\sigma}} \left(\frac{|u(x)-u(y)|}{|x-y|}\right)^{(p-2)_+} \\
& =\begin{cases}
 |x-y|^{-n-\sigma},&\quad 1<p \le 2,\\
|u(x)-u(y)|^{p-2}|x-y|^{-n-sp}, &\quad p >2.
 \end{cases}
\end{aligned}\end{equation}
The following geometric lemma, which will be used twice in the proof of the first density estimate, bounds the interaction of $x$ with $E$ from below in terms of the volume of $E$ inside a double cone with vertex $x$.

\begin{lemma}\label{pl:lem:cone-mass}
Let 
$\mathcal O\subset B_1$ be a convex open set with $\operatorname{diam}\mathcal O\le R$. 
Let $u\in W^{1,\infty}(\mathcal O)$ satisfy $|Du|\le1$ in $\mathcal O$, and let
$E\subset \mathcal O$ be measurable. 
Suppose that for some $0<a\le1$,
\[
 |Du-e_n|\le \frac a4
 \qquad\text{a.e. in }\ \mathcal O\setminus E.
\]
For $x\in\mathcal O$, let
\begin{equation}\label{eq:Gamma}
 \Gamma_a(x):=\{y\in\mathbb R^n:|y_n-x_n|\ge a|y-x|\}
\end{equation}
denote the double cone with vertex $x$, axis $e_n$, and half-angle $\arccos a$. 
At every point $x\in\mathcal O$ where $u$ is differentiable and $|Du(x)-e_n|\le a/4$, we have 
\begin{equation}\label{pl:lc:cone-mass} 
 \int_E\mathcal K_*(x,y)\,dy
 \ge c^{-1}a^{(p-2)_{+}+1}R^{-n-\sigma}|E\cap\Gamma_a(x)|,
\end{equation}
where $c=c(n,p,s)>0$. 
\end{lemma}

\begin{proof}
We first consider the case $p > 2$. 
Fix a point $x \in \mathcal{O}$ at which $u$ is differentiable and $|Du(x)-e_n| \le a/4$. 
For almost every $\nu\in\mathbb S^{n-1}$ with $|\nu_n|\ge a$, let $L=L(\nu)$ be the first $t>0$ for which $x+t\nu\in\partial\mathcal O$; note that  $L \le \operatorname{diam}\mathcal O\le R$.
Put
\[
 E_\nu:=\{t\in(0,L):x+t\nu\in E\}
 \quad\text{and}\quad
 z(t):=\operatorname{sgn}(\nu_n)\,[u(x+t\nu)-u(x)].
\]
For $y=x+t\nu$ with $t>0$, we have
\[
 y\in E\cap\Gamma_a(x)
 \quad\Longleftrightarrow\quad
 t\in E_\nu \;\; \text{and}\;\; |\nu_n|\ge a,
\]
since $|y_n-x_n|=t|\nu_n|$ and $|y-x|=t$.
Using $dy=t^{n-1}\,dt\,d\nu$ and
$|u(x+t\nu)-u(x)|=|z(t)|$, we obtain
\[
\begin{aligned}
 \int_E\mathcal K_*(x,y)\,dy
 &\ge \int_{E\cap\Gamma_a(x)}\mathcal K_*(x,y)\,dy\\
 &=\int_{|\nu_n|\ge a}\int_{E_\nu}
    \frac{1}{t^{n+\sigma}}
    \left(\frac{|u(x+t\nu)-u(x)|}{t}\right)^{p-2}
    t^{n-1}\,dt\,d\nu\\
 &=\int_{|\nu_n|\ge a}\int_{E_\nu}
    \left(\frac{|z(t)|}{t}\right)^{p-2}
    \frac{dt}{t^{1+\sigma}}\,d\nu.
\end{aligned}
\]
We estimate the inner integral. We first observe that for almost every such $\nu$,
\[
 \begin{aligned}
 |Du(x+t\nu)| &\le 1
     &&\text{for a.e. }t\in(0,L),\\
 |Du(x+t\nu)-e_n| &\le a/4
     &&\text{for a.e. }t\in(0,L)\setminus E_\nu.
 \end{aligned}
\]
For these $t$, we have
\[
 z'(t)=\operatorname{sgn}(\nu_n)\,Du(x+t\nu)\cdot\nu.
\]
If $t\in E_\nu$, then $|z'(t)|=|Du(x+t\nu)\cdot \nu|\le1$ and hence $z'(t)\ge-1$. 
If $t\in (0,L)\setminus E_\nu$, then $z'(t)\ge |\nu_n|-|Du(x+t\nu)-e_n|\ge a-a/4=3a/4$.
Moreover, since $u$ is differentiable at $x$ and $|Du(x)-e_n|\le a/4$, the same calculation gives $z'(0+)\ge 3a/4$. 
As $z(0)=0$, we have $z(t)/t\to z'(0+)>a/2$ as $t\to0^+$, and hence $z(t)>at/2$ for all sufficiently small $t>0$.
If $z(t)\ge at/2$ throughout $(0,L)$, then
\[
 \int_{E_\nu}\left(\frac{|z(t)|}{t}\right)^{p-2}\frac{dt}{t^{1+\sigma}}
 \ge \left(\frac a2\right)^{p-2} R^{-1-\sigma}\mathcal L^1(E_\nu) \ge c^{-1}a^{p-1}R^{-1-\sigma}\mathcal L^1(E_\nu).
\]
Otherwise, let $T$ be the first positive time at which $z(T)=aT/2$,
and put $b:= \mathcal L^1(E_\nu\cap(0,T))$. Since $z(0)=0$, we have
\[
 \frac{aT}{2}= z(T)-z(0) 
 = \int_{(0,T)\setminus E_\nu} z'(t)\,dt
    + \int_{(0,T)\cap E_\nu} z'(t)\,dt
 \ge \frac{3a}{4}(T-b)-b,
\]
which implies $b\ge aT/7$, since $a\in(0,1]$.
Therefore,
\[
\begin{aligned}
 \int_{E_\nu}\left(\frac{|z(t)|}{t}\right)^{p-2}
                  \frac{dt}{t^{1+\sigma}}
 &\ge \int_{E_\nu\cap(0,T)}
       \left(\frac a2\right)^{p-2} T^{-1-\sigma}\,dt = \left(\frac a2\right)^{p-2} T^{-1-\sigma}b \\
 &\ge \frac{a^{p-1}}{7\cdot 2^{p-2}}\,T^{-\sigma} 
 \ge \frac{a^{p-1}}{7\cdot 2^{p-2}}\,R^{-\sigma}
 \ge \frac{a^{p-1}}{7\cdot 2^{p-2}}\,R^{-1-\sigma} \mathcal L^1(E_\nu),
\end{aligned}
\]
since $E_\nu\subset(0,L)$ and $L\le R$.
Thus, in both cases,  since $\mathcal L^1(E_\nu) \ge R^{1-n}\int_{E_\nu}t^{n-1}\,dt$, we obtain
\[
 \int_{E_\nu}\left(\frac{|z(t)|}{t}\right)^{p-2}
                  \frac{dt}{t^{1+\sigma}}
 \ge c^{-1}a^{p-1}R^{-n-\sigma}
           \int_{E_\nu}t^{n-1}\,dt.
\]
Finally,  integrating over the directions $\nu\in\mathbb S^{n-1}$ with
$|\nu_n|\ge a$, we obtain  \eqref{pl:lc:cone-mass} as follows:
\[
\begin{aligned}
 \int_E\mathcal K_*(x,y)\,dy
 &\ge \int_{|\nu_n|\ge a}\int_{E_\nu}
       \left(\frac{|z(t)|}{t}\right)^{p-2}
       \frac{dt}{t^{1+\sigma}}\,d\nu\\
 &\ge c^{-1}a^{p-1}R^{-n-\sigma}
       \int_{|\nu_n|\ge a}\int_{E_\nu}t^{n-1}\,dt\,d\nu\\
 &= c^{-1}a^{p-1}R^{-n-\sigma}|E\cap\Gamma_a(x)|.
\end{aligned}
\]

When $1<p\le2$, we have $(p-2)_+=0$ and hence $\mathcal K_*(x,y)=|x-y|^{-n-\sigma}$. Since $|x-y|\le R$ for $x,y\in\mathcal O$, we directly obtain
\[
 \int_E\mathcal K_*(x,y)\,dy
 \ge R^{-n-\sigma}|E|
 \ge aR^{-n-\sigma}|E\cap\Gamma_a(x)|=a^{(p-2)_++1}R^{-n-\sigma}|E\cap\Gamma_a(x)|.
\]
Note in particular that for $1<p \le 2$, \eqref{pl:lc:cone-mass} holds for every $x\in\mathcal O$ independently of the gradient assumptions. 
\end{proof}


The first density estimate applies when the gradient stays away from
a given unit vector on a set of positive measure. Recall the notation \eqref{pl:eq:data-tails}.

\begin{lemma}\label{pl:lem:local-cap}
Let $1<p<\infty$, $0<s<1$, and $\sigma=sp-p+2>0$.
Fix $\varrho_0,\mu\in(0,1)$. There exist $\delta\in(0,1/32)$,
$\varepsilon_0>0$, and an integer $j_0\ge4$, all depending only on 
$n,p,s,\varrho_0,\mu$, such that the following property holds. For $j_*\ge j_0$, 
suppose that $u$ is a local weak solution of
\eqref{eq:equation} in $B_{2^{j_* +2}}$ 
such that $u(0)=0$ and 
\begin{equation}\label{pl:lc:annular}
 \|Du\|_{L^\infty(B_{2^j})}\le(1-\delta)^{-j}
 \qquad\text{for all }\ j=0,\ldots,j_*+2.
\end{equation}
If
\begin{equation}\label{pl:lc:scalar-tail}
\mathcal T_1(u;2^{j_* +2}) \le \varepsilon_0 
\end{equation}
and, for some $e\in\mathbb S^{n-1}$,
\begin{equation}\label{pl:lc:measure}
 |\{x\in B_1:|Du(x)-e|\ge\varrho_0\}|\ge\mu|B_1|,
\end{equation}
then
\begin{equation}\label{pl:lc:scalar-conclusion}
 Du\cdot e\le1-\delta\qquad\text{a.e. in }B_{1/2}.
\end{equation}
\end{lemma}

\begin{proof}
By rotational invariance, we may assume throughout the proof that $e=e_n$.
Putting $\lambda:=-\log_2(1-\delta)$, i.e., $(1-\delta)^{-j} = 2^{\lambda j}$, we may assume that $\delta$ satisfies
\begin{equation}\label{eq:delta-choice1}
\lambda (p-1)=-(p-1)\log_2(1-\delta)<\sigma/2.
\end{equation}

\noindent\textit{Step 1. The cutoff and the localized difference quotient.}
Let $N\ge4$ be a parameter whose value will be fixed in Step 3 below, and suppose $j_*\ge N$. Choose a radial nonincreasing function $\psi\in C^\infty_c(\R^n)$ with $0\le\psi\le1$, $\psi\equiv 1$ on $B_{1/2}$, $\operatorname{supp}\psi\subset B_{3/4}$, and $|D\psi|+|D^2\psi|\le c(n)$. 
Set
\begin{equation*}
 \eta(x)=(1-\delta)^{N+10}\psi(2^{-N-1}x)
              +(1-(1-\delta)^{N+10})\psi(x).
\end{equation*}
Then $0\le \eta\le 1$, $\eta \equiv 1$ on $B_{1/2}$, $\operatorname{supp}\eta\subset
B_{2^{N+1}}$. Since $\psi(2^{-N-1}x)=1$ for $x\in B_5$ and $1-(1-\delta)^{N+10}\le(N+10)\delta$, we have
\begin{equation}\label{pl:lc:scalar-eta-near}
 \|1-\eta\|_{L^\infty(B_5)}+
 \|D\eta\|_{L^\infty(B_5)}+
 \|D^2\eta\|_{L^\infty(B_5)}\le c(N+10)\delta.
\end{equation}
Moreover,
\begin{equation}\label{pl:lc:scalar-eta-middle}
 \begin{cases}
 \eta(x)=(1-\delta)^{N+10}\ \ \text{and}\ \ D\eta(x)=0\quad&\text{for }\ 4<|x|<2^N,\\
|D\eta(x)| \le  c(n)2^{-N-1}\mathbf1_{\{2^N\le|x|\le(3/2)2^N\}} \le \frac{3 c(n)}{4|x|} \quad& \text{for }\ |x|\ge2^N.
 \end{cases}
\end{equation}
We apply Lemma~\ref{lem:weak-difference-transforms} with $\mathcal O=\mathbb R^n$, $\mathcal{U} = B_{2^{j_* +2}}$ 
and $F=0$.
Choose $h\in (0,1/4)$ so small that $h\|D\eta\|_\infty\le1/2$, use the notations
\eqref{def:hatDhu} and \eqref{fd:notation} with $e=e_n$, and set
\[
 (\widehat D_h u)_k^+:=(\widehat D_h u-k)_+
 \qquad \text{for }\ 1-2\delta\le k<1-\delta.
\]
By Lemma~\ref{lem:weak-difference-transforms},
$T_h$ is a smooth diffeomorphism,
$1/2\le J_h\le3/2$, and $T_h$ is the identity outside
$B_{2^{N+1}}$. Moreover, the local Lipschitz regularity of $u$ implies, for almost every $x$,
\begin{equation}\label{pl:lc:scalar-segment}
 \widehat D_h u(x) =\eta(x)\int_0^1 D_nu(x+th\eta(x)e_n)\,dt.
\end{equation}
For $x\in B_{3/4}$, since $x+th\eta(x)e_n\in B_1$, \eqref{pl:lc:annular} implies $|\widehat D_h u(x)|\le1$.  
For $x\in \R^n\setminus B_{3/4}$,
\eqref{pl:lc:annular} again yields
\[
 |\widehat D_h u(x)|\le (1-\delta)^{N+10}(1-\delta)^{-N-2} =(1-\delta)^8 \le1-4\delta.
\]
Consequently,
\begin{equation}\label{pl:lc:scalar-cap-support}
 |\widehat D_h u|\le1,\quad 0\le (\widehat D_h u)_k^+\le2\delta,
 \quad\text{and}\quad
 \operatorname{supp}(\widehat D_h u)_k^+\subset B_{7/8}.
\end{equation}

\noindent\textit{Step 2. Energy estimate for the localized difference quotient and passage to the limit.}
We apply \eqref{fd:compensated-identity} with $F\equiv0$ and $\varphi=(\widehat D_h u)_k^+$, so that 
\begin{equation}\label{pl:lc:scalar-compensated-weak}
\frac12\iint A_p(\widehat u_h(x)-\widehat u_h(y)) \left(\frac{(\widehat D_h u)_k^+(x)}{J_h(x)}-\frac{(\widehat D_h u)_k^+(y)}{J_h(y)}\right) K_h(x,y)\,dx\,dy=0.
\end{equation}
Combining \eqref{pl:lc:scalar-compensated-weak} with
\eqref{eq:weak}, tested with $\varphi=(\widehat D_h u)_k^+$,
and dividing by $h$, we obtain
\begin{equation}\label{pl:lc:scalar-difference}
\begin{aligned}
 &\frac1{2h}\int_{B_4}\int_{B_4} \mathcal D_p(\widehat u_h(x)-\widehat u_h(y),u(x)-u(y)) ((\widehat D_h u)_k^+(x)-(\widehat D_h u)_k^+(y))K(x,y)\,dx\,dy\\
 &\le\frac1{2h}\iint \mathcal D_p(\widehat u_h(x)-\widehat u_h(y),u(x)-u(y)) ((\widehat D_h u)_k^+(x)-(\widehat D_h u)_k^+(y))K(x,y)\,dx\,dy\\
 &=\frac1{2h}\iint
 A_p(\widehat u_h(x)-\widehat u_h(y))\biggl[
 ((\widehat D_h u)_k^+(x)-(\widehat D_h u)_k^+(y))K(x,y)\\
 &\hspace{50mm}
 -\bigg(\frac{(\widehat D_h u)_k^+(x)}{J_h(x)}-\frac{(\widehat D_h u)_k^+(y)}{J_h(y)}\bigg)K_h(x,y) \biggr]\,dx\,dy\\
 &=:I_5+I_6,
\end{aligned}
\end{equation}
where $I_5$ is the integral over $B_4\times B_4$, and $I_6$
is the sum of the integrals over $B_4\times(\mathbb R^n\setminus B_4)$ and $(\mathbb R^n\setminus B_4)\times B_4$.

On $B_4\times B_4$, we write
\begin{equation*} 
\begin{aligned}
\frac{(\widehat D_h u)_k^+(x)}{J_h(x)}-\frac{(\widehat D_h u)_k^+(y)}{J_h(y)}
& = \frac{J_h(x)^{-1}+J_h(y)^{-1}}{2}((\widehat D_h u)_k^+(x) - (\widehat D_h u)_k^+(y)) \\
& \qquad + \frac{J_h(x)^{-1}-J_h(y)^{-1}}{2}((\widehat D_h u)_k^+(x) + (\widehat D_h u)_k^+(y))
\end{aligned}
\end{equation*}
and observe that \eqref{fd:local-kernel-errors}  and \eqref{pl:lc:scalar-eta-near} imply
\[
\begin{aligned}
 h^{-1}\left|2K-
   \left(J_h(x)^{-1}+J_h(y)^{-1}\right)K_h\right|
 &\le c(N+10)\delta K,\\
 h^{-1}|J_h(x)^{-1}-J_h(y)^{-1}|K_h
 &\le c(N+10)\delta|x-y|K.
\end{aligned}
\]
Using these two kernel bounds, symmetry, and \eqref{pl:lc:annular}, we have
\[
\begin{aligned}
 |I_5|&\le c(N+10)\delta\int_{B_4}\int_{B_4}
   |\widehat u_h(x)-\widehat u_h(y)|^{p-1} |(\widehat D_hu)_k^+(x)-(\widehat D_hu)_k^+(y)|K(x,y)\,dx\,dy\\
 &\quad+c(N+10)\delta\int_{B_4}(\widehat D_hu)_k^+(x)
                     \int_{B_4}|x-y|^{p-n-sp}\,dy\,dx .
\end{aligned}
\]
To estimate the first integral on the right-hand side, we apply \eqref{eq:difference-test-young} with the choices
$a=\widehat u_h(x)-\widehat u_h(y)$, $b=u(x)-u(y)$,
$\lambda=(\widehat D_hu)_k^+(x)$, $\mu=(\widehat D_hu)_k^+(y)$,
$\omega=c(N+10)\delta$ and $\varepsilon=1/(4h)$.
The truncation is nondecreasing and $1$-Lipschitz, so
$0\le(\lambda-\mu)/(a-b)\le1/h$ when $a\ne b$. 
Moreover, we may consider the case $\lambda\ne\mu$ only; then 
at least one of $x$ and $y$ lies in $\{\widehat D_hu>k\}$. Also, \eqref{pl:lc:annular} implies 
$|a|+|b|\le c|x-y|$. Thus, by symmetry, 
\[
\begin{aligned}
 &\iint_{\substack{x,y\in B_4\\(\widehat D_hu)_k^+(x)\ne(\widehat D_hu)_k^+(y)}}
 (|\widehat u_h(x)-\widehat u_h(y)|+|u(x)-u(y)|)^p K(x,y)\,dx\,dy\\
 &\qquad\le c\int_{B_4\cap\{\widehat D_hu>k\}}\int_{B_4}|x-y|^{p-n-sp}\,dy\,dx .
\end{aligned}
\]
Since $p-sp>0$ and $(\widehat D_hu)_k^+\le2\delta$ by
\eqref{pl:lc:scalar-cap-support}, we estimate $I_5$ as
\[
\begin{aligned}
 |I_5|&\le\frac1{4h}\int_{B_4}\int_{B_4}
 \mathcal D_p(\widehat u_h(x)-\widehat u_h(y),u(x)-u(y))\\
 &\qquad\qquad\qquad\times
   \bigl((\widehat D_hu)_k^+(x)-(\widehat D_hu)_k^+(y)\bigr)K(x,y)\,dx\,dy\\
 &\quad+c(N+10)^2\delta^2|B_4\cap\{\widehat D_hu>k\}|.
\end{aligned}
\]

We next estimate $I_6$.
Since $(\widehat D_h u)_k^+$ is supported in $B_{7/8}$, symmetry yields
\[
  I_6
 =\int_{B_{7/8}}\int_{\mathbb R^n\setminus B_4}
 A_p(\widehat u_h(x)-\widehat u_h(y))(\widehat D_h u)_k^+(x)
 \frac{K(x,y)-K_h(x,y)/J_h(x)}{h}\,dy\,dx,
 \]
 where  $K_h(x,y)/J_h(x)=J_h(y)|T_h(x)-T_h(y)|^{-n-sp}$. Recall that, 
for $x\in B_{7/8}$ and $y \in \mathbb{R}^n \setminus B_4$, 
 $||T_h(x)-T_h(y)|-|x-y|| \le h|\eta(x)-\eta(y)|$ and $|J_h(y)-1| \le h|D_n\eta(y)|$. In particular, $|T_h(x)-T_h(y)|\approx |x-y| \approx |y|$ since $h\|D\eta\|_\infty\le1/2$. 
Thus, applying the mean value theorem to $t\mapsto t^{-n-sp}$, we find
\[
\begin{aligned}
&\frac1h\left|K(x,y)-\frac{K_h(x,y)}{J_h(x)}\right|\\
&\le \frac1h\left| |x-y|^{-n-sp}-|T_h(x)-T_h(y)|^{-n-sp} \right|+|D_n\eta(y)|\,|T_h(x)-T_h(y)|^{-n-sp}\\
&\le \frac ch |x-y|^{-n-sp-1} \big||x-y|-|T_h(x)-T_h(y)|\big|+ c |D\eta(y)| |y|^{-n-sp} \\
&\le c \left(\frac{|\eta(x)-\eta(y)|}{|y|}+|D\eta(y)|\right)|y|^{-n-sp}.
 \end{aligned}
\]
Thus,  \eqref{pl:lc:scalar-eta-near} and \eqref{pl:lc:scalar-eta-middle} imply
\[
 \left|
 \frac{K(x,y)-K_h(x,y)/J_h(x)}{h}
 \right|
 \le
 \begin{cases}
 c(N+10)\delta|y|^{-n-sp-1},
       &4<|y|<2^N,\\
 c|y|^{-n-sp-1},
       &|y|\ge2^N.
 \end{cases}
\]
Moreover, by \eqref{pl:lc:annular} with $u(0)=0$,
\[
 |\widehat u_h(y)|\le c|y|^{1+\lambda}
 \qquad \text{for }\ 4 < |y| < 2^{j_* +2}, 
\]
whereas $\widehat u_h(y)=u(y)$ for $|y| \ge 2^{j_* +2}$. 
Also, $|\widehat u_h(x)|\le c$ for $x \in B_{7/8}$.
Using the above inequalities, we estimate $I_6$ as
\[
 \begin{aligned}
 |I_6|
 &\le c(N+10)\delta
       \left(\int_4^{2^N}
       t^{-1-\sigma+\lambda(p-1)}\,dt\right)
       \int_{B_4} (\widehat D_h u)_k^+\,dx\\
 &\quad+c\left[
       \int_{2^N}^{2^{j_* +2}}t^{-1-\sigma+\lambda(p-1)}\,dt
       + 2^{-j_*(sp+1)}+\mathcal T_1(u;2^{j_* +2})
       \right]\int_{B_4} (\widehat D_h u)_k^+\,dx\\
 &\le c\left[(N+10)\delta+2^{-N\sigma/2}+\varepsilon_0\right]\int_{B_4} (\widehat D_h u)_k^+\,dx,
 \end{aligned}
\]
where we have also used 
$2^{j_*} \ge 2^N$, \eqref{eq:delta-choice1} and \eqref{pl:lc:scalar-tail}. 
Connecting the estimates found for $I_5$ and $I_6$ to \eqref{pl:lc:scalar-difference}, and then reabsorbing terms, we arrive at
\begin{equation*}
\begin{aligned}
& \frac{1}{h} \int_{B_4}\int_{B_4} \mathcal D_p(\widehat u_h(x)-\widehat u_h(y),u(x)-u(y)) ((\widehat D_h u)_k^+(x)-(\widehat D_h u)_k^+(y))K(x,y)\,dx\,dy\\
&\le c(N+10)^2\delta^2
 |\{\widehat D_h u>k\}\cap B_4| + c\bigl[(N+10)\delta+2^{-N\sigma/2}+\varepsilon_0\bigr] \int_{B_4}(\widehat D_h u)_k^+\,dx.
\end{aligned}
\end{equation*}

We now estimate the left-hand side of the above inequality from below. 
Observe that, for $x,y\in B_4$ with $(\widehat D_h u)_k^+(x)\ne (\widehat D_h u)_k^+(y)$,  \eqref{eq:deiffernece-comparison} and the Lipschitz bound $|\widehat u_h(x)-\widehat u_h(y)|+|u(x)-u(y)|\le c|x-y|$ imply
\[
\begin{aligned}
\frac{\mathcal D_p(\widehat u_h(x)-\widehat u_h(y),u(x)-u(y))}
     {\widehat u_h(x)-\widehat u_h(y)-(u(x)-u(y))}
&\ge c^{-1}\bigl(|\widehat u_h(x)-\widehat u_h(y)|+|u(x)-u(y)|\bigr)^{p-2}\\
&\ge \begin{cases} 
c^{-1}|x-y|^{p-2}, &\quad \text{if } \ 1<p \le 2,\\
c^{-1}|u(x)-u(y)|^{p-2} &\quad \text{if } \ p > 2,
\end{cases}
\end{aligned}
\]
and hence
\[
\frac{\mathcal D_p(\widehat u_h(x)-\widehat u_h(y),u(x)-u(y))}
     {\widehat u_h(x)-\widehat u_h(y)-(u(x)-u(y))}
K(x,y)
\ge c^{-1}\mathcal K_*(x,y),
\]
where $\mathcal K_*$ is given by \eqref{pl:lc:common-kernel-definition}. 
Applying \eqref{eq:truncation-product} with $v=\widehat D_hu$ and $\eta=1$, we have 
\begin{equation*} 
\begin{aligned}
& (\widehat D_h u(x)-\widehat D_h u(y))((\widehat D_hu)^{+}_{k}(x) - (\widehat D_hu)^{+}_{k}(y)) \\
& = |(\widehat D_hu)^{+}_{k}(x) - (\widehat D_hu)^{+}_{k}(y)|^2 +(\widehat D_hu)^{+}_{k}(x)(\widehat D_hu)^{-}_{k}(y)
       +(\widehat D_hu)^{+}_{k}(y)(\widehat D_hu)^{-}_{k}(x).
\end{aligned}
\end{equation*}
This, together with the preceding kernel lower bound and the symmetry of $\mathcal K_*$, gives
\[
\begin{aligned}
&\int_{B_4}\int_{B_4}\left[ |(\widehat D_h u)_k^+(x)-(\widehat D_h u)_k^+(y)|^2 + 2(\widehat D_h u)_k^+(x)(k-\widehat D_h u(y))_+\right] \mathcal K_*(x,y)\,dx\,dy\\
&\le \frac ch \int_{B_4}\int_{B_4} \mathcal D_p(\widehat u_h(x)-\widehat u_h(y),u(x)-u(y)) ((\widehat D_h u)_k^+(x)-(\widehat D_h u)_k^+(y))K(x,y)\,dx\,dy\\
&\le c(N+10)^2\delta^2
 |\{\widehat D_h u>k\}\cap B_4| + c\bigl[(N+10)\delta+2^{-N\sigma/2}+\varepsilon_0\bigr] \int_{B_4}(\widehat D_h u)_k^+\,dx.
\end{aligned}
\]

Since $u$ is locally Lipschitz, we have
\begin{equation}\label{eq:wh_aecovergence}
\widehat D_h u \longrightarrow \eta D_nu =: w \qquad \text{a.e. in}\  B_4.
\end{equation}
Moreover, \eqref{pl:lc:scalar-segment} and $0\le\eta\le1$ give
$|\widehat D_h u(x)|\le \|Du\|_{L^\infty(B_5)}$ for a.e. $x\in B_4$.
Hence, by the dominated convergence theorem,
\[
\widehat D_h u\longrightarrow w \quad\text{in }\ L^t(B_4)
\qquad\text{for every }\ 1\le t<\infty.
\]
For each level $k$ such that $|\{w=k\}\cap B_4|=0$,
the dominated convergence theorem implies
\[
|\{\widehat D_h u>k\}\cap B_4|\longrightarrow|\{w>k\}\cap B_4|.
\]
Thus, passing to the limit in the preceding estimate and using
Fatou's lemma, we obtain
\begin{equation}\label{pl:lc:scalar-energy}
\begin{aligned}
&\int_{B_4}\int_{B_4}
 \left[|(w(x)-k)_+-(w(y)-k)_+|^2+ 2(w(x)-k)_+(k-w(y))_+\right]
 \mathcal K_*(x,y)\,dx\,dy\\
&\le c_3(N+10)^2\delta^2|\{w>k\}\cap B_4|+c_3\bigl[(N+10)\delta+2^{-N\sigma/2}+\varepsilon_0\bigr] \int_{B_4}(w-k)_+\,dx
\end{aligned}
\end{equation}
for some $c_3=c_3(n,p,s)>0$, whenever $|\{w=k\}\cap B_4|=0$. Otherwise, we choose  $k_m\searrow k$ with 
$|\{w=k_m\}\cap B_4|=0$ and then apply Fatou's lemma once more. 
Consequently, \eqref{pl:lc:scalar-energy} holds for every $k\in [1-2\delta,1-\delta)$.

\medskip
\noindent\textit{Step 3. Interaction with the lower values.}
We claim that there is a constant $g_0=g_0(n,p,s,\varrho_0,\mu)>0$ such that,
for sufficiently small $\delta>0$,
\begin{equation}\label{pl:lc:common-gap}
 \int_{B_4}(k-w(y))_+\mathcal K_*(x,y)\,dy\ge g_0
 \qquad\text{for a.e. }x\in B_4\cap\{w>k\}.
\end{equation}
Recalling the definition of $\Gamma_a(x)$ 
given in \eqref{eq:Gamma}, we choose $a=c_n\mu\in(0,1/4)$ so small that
\[
|B_2\setminus \Gamma_a(0)| \le \frac{\mu|B_1|}{2}
\]
and accordingly set
\[
 \varrho_* := \min\{\varrho_0,a/4\}
 \qquad\text{and}\qquad
 E_* :=\{y\in B_1:|Du(y)-e_n|\ge\varrho_*\}.
\]
By \eqref{pl:lc:measure}, $|E_*|\ge\mu|B_1|$. For $x\in B_{7/8}$, since $E_*-x\subset B_2$ and
$\Gamma_a(x)=x+\Gamma_a(0)$, translation invariance gives
\[
 |E_*\setminus\Gamma_a(x)|
 =|(E_*-x)\setminus\Gamma_a(0)|
 \le |B_2\setminus\Gamma_a(0)|
 \le \frac{\mu|B_1|}{2}.
\]
The bounds $|Du|\le1$ and $0\le\eta\le1$ imply
\[
 |Du-e_n|^2\le2(1-D_nu)
 \quad\text{and hence}\quad
 w\le\max\{D_nu,0\}\le1-\varrho_*^2/2 
\quad\text{on }\  E_*.
\]
On the other hand, $B_4\cap\{w>k\}\subset B_{7/8}$ up to a null set by \eqref{pl:lc:scalar-cap-support} and \eqref{eq:wh_aecovergence}. 
For almost every $x$ in this set, $D_nu(x)\ge w(x)>1-2\delta$, and hence
\begin{equation}\label{eq:2sqrtdelta}
|Du(x)-e_n|<2\sqrt\delta.
\end{equation}
Assume that $\delta$ is small enough to satisfy
\begin{equation}\label{eq:delta-choice2}
2\sqrt\delta\le\varrho_*/2.
\end{equation}
Then, since $k\ge1-2\delta$, we have $(k-w)_+\ge\varrho_*^2/4$ on $E_*$.
Applying Lemma~\ref{pl:lem:cone-mass} 
with the choices $\mathcal O=B_1$, $E=E_*$ and $R=2$, we obtain
\[
 \int_{B_4}(k-w(y))_+\mathcal K_*(x,y)\,dy
 \ge \frac{\varrho_*^2}{4}\int_{E_*}\mathcal K_*(x,y)\,dy \ge c^{-1}\varrho_*^2a^{(p-2)_++1}\mu=: g_0
\]
for almost every $x\in B_4\cap\{w>k\}$. This proves
\eqref{pl:lc:common-gap}.

With $g_0 = g_0(n,p,s,\varrho_0,\mu)$ determined above and $c_3 = c_3(n,p,s)$ given in \eqref{pl:lc:scalar-energy}, 
we choose $N = N(n,p,s,\varrho_0,\mu)$ so large that
\[  c_32^{-N\sigma/2}\le g_0/3 \]
and set $j_0=N$. Subsequently, we choose $\varepsilon_0 = \varepsilon_0(n,p,s,\varrho_0,\mu)$ so small that
\[
 c_3\varepsilon_0\le g_0/3
 \]
and assume that 
 \begin{equation}\label{eq:delta-choice3}
c_3(N+10)\delta\le g_0/3.
 \end{equation}
Using the above three conditions, we deduce from \eqref{pl:lc:scalar-energy} and
\eqref{pl:lc:common-gap} that 
\begin{equation}\label{pl:lc:scalar-absorbed}
\begin{aligned}
 &\int_{B_4}\int_{B_4}
 |(w(x)-k)_+-(w(y)-k)_+|^2\mathcal K_*(x,y)\,dx\,dy+g_0\int_{B_4}(w-k)_+\,dx\\
 &\qquad
 \le c(N+10)^2\delta^2|B_4\cap\{w>k\}|.
\end{aligned}
\end{equation}
In particular, letting $k=1-2\delta$ in \eqref{pl:lc:scalar-absorbed}, we have $(w-k)_+\ge\delta/2$ on
$\{w>1-3\delta/2\}$ and hence
\begin{equation}\label{pl:lc:common-initial}
 |B_4\cap\{w>1-3\delta/2\}|
 \le c(N+10)^2\delta/g_0 .
\end{equation}
We remark that $\delta$ is still free; we will fix its value in the next step.

\medskip
\noindent\textit{Step 4. The level-set iteration.}
For $j=0,1,\ldots$, put
\[
 k_j=1-\delta-\delta2^{-j-1},\qquad
 G_j=B_4\cap\{w>k_j\}.
\]
If $|G_j|=0$ for some $j$, then the conclusion follows at once. Otherwise
let $r_j=c_n|G_j|^{1/n}$, where $c_n$ is chosen so that
\[
 |B_{r_j}(x)\cap\Gamma_{1/2}(x)|=2|G_j|.
\]
For $j=0$, \eqref{pl:lc:common-initial} gives
$r_0=c_n|G_0|^{1/n} \le c_n(c(N+10)^2\delta/g_0)^{1/n}$.
Recalling that $N$ and $g_0$ have been fixed in Step 3, 
we assume that $\delta$ is small enough to have 
\begin{equation}\label{eq:delta-choice4}
r_0 \le c_n|G_0|^{1/n} \le c_n(c(N+10)^2\delta/g_0)^{1/n} <1/8. 
\end{equation} 
Note that, since the sets $G_j$ are decreasing,  $r_j\le r_0$. 
We therefore have $x\in B_{7/8}$ and $B_{r_j}(x)\subset B_1$ for a.e. $x\in G_j$. Moreover,
\[
 |(B_{r_j}(x)\setminus G_j)\cap\Gamma_{1/2}(x)|
 =|(B_{r_j}(x)\cap\Gamma_{1/2}(x))\setminus G_j|
 \ge 2|G_j|-|G_j|=|G_j|.
\]
By \eqref{eq:2sqrtdelta},  we have $|Du(x)-e_n|\le2\sqrt\delta\le1/8$ for a.e. $x\in G_j$.
Lemma \ref{pl:lem:cone-mass} with the choices $\mathcal O=B_{r_j}(x)$, $E=B_{r_j}(x)\setminus G_j$, $a=1/2$, and $R=2r_j$ implies that, for a.e. $x\in G_j$,
\begin{equation}\label{pl:lc:complement-kernel}
 \int_{B_4\setminus G_j}\mathcal K_*(x,y)\,dy
 \ge c^{-1}r_j^{-n-\sigma} |(B_{r_j}(x)\setminus G_j)\cap\Gamma_{1/2}(x)|
 \ge c^{-1}|G_j|^{-\sigma/n}.
\end{equation}

We then note that  $(w-k_j)_+=0$ on $B_4\setminus G_j$, while $(w-k_j)_+\ge k_{j+1}-k_j=\delta2^{-j-2}$ on $G_{j+1}$.
Thus, by symmetry and \eqref{pl:lc:complement-kernel},
\[
\begin{aligned}
 &\int_{B_4} \int_{B_4} |(w(x)-k_j)_+-(w(y)-k_j)_+|^2 \mathcal K_*(x,y)\,dx\,dy\\
 &\qquad\ge\int_{G_{j+1}}(w(x)-k_j)_+^2
               \int_{B_4\setminus G_j}\mathcal K_*(x,y)\,dy\,dx\ge c^{-1}\delta^2 4^{-j}|G_j|^{-\sigma/n}|G_{j+1}|.
\end{aligned}
\]
Connecting this inequality to \eqref{pl:lc:scalar-absorbed} with $k=k_j$, and then recalling that $N = N(n,p,s,\varrho_0,\mu)$ has been fixed in Step 3, we arrive at
\[
 |G_{j+1}|\le C4^j|G_j|^{1+\sigma/n},
 \qquad C=C(n,p,s,\varrho_0,\mu)\ge1.
\]
Finally, in view of \eqref{pl:lc:common-initial}, we fix $\delta$ as a function of $n,p,s,\varrho_0,\mu$ by requiring that \eqref{eq:delta-choice1}, \eqref{eq:delta-choice2}, \eqref{eq:delta-choice3}, \eqref{eq:delta-choice4} and 
\[
 |G_0|\le C^{-n/\sigma}4^{-n^2/\sigma^2}
\]
are satisfied. Then Lemma~\ref{lem:dg-iteration} with the choices $Y_j=|G_j|$, $b=4$, and $\theta=\sigma/n$ yields $|G_j|\to0$.
Since $k_j\nearrow1-\delta$, it follows that $w\le1-\delta$ a.e. in $B_4$. 
Finally, recalling the definition of $w$ in \eqref{eq:wh_aecovergence} and the fact that $\eta \equiv 1$ on $B_{1/2}$, we conclude with \eqref{pl:lc:scalar-conclusion}. 
\end{proof}

The following lemma shows that if $Du\cdot e\ge 7/8$ on most of $B_1$,
then $Du\cdot e\ge 1/2$ almost everywhere in $B_{1/4}$.

\begin{lemma}\label{dn:lower}
Let $1<p<\infty$, $0<s<1$, and $\sigma=sp-p+2>0$.
Suppose that $u$ is a locally Lipschitz weak solution of
\eqref{eq:equation} in $B_3$, and that
\begin{equation}\label{dn:lower:normalization}
 u(0)=0,
 \quad \|Du\|_{L^\infty(B_2)}\le2,
 \quad\text{and}\quad
 \mathcal T_1(u;2)\le T.
\end{equation}
There is a constant $\varepsilon_0=\varepsilon_0(n,p,s,T)>0$ such that, for every
$e\in\mathbb S^{n-1}$,
\begin{equation}\label{dn:lower:conclusion}
 |B_1\cap\{Du\cdot e<7/8\}|\le\varepsilon_0
 \quad\Longrightarrow\quad
 Du\cdot e\ge1/2\quad\text{a.e. in }B_{1/4}.
\end{equation}
\end{lemma}

We consider the cases $p\ge2$ and $1<p<2$ separately.

\begin{proof}[Proof of Lemma~\ref{dn:lower} when $p\ge2$]
By rotational invariance, we may assume throughout the proof that $e=e_n$. 
In the following, $c$ denotes a constant depending only on $n,p,s,T$.

\medskip\noindent\textit{Step 1. Energy estimates.}
Fix $\ell=1/8$ and let $\xi \in C_c^\infty(B_{1/4})$ be a radial cutoff function such that $0\le\xi\le1$, $\xi\equiv1$ on $B_{1/8}$, and $|D\xi|\le c(n)$. For $|t|\le4$, define 
\[
F(x,t):= \int_{\mathbb R^n}(1-\xi(x-y)) \frac{A_p(t-u(y))}{|x-y|^{n+sp}}\,dy,
\] 
which is the same formula as $F_\ell (x,t)$ in \eqref{lipnew:exterior-function} with $\ell=1/8$.
For $0<h<1/16$, take $e=e_n$ in \eqref{def:Dhu} and \eqref{def:uh}.
Differentiating $F$ with respect to $x$, see \eqref{lipnew:exterior-bounds}, gives
\begin{equation}\label{dn:lower:spatial-exterior}
 \sup_{\substack{x\in B_{11/8}\\ |t|\le4}}
 |D_xF(x,t)| \le c+c\int_{|y|>2}\frac{|u(y)|^{p-1}}{|y|^{n+sp+1}}\,dy  \le c(1+T).
\end{equation}
This calculation holds for every $p>1$. When $p>2$, H\"older's inequality also gives
\[
 \int_{|y|>2}\frac{|u(y)|^{p-2}}{|y|^{n+sp}}\,dy
 \le \left(\int_{|y|>2}\frac{|u(y)|^{p-1}}{|y|^{n+sp+1}}\,dy\right)^{\frac{p-2}{p-1}} \left(\int_{|y|>2}|y|^{-n-\sigma}\,dy\right)^{\frac1{p-1}}
\le cT^{\frac{p-2}{p-1}}.
\]
Using the formula for $\partial_tF_\ell$ in \eqref{lipnew:exterior-bounds} and $|u|\le4$ on $B_2$ by \eqref{dn:lower:normalization}, we obtain from the preceding  estimate for $p>2$ and from $A_2'=1$ for $p=2$ that
\begin{equation}\label{dn:lower:value-exterior}
 0\le\partial_tF(x,t)\le c(1+T)
 \qquad \text{for }\ x\in B_{11/8}\ \text{ and }\ |t|\le4.
\end{equation}

Using \eqref{fd:translation-linear} with $\chi=\xi$ and $e=e_n$, we obtain
\begin{equation}\label{dn:lower:deg:finite-equation}
\begin{aligned}
 &\frac12\int_{B_{7/4}}\int_{B_{7/4}}\xi(x-y)\mathcal A_h(x,y)
 \frac{(D_h u(x)-D_h u(y))(\varphi(x)-\varphi(y))}{|x-y|^{n+sp}}\,dx\,dy\\
 &\qquad+\int_{B_1}\mathcal B_hD_h u\varphi\,dx
 =-\int_{B_1}\mathcal F_h\varphi\,dx
\end{aligned}
\end{equation}
for every test function $\varphi$ with support in $B_1$, where $\mathcal A_h$, $\mathcal B_h$, and $\mathcal F_h$ are given by \eqref{fd:translation-coefficients} with the function $F$ defined above.
By the Lipschitz bound in \eqref{dn:lower:normalization},
\begin{equation}\label{dn:lower:deg:upper-kernel}
 0\le\mathcal A_h(x,y)|x-y|^{-n-sp} \le c|x-y|^{-n-\sigma}
 \qquad\text{for }\ x,y\in B_{7/4} \ \text{ with }\ x\ne y,
\end{equation}
and, by \eqref{dn:lower:spatial-exterior} and \eqref{dn:lower:value-exterior},
\begin{equation}\label{dn:lower:deg:bounded-exterior}
 \mathcal B_h  \ge 0, \quad
 \sup_{B_1}(|\mathcal B_h|+|\mathcal F_h|)
 \le \sup_{B_{11/8}\times[-4,4]}|\partial_tF|
    +\sup_{B_{11/8}\times[-4,4]}|D_xF|
 \le c(1+T).
\end{equation}

Let 
\[
1/4\le\rho<r\le 3/4,
\qquad 1/4<k<7/8,
\qquad\text{and}\qquad (D_h u)_k^-:=(k-D_h u)_+.
\] 
Choose $\eta\in C_c^\infty(B_r)$
with $0\le\eta\le1$, $\eta \equiv 1$ on $B_\rho$, and
$|D\eta|\le c/(r-\rho)$. 
Then observe that $-\eta^2(D_hu)_k^-$ is Lipschitz and compactly supported in $B_r$. Apply the lower truncation in \eqref{eq:truncation-caccioppoli} to \eqref{dn:lower:deg:finite-equation}, with
$\mathcal K(x,y)=\xi(x-y)\mathcal A_h(x,y)|x-y|^{-n-sp}$ on
$B_{7/4}\times B_{7/4}$ and zero elsewhere. Dropping the nonnegative
cross term gives
\[
\begin{aligned}
 &\int_{B_{7/4}}\int_{B_{7/4}}
 |\eta(x)(D_hu)_k^-(x)-\eta(y)(D_hu)_k^-(y)|^2\mathcal K(x,y)\,dx\,dy\\
 &\le\int_{B_{7/4}}\int_{B_{7/4}}|\eta(x)-\eta(y)|^2
       (D_hu)_k^-(x)(D_hu)_k^-(y)\mathcal K(x,y)\,dx\,dy\\
 &\qquad+2\int_{B_r}|\mathcal B_hD_hu+\mathcal F_h|\,\eta^2(D_hu)_k^-\,dx\\
 &\le c\int_{B_r\cap\{D_hu<k\}}
       \left((r-\rho)^{-2}\int_{B_{7/4}}|x-y|^{2-n-\sigma}\,dy
                     +1+T\right)dx\\
 &\le c\bigl((r-\rho)^{-2}+1+T\bigr)|B_r\cap\{D_hu<k\}|.
\end{aligned}
\]
Note that we have also used symmetry, \eqref{dn:lower:deg:upper-kernel},
\eqref{dn:lower:deg:bounded-exterior}, and $|D_hu|\le2$. 
On the other hand, since $\xi\equiv1$ on $B_{1/8}$ and $\supp \eta \subset B_r$, symmetry and \eqref{dn:lower:deg:upper-kernel} give
\[
\begin{aligned}
 &\int_{B_{7/4}}\int_{B_{7/4}}
 (1-\xi(x-y))\mathcal A_h(x,y)
 \frac{|\eta(x)(D_h u)_k^-(x)
       -\eta(y)(D_h u)_k^-(y)|^2}{|x-y|^{n+sp}}\,dx\,dy\\
 &\quad\le c\int_{B_r\cap\{D_h u<k\}}
       \int_{|x-y|\ge1/8}|x-y|^{-n-\sigma}\,dy\,dx
 \le c|B_r\cap\{D_h u<k\}|.
\end{aligned}
\]
Combining the above two displays, we obtain
\begin{equation*}
\begin{aligned}
& \int_{B_{7/4}}\int_{B_{7/4}} \mathcal A_h(x,y)
 \frac{|\eta(x)(D_h u)_k^-(x)-\eta(y)(D_h u)_k^-(y)|^2}{|x-y|^{n+sp}}\,dx\,dy \\
& \quad \le\frac{c}{(r-\rho)^2}|B_r\cap\{D_h u<k\}|.
\end{aligned}
\end{equation*}
We now let $h \searrow 0$ in the above estimate. 
At every differentiability point of $u$, we have $D_h u\to D_n u$.
For $p>2$, $\mathcal A_h(x,y)\to(p-1)|u(x)-u(y)|^{p-2}$ by continuity, and for $p=2$, $\mathcal A_h(x,y)\equiv 1$. Fatou's lemma therefore implies that, for each $k\in(1/4,7/8)$ satisfying 
$|\{D_nu=k\}\cap B_r|=0$,
\begin{equation}\label{dn:lower:deg:cap}
\begin{aligned}
 &\int_{B_{7/4}}\int_{B_{7/4}}|u(x)-u(y)|^{p-2}
 \frac{|\eta(x)(k-D_nu(x))_+-\eta(y)(k-D_nu(y))_+|^2}{|x-y|^{n+sp}}\,dx\,dy\\
 &\qquad\le\frac{c}{(r-\rho)^2}|\{D_n u<k\}\cap B_r|.
\end{aligned}
\end{equation}
Similarly to the last part of Step 2 in the proof of Lemma~\ref{pl:lem:local-cap}, we use an approximation argument, this time approximating $k$ from below by levels $k_m$ with $|B_r\cap\{D_nu=k_m\}|=0$. Since $\{D_nu<k_m\}\nearrow\{D_nu<k\}$, Fatou's lemma gives \eqref{dn:lower:deg:cap} for every $k\in(1/4,7/8)$.

\medskip\noindent\textit{Step 2. The level estimate.}
We obtain a lower bound for the left-hand side of \eqref{dn:lower:deg:cap}. 
Let $1/2 \le k \le 3/4$. If $|B_r\cap\{D_n u<k\}|=0$, then the conclusion of the lemma follows directly. 
Thus, we may assume $|B_r\cap\{D_n u<k\}|>0$.
Put $\tau=c_0|B_r\cap\{D_n u<k\}|^{1/n}$ and $\tilde r=\tau/128$,
choosing $c_0=c_0(n)$ so large that
$|B_r\cap\{D_n u<k\}|= (128 \tilde r /c_0)^n \le |B_{\tilde r}|/16$. 

We first consider the case $\tau<r-\rho$ and fix $x\in B_\rho$.
For $z$ on the segment from $x$ to $x+\tau e_n/2$, i.e., $z \in \{x+te_n: t\in [0,\tau/2] \}$, the ball
$B_{\tilde r}(z)$ is contained in $B_r$. 
Put $\bar{u}_{\tilde r}(z):=\fint_{B_{\tilde r}(z)}u$.   
Since $D_nu\ge-2$ a.e. in $B_r$ and $k\ge1/2$, we have
\[
\begin{aligned}
 D_n\bar{u}_{\tilde r}(z)
& \ge \frac{\tfrac12|B_{\tilde r}(z)\cap\{D_nu\ge k\}| -2|B_{\tilde r}(z)\cap\{D_nu<k\}|}{|B_{\tilde r}|}\\
&=\frac12-\frac52 \frac{|B_{\tilde r}(z)\cap\{D_nu<k\}|}{|B_{\tilde r}|} \ge\frac12-\frac52 \frac{|B_r\cap\{D_nu<k\}|}{|B_{\tilde r}|} \ge\frac14,
\end{aligned}
\]
which implies 
\[
 \bar{u}_{\tilde r}(x+\tau e_n/2)-\bar{u}_{\tilde r}(x)
 =\int_0^{\tau/2}D_n\bar{u}_{\tilde r}(x+te_n)\,dt
 \ge \frac{\tau}{8}.
\]
Using this inequality and the Lipschitz bound \eqref{dn:lower:normalization}, we have that for every $y\in B_{\tilde r}(x+\tau e_n/2)$, 
\[\begin{aligned}
 u(y)-u(x)
 & \ge \bar{u}_{\tilde r}(x+\tau e_n/2)-\bar{u}_{\tilde r}(x)- |\bar{u}_{\tilde r}(x)-u(x)|\\
 &\qquad -|\bar{u}_{\tilde r}(x+\tau e_n/2)-u(x+\tau e_n/2)| -|u(y)-u(x+\tau e_n/2)| \\
 &\ge \frac{\tau}{8}-6\tilde r \ge \frac{\tau}{16}.
\end{aligned}\]
Moreover, since  $B_{\tilde r}(x+\tau e_n/2)\subset B_r$, we have
\[
 |B_{\tilde r}(x+\tau e_n/2)\cap\{D_nu\ge k\}|
 \ge |B_{\tilde r}|-|B_r\cap\{D_nu<k\}|
 \ge \frac{15}{16}|B_{\tilde r}|.
\]
The above two inequalities yield
\begin{equation}\label{dn:lower:deg:support-kernel}
 \begin{aligned}
 \int_{B_r\cap\{D_n u\ge k\}}\frac{|u(x)-u(y)|^{p-2}}{|x-y|^{n+sp}}\,dy 
 &\ge \int_{B_{\tilde r}(x+\tau e_n/2)\cap\{D_n u\ge k\}}\frac{|u(x)-u(y)|^{p-2}}{|x-y|^{n+sp}}\,dy \\
& \ge c^{-1}\tau^{p-2-n-sp}\tilde r^n \ge c^{-1}|B_r\cap\{D_n u<k\}|^{-\sigma/n}.
\end{aligned}\end{equation}
Restricting the left-hand side of \eqref{dn:lower:deg:cap} to $x\in B_\rho$ and
$y\in B_r\cap\{D_n u\ge k\}$, and then combining the resulting estimate with 
\eqref{dn:lower:deg:support-kernel}, we obtain
\begin{equation}\label{dn:lower:deg:level}
 \int_{B_\rho}(k-D_n u)_+^2\,dx
 \le \frac{c}{(r-\rho)^2}|B_r\cap\{D_n u<k\}|^{1+\sigma/n}.
\end{equation}

In the remaining case $\tau\ge r-\rho$, we also obtain \eqref{dn:lower:deg:level} from
$\int_{B_\rho}(k-D_n u)_+^2\,dx\le c|B_r\cap\{D_n u<k\}|$ and
$(r-\rho)^2\le (r-\rho)^\sigma\le c|B_r\cap\{D_n u<k\}|^{\sigma/n}$.

\medskip\noindent\textit{Step 3. Iteration.}
For $j=0,1,\dots$, put 
$r_j=1/4+2^{-j-1}$, $k_j=1/2+2^{-j-2}$, and $E_j=B_{r_j}\cap\{D_nu<k_j\}$. 
Note that $(k_j-D_nu)_+\ge k_j-k_{j+1}=2^{-j-3}$ on $E_{j+1}$. Applying \eqref{dn:lower:deg:level} with $r=r_j$, $\rho=r_{j+1}$ and $k=k_j$ gives
\[
 2^{-2j-6}|E_{j+1}|\le\int_{B_{r_{j+1}}}(k_j-D_nu)_+^2\,dx
 \le c4^j|E_j|^{1+\sigma/n}.
\]
Thus $|E_{j+1}|\le c_1 16^j|E_j|^{1+\theta}$ with $\theta=\sigma/n$ and $c_1\ge1$. By the measure hypothesis in \eqref{dn:lower:conclusion}, $|E_0|\le\varepsilon_0$.
Choose $\varepsilon_0\le c_1^{-1/\theta}(16)^{-1/\theta^2}$. Then 
Lemma~\ref{lem:dg-iteration} gives $|E_j|\to0$ and hence
\[
 |B_{1/4}\cap\{D_nu<1/2\}|\le |E_j|\longrightarrow0.
\]
This proves \eqref{dn:lower:conclusion}.
\end{proof}

When $1<p<2$, the derivative $A_p'(t)=(p-1)|t|^{p-2}$ is unbounded near $t=0$, so the Lipschitz bound for $u$ alone does not give the kernel upper bound used in \eqref{dn:lower:deg:upper-kernel}.
To estimate the terms containing differences of the cutoff function, we first fix $x'\in\R^{n-1}$ and estimate the finite differences of $A_p(u(x',x_n)-b)$ in the variable $x_n$.

For $x'\in\R^{n-1}$ and a bounded measurable set $E\subset\R^n$, set
\begin{equation*}
 E_{x'}=\{x_n \in\R:(x',x_n)\in E\}
 \quad\text{and}\quad
 Y(E)=\int_{\R^{n-1}}\mathcal L^1(E_{x'})^{p-1}\,dx'.
\end{equation*}
Using $\mathcal L^{1}(E_{x'})\le2$, $p-1\in(0,1)$, $\mathcal{L}^1(E_{x'})=0$ for $x'\not\in B_1':= \{y'\in \R^{n-1}: |y'|<1\}$, and H\"older's inequality, we have 
\begin{equation}\label{dn:lower:section-bounds}
 2^{p-2} |E|\le  Y(E) \le \mathcal L^{n-1}(B'_1)^{2-p}|E|^{p-1},\end{equation}
 for any $E \subset B_1$. Also, using the inequality $|a^{t}-b^{t}|\le |a-b|^{t}$ for $a,b\ge 0$ and $t\in(0,1]$, 
\begin{equation}\label{dn:lower:section-bounds1}
\begin{aligned}
 |Y(E)-Y(F)|&\le \int_{\R^{n-1}}|\mathcal L^1(E_{x'})-\mathcal L^1(F_{x'})|^{p-1}\,dx' \\
&\le \int_{\R^{n-1}}\mathcal L^1((E\triangle F)_{x'})^{p-1}\,dx' = Y(E\triangle F)
 \end{aligned}
\end{equation}
for any $E,F \subset B_1$, where $E\triangle F:=(E\setminus F)\cup(F\setminus E)$.

We start with a one-dimensional difference quotient estimate.

\begin{lemma}
Let $1<p<2$, $h>0$ and let $u: \mathbb{R}^n \to \mathbb{R}$ be a measurable function. 
Fix $x' \in \mathbb{R}^{n-1}$ and suppose that there exists a bounded interval $I = (t_1,t_2) \subset \mathbb{R}$ such that $|D_h u(x',x_n)| \le 2$ a.e. in $I$, where $D_h u$ is the difference quotient  in direction $e_n$.  Then there exists a constant $c=c(p)>0$ such that, for any $b\in \mathbb{R}$ and any bounded nonincreasing function $g:\mathbb{R} \to \mathbb{R}$, 
%
\begin{equation}\label{dn:lower:sing:record-inequality}
\begin{aligned}
& \int_I D_h(A_p(u(x',x_n)-b))\,g(D_hu(x',x_n))\,dx_n \\
& \le c\|g\|_\infty \mathcal{L}^1(I\cap\{g(D_hu(x',\cdot))\ne0\})^{p-1}.
\end{aligned}
\end{equation}
\end{lemma}
\begin{proof}
Let $\ell=\mathcal{L}^1(I\cap\{g(D_hu(x',\cdot))\ne0\})$. We may assume $\ell>0$, since otherwise there is nothing to prove. 
We split $A_p$ at the values $\pm\ell$ by putting
\[
 S_\ell(t):=A_p(\max\{-\ell,\min\{t,\ell\}\})
 \qquad \text{for }\ t\in \R.
\]
If $D_hu(x)\ge0$, then $u_h(x)\ge u(x)$, and hence
\[
 D_hS_\ell(u-b)(x)
 =\frac{S_\ell(u_h(x)-b)-S_\ell(u(x)-b)}{h}\ge0,
 \quad g(D_hu(x))-g(0)\le0.
\]
If $D_hu(x)<0$, then both inequalities are reversed. Thus
\[
 D_hS_\ell(u-b)\,[g(D_hu)-g(0)]\le0.
\]
Integrating over $I$ and using $|S_\ell|\le\ell^{p-1}$, we obtain
\[
\begin{aligned}
 &\int_I D_hS_\ell(u(x',x_n)-b)\,g(D_hu(x',x_n))\,dx_n \\
 & \le g(0)\int_I D_hS_\ell(u(x',x_n)-b)\,dx_n \\
 & =\frac{g(0)}{h} \left(\int_{t_1+h}^{t_2+h}S_\ell(u(x',x_n)-b)\,dx_n -\int_{t_1}^{t_2} S_\ell(u(x',x_n)-b)\,dx_n \right)\\
 & =\frac{g(0)}{h} \left(\int_{t_2}^{t_2+h}S_\ell(u(x',x_n)-b)\,dx_n -\int_{t_1}^{t_1+h}S_\ell(u(x',x_n)-b)\,dx_n \right)
 \le 2\|g\|_\infty\ell^{p-1}.
\end{aligned}
\]
Moreover, since $[A_p-S_\ell]_{\mathrm{Lip}(\R)}\le (p-1)\ell^{p-2}$ and $|D_hu(x',\cdot)|\le2$ on $I$, we have
\[\begin{aligned}
&\left|\int_I D_h\big((A_p-S_\ell)(u(x',x_n)-b)\big)\,g(D_hu(x',x_n))\,dx_n \right|\\
&\le 2(p-1)\ell^{p-2}\|g\|_\infty \mathcal{L}^1(I\cap\{g(D_hu(x',\cdot))\ne0\})=2(p-1)\|g\|_\infty\ell^{p-1}.
\end{aligned}\]
Combining the two estimates yields \eqref{dn:lower:sing:record-inequality}.
\end{proof}

\begin{proof}[Proof of Lemma~\ref{dn:lower} when $1<p<2$]
By rotational invariance, we may assume throughout the proof that $e=e_n$.

\medskip\noindent\textit{Step 1. Weighted estimates on vertical sections.}
We apply \eqref{dn:lower:sing:record-inequality} with two nonnegative bounded weights $W_1$ and $W_2$. 
Assume that, for each $x'\in\R^{n-1}$, $s>0$, and $i=1,2$, the set $\{x_n\in\R:W_i(x',x_n)>s\}$ is either empty or an interval. 
Assume also that $\{W_1W_2>0\}$ is bounded and that $|D_hu|\le2$ on this set. 
Then, for any $x' \in \mathbb{R}^{n-1}$ and $s_1,s_2>0$, the set
\[
 I \equiv I(x',s_1,s_2):= \{x_n\in\R:W_1(x',x_n)>s_1\}\cap\{x_n\in\R:W_2(x',x_n)>s_2\}
\]
is either the  empty set or a bounded interval on which $|D_hu(x',x_n)|\le2$.
We may therefore apply \eqref{dn:lower:sing:record-inequality} on $I$ when it is nonempty.
Fix $x'\in\R^{n-1}$ and $s_1,s_2>0$.  Put
\[
 E=\{W_1W_2>0\}\cap\{g(D_hu)\ne0\}.
\]
Since $\{x_n\in I:g(D_hu(x',x_n))\ne0\}\subset E_{x'}$,
\eqref{dn:lower:sing:record-inequality} gives
\[
 \begin{aligned}
 &\int_I D_h(A_p(u-b))(x',x_n)\,g(D_hu(x',x_n))\,dx_n \\
 &\quad\le c\|g\|_\infty
       \mathcal{L}^1(\{x_n\in I:g(D_hu(x',x_n))\ne0\})^{p-1}
 \le c\|g\|_\infty \mathcal{L}^1(E_{x'})^{p-1}.
 \end{aligned}
\]
The last bound is independent of $s_1,s_2$. 
We integrate each side first in $s_1,s_2$ and then in $x'$. Then, using the fact that
\[
 W_1(x)W_2(x)
 =\int_0^{\|W_1\|_\infty}\int_0^{\|W_2\|_\infty}
   \mathbf1_{\{W_1(x)>s_1\}}\mathbf1_{\{W_2(x)>s_2\}}
   \,ds_2\,ds_1
\]
for a.e. $x\in\R^n$, where $\|W_i\|_\infty:=\|W_i\|_{L^\infty(\{W_1W_2>0\})}$ for $i=1,2$, 
we obtain
\begin{equation}\label{dn:lower:sing:record-spatial}
\begin{aligned}
 &\int_{\R^n}W_1W_2\,D_h(A_p(u-b))\,g(D_hu)\,dx\\
 &=\int_{\R^{n-1}}\int_0^{\|W_1\|_\infty}\int_0^{\|W_2\|_\infty}
   \int_{I(x',s_1,s_2)}\!\!\!\!\!\!\!\! D_h(A_p(u(x',x_n)-b))\,g(D_hu(x',x_n))\,dx_n \,ds_2\,ds_1\,dx'\\
 &\le c\|g\|_\infty
   \int_{\R^{n-1}}\int_0^{\|W_1\|_\infty}\int_0^{\|W_2\|_\infty}
   \mathcal{L}^1(E_{x'})^{p-1}\,ds_2\,ds_1\,dx'\\
 &=c\|W_1\|_\infty\|W_2\|_\infty\|g\|_\infty Y(E).
\end{aligned}
\end{equation}

\medskip\noindent\textit{Step 2. Energy estimates.}
For $j=0,1,2,\dots$, put $r_j:=1/4+2^{-j-1}$ and choose a smooth radial nonincreasing function $\eta_j\in C_c^\infty(B_{r_j-(r_j-r_{j+1})/4})$ satisfying $0\le\eta_j\le1 $, $\eta_j=1$ on $B_{r_{j+1}}$, and $|D\eta_j|+ (r_j-r_{j+1}) |D^2\eta_j|\le c(n)/(r_j-r_{j+1})$.

Fix $j$ and put $\delta:=(r_j-r_{j+1})/16$. Take $0<h \le \delta/8=(r_j-r_{j+1})/128$ and $1/4<k<7/8$, and set $(D_h u)_k^-:=(k-D_h u)_+$. 
This function is bounded by $3$ in $B_1$. 
On $B_{r_j}\times B_{r_j}$, \eqref{eq:deiffernece-comparison} and the local Lipschitz bound \eqref{dn:lower:normalization} imply that if $(D_hu)_k^-(x)\neq (D_hu)_k^-(y)$, then
\begin{equation}\label{dn:lower:sing:coercivity}
\begin{aligned}
 &-\frac{\mathcal D_p(u_h(x)-u_h(y),u(x)-u(y))}{h}
   \bigl((D_hu)_k^-(x)-(D_hu)_k^-(y)\bigr)\\
 &=\frac{\mathcal D_p(u_h(x)-u_h(y),u(x)-u(y))}
        {d_hu(x)-d_hu(y)}\\
&\qquad\qquad \times   \bigl[-(D_hu(x)-D_hu(y)) ((D_hu)_k^-(x)-(D_hu)_k^-(y))\bigr]\\
 &\ge \frac1c\bigl(|u_h(x)-u_h(y)|+|u(x)-u(y)|\bigr)^{p-2}
       |(D_hu)_k^-(x)-(D_hu)_k^-(y)|^2\\
 &\ge \frac1c|x-y|^{p-2}|(D_hu)_k^-(x)-(D_hu)_k^-(y)|^2.
\end{aligned}
\end{equation}
For the first inequality, we have used the fact that $t\mapsto(k-t)_+$ is
nonincreasing and $1$-Lipschitz. 
If $(D_hu)_k^-(x)=(D_hu)_k^-(y)$, then the left-hand side and the final lower bound both vanish. Hence we have 
\begin{equation}\label{def:Eh}
\begin{aligned}
 \mathcal E_h
 &:=-\frac1h\int_{B_{r_j}}\int_{B_{r_j}}
 \mathcal D_p\bigl(u_h(x)-u_h(y),u(x)-u(y)\bigr)\\
 &\qquad\qquad\qquad\times\bigl((D_hu)_k^-(x)-(D_hu)_k^-(y)\bigr) \frac{\min\{\eta_j(x)^2,\eta_j(y)^2\}}{|x-y|^{n+sp}}\,dx\,dy\\
 &\ge \frac1c\int_{B_{r_j}}\int_{B_{r_j}} |(D_hu)_k^-(x)-(D_hu)_k^-(y)|^2\frac{\min\{\eta_j(x)^2,\eta_j(y)^2\}}{|x-y|^{n+\sigma}}\,dx\,dy\\
 &\ge  \frac1c\int_{B_{r_j}}\int_{B_{r_j}} \frac{|\eta_j(x)(D_h u)_k^-(x)-\eta_j(y)(D_h u)_k^-(y)|^2}{|x-y|^{n+\sigma}}\,dx\,dy\\ 
 &\qquad - \frac1c\int_{B_{r_j}}\int_{B_{r_j}} \frac{|\eta_j(x)-\eta_j(y)|^2((D_h u)_k^-(x)^2 +(D_h u)_k^-(y)^2)}{|x-y|^{n+\sigma}}\,dx\,dy.
\end{aligned}
\end{equation}
Since $\operatorname{supp}\eta_j\subset B_{r_j-4\delta}$, $|\eta_j(x)-\eta_j(y)|\le c\min\{|x-y|/\delta,1\}$ and $0\le (D_hu)_k^-\le 3\mathbf1_{\{D_hu<k\}}$ on $B_{r_j}$, we have
\[
\begin{aligned}
&\int_{B_{r_j}}\int_{B_{r_j}}\frac{|\eta_j(x)-\eta_j(y)|^2\,|(D_hu)_k^-(x)|^2}{|x-y|^{n+\sigma}}\,dy\,dx\\
&\le c\int_{B_{r_j}\cap\{D_hu<k\}}\bigg(\int_{|y-x|<\delta}\frac{|x-y|^{-n+2-\sigma}}{\delta^{2}} \,dy+\int_{|y-x|\ge \delta} |x-y|^{-n-\sigma}\,dy\bigg)\,dx\\
 &\le c \delta^{-\sigma}|B_{r_j}\cap\{D_hu<k\}|,
\end{aligned}
\]
and 
\[
\begin{aligned}
 &\int_{B_{r_j}}\int_{\R^n\setminus B_{r_j}}
 \frac{|\eta_j(x)(D_hu)_k^-(x)-\eta_j(y)(D_hu)_k^-(y)|^2}
      {|x-y|^{n+\sigma}}\,dy\,dx\\
 &\le c\int_{B_{r_j-4\delta}\cap\{D_hu<k\}} |(D_hu)_k^-(x)|^2\left(
       \int_{|x-y|\ge \delta}\frac{dy}{|y-x|^{n+\sigma}}\right)\,dx\\
 &\le c\delta^{-\sigma}|B_{r_j}\cap\{D_hu<k\}|.
\end{aligned}
\]
Therefore, combining the above two displays and using symmetry, we get
\begin{equation}\label{dn:lower:sing:product-energy}
 [\eta_j(D_h u)_k^-]_{H^{\sigma/2}(\R^n)}^2
 \le c\mathcal E_h+c\delta^{-\sigma}|B_{r_j}\cap\{D_h u<k\}|.
\end{equation}

\medskip\noindent\textit{Step 3. Estimate of $\mathcal E_h$.}
Testing \eqref{eq:weak} with $\varphi_{-h}$ and translating both variables gives
\[
 0=\frac12\iint 
 A_p(u_h(x)-u_h(y))
 \bigl(\varphi(x)-\varphi(y)\bigr)K(x,y)\,dx\,dy .
\]
Set $\varphi=-\eta_j^2(D_hu)_k^-$. Subtracting \eqref{eq:weak} tested with $\varphi$ from the above equation and then dividing by $h$, we obtain
\[
\begin{aligned}
 0
 &=-\frac1{2h}\iint
   \mathcal D_p(u_h(x)-u_h(y),u(x)-u(y))\\
 &\qquad\qquad\qquad\times
   \bigl(\eta_j(x)^2(D_hu)_k^-(x)-\eta_j(y)^2(D_hu)_k^-(y)\bigr)
   K(x,y)\,dx\,dy .
\end{aligned}
\]
Using $a=\min\{a,b\}+(a-b)_+$, we write
\[
\begin{aligned}
 &\eta_j(x)^2(D_hu)_k^-(x)-\eta_j(y)^2(D_hu)_k^-(y)\\
 &=\min\{\eta_j(x)^2,\eta_j(y)^2\}
       \bigl((D_hu)_k^-(x)-(D_hu)_k^-(y)\bigr)\\
 &\qquad+(\eta_j(x)^2-\eta_j(y)^2)_+(D_hu)_k^-(x)
       -(\eta_j(y)^2-\eta_j(x)^2)_+(D_hu)_k^-(y).
\end{aligned}
\]
Since $\supp\eta_j\subset B_{r_j}$, $\min\{\eta_j(x)^2,\eta_j(y)^2\}=0$ whenever $x\notin B_{r_j}$ or $y\notin B_{r_j}$. 
Thus the first term contributes
\[
\begin{aligned}
 &-\frac1{2h}\int_{B_{r_j}}\int_{B_{r_j}}
   \mathcal D_p(u_h(x)-u_h(y),u(x)-u(y))\\
 &\qquad\qquad\times\bigl((D_hu)_k^-(x)-(D_hu)_k^-(y)\bigr)
   \min\{\eta_j(x)^2,\eta_j(y)^2\}K(x,y)\,dx\,dy
 =\frac12\mathcal E_h .
\end{aligned}
\]
For the remaining two terms, put
\[
\begin{aligned}
H(x,y)
 &:=\frac{\mathcal D_p(u_h(x)-u_h(y),u(x)-u(y))}{h}(\eta_j(x)^2-\eta_j(y)^2)_+(D_hu)_k^-(x).
\end{aligned}
\]
Since $\mathcal D_p(-a,-b)=-\mathcal D_p(a,b)$ and $K(x,y)=K(y,x)$, substitution gives
\[
\begin{aligned}
 0
 &=\frac12\mathcal E_h
   -\frac12\iint
      \bigl(H(x,y)+H(y,x)\bigr)K(x,y)\,dx\,dy\\
 &=\frac12\mathcal E_h
   -\iint H(x,y)K(x,y)\,dx\,dy.
\end{aligned}
\]
For $t>0$, put
\[
 Q_{t}(x,y):=(\max\{t,|x-y|\})^{-n-sp}
 =(n+sp)\int_{t}^\infty \mathbf1_{B_{\tilde t}(y)}(x)\frac{d\tilde t}{\tilde{t}^{n+sp+1}}
\]
so that $K(x,y)=(K(x,y)-Q_{8h}(x,y))+(Q_{8h}(x,y)-Q_{\delta}(x,y))+Q_{\delta}(x,y)$.
Accordingly, we split 
\begin{equation}\label{dn:lower:sing:full-energy-identity}
\begin{aligned}
 \mathcal E_h
 &=2\iint H(x,y)\bigl(K(x,y)-Q_{8h}(x,y)\bigr)\,dx\,dy\\
 &\quad+2\iint H(x,y)\bigl(Q_{8h}(x,y)-Q_{\delta}(x,y)\bigr)\,dx\,dy\\
 &\quad+2\iint H(x,y)Q_{\delta}(x,y)\,dx\,dy\\
 &=:2I_7+2I_8+2I_9.
\end{aligned}
\end{equation}

\smallskip\noindent\textit{(i) Estimate of $I_7$.} By \eqref{dn:lower:sing:coercivity},
\[
 \frac{\mathcal D_p(u_h(x)-u_h(y),u(x)-u(y))}{h}\big((D_hu)_k^-(x) -(D_hu)_k^-(y)\big) \le 0.
\]
Using this, we estimate
\[
\begin{aligned}
 I_7 &\le \iint_{\eta_j(x)>\eta_j(y)}
 \frac{\mathcal D_p(u_h(x)-u_h(y),u(x)-u(y))}{h}(\eta_j(x)-\eta_j(y))\\
 &\qquad\ \ \times \bigl[\eta_j(x)(D_hu)_k^-(x)+\eta_j(y)(D_hu)_k^-(y)\bigr] \bigl(K(x,y)-Q_{8h}(x,y)\bigr)\,dy\,dx\\
 &=\iint   \frac{\mathcal D_p(u_h(x)-u_h(y),u(x)-u(y))}{h}(\eta_j(x)-\eta_j(y))\eta_j(x)(D_hu)_k^-(x)\\
 &\qquad\quad\times  \bigl(K(x,y)-Q_{8h}(x,y)\bigr)\,dy\,dx\\
 &=: \int \eta_j(x)(D_hu)_k^-(x)\,I_{71}(x)\,dx,
\end{aligned}
\]
where $I_{71}(x)$ denotes the inner integral after factoring out $\eta_j(x)(D_hu)_k^-(x)$.
To estimate $I_{71}$, set
\[
 \Theta(x):=\int A_p(u(x)-u(y))
   \bigl(\eta_j(x)-\eta_j(y)\bigr)
   \bigl(K(x,y)-Q_{8h}(x,y)\bigr)\,dy .
\]
Changing variables $Y=y+he_n$ in $\Theta_h(x)$ and using \eqref{def:Dhu}, we get
\[
\begin{aligned}
&D_h\Theta(x) -I_{71}(x)\\
&= \int A_p(u_h(x)-u_h(y)) \bigl(D_h\eta_j(x)-D_h\eta_j(y)\bigr) \bigl(K(x,y)-Q_{8h}(x,y)\bigr)\,dy .
\end{aligned}
\]
For $x\in B_{r_j}$ and $|x-y|<8h$, the four points $x$, $y$, $x+he_n$, and $y+he_n$ lie in $B_2$, since $r_j+9h<2$. 
Hence the Lipschitz bound in \eqref{dn:lower:normalization} gives
\[
 |A_p(u(x)-u(y))|
 +|A_p(u_h(x)-u_h(y))|
 \le c|x-y|^{p-1}.
\]
Also, the bounds for $D\eta_j$ and $D^2\eta_j$ give
$ |\eta_j(x)-\eta_j(y)| + \delta |D_h\eta_j(x)-D_h\eta_j(y)|\le c\delta^{-1}|x-y|$.
We also note from the definition of $Q_{8h}(x,y)$ that
\[
 0\le K(x,y)-Q_{8h}(x,y)
 \le |x-y|^{-n-sp}\mathbf1_{\{|x-y|<8h\}}.
\]
Thus, the two integrals satisfy
\[
\begin{aligned}
 |\Theta(x)|
 &\le c\delta^{-1}
       \int_{|x-y|<8h}|x-y|^{p-n-sp}\,dy \le c\delta^{-1}h^{2-\sigma},\\
 |D_h\Theta(x)-I_{71}(x)|
 &\le c\delta^{-2}
       \int_{|x-y|<8h}|x-y|^{p-n-sp}\,dy  \le c\delta^{-2}h^{2-\sigma}.
\end{aligned}
\]

Finally, $\eta_j(D_hu)_k^-$ can be nonzero only on
$E:=B_{r_j}\cap\{D_hu<k\}$. Its backward difference can therefore
be nonzero only if $x\in E$ or $x-he_n\in E$. Thus
\[
 \big|\{D_{-h}(\eta_j(D_hu)_k^-)\ne0\}\big|
 \le |E\cup(E+he_n)|\le 2|E|.
\]
By discrete integration by parts and H\"older's inequality, we have   
\[
\begin{aligned}
\left|\int \eta_j(D_h u)_k^- D_h \Theta\,dx\right|
&=\left|\int_{B_{r_j}} D_{-h}[\eta_j(D_h u)_k^-]  \Theta\,dx\right|\\
&\le c\delta^{-1}h^{1-\sigma}|B_{r_j}\cap\{D_h u<k\}|^{1/2}
\big\|d_{-h}\bigl(\eta_j(D_h u)_k^-\bigr)\big\|_{L^2(\R^n)} \\
&\le c\delta^{-1}h^{1-\sigma/2}|B_{r_j}\cap\{D_h u<k\}|^{1/2}[\eta_j(D_h u)_k^-]_{H^{\sigma/2}},
\end{aligned}
\]
where we have also used the following translation estimate for $v=\eta_j(D_hu)_k^-$:
\begin{equation*}
\begin{aligned}
\|d_{-h}v\|_{L^2(\mathbb{R}^n)}^{2} & = \int_{\mathbb{R}^n}|d_{-h}v(x)|^{2}\,dx \\
& \le 2\int_{\mathbb{R}^n}\fint_{B_h}(|v_{-h}(x)-v(x+z)|^2+|v(x+z)-v(x)|^2\bigr)\,dz \,dx \\
& \le \frac{4}{|B_h|}\int_{B_{2h}}\int_{\R^n}|v(x+z)-v(x)|^2\,dx\,dz
 \le c h^\sigma[v]_{H^{\sigma/2}(\R^n)}^2.
\end{aligned}
\end{equation*}
Since $I_7\le\int\eta_j(D_hu)_k^- I_{71}\,dx$, the preceding estimates give
\[
\begin{aligned}
 &I_7
 \le \left|\int \eta_j(D_hu)_k^- D_h\Theta\,dx\right|+\int \eta_j(D_hu)_k^- |I_{71}-D_h\Theta|\,dx\\
&\le c\delta^{-1}h^{1-\sigma/2}|B_{r_j}\cap\{D_hu<k\}|^{1/2}[\eta_j(D_hu)_k^-]_{H^{\sigma/2}}+c\delta^{-2}h^{2-\sigma}|B_{r_j}\cap\{D_hu<k\}|.
\end{aligned}
\]
Note that, for the second term, we have used that $0\le\eta_j(D_hu)_k^-\le 3\mathbf1_{B_{r_j}\cap\{D_hu<k\}}$.
Applying Young's inequality to the first term and then using the inequality
$\delta^{-2}h^{2-\sigma} = \delta^{-\sigma}(h/\delta)^{2-\sigma}\le \delta^{-\sigma}$, we deduce that, for any $\varepsilon\in(0,1)$,
\[
 I_7 \le \varepsilon[\eta_j(D_hu)_k^-]_{H^{\sigma/2}}^2+c_\varepsilon\delta^{-2}|B_{r_j}\cap\{D_hu<k\}|.
\]

\smallskip\noindent\textit{(ii) Estimate of $I_8$.}
We set
\[\begin{aligned}
\widetilde Q (x,y)&:=(\eta_j(x)^2-\eta_j(y)^2)_+(Q_{8h}(x,y)-Q_{\delta}(x,y))\\
&\ =(n+sp) (\eta_j(x)^2-\eta_j(y)^2)_+\int_{8h}^{\delta}\frac{\mathbf1_{B_t(y)}(x)}{t^{n+sp+1}}\, dt.
\end{aligned}\]
In the integrand of $I_8$, we split
\begin{equation*}
\begin{aligned}
\mathcal{D}_{p}(u_h(x)-u_h(y),u(x)-u(y)) & = A_p(u_h(x)-u_h(y)) - A_p(u(x)-u_h(y)) \\
& \quad\, + A_p(u(x)-u_h(y)) - A_p(u(x)-u(y))
\end{aligned}
\end{equation*}
so that we can treat the translations in $x$ and $y$ separately.
In the term containing $A_p(u_h(x)-u_h(y))-A_p(u(x)-u_h(y))$, we write $(D_hu)_k^-(x) =\bigl((D_hu)_k^-(x)-(D_hu)_k^-(y)\bigr)+(D_hu)_k^-(y)$.
Then, changing variables in the remaining terms, we obtain
\begin{equation}\label{dn:lower:sing:far-identity}
\begin{aligned}
 I_8
 &=\iint
   \frac{A_p(u_h(x)-u_h(y))-A_p(u(x)-u_h(y))}{h}\\
 &\quad\qquad\qquad\qquad\qquad\qquad\times
   \bigl((D_hu)_k^-(x)-(D_hu)_k^-(y)\bigr)\widetilde Q(x,y)\,dx\,dy\\
 &\quad-\iint A_p(u(x)-u(y))(D_hu)_k^-(x)
   \frac{\widetilde Q(x,y)-\widetilde Q(x-he_n,y-he_n)}{h}\,dx\,dy\\
 &\quad-\iint A_p(u(x)-u(y))
   \bigl((D_hu)_k^-(y-he_n)-(D_hu)_k^-(x)\bigr)\\
 &\quad\qquad\qquad\qquad\qquad\qquad\times
   \frac{\widetilde Q(x,y-he_n)-\widetilde Q(x-he_n,y-he_n)}{h}\,dx\,dy\\
&=:I_{81}+I_{82}+I_{83}.
\end{aligned}
\end{equation}

We first estimate $I_{81}$. Fix $y\in\R^n$ and $8h<t<\delta$, where $t$ is the variable of integration in $\widetilde Q$, and take
\[
 W_1(x)=(\eta_j(x)^2-\eta_j(y)^2)_+
 \quad\text{and}\quad
 W_2(x)=\mathbf1_{B_t(y)}(x).
\]
If $x\in\{W_1W_2>0\}$, then $x\in\supp\eta_j\subset B_{r_j-4\delta}$ and $|x-y|<t<\delta$, so both $x$ and $y$ belong to $B_{r_j}$.
On this set, $0<\eta_j(x)-\eta_j(y)\le t\|D\eta_j\|_\infty$, and hence
\[
  W_1(x)
= (\eta_j(x)-\eta_j(y))
    \bigl(2\eta_j(y)+\eta_j(x)-\eta_j(y)\bigr)
\le 2\eta_j(y)t\|D\eta_j\|_\infty+t^2\|D\eta_j\|_\infty^2.
\]
Moreover, since $0 \le (D_h u)^{-}_{k} \le 3$ on $B_{r_j}$, we have $|(D_hu)_k^-(x)-(D_hu)_k^-(y)|\le3$ on $\{W_1W_2>0\}$.
For $M>0$, put $T_M (a):=\max\{-M,\min\{a,M\}\}$ for $a\in \R$ and
\[
 g(v):= T_M \bigl((k-v)_+-(D_hu)_k^-(y)\bigr)
 \quad\text{for }v\in[-2,2],
\]
and extend $g$ constantly at both ends. Then $g$ is nonincreasing, $\|g\|_\infty\le M$, and
\[
 g(D_hu(x))= T_M \bigl((D_hu)_k^-(x)-(D_hu)_k^-(y)\bigr)
 \qquad\text{on }\ \{W_1W_2>0\}.
\]
Using the integral representation of $\widetilde Q$, we obtain
\[
(n+sp)^{-1}I_{81}=\int_{8h}^{\delta} \frac{1}{t^{n+sp+1}} \int (I_{a}(t,y)+I_{b}(t,y))\,dy\,dt,
\]
where
\[
I_{a}(t,y):= \int \frac{A_p(u_h(x)-u_h(y))-A_p(u(x)-u_h(y))}{h}\, W_1(x)W_2(x)\,g(D_hu(x))\,dx
\]
and
\[
\begin{aligned}
I_{b}(t,y) &:=\int \frac{A_p(u_h(x)-u_h(y))-A_p(u(x)-u_h(y))}{h}\, W_1(x) W_2(x)\\
&\qquad\quad\times\Bigl[(D_hu)_k^-(x)-(D_hu)_k^-(y)- T_M \bigl((D_hu)_k^-(x)-(D_hu)_k^-(y)\bigr)\Bigr]\,dx .
\end{aligned}
\]

The nonempty positive superlevel sets of $W_1$ are balls, since $\eta_j$ is radial and nonincreasing. The same holds for $W_2=\mathbf1_{B_t(y)}$, so both weights satisfy the assumption on vertical sections in Step 1.
Applying \eqref{dn:lower:sing:record-spatial} to $I_a$ with $b=u_h(y)$ and with $W_1$, $W_2$ and $g$ as above, we obtain
\[\begin{aligned}
I_{a}(t,y) & \le c\,\|g\|_\infty\,\Big(\sup_{B_t(y)}W_1\Big)\, Y\bigl(\{W_1W_2>0\} \cap \{g(D_hu)\neq0\}\bigr)\\
&\le c\,\|g\|_\infty\,\Big(\sup_{B_t(y)}W_1\Big)\, Y\bigl(B_t(y)\cap B_{r_j}\cap \{x:(D_hu)_k^-(x)\ne(D_hu)_k^-(y)\}\bigr).
\end{aligned}\]
For the second inequality, we have used the monotonicity of $Y$ under set inclusion and the fact that, for $x\in\{W_1W_2>0\}\subset B_t(y)\cap B_{r_j}$, $g(D_hu(x))\ne0$ if and only if $(D_hu)_k^-(x)\ne(D_hu)_k^-(y)$.

We now choose $M$. Since $\|g\|_\infty\le M$, the preceding bound for $W_1$ gives
\[
 \|g\|_\infty\sup_{B_t(y)}W_1
 \le 2M\eta_j(y)t\|D\eta_j\|_\infty
      +Mt^2\|D\eta_j\|_\infty^2.
\]
To obtain the power $t^2$ also in the first term, we fix $0<\varepsilon<1$ and choose
\begin{equation}\label{def:Mepsilon}
 M=\min\left\{3,\frac{t\|D\eta_j\|_\infty}
                       {\varepsilon\eta_j(y)}\right\},
 \quad\text{with }\ M=3\text{ if }\eta_j(y)=0.
\end{equation}
Then $M\eta_j(y)\le t\|D\eta_j\|_\infty/\varepsilon$ and $M\le3$, and hence
\[
 \|g\|_\infty\sup_{B_t(y)}W_1
 \le (2/\varepsilon+3)t^2\|D\eta_j\|_\infty^2
 \le c_\varepsilon\delta^{-2}t^2.
\]
Therefore,
\begin{equation}\label{dn:lower:sing:layer-error}
 I_a(t,y)  \le c_\varepsilon\delta^{-2}t^2
 Y\bigl(B_t(y)\cap B_{r_j}\cap\{x:(D_hu)_k^-(x)\ne(D_hu)_k^-(y)\}\bigr).
\end{equation}

We next integrate \eqref{dn:lower:sing:layer-error} with respect to $y$ and $t$.
Recall that $E=B_{r_j}\cap\{D_hu<k\}$ and that $I_a(t,y)=0$ for $y\notin B_{r_j}$.
If $x,y\in B_{r_j}$ and $(D_hu)_k^-(x)\ne(D_hu)_k^-(y)$, then $x\in E$ or $y\in E$.
Thus, for $y\in B_{r_j}$,
\[
Y\bigl(B_t(y)\cap B_{r_j}\cap\{x:(D_hu)_k^-(x)\ne(D_hu)_k^-(y)\}\bigr)\le Y(B_t(y)\cap E)+\mathbf1_E(y)Y(B_t(y)).
\]
For the first term on the right-hand side, write $y=(y',y_n)$. If $x\in B_t(y)\cap E$, then $|x'-y'|<t$ and $x_n\in E_{x'}\cap(y_n -t,y_n +t)$.
Integrating first in $y'$, we have
\[
 \int_{B_1}Y(B_t(y)\cap E)\,dy
 \le ct^{n-1}\int_{\R^{n-1}}\int_{-1}^{1}
       \mathcal{L}^1(E_{x'}\cap(y_n -t,y_n +t))^{p-1}\,dy_n \,dx'.
\]
Since $0<p-1<1$, Jensen's inequality in $y_n$ gives
\[
 \begin{aligned}
 &\int_{-1}^{1}\mathcal{L}^1(E_{x'}\cap(y_n -t,y_n +t))^{p-1}\,dy_n\\
 &\qquad\le 2^{2-p}
      \left(\int_{-1}^{1}\mathcal{L}^1(E_{x'}\cap(y_n -t,y_n +t))\,dy_n \right)^{p-1}
 \le 2^{2-p}(2t \mathcal{L}^1(E_{x'}))^{p-1},
 \end{aligned}
\]
where the last inequality follows from Fubini's theorem, since each point of $E_{x'}$ belongs to $(y_n -t,y_n +t)$ for a set of $y_n$ of length at most $2t$. Consequently,
\[
 \int_{B_1}Y(B_t(y)\cap E)\,dy\le ct^{n+p-2}Y(E).
\]
For the second term, we use $Y(B_t(y))\le ct^{n+p-2}$ and $|E|\le cY(E)$, which follows from \eqref{dn:lower:section-bounds}. Hence
\[
 \int_E Y(B_t(y))\,dy\le ct^{n+p-2}Y(E).
\]
Using these two bounds in \eqref{dn:lower:sing:layer-error} and integrating in $t$, we obtain
\[
 \begin{aligned}
 (n+sp)\int_{8h}^{\delta}\frac{1}{t^{n+sp+1}}
       \int I_a(t,y)\,dy\,dt
 &\le c_\varepsilon\delta^{-2}Y(E)
      \int_{8h}^{\delta}\frac{t^2t^{n+p-2}}{t^{n+sp+1}}\,dt\\
 &=c_\varepsilon\delta^{-2}Y(E)
      \int_{8h}^{\delta}t^{1-\sigma}\,dt
 \le c_\varepsilon\delta^{-\sigma}Y(E),
 \end{aligned}
\]
where we have also used $\sigma<2$ in the last inequality.

We next estimate $I_b(t,y)$. Its integrand can be nonzero only where $W_1W_2>0$ and $M<|(D_hu)_k^-(x)-(D_hu)_k^-(y)|\le3$. On this set we have $M<3$, so $\eta_j(y)>0$ and the definition of $M$ in \eqref{def:Mepsilon} gives
$t\|D\eta_j\|_\infty=\varepsilon\eta_j(y)M\le3\varepsilon\eta_j(y)$.
Since $|a- T_M (a)|=(|a|-M)_+\le |a|^2/M$ for $a\in\R$, we obtain
\[
\begin{aligned}
&W_1(x)\Bigl|(D_hu)_k^-(x)-(D_hu)_k^-(y)- T_M \bigl((D_hu)_k^-(x)-(D_hu)_k^-(y)\bigr)\Bigr|\\
&\quad\le \frac{t\|D\eta_j\|_\infty}{M} \bigl(2\eta_j(y)+t\|D\eta_j\|_\infty\bigr)|(D_hu)_k^-(x)-(D_hu)_k^-(y)|^2\\
&\quad\le (2+3\varepsilon)\varepsilon\eta_j(y)^2|(D_hu)_k^-(x)-(D_hu)_k^-(y)|^2.
\end{aligned}
\]
On the same set, we claim that
\begin{equation*}
\begin{aligned}
&\left|
 \frac{A_p(u_h(x)-u_h(y))-A_p(u(x)-u_h(y))}{h}
 \right|
\le c\bigl(|u_h(x)-u_h(y)|+h\bigr)^{p-2}\\
&\qquad\le c\bigl(|u_h(x)-u_h(y)|+|u(x)-u(y)|\bigr)^{p-2}
\le c\mathcal A_h(x,y),
\end{aligned}
\end{equation*}
where $\mathcal A_h$ is given by \eqref{fd:translation-coefficients}.
Indeed, recall that $|d_hu|\le2h$ on $B_{r_j}$.
If $|u_h(x)-u_h(y)|\ge4h$, then $|u_h(x)-u_h(y)-\theta d_hu(x)| \ge \tfrac12|u_h(x)-u_h(y)|$ for every $\theta\in[0,1]$, and the mean value theorem gives
\[
 |A_p(u_h(x)-u_h(y))-A_p(u(x)-u_h(y))|
 \le c|u_h(x)-u_h(y)|^{p-2} h .
\]
If $|u_h(x)-u_h(y)|<4h$, then the $(p-1)$-H\"older continuity of $A_p$ yields
\[
 |A_p(u_h(x)-u_h(y))-A_p(u(x)-u_h(y))|
 \le c|d_hu(x)|^{p-1} \le c h^{p-1}.
\]
This proves the first inequality. The second one follows from $p<2$ and
\[
 |u_h(x)-u_h(y)|+|u(x)-u(y)|
 \le 2|u_h(x)-u_h(y)|+4h,
\]
and the third one follows from \eqref{eq:deiffernece-comparison}, since $(u_h(x)-u_h(y))-(u(x)-u(y))=h(D_hu(x)-D_hu(y))\ne0$.
Hence we have
\[
 |I_b(t,y)|
 \le c\varepsilon \int_{\{W_1>0\}}W_2(x) \mathcal A_h(x,y)\,\eta_j(y)^2|(D_hu)_k^-(x)-(D_hu)_k^-(y)|^2\,dx.
\]
Since $v\mapsto(k-v)_+$ is nonincreasing and $1$-Lipschitz,
\[
 |(D_hu)_k^-(x)-(D_hu)_k^-(y)|^2\le -(D_hu(x)-D_hu(y))\bigl((D_hu)_k^-(x)-(D_hu)_k^-(y)\bigr).
\]
Moreover, $W_1(x)>0$ implies $\eta_j(y)^2=\min\{\eta_j(x)^2,\eta_j(y)^2\}$. Thus, on $\{W_1>0\}$,
\[
\begin{aligned}
 &\mathcal A_h(x,y)\eta_j(y)^2|(D_hu)_k^-(x)-(D_hu)_k^-(y)|^2\\
 &\quad\le -\min\{\eta_j(x)^2,\eta_j(y)^2\}
       \frac{\mathcal D_p(u_h(x)-u_h(y),u(x)-u(y))}{h}\\
 &\qquad\qquad\times\bigl((D_hu)_k^-(x)-(D_hu)_k^-(y)\bigr),
\end{aligned}
\]
where the right-hand side is nonnegative by \eqref{dn:lower:sing:coercivity}. Recalling
\[
 (n+sp)\int_{8h}^{\delta} \mathbf1_{B_t(y)}(x)\,\frac{dt}{t^{n+sp+1}}
 =Q_{8h}(x,y)-Q_{\delta}(x,y)\le K(x,y)
\]
and the definition of $\mathcal E_h$ in \eqref{def:Eh}, we obtain
\[
\begin{aligned}
 &(n+sp)\int_{8h}^{\delta}\frac{1}{t^{n+sp+1}} \int |I_b(t,y)|\,dy\,dt\\
 &\quad\le -\frac{c\varepsilon}{h}\int_{B_{r_j}}\int_{B_{r_j}} \mathcal D_p(u_h(x)-u_h(y),u(x)-u(y))\\
 &\qquad\qquad\qquad\times\bigl((D_hu)_k^-(x)-(D_hu)_k^-(y)\bigr)\min\{\eta_j(x)^2,\eta_j(y)^2\}K(x,y) \,dx\,dy\\
 &\quad= c\varepsilon\mathcal E_h.
\end{aligned}
\]
Therefore, combining the estimates for $I_a$ and $I_b$, we arrive at
\[
 I_{81}\le c_\varepsilon\delta^{-\sigma}Y(E)
           +c\varepsilon\mathcal E_h.
\]

We next estimate $I_{82}$. Since $Q_{8h}$ and $Q_\delta$ are invariant under the translation $(x,y)\mapsto(x-he_n,y-he_n)$ and the positive part is $1$-Lipschitz, we have
\[
\begin{aligned}
 \left|\frac{\widetilde Q(x,y)-\widetilde Q(x-he_n,y-he_n)}{h}\right|
 &\le \|D^2(\eta_j^2)\|_\infty |x-y|\bigl(Q_{8h}(x,y)-Q_{\delta}(x,y)\bigr)\\
 &\le \frac{c\,\mathbf1_{\{|x-y|<\delta\}}}{\delta^{2}|x-y|^{n+sp-1}}.
\end{aligned}
\]
Moreover, the integrand of $I_{82}$ vanishes unless $x\in E$, and $|u(x)-u(y)|\le2|x-y|$ for $x\in E$ and $|x-y|<\delta$ by \eqref{dn:lower:normalization}. Thus
\[
 |I_{82}|\le c\delta^{-2}\int_E\int_{|x-y|<\delta}|x-y|^{p-n-sp}\,dy\,dx
 \le c\delta^{-2}\delta^{p-sp}|E|=c\delta^{-\sigma}|E|.
\]

For $I_{83}$, we change variables from $y$ to $y+he_n$, so that
\[
\begin{aligned}
 I_{83}&=-\iint A_p(u(x)-u_h(y))
   \bigl((D_hu)_k^-(y)-(D_hu)_k^-(x)\bigr)\\
 &\qquad\qquad\qquad\times
   \frac{\widetilde Q(x,y)-\widetilde Q(x-he_n,y)}{h}\,dx\,dy.
\end{aligned}
\]
We claim that
\begin{equation*}
 \left|\frac{\widetilde Q(x,y)-\widetilde Q(x-he_n,y)}{h}\right|
 \le \frac{c}{\delta}\left(\eta_j(y)+\frac{|x-y|+h}{\delta}\right)
     \frac{\mathbf1_{\{|x-y|<\delta+h\}}}{(|x-y|+h)^{n+sp}}.
\end{equation*}
Indeed, since $|\eta_j(x)^2-\eta_j(x-he_n)^2|\le ch\delta^{-1}(\eta_j(x)+\eta_j(x-he_n))$ and $\eta_j(x)+\eta_j(x-he_n)\le 2\eta_j(y)+c\delta^{-1}(|x-y|+h)$, the difference of the factors $(\eta_j(x)^2-\eta_j(y)^2)_+$ and $(\eta_j(x-he_n)^2-\eta_j(y)^2)_+$ is at most $ch\delta^{-1}(\eta_j(y)+\delta^{-1}(|x-y|+h))$, while
\[
 0\le Q_{8h}(x,y)-Q_\delta(x,y)\le c(|x-y|+h)^{-n-sp}\mathbf1_{\{|x-y|<\delta\}}.
\]
On the other hand, by the mean value theorem, the values of $Q_{8h}-Q_\delta$ at $(x,y)$ and $(x-he_n,y)$ differ by at most $ch(|x-y|+h)^{-n-sp-1}\mathbf1_{\{|x-y|<\delta+h\}}$, and each of the two factors above is bounded by $c\delta^{-1}(|x-y|+h)(\eta_j(y)+\delta^{-1}(|x-y|+h))$. This proves the claim.
Whenever the integrand of $I_{83}$ does not vanish, we have $x,y\in B_{r_j}$ and $|x-y|<\delta+h$, and hence $|u(x)-u_h(y)|\le 2(|x-y|+h)$ by \eqref{dn:lower:normalization}.
Using also
\[
 \eta_j(y)\le\min\{\eta_j(x),\eta_j(y)\}+c\delta^{-1}|x-y|,
\]
we see that the absolute value of the integrand of $I_{83}$ is bounded by
\[
 c\left(\frac{\min\{\eta_j(x),\eta_j(y)\}}{\delta(|x-y|+h)^{n+sp-p+1}}
       +\frac{1}{\delta^{2}(|x-y|+h)^{n+sp-p}}\right)
 |(D_h u)_k^-(x)-(D_h u)_k^-(y)|.
\]
For the first term, Young's inequality and $|x-y|^{n+\sigma}\le(|x-y|+h)^{n+sp-p+2}$ give
\[
\begin{aligned}
 &\frac{\min\{\eta_j(x),\eta_j(y)\}}{\delta(|x-y|+h)^{n+sp-p+1}}|(D_h u)_k^-(x)-(D_h u)_k^-(y)|\\
 &\quad\le \varepsilon\min\{\eta_j(x)^2,\eta_j(y)^2\}\frac{|(D_h u)_k^-(x)-(D_h u)_k^-(y)|^2}{|x-y|^{n+\sigma}}
 +\frac{c_\varepsilon\mathbf1_{\{(D_h u)_k^-(x)\ne(D_h u)_k^-(y)\}}}{\delta^{2}(|x-y|+h)^{n+sp-p}}.
\end{aligned}
\]
For the second term, we use $|(D_h u)_k^-(x)-(D_h u)_k^-(y)|\le 3\,\mathbf1_{\{(D_h u)_k^-(x)\ne(D_h u)_k^-(y)\}}$.
If $x,y\in B_{r_j}$ and $(D_h u)_k^-(x)\ne(D_h u)_k^-(y)$, then $x\in E$ or $y\in E$. Therefore, by \eqref{def:Eh} and symmetry,
\[
\begin{aligned}
 I_{83}
 &\le c\varepsilon\mathcal E_h+c_\varepsilon\delta^{-2}\int_E\int_{|x-y|<\delta+h}(|x-y|+h)^{p-n-sp}\,dy\,dx\\
 &\le c\varepsilon\mathcal E_h+c_\varepsilon\delta^{-2}\delta^{p-sp}|E|
 = c\varepsilon\mathcal E_h+c_\varepsilon\delta^{-\sigma}|E|.
\end{aligned}
\]

Connecting the bounds for $I_{81}$, $I_{82}$ and $I_{83}$ to \eqref{dn:lower:sing:far-identity} and using $|E|\le cY(E)$, we obtain
\[
 I_8\le c\varepsilon\mathcal E_h+c_\varepsilon\delta^{-\sigma}Y(E).
\]

\smallskip\noindent\textit{(iii) Estimate of $I_9$.}
We split the difference $\mathcal{D}_{p}(u_h(x)-u_h(y),u(x)-u(y))$ as in (ii) and change variables from $y$ to $y-he_n$ in the term containing $A_p(u(x)-u_h(y))$. This gives
\[
\begin{aligned}
 I_9
 &=\iint
   \frac{A_p(u_h(x)-u_h(y))-A_p(u(x)-u_h(y))}{h}\\
 &\quad\qquad\qquad\qquad\times
   (\eta_j(x)^2-\eta_j(y)^2)_+(D_hu)_k^-(x)Q_\delta(x,y)\,dx\,dy\\
 &\quad-\iint A_p(u(x)-u(y))(D_hu)_k^-(x)\,
   \frac1h\Bigl[(\eta_j(x)^2-\eta_j(y)^2)_+Q_\delta(x,y)\\
 &\quad\qquad\qquad\qquad
   -(\eta_j(x)^2-\eta_j(y-he_n)^2)_+Q_\delta(x,y-he_n)\Bigr]\,dx\,dy\\
 &=:I_{91}+I_{92}.
\end{aligned}
\]
For $I_{91}$, we fix $y\in\R^n$ and apply \eqref{dn:lower:sing:record-spatial} with $b=u_h(y)$,
\[
 W_1(x)=(\eta_j(x)^2-\eta_j(y)^2)_+,\qquad W_2(x)=Q_{\delta}(x,y),
\]
and $g(v)=(k-v)_+$ for $v\in[-2,2]$, extended constantly outside $[-2,2]$.
The nonempty positive superlevel sets of both weights are balls, $\{W_1W_2>0\}\subset B_{r_j}$, and $g(D_hu)=(D_hu)_k^-$ on $B_{r_j}$. Hence
\[
 I_{91}
 \le cY(E)\int\sup_{x\in B_{r_j}}Q_{\delta}(x,y)\,dy
 \le c\delta^{-n-sp}Y(E),
\]
where we have used $Q_{\delta}(x,y)\le\delta^{-n-sp}$ for $|y|\le2$, and $Q_{\delta}(x,y)\le c|y|^{-n-sp}$ for $|y|>2$ and $x\in B_{r_j}$.

For $I_{92}$, we observe that the integrand vanishes unless $x\in E$. If $|y|\le2$, then the Lipschitz bounds for $\eta_j^2$ and $Q_{\delta}(x,\cdot)$ imply
\[
 \frac1h\Bigl|(\eta_j(x)^2-\eta_j(y)^2)_+Q_\delta(x,y)
   -(\eta_j(x)^2-\eta_j(y-he_n)^2)_+Q_\delta(x,y-he_n)\Bigr|
 \le c\delta^{-n-sp-1}.
\]
If $|y|>2$, then $\eta_j(y)=\eta_j(y-he_n)=0$, and the left-hand side of the preceding inequality is bounded by $c|y|^{-n-sp-1}$ for $x\in E$.
Since $|u|\le4$ in $B_2$, we obtain
\[
 |I_{92}|\le c\delta^{-n-sp-1}|E|
  \left(1+\int_{|y|>2}\frac{|u(y)|^{p-1}}{|y|^{n+sp+1}}\,dy\right)
 \le c(1+T)\delta^{-n-sp-1}|E|.
\]
Combining the estimates for $I_{91}$ and $I_{92}$ and using $|E|\le cY(E)$, we have
\[
 I_9\le c(1+T)\delta^{-n-sp-1}Y(E).
\]

\smallskip
We now insert the estimates for $I_7$, $I_8$ and $I_9$ into \eqref{dn:lower:sing:full-energy-identity} and use \eqref{dn:lower:section-bounds} and \eqref{dn:lower:sing:product-energy}. Choosing $\varepsilon>0$ small enough to absorb the terms $c\varepsilon\mathcal E_h$ and $\varepsilon[\eta_j(D_hu)_k^-]_{H^{\sigma/2}(\R^n)}^2$, we obtain
\begin{equation}\label{dn:lower:sing:caccioppoli}
 [\eta_j(k-D_h u)_+]_{H^{\sigma/2}(\R^n)}^2
 \le c\delta^{-n-sp-1}Y(B_{r_j}\cap\{D_h u<k\}),
\end{equation}
where $c$ depends only on $n,p,s,T$.

\medskip\noindent\textit{Step 4. Passage to the limit and the level iteration.}
Since $u$ is differentiable almost everywhere, $D_h u\to D_nu$ almost everywhere in $B_1$ as $h\to0$. For each level $k$ with $|B_{r_j}\cap\{D_nu=k\}|=0$, the measure of the symmetric difference of $B_{r_j}\cap\{D_h u<k\}$ and $B_{r_j}\cap\{D_nu<k\}$ tends to zero.
By \eqref{dn:lower:section-bounds1} and \eqref{dn:lower:section-bounds}, the corresponding values of $Y$ converge. Thus, applying Fatou's lemma to \eqref{dn:lower:sing:caccioppoli} and recalling $\delta=2^{-j-6}$, we get
\begin{equation}\label{dn:lower:limiting-energy}
 [\eta_j(k-D_nu)_+]_{H^{\sigma/2}(\R^n)}^2\le c2^{(n+sp+1)j} Y(B_{r_j}\cap\{D_nu<k\}).
\end{equation}
An approximation argument as in the last part of Step 2 in the proof of Lemma~\ref{pl:lem:local-cap} gives \eqref{dn:lower:limiting-energy} for every $k\in[1/2,3/4]$. Here we approximate $k$ from below by levels $k_m$ with $|B_{r_j}\cap\{D_nu=k_m\}|=0$ and use Fatou's lemma together with the monotonicity of $Y$.

For $j=0,1,2,\dots$, put
\[
 k_j=1/2+2^{-j-2},\qquad A_j=B_{r_j}\cap\{D_nu<k_j\},\qquad v_j=\eta_j(k_j-D_nu)_+.
\]
Then $v_j=0$ almost everywhere outside $A_j$ and $v_j\ge k_j-k_{j+1}=2^{-j-3}$ on $A_{j+1}$.
For almost every $x'\in\R^{n-1}$, the one-dimensional fractional Sobolev inequality gives
\[
 2^{-2j-6}\mathcal{L}^1((A_{j+1})_{x'})^{p-1}
 \le \|v_j(x',\cdot)\|_{L^{2/(p-1)}(\R)}^2
 \le c[v_j(x',\cdot)]_{H^{(2-p)/2}(\R)}^2.
\]
Integrating in $x'$ and using Plancherel's theorem with $|\xi_n|^{2-p}\le|\xi|^{2-p}$, we get
\[
 2^{-2j-6}Y(A_{j+1})\le c[v_j]_{H^{(2-p)/2}(\R^n)}^2.
\]
By H\"older's inequality on $A_j$ and the fractional Sobolev inequality in $\R^n$,
\[
 \|v_j\|_{L^2(\R^n)}^2\le |A_j|^{\sigma/n}
 \|v_j\|_{L^{2n/(n-\sigma)}(\R^n)}^2
 \le c|A_j|^{\sigma/n}[v_j]_{H^{\sigma/2}(\R^n)}^2.
\]
Since $0<2-p<\sigma$ and $\sigma-(2-p)=sp$, interpolation gives
\[
 [v_j]_{H^{(2-p)/2}(\R^n)}^2
 \le c\|v_j\|_{L^2(\R^n)}^{2(1-(2-p)/\sigma)}
       [v_j]_{H^{\sigma/2}(\R^n)}^{2(2-p)/\sigma}
 \le c|A_j|^{sp/n}[v_j]_{H^{\sigma/2}(\R^n)}^2.
\]
Combining these estimates with \eqref{dn:lower:limiting-energy} for $k=k_j$ and with $|A_j|\le2^{2-p}Y(A_j)$ from \eqref{dn:lower:section-bounds}, we obtain
\begin{equation*}
 2^{-2j-6}Y(A_{j+1})
 \le c2^{(n+sp+1)j}|A_j|^{sp/n}Y(A_j)
 \le c2^{(n+sp+1)j}Y(A_j)^{1+sp/n}.
\end{equation*}
Moreover, \eqref{dn:lower:section-bounds} and the measure hypothesis in \eqref{dn:lower:conclusion} give $Y(A_0)\le c\varepsilon_0^{p-1}$.
Choosing $\varepsilon_0$ sufficiently small and applying Lemma~\ref{lem:dg-iteration} with $Y_j=Y(A_j)$ and $\theta=sp/n$, we obtain $Y(A_j)\to0$. Hence
\[
 |B_{1/4}\cap\{D_nu<1/2\}|\le |A_j|\le 2^{2-p}Y(A_j)\longrightarrow0,
\]
which proves \eqref{dn:lower:conclusion}.
\end{proof}

\subsection{Density estimates and a positive directional derivative}
\label{pg:section}
With the help of Lemmas \ref{pl:lem:local-cap} and \ref{dn:lower}, we now prove Theorem~\ref{thm:uniform} for $sp>p-2$.
We first show that a positive lower bound for one directional derivative yields a H\"older estimate for the full gradient.

\begin{lemma}\label{dn:nondegenerate}
Let $1<p<\infty$, $0<s<1$, and $sp>p-2$. Suppose that
$u$ is a local weak solution of \eqref{eq:equation} in $B_4$ and that,
for some $e \in \mathbb{S}^{n-1}$ and  $\kappa>0$,
\begin{equation}\label{dn:nondegenerate-assumptions}
 [u]_{\Lip(B_4)}\le1,\qquad
 Du\cdot e\ge\kappa\quad\text{a.e. in }B_4,\qquad
 \mathcal T_1(u-u(0);3)\le T.
\end{equation}
There are constants $\beta\in(0,1)$ and $c\ge1$, depending only on
$n,p,s,\kappa$, such that
\begin{equation}\label{dn:nondegenerate-estimate}
 u\in C^{1,\beta}(B_{1/2}),\qquad
 [Du]_{C^{0,\beta}(B_{1/2})}\le c(1+T).
\end{equation}
\end{lemma}
\begin{proof}
We may assume that $u(0)=0$; otherwise, we consider $u-u(0)$.
Put $\sigma=sp-p+2$ and $a=(2-p)_{+}$, so that $0\le a<\sigma<2\le n$.
Fix $\ell=1/8$, $0<h<1/8$ and $\nu\in\mathbb S^{n-1}$, and consider the translations and difference quotients in \eqref{def:Dhu} and \eqref{def:uh} in direction $\nu$.
For $u_{t,h}(x)=(1-t)u(x)+tu_h(x)$ with $0\le t\le1$, we have, on $B_3$,
\begin{equation}\label{dn:nondegenerate-mixtures}
 |D_h u|\le1,\qquad [u_{t,h}]_{\Lip(B_3)}\le1,\qquad
 Du_{t,h}\cdot e\ge\kappa\quad\text{a.e.}
\end{equation}
In the following, $c$ denotes a constant depending only on $n,p,s,\kappa$.

\medskip\noindent\textit{Step 1. Bounds for the coefficients.}
We use the cutoff function $\xi_\ell$ and the function $F_\ell(x,t)$ in \eqref{lipnew:exterior-function} for $|t|\le4$, and the coefficients $\mathcal A_h$, $\mathcal B_h$ and $\mathcal F_h$ in \eqref{fd:translation-coefficients} with $F=F_\ell$ and direction $\nu$.
We also set
\begin{equation*}
 \mathcal L_h(x,y):=\mathcal A_h(x,y)K(x,y)=\frac{p-1}{|x-y|^{n+sp}}
              \int_0^1|u_{t,h}(x)-u_{t,h}(y)|^{p-2}\,dt
\end{equation*}
for $x,y \in B_2$.
If $\omega \in \mathbb{S}^{n-1}$ and $|\omega-e|<\kappa/2$, then $Du_{t,h}\cdot\omega\ge\kappa-|\omega-e|\ge\kappa/2$ a.e. in $B_3$. Integrating along segments and using \eqref{dn:nondegenerate-mixtures}, we have
\[
 \frac\kappa2\le
 \frac{|u_{t,h}(x)-u_{t,h}(y)|}{|x-y|}\le1
 \qquad \text{for any }\ x,y \in B_2 \ \text{ with }\ x-y\in\Gamma_e,
\]
where $\Gamma_e$ is the double cone introduced in Subsection \ref{subsec:weak-linear-inputs} with $\vartheta=\kappa/2$. Thus, for every $p>1$,
\begin{equation}\label{dn:nondegenerate-lower}
 \mathcal L_h(x,y)\ge c^{-1}\mathbf1_{\Gamma_e}(x-y)|x-y|^{-n-\sigma}.
\end{equation}
Moreover, since $|u(y)|\le |y|$ on $B_3$, the argument for \eqref{dn:lower:spatial-exterior} gives $|D_xF_\ell(x,t)|\le c(1+T)$ for $x\in B_{11/8}$ and $|t|\le4$. In particular,
\begin{equation}\label{dn:exterior-bound}
 \mathcal B_h\ge0\qquad\text{and}\qquad \|\mathcal F_h\|_{L^\infty(B_1)}\le c(1+T).
\end{equation}
We claim that
\begin{equation}\label{dn:nondegenerate-annular}
 \sup_{x\in B_2}\int_{B_2\cap\{\rho<|x-y|<2\rho\}}
    \mathcal L_h(x,y)\,dy\le c\rho^{-\sigma}
      \qquad(\rho>0)
\end{equation}
and
\begin{equation}\label{dn:reaction-growth}
 \int_{B_\rho(z)}\mathcal B_h(x)\,dx\le c(1+T)\rho^{n-a}
       \qquad(B_\rho(z)\subset B_1).
\end{equation}

We first consider the case $p\ge2$, in which $a=0$. The Lipschitz bound in \eqref{dn:nondegenerate-mixtures} gives $\mathcal L_h(x,y)\le c|x-y|^{-n-\sigma}$, and this implies \eqref{dn:nondegenerate-annular}.
The argument for \eqref{dn:lower:value-exterior} gives $\mathcal B_h\le c(1+T)$ in $B_1$, which implies \eqref{dn:reaction-growth}.

We next consider the case $1<p<2$, in which $a=2-p$. On almost every line parallel to $e$, the function $u_{t,h}$ increases at rate at least $\kappa$ by \eqref{dn:nondegenerate-mixtures}. Hence, for $b\in\R$, $\varepsilon>0$ and $B_\rho(z)\subset\R^n$, the part of such a line in $B_\rho(z)\cap B_2$ on which $|u_{t,h}-b|<\varepsilon$ has length at most $2\min\{\rho,\varepsilon/\kappa\}$. Integrating over the hyperplane orthogonal to $e$ and then over the levels, we obtain, uniformly in $b\in\R$,
\begin{equation}\label{dn:phase-integral}
\begin{aligned}
 \int_{B_\rho(z)\cap B_2}|u_{t,h}(y)-b|^{-a}\,dy
 &=\int_0^\infty\bigl|\{y\in B_\rho(z)\cap B_2:|u_{t,h}(y)-b|<\tau^{-1/a}\}\bigr|\,d\tau\\
 &\le c\rho^{n-1}\int_0^\infty
       \min\{\rho,\kappa^{-1}\tau^{-1/a}\}\,d\tau
 \le c\rho^{n-a}.
\end{aligned}
\end{equation}
Applying \eqref{dn:phase-integral} on $B_{2\rho}(x)$ with $b=u_{t,h}(x)$ and integrating in $t$, we have
\[
\begin{aligned}
 \int_{B_2\cap\{\rho<|x-y|<2\rho\}}\mathcal L_h(x,y)\,dy
 &\le \frac{c}{\rho^{n+sp}}\int_0^1\int_{B_{2\rho}(x)\cap B_2}|u_{t,h}(x)-u_{t,h}(y)|^{-a}\,dy\,dt\\
 &\le c\rho^{-sp-a}
\end{aligned}
\]
for every $x\in B_2$, which is \eqref{dn:nondegenerate-annular} since $\sigma=sp+a$.
To obtain \eqref{dn:reaction-growth}, we use the formula for $\partial_t F_\ell$ in \eqref{lipnew:exterior-bounds}. For $x\in B_1$, we have $(1-\xi_\ell(x+h\nu-y))|x+h\nu-y|^{-n-sp}\le c(1+|y|)^{-n-sp}$. Thus, by \eqref{dn:phase-integral} with $b=u(y)$,
\[
 \int_{B_\rho(z)}\mathcal B_h(x)\,dx
 \le c\int_{\R^n}\frac1{(1+|y|)^{n+sp}}
      \int_0^1\int_{B_\rho(z)}|u_{t,h}(x)-u(y)|^{-a}\,dx\,dt\,dy
 \le c\rho^{n-a}.
\]
Note that all the bounds above are independent of $h$ and $\nu$.

\medskip\noindent\textit{Step 2. The linear estimate and the limit.}
Using \eqref{fd:translation-linear} with $\chi=\xi_\ell$ in direction $\nu$, we obtain, for every $\varphi\in C_c^\infty(B_1)$,
\begin{equation}\label{dn:nondegenerate-equation}
\begin{aligned}
 &\frac12\int_{B_2}\int_{B_2}\xi_\ell(x-y)\mathcal L_h(x,y)
 (D_h u(x)-D_h u(y))(\varphi(x)-\varphi(y))\,dx\,dy\\
 &\qquad=-\int_{B_1}(\mathcal B_hD_h u+\mathcal F_h)\varphi\,dx.
\end{aligned}
\end{equation}
Here the coefficient $\mathcal B_h$ is integrable on $B_1$ by \eqref{dn:reaction-growth}. Moreover, for fixed $h$, both $D_hu$ and $\varphi$ are Lipschitz, so \eqref{dn:nondegenerate-annular} and $\sigma<2$ imply that the integral on the left-hand side converges absolutely.

Choose $\psi\in C_c^\infty(B_{7/4})$ with $0\le\psi\le1$ and $\psi=1$ on $B_{3/2}$, and consider the function $\psi D_h u$, extended by zero outside $B_{7/4}$.
Then $\|\psi D_hu\|_{L^\infty(\R^n)}\le1$ and $\psi D_hu\in H^{\sigma/2}(\R^n)$. We define
\[
 \mathcal L_h^{\mathrm{ext}}(x,y) :=
 \begin{cases}
 \xi_\ell(x-y)\mathcal L_h(x,y)
 +(1-\xi_\ell(x-y))|x-y|^{-n-\sigma},&(x,y)\in B_2 \times B_2,\\
 |x-y|^{-n-\sigma},&\text{otherwise}.
 \end{cases}
\]
Summing \eqref{dn:nondegenerate-annular} over dyadic annuli and using \eqref{dn:nondegenerate-lower}, we see that $\mathcal L_h^{\mathrm{ext}}$ satisfies \eqref{dn:linear-kernel} with $\vartheta=\kappa/2$ and with constants $\lambda$ and $\Lambda$ depending only on $n,p,s,\kappa$.
If $x\in B_1$ and $\xi_\ell(x-y)\ne0$, then $y\in B_{5/4}$, and $\psi D_hu=D_h u$ in $B_{5/4}$. Hence \eqref{dn:nondegenerate-equation} implies
\begin{equation*}
 L_{\mathcal L_h^{\mathrm{ext}}}(\psi D_hu)=\mu_h\quad\text{weakly in }B_1,
 \qquad d\mu_h=(-\mathcal B_hD_h u-\mathcal F_h+q_h)\,dx,
\end{equation*}
where
\[
 q_h(x):=\int_{\R^n}(1-\xi_\ell(x-y))
            \frac{\psi(x)D_hu(x)-\psi(y)D_hu(y)}{|x-y|^{n+\sigma}}\,dy
\]
satisfies $|q_h(x)|\le2\int_{|y|>\ell}|y|^{-n-\sigma}\,dy\le c$.
By \eqref{dn:exterior-bound} and \eqref{dn:reaction-growth}, $|\mu_h|(B_\rho(z))\le c(1+T)\rho^{n-a}$ for any $B_{\rho}(z) \subset B_1$.
Lemma~\ref{dn:linear-measure} therefore gives
\begin{equation}\label{dn:uniform-difference-holder}
 [D_h u]_{C^{0,\beta}(B_{1/2})}\le c(1+T),\qquad
 \beta=\frac{\gamma(\sigma-a)}{\gamma+\sigma-a}>0.
\end{equation}
For each $\nu = e_i$, $i=1,\dots,n$, we have $D_h u\to \partial_i u$ in $L^2(B_{1/2})$ as $h\to0$, as in \eqref{eq:convergence_difference quotient}.
Hence the uniform bound \eqref{dn:uniform-difference-holder} holds for a representative of $\partial_iu$, which proves \eqref{dn:nondegenerate-estimate}.
\end{proof}

\begin{lemma}[Gradient alternative]\label{pos:stop}
Let $n\ge2$, $1<p<\infty$, $0<s<1$, and $\sigma=sp-p+2>0$. There exist $q\in[31/32,1)$,
$\varepsilon_c\in(0,1]$, an integer $j_0\ge4$, $\alpha_0\in(0,1)$
and $c\ge1$, all depending only on $n,p,s$, such that
\begin{equation}\label{dn:iter:contraction}
 2^{-\sigma}q^{-(p-1)}\le 2^{-\sigma/2}
\end{equation}
and the following holds. Let $j_*\ge j_0$, and let
$v$ be a locally Lipschitz weak solution of \eqref{eq:equation} in $B_{2^{j_*+2}}$ satisfying
\begin{equation}\label{dn:iter:state}
 \begin{gathered}
 v(0)=0,\quad [v]_{\Lip(B_{2^j})}\le q^{-j}
       \;\;(0\le j\le j_*+2),\quad
 \mathcal T_1(v;2^{j_*+2})\le\varepsilon_c .
 \end{gathered}
\end{equation}
Then either
\begin{equation}\label{dn:iter:decrease}
 [v]_{\Lip(B_{1/2})}\le q,
\end{equation}
or there is $P\in\R^n$ such that
\begin{equation}\label{dn:iter:stop}
 |P|\le1,\qquad |v(x)-P\cdot x|\le c|x|^{1+\alpha_0}
 \qquad(x\in B_1).
\end{equation}
\end{lemma}

\begin{proof}
Let $q\in[31/32,1)$ satisfy \eqref{dn:iter:contraction}.
Since $|v(y)|\le q^{-(j+1)}|y|$ for $2^j<|y|\le2^{j+1}$ and $0 \le j \le j_* +1$ by \eqref{dn:iter:state}, we have
\begin{equation*}
\begin{aligned}
 \mathcal T_1(v;1)
 &\le \mathcal T_1(v;2^{j_*+2})+c\sum_{j=0}^{j_*+1}q^{-(j+1)(p-1)}\int_{2^j}^{2^{j+1}}t^{-1-\sigma}\,dt\\
 &\le 1+c q^{-(p-1)}\sum_{j=0}^{j_*+1}\bigl(2^{-\sigma}q^{-(p-1)}\bigr)^j
 \le 1+\frac{c(32/31)^{p-1}}{1-2^{-\sigma/2}}=:T_*.
\end{aligned}
\end{equation*}
Fix $\varrho_0=1/8$ and choose $\mu\in(0,1)$ so that $\mu|B_1|$ is at most the constant $\varepsilon_0$ of Lemma~\ref{dn:lower} with $T=T_*$.
With these $\varrho_0$ and $\mu$, Lemma~\ref{pl:lem:local-cap} determines $\delta$, $\varepsilon_0$ and $j_0$, and we take $q=1-\delta$ and $\varepsilon_c=\min\{\varepsilon_0,1\}$.
Decreasing $\delta$ if necessary, we may assume that \eqref{dn:iter:contraction} holds for this $q$, since a smaller $\delta$ strengthens the hypothesis \eqref{pl:lc:annular} and weakens the conclusion \eqref{pl:lc:scalar-conclusion}.

Suppose that \eqref{dn:iter:decrease} fails. Then there is $e\in\mathbb S^{n-1}$ such that $Dv\cdot e>q$ on a subset of $B_{1/2}$ of positive measure.
Hence Lemma~\ref{pl:lem:local-cap} gives
\begin{equation*}
 |\{x\in B_1:|Dv(x)-e|\ge1/8\}|<\mu|B_1|.
\end{equation*}
This set contains $B_1\cap\{Dv\cdot e<7/8\}$. Since $[v]_{\Lip(B_2)}\le q^{-1}<2$ and $\mathcal T_1(v;2)\le T_*$, Lemma~\ref{dn:lower} implies
$Dv\cdot e\ge1/2$ almost everywhere in $B_{1/4}$.
The function $w(x)=16v(x/16)$ thus satisfies \eqref{dn:nondegenerate-assumptions} with $\kappa=1/2$ and
\[
 \mathcal T_1(w;3)=16^{-\sigma}\mathcal T_1(v;3/16)
 \le 16^{-\sigma}\left(c\int_{3/16}^1t^{-1-\sigma}\,dt+T_*\right).
\]
Therefore, Lemma~\ref{dn:nondegenerate} gives \eqref{dn:iter:stop} in $B_{1/32}$ with $P=Dv(0)$ and with the exponent $\alpha_0=\beta$ from that lemma. Since $[v]_{\Lip(B_1)}\le1$, we have $|P|\le1$ and $|v(x)-P\cdot x|\le2|x|$ for $x\in B_1\setminus B_{1/32}$.
Increasing $c$, we obtain \eqref{dn:iter:stop} in $B_1$.
\end{proof}

\begin{proof}[Proof of Theorem~\ref{thm:uniform} when $n\ge2$ and $sp>p-2$]  \,

\medskip\noindent\textit{Step 1. Rescaling after a decrease.}
Let $q$, $\varepsilon_c$, $j_0$, $\alpha_0$ and $c$ be the constants of Lemma~\ref{pos:stop}. Suppose that $v$ satisfies \eqref{dn:iter:state} and \eqref{dn:iter:decrease}, and put $v^+(x)=2q^{-1}v(x/2)$. Then $[v^+]_{\Lip(B_1)}\le1$ and, for $1\le j\le j_*+2$,
\[
 [v^+]_{\Lip(B_{2^j})}
 =q^{-1}[v]_{\Lip(B_{2^{j-1}})}\le q^{-j}.
\]
Since $|v(y)|\le q^{-(j_*+2)}|y|$ for $2^{j_*+1}<|y|<2^{j_*+2}$, a change of variables and \eqref{dn:iter:contraction} give
\begin{equation*}
 \begin{aligned}
 \mathcal T_1(v^+;2^{j_*+2})&=2^{-\sigma}q^{-(p-1)}\mathcal T_1(v;2^{j_*+1})\\
 &\le2^{-\sigma}q^{-(p-1)}\mathcal T_1(v;2^{j_*+2})
      +c\bigl(2^{-\sigma}q^{-(p-1)}\bigr)^{j_*+2}\\
 &\le2^{-\sigma/2}\varepsilon_c+c2^{-\sigma(j_*+2)/2}.
 \end{aligned}
\end{equation*}
We choose $j_*\ge j_0$ so large that
\begin{equation}\label{dn:iter:outer-radius}
 c2^{-\sigma(j_*+2)/2}\le (1-2^{-\sigma/2})\varepsilon_c
 \qquad\text{and}\qquad 2^{-\sigma(j_*+2)}\le\varepsilon_c .
\end{equation}
With this choice of $j_*$, the function $v^+$ is a weak solution of \eqref{eq:equation} in $B_{2^{j_*+3}}$ satisfying \eqref{dn:iter:state}.

\medskip\noindent\textit{Step 2. The initial estimates at each center.}
By scaling, we may assume that $B_{8r}(x_0)=B_8$. We subtract $u_0$ and divide by
\[
 \left(\fint_{B_8}|u-u_0|^p\,dx\right)^{1/p}
        +\Tail(u-u_0;0,8),
\]
assuming that this quantity is positive, since otherwise there is nothing to prove. We denote the
normalized solution again by $u$. Then, by \eqref{eq:local-bound},
\[ \left(\fint_{B_8}|u|^p\,dx\right)^{1/p} + \Tail(u;0,8)=1 \qquad\text{and}\qquad \|u\|_{L^\infty(B_3)}\le c. \]
Accordingly, the Lipschitz estimate \eqref{pl:eq:main-lip} with $8r=4$ gives $\|Du\|_{L^\infty(B_{1/2}(z))} \le c$ for any $z \in B_2$, and hence $[u]_{\Lip(B_2)}\le c$.

For $x_0\in B_1$, put $u_{x_0}(y)=u(x_0+y)-u(x_0)$. Splitting the integral at $B_8$, we have
\[
 \mathcal T_1(u_{x_0};1)
 \le c\left(1+\int_{B_8}|u|^{p-1}\,dy
             +\int_{|y|>8}\frac{|u(y)|^{p-1}}{|y|^{n+sp}}\,dy\right)
 \le c .
\]
We choose $L=L(n,p,s)\ge1$ so that, for all $x_0\in B_1$,
\[
 [u]_{\Lip(B_2)}\le L\qquad\text{and}\qquad
 L^{1-p}\mathcal T_1(u_{x_0};1)\le1 .
\]
We then set
\begin{equation}\label{dn:iter:initial-function}
 v(x)=\frac{u(x_0+2^{-j_*-2}x)-u(x_0)}{2^{-j_*-2} L}.
\end{equation}
Then $v(0)=0$, $[v]_{\Lip(B_{2^{j_*+2}})}\le1$, and, by \eqref{dn:iter:outer-radius},
\[
 \mathcal T_1(v;2^{j_*+2})=2^{-\sigma(j_*+2)} L^{1-p}\mathcal T_1(u_{x_0};1)
 \le 2^{-\sigma(j_*+2)}\le\varepsilon_c .
\]
In particular, \eqref{dn:iter:state} holds for every $x_0\in B_1$ with the same constants.

\medskip\noindent\textit{Step 3. The expansion.}
We put
\begin{equation*}
 \alpha_+=\tfrac12\min\{-\log_2q,\alpha_0\},
\end{equation*}
so that $q\le2^{-\alpha_+}$ and $\alpha_+\le\alpha_0$.
Starting with the function $v$ in \eqref{dn:iter:initial-function}, we apply Lemma~\ref{pos:stop} to the functions $v_j(x)=2^jq^{-j}v(2^{-j}x)$, $j=0,1,2,\dots$. By Step~1, $v_{j+1}$ satisfies \eqref{dn:iter:state} whenever $v_j$ satisfies \eqref{dn:iter:state} and \eqref{dn:iter:decrease}. In this case,
\[
 \sup_{B_{2^{-j}}}|v|\le2^{-j}q^j.
\]
If $j$ is the first index for which $v_j$ does not satisfy \eqref{dn:iter:decrease}, then \eqref{dn:iter:stop} gives a vector $P_j$ with $|P_j|\le1$ and $|v_j(x)-P_j\cdot x|\le c|x|^{1+\alpha_0}$ for $x\in B_1$.
The stopping calculation in Step 2 of the proof of Theorem~\ref{common:iteration}, with radius ratio $1/2$, therefore gives
\begin{equation*}
 |v(x)-P\cdot x|\le c|x|^{1+\alpha_+}\quad(x\in B_1),
 \qquad |P|\le1,
\end{equation*}
where $P=q^jP_j$ if such an index $j$ exists, and $P=0$ otherwise. Returning to $u$, we obtain a vector $P_{x_0}=LP$ with $|P_{x_0}|\le L$ and
\begin{equation*}
 |u(x_0+h)-u(x_0)-P_{x_0}\cdot h|
 \le c|h|^{1+\alpha_+}
 \qquad(x_0\in B_1,\ |h|\le2^{-j_*-2}).
\end{equation*}
In particular, $Du(x_0)=P_{x_0}$. Comparing the expansions at two centers as in Step 3 of the proof of Theorem~\ref{common:iteration}, we obtain $[Du]_{C^{0,\alpha_+}(B_1)}\le c(n,p,s)$. Scaling back proves \eqref{eq:main-structural}.
\end{proof}

\section{Gradient estimates when $sp\le p-2$}\label{sec:nonpositive}
Unless otherwise stated, we assume $n\ge2$, $p>2$, $0<s<1$, and
$sp\le p-2$. Lemma~\ref{lem:regional-lip} holds for $sp<p-1$.
We write
\[
 \beta=p-2-sp\qquad\text{and}\qquad \nu=\min\{1,p-2\}.
\]
We first split the operator in \eqref{eq:equation} into a regional
fractional $p$-Laplacian and an exterior integral. At a scale at
which the values fail to decrease, a power test gives an interior
$L^q$ estimate for the gradient. A truncation test then bounds the
difference quotients in $L^\infty$. Theorem~\ref{common:iteration}
with $\alpha=0$ yields the Lipschitz estimate.

For the gradient estimate we use the zeroth-order coefficient
obtained by differentiating the exterior integral in its scalar
argument. In Lemma~\ref{low:stop} we find a radius at which this
coefficient absorbs the error from translating the kernel.
The radius has a uniform positive lower bound even when $sp=p-2$.
This gives the gradient estimate for every $0<\alpha<\nu$.
In Lemma~\ref{low:endpoint} we use one such estimate to control a
second localized translation and obtain the endpoint $\alpha=\nu$.

\subsection{A Lipschitz estimate with an exterior integral}\label{subsec:regional-lip}
In the following regional equation the exterior values enter only
through the prescribed function $F$.

\begin{lemma}\label{lem:regional-lip}
Let $n\ge2$, $p>2$, $0<s<1$, $sp<p-1$, and $r>0$.
Fix $s<\xi<1$.
Suppose that $F$ and $D_xF$ are continuous on
$B_{2r}\times[-1,1]$ and that, for all $x\in B_{2r}$
and $t,t'\in[-1,1]$,
\[
 \left\{
 \begin{aligned}
 &|F(x,t)|+|D_xF(x,t)|\le\Lambda,\\
 &(F(x,t)-F(x,t'))(t-t')\ge\lambda\Lambda|t-t'|^2
 \end{aligned}
 \right.
\]
for some $\Lambda\ge1$ and $\lambda>0$. Let $v\in W^{s,p}(B_{4r})\cap C^{0,\xi}(B_{4r})$ satisfy $\|v\|_{L^\infty(B_{4r})}\le1$ and
\begin{equation}\label{reglip:weak}
\begin{aligned}
 &\frac12\iint_{B_{4r}\times B_{4r}}
 \frac{A_p(v(x)-v(y))(\varphi(x)-\varphi(y))}{|x-y|^{n+sp}}\,dx\,dy+\int_{B_{2r}}F(x,v(x))\varphi(x)\,dx=0
\end{aligned}
\end{equation}
for every $\varphi\in W^{s,p}_0(B_{2r})$.
Then $v\in W^{1,\infty}(B_r)$ and
\[
 \|Dv\|_{L^\infty(B_r)}\le c,
\]
where $c=c(n,p,s,r,\xi,\lambda,[v]_{C^{0,\xi}(B_{4r})})$ is independent
of $\Lambda$.
\end{lemma}
\begin{proof}
\noindent\textit{Step 1. The localized difference equation.}
Fix $i\in\{1,\ldots,n\}$ and let $\eta\in C_c^\infty(B_{2r})$
satisfy $0\le\eta\le1$ and $\|D\eta\|_\infty\le c(n)/r$.
For sufficiently small $h>0$, we use the notation
in \eqref{def:hatDhu} and \eqref{fd:notation} with $e=e_i$.
By Lemma~\ref{lem:localized-translation},
\[
 T_h(B_{2r})=B_{2r},\qquad T_h(B_{4r})=B_{4r},\qquad\text{and}\qquad
 |T_h(x)-T_h(y)|\le\tfrac32|x-y|.
\]
Since $|v|\le1$ and $|\widehat v_h|\le1$ in $B_{4r}$, we may apply the change of variables in the proof of
Lemma~\ref{lem:weak-difference-transforms} to
\eqref{reglip:weak} without extending $F$ beyond
$B_{2r}\times[-1,1]$. Then, for every $\varphi\in W^{s,p}_0(B_{2r})$, we obtain
\begin{equation}\label{reglip:difference}
\begin{aligned}
 &\frac12\iint_{B_{4r}\times B_{4r}}
 \mathcal D_p\bigl(\widehat v_h(x)-\widehat v_h(y),v(x)-v(y)\bigr) (\varphi(x)-\varphi(y))K(x,y)\,dx\,dy\\
 &\quad+\int_{B_{2r}}
 \bigl(F(x,\widehat v_h(x))-F(x,v(x))\bigr)\varphi(x)\,dx\\
 &=\frac12\iint_{B_{4r}\times B_{4r}}
 A_p\bigl(\widehat v_h(x)-\widehat v_h(y)\bigr)(\varphi(x)-\varphi(y))(K-K_h)(x,y)\,dx\,dy\\
 &\quad+\int_{B_{2r}}
 \bigl(F(x,\widehat v_h(x))-J_h(x)F(T_h(x),\widehat v_h(x))\bigr)
 \varphi(x)\,dx .
\end{aligned}
\end{equation}
By \eqref{eq:KhK} and \eqref{fd:notation},
$|K_h-K|\le chK$ and $|J_h-1|\le ch$, where $c$ may depend on $r$.
Since $T_h(B_{2r})=B_{2r}$, the bound on $D_xF$ gives, for every $t\in[-1,1]$,
\[
 \begin{aligned}
 |F(x,t)-J_h(x)F(T_h(x),t)|
 &\le |F(x,t)-F(T_h(x),t)|+|1-J_h(x)|\,|F(T_h(x),t)|\\
 &\le \Lambda|x-T_h(x)|+ch\Lambda\le ch\Lambda .
 \end{aligned}
\]
In particular, this holds for $t=\widehat v_h(x)$.

For $x,y\in B_{4r}$, the H\"older continuity of $v$ gives
\[
 \begin{aligned}
 |\widehat v_h(x)-\widehat v_h(y)|+|v(x)-v(y)|
 &\le [v]_{C^{0,\xi}(B_{4r})} \bigl(|T_h(x)-T_h(y)|^\xi+|x-y|^\xi\bigr)\\
 &\le \bigl((3/2)^\xi+1\bigr)[v]_{C^{0,\xi}(B_{4r})}|x-y|^\xi .
 \end{aligned}
\]
Since $\xi>s$ and $T_h(x)=x$ for $x\in\R^n\setminus\supp\eta$, we obtain,
after extension by zero,
\[
 \widehat d_hv\in W^{s,p}_0(B_{2r})\cap L^\infty(\R^n),
 \qquad \supp\widehat d_hv\subset\supp\eta\Subset B_{2r}.
\]

\medskip\noindent\textit{Step 2. An interior $L^q$ estimate for the gradient.}
We choose $\eta\in C_c^\infty(B_{2r})$
as in Step~1 with $\eta=1$ on $B_{3r/2}$. Then
$\widehat D_hv=D_hv$ on $B_{3r/2}$.
Fix an exponent
\[
 q>\max\left\{2,n,\frac{n(p-1)}{p-1-sp}\right\}.
\]
This choice ensures that the Morrey exponent $1-n/q$ satisfies
$(1-n/q)(p-1)>sp$, as needed in Step~3.

By \eqref{eq:testfunction} and $A_q(0)=0$, we may take
\[
 \varphi=A_q(\widehat d_hv)\in W^{s,p}_0(B_{2r}),
 \qquad \supp\varphi\subset\supp\eta\Subset B_{2r}
\]
in \eqref{reglip:difference}.

For $x,y\in B_{4r}$, we have
\[
 \bigl(\widehat v_h(x)-\widehat v_h(y)\bigr)-\bigl(v(x)-v(y)\bigr)
 =\widehat d_hv(x)-\widehat d_hv(y).
\]
If $\widehat d_hv(x)\ne\widehat d_hv(y)$, then the monotonicity of $A_q$
and \eqref{eq:testfunction} give
\[
 0\le\frac{\varphi(x)-\varphi(y)}{\widehat d_hv(x)-\widehat d_hv(y)}
 \le(q-1)\bigl(|\widehat d_hv(x)|^{q-2}
               +|\widehat d_hv(y)|^{q-2}\bigr).
\]
Otherwise $\varphi(x)=\varphi(y)$. Applying
\eqref{eq:difference-test-young} with $\omega=ch$ and
$\varepsilon=1/2$, and using $|K_h-K|\le chK$, we obtain
\[
 \begin{aligned}
 &\frac12\iint_{B_{4r}\times B_{4r}}
 |A_p(\widehat v_h(x)-\widehat v_h(y))| |\varphi(x)-\varphi(y)|\,|K-K_h|(x,y)\,dx\,dy\\
 &\quad\le\frac14\iint_{B_{4r}\times B_{4r}}
 \mathcal D_p\bigl(\widehat v_h(x)-\widehat v_h(y),v(x)-v(y)\bigr)(\varphi(x)-\varphi(y))K(x,y)\,dx\,dy\\
 &\qquad{}+ch^2(q-1)\iint_{B_{4r}\times B_{4r}}
 \bigl(|\widehat v_h(x)-\widehat v_h(y)|+|v(x)-v(y)|\bigr)^p\\
 &\qquad\qquad{}\times\bigl(|\widehat d_hv(x)|^{q-2}
                 +|\widehat d_hv(y)|^{q-2}\bigr)K(x,y)\,dx\,dy .
 \end{aligned}
\]
The first integral on the right-hand side can be absorbed into the
left-hand side of \eqref{reglip:difference}. For the second integral, symmetry in $x$ and $y$ gives
\[
 \begin{aligned}
 &\iint_{B_{4r}\times B_{4r}}
 \bigl(|\widehat v_h(x)-\widehat v_h(y)|+|v(x)-v(y)|\bigr)^p\\
 &\qquad{}\times\bigl(|\widehat d_hv(x)|^{q-2}
              +|\widehat d_hv(y)|^{q-2}\bigr)K(x,y)\,dx\,dy\\
 &=2\int_{B_{4r}}|\widehat d_hv(x)|^{q-2}\left[\int_{B_{4r}}
 \bigl(|\widehat v_h(x)-\widehat v_h(y)|+|v(x)-v(y)|\bigr)^p
 K(x,y)\,dy\right]dx .
 \end{aligned}
\]
For each $x\in B_{4r}$, Step~1 and $B_{4r}\subset B_{8r}(x)$ yield
\[
 \begin{aligned}
 &\int_{B_{4r}}\bigl(|\widehat v_h(x)-\widehat v_h(y)|+|v(x)-v(y)|\bigr)^p
 K(x,y)\,dy\\
 &\quad\le c[v]_{C^{0,\xi}(B_{4r})}^p
 \int_{B_{8r}(x)}|x-y|^{-n+p(\xi-s)}\,dy\\
 &\quad\le c[v]_{C^{0,\xi}(B_{4r})}^p
 \int_0^{8r}\rho^{p(\xi-s)-1}\,d\rho\le c,
 \end{aligned}
\]
uniformly in $x$ and $h$, since $\xi>s$. Hence we obtain
\[
 \begin{aligned}
 &\frac12\iint_{B_{4r}\times B_{4r}}
 |A_p(\widehat v_h(x)-\widehat v_h(y))|\\
 &\qquad\qquad{}\times|\varphi(x)-\varphi(y)|\,|K-K_h|(x,y)\,dx\,dy\\
 &\quad\le\frac14\iint_{B_{4r}\times B_{4r}}
 \mathcal D_p\bigl(\widehat v_h(x)-\widehat v_h(y),v(x)-v(y)\bigr)(\varphi(x)-\varphi(y))K(x,y)\,dx\,dy\\
 &\qquad{}+c(q-1)h^2\int_{B_{4r}}|\widehat d_hv(x)|^{q-2}\,dx .
 \end{aligned}
\]

For the single integral on the left-hand side of \eqref{reglip:difference},
the monotonicity assumption on $F$ gives
\[
 \begin{aligned}
 &\bigl(F(x,\widehat v_h)-F(x,v)\bigr)A_q(\widehat d_hv)\\
 &\qquad=|\widehat d_hv|^{q-2}
 \bigl(F(x,\widehat v_h)-F(x,v)\bigr)(\widehat v_h-v)
 \ge\lambda\Lambda|\widehat d_hv|^q .
 \end{aligned}
\]
For the single integral on the right-hand side of \eqref{reglip:difference},
we use the estimate in Step~1 with $t=\widehat v_h(x)\in[-1,1]$. Since
\[
 |\varphi(x)|=|A_q(\widehat d_hv(x))|=|\widehat d_hv(x)|^{q-1},
 \qquad \supp\widehat d_hv\subset\supp\eta\Subset B_{2r},
\]
we obtain
\[
 \begin{aligned}
 &\left|\int_{B_{2r}}
 \bigl(F(x,\widehat v_h(x))-J_h(x)F(T_h(x),\widehat v_h(x))\bigr)
 \varphi(x)\,dx\right|\\
 &\quad\le\int_{B_{2r}}
 \bigl|F(x,\widehat v_h(x))-J_h(x)F(T_h(x),\widehat v_h(x))\bigr|
 |\widehat d_hv(x)|^{q-1}\,dx\\
 &\quad\le\int_{B_{2r}}
 \bigl(\Lambda|x-T_h(x)|+\Lambda|1-J_h(x)|\bigr)
 |\widehat d_hv(x)|^{q-1}\,dx\\
 &\quad=h\Lambda\int_{B_{2r}}
 \bigl(\eta(x)+|\partial_i\eta(x)|\bigr)
 |\widehat d_hv(x)|^{q-1}\,dx\\
 &\quad\le h\Lambda\bigl(1+\|D\eta\|_\infty\bigr)
 \int_{B_{2r}}|\widehat d_hv(x)|^{q-1}\,dx\\
 &\quad\le ch\Lambda\int_{B_{2r}}|\widehat d_hv(x)|^{q-1}\,dx
 =ch\Lambda\int_{B_{4r}}|\widehat d_hv(x)|^{q-1}\,dx .
 \end{aligned}
\]
Combining these estimates with \eqref{reglip:difference}, we obtain
\[
 \begin{aligned}
 &\frac12\iint_{B_{4r}\times B_{4r}}
 \mathcal D_p\bigl(\widehat v_h(x)-\widehat v_h(y),v(x)-v(y)\bigr)(\varphi(x)-\varphi(y))K(x,y)\,dx\,dy\\
 &\quad{}+\lambda\Lambda\int_{B_{4r}}|\widehat d_hv(x)|^q\,dx\\
 &\le\frac14\iint_{B_{4r}\times B_{4r}}
 \mathcal D_p\bigl(\widehat v_h(x)-\widehat v_h(y),v(x)-v(y)\bigr)(\varphi(x)-\varphi(y))K(x,y)\,dx\,dy\\
 &\quad{}+c(q-1)h^2\int_{B_{4r}}|\widehat d_hv(x)|^{q-2}\,dx
 +ch\Lambda\int_{B_{4r}}|\widehat d_hv(x)|^{q-1}\,dx .
 \end{aligned}
\]
Since $\varphi=A_q(\widehat d_hv)$, the monotonicity of $A_p$ and
$A_q$ gives
\[
 \begin{aligned}
 &\mathcal D_p\bigl(\widehat v_h(x)-\widehat v_h(y),v(x)-v(y)\bigr)
 (\varphi(x)-\varphi(y))\\
 &=\bigl(A_p(\widehat v_h(x)-\widehat v_h(y))-A_p(v(x)-v(y))\bigr)\bigl(A_q(\widehat d_hv(x))-A_q(\widehat d_hv(y))\bigr)
 \ge0.
 \end{aligned}
\]
Consequently,
\[
 \begin{aligned}
 &\lambda\Lambda\int_{B_{4r}}|\widehat d_hv(x)|^q\,dx\\
 &\le\frac14\iint_{B_{4r}\times B_{4r}}
 \mathcal D_p\bigl(\widehat v_h(x)-\widehat v_h(y),v(x)-v(y)\bigr)(\varphi(x)-\varphi(y))K(x,y)\,dx\,dy\\
 &\quad{}+\lambda\Lambda\int_{B_{4r}}|\widehat d_hv(x)|^q\,dx\\
 &\le c(q-1)h^2\int_{B_{4r}}|\widehat d_hv(x)|^{q-2}\,dx
 +ch\Lambda\int_{B_{4r}}|\widehat d_hv(x)|^{q-1}\,dx .
 \end{aligned}
\]
Dividing by $h^q$ and applying H\"older's inequality, we obtain
\[
 \begin{aligned}
 \lambda\Lambda\|\widehat D_hv\|_{L^q(B_{4r})}^q
 &\le c(q-1)|B_{4r}|^{2/q}
           \|\widehat D_hv\|_{L^q(B_{4r})}^{q-2} +c\Lambda|B_{4r}|^{1/q}
           \|\widehat D_hv\|_{L^q(B_{4r})}^{q-1}.
 \end{aligned}
\]
If $\|\widehat D_hv\|_{L^q(B_{4r})}\ge1$, we divide by
$\Lambda\|\widehat D_hv\|_{L^q(B_{4r})}^{q-1}$ and use
$\Lambda\ge1$. In either case, we obtain
$\|\widehat D_hv\|_{L^q(B_{4r})}\le c$, where $c$ is independent of $h$
and $\Lambda$.

By our choice of $\eta$, this gives a uniform bound for $D_hv$
in $L^q(B_{3r/2})$.
For $\psi\in C_c^\infty(B_{3r/2})$, we have
\[
 \lim_{h\to0}\int_{B_{3r/2}}D_hv\,\psi\,dx
 =-\int_{B_{3r/2}}v\,\partial_i\psi\,dx .
\]
Hence every weak limit of $D_hv$ in $L^q(B_{3r/2})$ along a sequence $h\to0$
equals $\partial_i v$. Since $i$ is arbitrary, we obtain $\|Dv\|_{L^q(B_{3r/2})}\le c$. Since $q>n$, Morrey's
inequality implies
\begin{equation}\label{reglip:morrey}
 [v]_{C^{0,\zeta}(B_{3r/2})}\le c,\qquad
 \zeta=1-\frac nq,\qquad\text{and}\qquad \zeta(p-1)>sp .
\end{equation}

\medskip\noindent\textit{Step 3. An interior $L^\infty$ estimate for the gradient.}
To apply the improved H\"older estimate \eqref{reglip:morrey}, we now choose $\eta\in C_c^\infty(B_{5r/4})$ as in Step~1 with $\eta=1$ on $B_r$, and we use this $\eta$ to define $T_h$,
$J_h$, $K_h$ and the localized differences in \eqref{reglip:difference}.
If $x\in\supp\eta$ and $|x-y|<r/4$, then
$x,y\in B_{3r/2}$. Since $T_h$ is a bijection and fixes every point
outside $B_{5r/4}$, it also maps $B_{3r/2}$ onto itself.
We may therefore apply \eqref{reglip:morrey} at $T_h(x)$ and $T_h(y)$
to obtain
\[
 |\widehat v_h(x)-\widehat v_h(y)|
 \le [v]_{C^{0,\zeta}(B_{3r/2})}|T_h(x)-T_h(y)|^\zeta\le c|x-y|^\zeta .
\]
For $|x-y|\ge r/4$, we use $|\widehat v_h|\le1$. Consequently,
for $x\in\supp \eta$,
\[
 \int_{B_{4r}}
 \frac{|\widehat v_h(x)-\widehat v_h(y)|^{p-1}}{|x-y|^{n+sp}}\,dy
 \le c\int_0^{r/4}\rho^{\zeta(p-1)-sp-1}\,d\rho
     +c\int_{r/4}^\infty \rho^{-sp-1}\,d\rho\le c ,
\]
where the first integral is finite since $\zeta(p-1)>sp$.

For $k>0$, we use
\[
 (\widehat D_hv-k)_+\in W^{s,p}_0(B_{2r}),\qquad
 \supp(\widehat D_hv-k)_+\subset\supp\eta\Subset B_{5r/4}
\]
as a test function in \eqref{reglip:difference} and divide by $h$.
This function is admissible, since $t\mapsto(t-k)_+$ is $1$-Lipschitz and vanishes at zero.
Since $h>0$ and
\[
 \bigl(\widehat v_h(x)-\widehat v_h(y)\bigr)-\bigl(v(x)-v(y)\bigr)
 =h\bigl(\widehat D_hv(x)-\widehat D_hv(y)\bigr),
\]
the monotonicity of $A_p$ and of the truncation gives
\[
 \begin{aligned}
 &\mathcal D_p\bigl(\widehat v_h(x)-\widehat v_h(y),v(x)-v(y)\bigr)\\
 &\quad{}\times
 \bigl((\widehat D_hv(x)-k)_+-(\widehat D_hv(y)-k)_+\bigr)\ge0.
 \end{aligned}
\]
On $\{\widehat D_hv>k\}$, the monotonicity assumption on $F$
gives
\[
 \frac{F(x,\widehat v_h)-F(x,v)}h
 \ge\lambda\Lambda\widehat D_hv\ge\lambda\Lambda k.
\]
By $|K_h-K|\le chK$, symmetry, and the preceding integral bound,
the absolute value of the double integral on the right-hand side of \eqref{reglip:difference}, after
division by $h$, is at most
\[
 \begin{aligned}
 &c\int_{\supp\eta}(\widehat D_hv(x)-k)_+
       \int_{B_{4r}}
       \frac{|\widehat v_h(x)-\widehat v_h(y)|^{p-1}}
            {|x-y|^{n+sp}}\,dy\,dx\\
 &\qquad\le c\int_{B_{4r}}(\widehat D_hv-k)_+\,dx.
 \end{aligned}
\]
Using the bound $ch\Lambda$ from Step~1 for the remaining term,
we obtain
\[
 \lambda\Lambda k\int_{B_{4r}}(\widehat D_hv-k)_+\,dx
 \le c(1+\Lambda)\int_{B_{4r}}(\widehat D_hv-k)_+\,dx.
\]
Since $\Lambda\ge1$, any fixed $k>2c/\lambda$ gives
$\widehat D_hv\le k$ almost everywhere. The same argument with
$-(-\widehat D_hv-k)_+$ gives $\widehat D_hv\ge-k$.
As $\eta=1$ on $B_r$, we have $|D_hv|\le k$ there.
Weak-$*$ compactness in $L^\infty(B_r)$ and the
distributional limit from Step~2 give
\begin{align*}
\|\partial_i v\|_{L^\infty(B_r)}\le k.
\end{align*}
Since $i$ is arbitrary, this completes the proof.
\end{proof}

Recall from \eqref{common:moment} that
\[
 \mathcal T_N(v;16)=\int_{\R^n\setminus B_{16}}
       \frac{|v(y)|^{p-1}}{|y|^{n+sp+N}}\,dy.
\]
At the stopping scale, we have a uniform bound for this quantity,
whereas the usual tail in \eqref{eq:tail} need only be finite.

\begin{remark}\label{rem:lip-range}
The Lipschitz argument in this subsection also applies
when $p-2<sp<p-1$.
The restriction $sp\le p-2$ is needed for the gradient
H\"older estimate, specifically in the derivation of
\eqref{eq:reaction-coefficient-translation}.
\end{remark}

We now prove the Lipschitz bound at a scale at which the values
fail to decrease. We keep the threshold $b_0$ arbitrary for the
gradient estimate in Lemma~\ref{low:stop}.

\begin{lemma}\label{low:lip-stop}
Let $n\ge2$, $p>2$, $0<s<1$, and $sp\le p-2$.
Fix $0<b_0<1$, $M>0$, and an integer $N\ge2$.
Let $v\in W^{s,p}_{\rm loc}(B_{16})\cap L^{p-1}_{sp}(\R^n)$
be a local weak solution of
\[
 (-\Delta_p)^s v=0\qquad\text{in }B_{16}
\]
in the sense of \eqref{eq:weak}, with the double integral taken
over $\R^n\times\R^n$. Suppose that
\begin{equation}\label{rev:low:state}
 v(0)=0,\quad \|v\|_{L^\infty(B_{16})}\le1,\quad
 \mathcal T_N(v;16)\le M,\quad\text{and}\quad \sup_{B_{1/4}}|v|>b_0 .
\end{equation}
Then $v\in W^{1,\infty}(B_{3/2})$ and
\[
 \|Dv\|_{L^\infty(B_{3/2})}\le c(n,p,s,N,M,b_0).
\]
In particular, the constant is independent of $\Tail(v;0,16)$.
\end{lemma}

\begin{proof}
\noindent\textit{Step 1. Bounds for the exterior integral.}
Let $\mathcal O\Subset B_8$ be open and
$\varphi\in W^{s,p}_0(\mathcal O)$. Since $\varphi=0$ in $\R^n\setminus B_8$,
splitting the double integral in \eqref{eq:weak} and using symmetry, we obtain
\begin{equation}\label{rev:low:regional}
\begin{aligned}
 &\frac12\iint_{B_8\times B_8}
 \frac{A_p(v(x)-v(y))(\varphi(x)-\varphi(y))}
 {|x-y|^{n+sp}}\,dx\,dy+\int_{B_8}H(x,v(x))\varphi(x)\,dx=0,
\end{aligned}
\end{equation}
where
\[
 H(x,t)=\int_{\R^n\setminus B_8}
 \frac{A_p(t-v(y))}{|x-y|^{n+sp}}\,dy.
\]
For $x\in B_7$ and $y\in\R^n\setminus B_8$, we have
\[
 \tfrac18|y|\le |x-y|\le\tfrac{15}{8}|y|,
 \qquad |x-y|\ge1.
\]
On every bounded $t$-interval, the integrand defining $H$ and its
$t$-derivative are therefore bounded in absolute value by a constant
multiple of $(1+|v(y)|^{p-1})|y|^{-n-sp}$. Since $|v|\le1$ on
$B_{16}\setminus B_8$, we have
\[
 \int_{\R^n\setminus B_8}\frac{1+|v(y)|^{p-1}}{|y|^{n+sp}}\,dy
 \le 2\int_{\R^n\setminus B_8}\frac{dy}{|y|^{n+sp}}
      +16^{-sp}\Tail(v;0,16)^{p-1}<\infty .
\]
Thus differentiation under the integral sign gives
\[
 \partial_tH(x,t)=(p-1)\int_{\R^n\setminus B_8}
                 \frac{|t-v(y)|^{p-2}}{|x-y|^{n+sp}}\,dy .
\]
We shall estimate this derivative in terms of $\Lambda_0$, where
\[
 \Lambda_0:=\partial_tH(0,0)
 =(p-1)\int_{\R^n\setminus B_8}\frac{|v(y)|^{p-2}}{|y|^{n+sp}}\,dy .
\]
Fix $T>0$ and $|t|\le T$. On the set $\{|v(y)|\ge2T\}$, we have
$|t-v(y)|\ge |v(y)|/2$. Using also $|x-y|\le(15/8)|y|$, we obtain
\[
 \begin{aligned}
 \partial_tH(x,t)
 &\ge \underline c(p-1)
 \int_{\R^n\setminus B_8\cap\{|v(y)|\ge2T\}}
 \frac{|v(y)|^{p-2}}{|y|^{n+sp}}\,dy\\
 &=\underline c\Lambda_0
 -\underline c(p-1)
 \int_{\R^n\setminus B_8\cap\{|v(y)|<2T\}}
 \frac{|v(y)|^{p-2}}{|y|^{n+sp}}\,dy\\
 &\ge \underline c\Lambda_0
 -\underline c(p-1)(2T)^{p-2}
 \int_{\R^n\setminus B_8}\frac{dy}{|y|^{n+sp}}
 =\underline c\Lambda_0-d_T,
 \end{aligned}
\]
where
\[
 \underline c:=2^{2-p}(8/15)^{n+sp},\qquad
 d_T:=\underline c(p-1)(2T)^{p-2}
          \int_{\R^n\setminus B_8}|y|^{-n-sp}\,dy .
\]

For the upper bound, we note that, for every integer $i\ge0$, the preceding bounds for $|x-y|$ give
\[
 \left|D_x^i\bigl(|x-y|^{-n-sp}\bigr)\right|
 \le c_i|x-y|^{-n-sp-i}
 \le c_i'|y|^{-n-sp}.
\]
Since $|t-v(y)|^{p-2}\le c_p(T^{p-2}+|v(y)|^{p-2})$,
differentiation under the integral sign yields
\[
 |D_x^iH_t(x,t)|
 \le c_i\int_{\R^n\setminus B_8}
 \frac{T^{p-2}+|v(y)|^{p-2}}{|y|^{n+sp}}\,dy
 \le c_{T,i}(1+\Lambda_0).
\]
Thus, for any integer $i\ge0$ and any $(x,t)\in B_7\times[-T,T]$, we have
\begin{equation}\label{rev:low:ht}
 \underline c\Lambda_0-d_T\le \partial_tH(x,t),\qquad
 |D_x^iH_t(x,t)|\le c_{T,i}(1+\Lambda_0).
\end{equation}

We also need a continuity estimate for $\partial_tH$ in $t$. If $0<p-2\le1$,
then, for $t,t'\in[-T,T]$,
\[
 \bigl||t-v(y)|^{p-2}-|t'-v(y)|^{p-2}\bigr|
 \le |t-t'|^{p-2}.
\]
If $p-2>1$, then the mean value theorem gives
\[
 \begin{aligned}
 \bigl||t-v(y)|^{p-2}-|t'-v(y)|^{p-2}\bigr|
 &\le (p-2)|t-t'|(T+|v(y)|)^{p-3}\\
 &\le c_T|t-t'|(1+|v(y)|^{p-2}).
 \end{aligned}
\]
Integrating these inequalities against $(p-1)|x-y|^{-n-sp}\,dy$ over $\R^n\setminus B_8$, we obtain
\[
 \sup_{x\in B_7}[\partial_tH(x,\cdot)]_{C^{0,\nu}([-T,T])}
 \le c_T(1+\Lambda_0).
\]

We next estimate $H(\cdot,0)$. Taking $N$ spatial derivatives gives
the additional decay $|x-y|^{-N}$ needed to use
$\mathcal T_N(v;16)$. Since $|v|\le1$ on $B_{16}\setminus B_8$, we have
\[
 \begin{aligned}
 \sup_{x\in B_7}|D_x^NH(x,0)|
 &\le c\sup_{x\in B_7}\int_{B_{16}\setminus B_8}
 \frac{dy}{|x-y|^{n+sp+N}}
 +c\int_{\R^n\setminus B_{16}}
 \frac{|v(y)|^{p-1}}{|y|^{n+sp+N}}\,dy\\
 &\le c\bigl(1+\mathcal T_N(v;16)\bigr)
 \le c(1+M).
 \end{aligned}
\]
Note that, for every integer $0\le k<N$,
\[
 \begin{aligned}
 \|D_x^kH(\cdot,0)\|_{L^\infty(B_7)}
 &\le c\int_{\R^n\setminus B_8}
 \frac{|v(y)|^{p-1}}{|y|^{n+sp+k}}\,dy\\
 &\le c\bigl(1+\Tail(v;0,16)^{p-1}\bigr)<\infty.
 \end{aligned}
\]
We next derive estimates independent of $\Tail(v;0,16)$.

Choose $\eta\in C_c^\infty(B_5)$ with $0\le\eta\le1$, $\eta=1$
on $B_4$, and $\|D\eta\|_\infty\le c(n)$. For $x,y\in B_8$, we use
the identity in the proof of \eqref{eq:power-difference-cutoff}
with $q=2$ and cutoff values $\eta(x)^{p/2}$ and $\eta(y)^{p/2}$.
Since $|v(x)+v(y)|\le2$ and
\[
 |\eta(x)^p-\eta(y)^p|
 \le p\bigl(\eta(x)^p+\eta(y)^p\bigr)^{(p-1)/p}|\eta(x)-\eta(y)|,
\]
Young's inequality gives
\[
 \begin{aligned}
 &A_p(v(x)-v(y))\bigl(\eta(x)^pv(x)-\eta(y)^pv(y)\bigr)\\
 &=\tfrac12\bigl(\eta(x)^p+\eta(y)^p\bigr)|v(x)-v(y)|^p\\
 &\quad{}+\tfrac12\bigl(\eta(x)^p-\eta(y)^p\bigr)
 A_p(v(x)-v(y))\bigl(v(x)+v(y)\bigr)\\
 &\ge\tfrac14\bigl(\eta(x)^p+\eta(y)^p\bigr)|v(x)-v(y)|^p
 -c|\eta(x)-\eta(y)|^p .
 \end{aligned}
\]
Testing \eqref{rev:low:regional} with $\eta^pv\in W^{s,p}_0(B_5)$
and using $\eta=1$ on $B_4$, we obtain
\[
 \begin{aligned}
 &-\int_{B_5}H(x,v(x))\eta(x)^pv(x)\,dx\\
 &=\frac12\iint_{B_8\times B_8}
 \frac{A_p(v(x)-v(y))\bigl(\eta(x)^pv(x)-\eta(y)^pv(y)\bigr)}
 {|x-y|^{n+sp}}\,dx\,dy\\
 &\ge\frac14\iint_{B_4\times B_4}\frac{|v(x)-v(y)|^p}{|x-y|^{n+sp}}
 \,dx\,dy-c[\eta]_{W^{s,p}(B_8)}^p .
 \end{aligned}
\]
Since $\partial_tH\ge0$, we have
\[
 \bigl(H(x,v(x))-H(x,0)\bigr)v(x)\ge0 .
\]
Consequently,
\[
 \begin{aligned}
 [v]_{W^{s,p}(B_4)}^p
 &\le c[\eta]_{W^{s,p}(B_8)}^p
 -4\int_{B_5}H(x,v(x))\eta(x)^pv(x)\,dx\\
 &\le c[\eta]_{W^{s,p}(B_8)}^p
 -4\int_{B_5}H(x,0)\eta(x)^pv(x)\,dx\\
 &\le c+4|B_5|\|H(\cdot,0)\|_{L^\infty(B_7)}\\
 &\le c\bigl(1+\|H(\cdot,0)\|_{L^\infty(B_7)}\bigr).
 \end{aligned}
\]

Fix $0\le\chi\in C_c^\infty(B_2)$ with $\int_{B_2}\chi\,dx=1$.
For every multi-index $\delta$ with $|\delta|<N$, integration by
parts in $x$ and \eqref{rev:low:ht} with $T=1$ give
\[
 \begin{aligned}
 \left|\int_{B_2}\chi(x)D_x^\delta H(x,0)\,dx\right|
 &=\left|\int_{B_2}H(x,0)D^\delta\chi(x)\,dx\right|\\
 &\le c(1+\Lambda_0)
     +\left|\int_{B_2}H(x,v(x))D^\delta\chi(x)\,dx\right|.
 \end{aligned}
\]
Testing \eqref{rev:low:regional} with $D^\delta\chi\in W^{s,p}_0(B_2)$
and using $\supp D^\delta\chi\subset B_2$ and symmetry in $x,y$, we obtain
\[
 \begin{aligned}
 &-\int_{B_2}H(x,v(x))D^\delta\chi(x)\,dx\\
 &=\frac12\iint_{B_4\times B_4}
 \frac{A_p(v(x)-v(y))\bigl(D^\delta\chi(x)-D^\delta\chi(y)\bigr)}
 {|x-y|^{n+sp}}\,dx\,dy\\
 &\quad{}+\int_{B_2}\int_{B_8\setminus B_4}
 \frac{A_p(v(x)-v(y))D^\delta\chi(x)}{|x-y|^{n+sp}}\,dy\,dx .
 \end{aligned}
\]
For the first term, H\"older's inequality gives
\[
 \begin{aligned}
 &\iint_{B_4\times B_4}
 \frac{|v(x)-v(y)|^{p-1}|D^\delta\chi(x)-D^\delta\chi(y)|}
 {|x-y|^{n+sp}}\,dx\,dy\\
 &\quad\le
 \left(\iint_{B_4\times B_4}
 \frac{|v(x)-v(y)|^p}{|x-y|^{n+sp}}\,dx\,dy\right)^{(p-1)/p}\\
 &\qquad{}\times\left(\iint_{B_4\times B_4}
 \frac{|D^\delta\chi(x)-D^\delta\chi(y)|^p}{|x-y|^{n+sp}}\,dx\,dy\right)^{1/p}\\
 &\quad=[v]_{W^{s,p}(B_4)}^{p-1}[D^\delta\chi]_{W^{s,p}(B_4)}
 \le c[v]_{W^{s,p}(B_4)}^{p-1}.
 \end{aligned}
\]
For $x\in B_2$ and $y\in B_8\setminus B_4$, we have
$|x-y|\ge2$ and $|v(x)-v(y)|\le2$. Hence
\[
 \begin{aligned}
 &\left|\int_{B_2}\int_{B_8\setminus B_4}
 \frac{A_p(v(x)-v(y))D^\delta\chi(x)}{|x-y|^{n+sp}}\,dy\,dx\right|\\
 &\quad\le \frac{2^{p-1}}{2^{n+sp}}\,|B_8\setminus B_4|\,
 \|D^\delta\chi\|_{L^1(B_2)}\le c .
 \end{aligned}
\]
Consequently,
\[
 \left|\int_{B_2}\chi(x)D_x^\delta H(x,0)\,dx\right|
 \le c\bigl(1+\Lambda_0+[v]_{W^{s,p}(B_4)}^{p-1}\bigr).
\]

For $x\in B_7$ and $y\in B_2$, integrating the difference
$D^\delta H(x,0)-D^\delta H(y,0)$ against $\chi(y)$ gives
\[
 \begin{aligned}
 |D_x^\delta H(x,0)|
 &\le \left|\int_{B_2}\chi(y)D^\delta H(y,0)\,dy\right|+c\|D_x^{|\delta|+1}H(\cdot,0)\|_{L^\infty(B_7)}.
 \end{aligned}
\]
Starting with the bound for $D_x^NH(\cdot,0)$ and descending from
$|\delta|=N-1$ to $0$, we obtain, since $N\ge2$,
\[
 \begin{aligned}
 \|H(\cdot,0)\|_{C^2(B_7)}
 &\le c\bigl(1+\Lambda_0+[v]_{W^{s,p}(B_4)}^{p-1}\bigr)\\
 &\le c(1+\Lambda_0)
      +c\bigl(1+\|H(\cdot,0)\|_{L^\infty(B_7)}\bigr)^{(p-1)/p}.
 \end{aligned}
\]
Here $c$ depends only on $n$, $p$, $s$, $N$, and $M$. Since $(p-1)/p<1$,
Young's inequality bounds the last term by
$\frac12\|H(\cdot,0)\|_{L^\infty(B_7)}+c$.
Absorbing this term, we obtain
\[
 \|H(\cdot,0)\|_{C^2(B_7)}\le c(1+\Lambda_0).
\]
For $i=0,1,2$ and $|t|\le T$, we write
\[
 D_x^iH(x,t)
 =D_x^iH(x,0)+\int_0^tD_x^iH_t(x,\tau)\,d\tau.
\]
Applying \eqref{rev:low:ht} to the integral, we obtain
\begin{equation}\label{rev:low:spatial}
 \sup_{|t|\le T}\|H(\cdot,t)\|_{C^2(B_7)}
 \le c_T(1+\Lambda_0).
\end{equation}

\medskip\noindent\textit{Step 2. A uniform H\"older estimate via a barrier argument.}
We set $v_{\mathrm{ext}}:=v\mathbf 1_{B_8}$ and, for $x\in B_5$,
\[
 f(x):=-H(x,v(x))+A_p(v(x))\int_{\R^n\setminus B_8}|x-y|^{-n-sp}\,dy .
\]
By \eqref{rev:low:regional} and the definition of $f$,
\[
 v_{\mathrm{ext}}\in W^{s,p}_{\rm loc}(B_5)\cap L^{p-1}_{sp}(\R^n),
 \qquad \|v_{\mathrm{ext}}\|_{L^\infty(\R^n)}\le1,
\]
and $v_{\mathrm{ext}}$ is a local weak solution of
\[
 (-\Delta_p)^s v_{\mathrm{ext}}=f\qquad\text{in }B_5.
\]
Since $|v(x)|\le1$ and $|x-y|\ge3$ for $x\in B_5$ and $y\in \R^n\setminus B_8$, we have
\[
 \|f\|_{L^\infty(B_5)}
 \le \|H(\cdot,v(\cdot))\|_{L^\infty(B_5)}
      +\int_{|z|\ge3}|z|^{-n-sp}\,dz .
\]
To apply \eqref{eq:initial-forced}, it thus suffices to prove
$\|H(\cdot,v(\cdot))\|_{L^\infty(B_5)}\le c$ independently of
$\Lambda_0$. For this, we use the lower bound for $\partial_tH$ in
\eqref{rev:low:ht}.

\smallskip\noindent\emph{The zero of the exterior integral.} By \eqref{rev:low:spatial} at $t=0$, there is a constant $c_0$,
depending only on $n$, $p$, $s$, $N$, and $M$, such that, for any $x\in B_7$
and any $\Lambda_0\ge1$,
\[
 |H(x,0)|\le c_0\Lambda_0.
\]
Fix $T_0:=2+2(c_0+1)/\underline c$, where $\underline c$
is the coefficient in the lower bound of \eqref{rev:low:ht}.
We first consider the case
$\Lambda_0\ge\max\{1,2d_{T_0}/\underline c\}$. Then
\[
 \partial_tH(x,t)\ge \tfrac12\underline c\Lambda_0
\]
for any $x\in B_7$ and $|t|\le T_0$.
In particular,
\[
 \begin{aligned}
 H(x,T_0)&\ge
 \bigl(-c_0+\tfrac12\underline c T_0\bigr)\Lambda_0>0,\\
 H(x,-T_0)&\le
 \bigl(c_0-\tfrac12\underline c T_0\bigr)\Lambda_0<0.
 \end{aligned}
\]
Thus, for each $x\in B_7$, there is a unique $G(x)\in(-T_0,T_0)$
such that $H(x,G(x))=0$. The implicit function theorem and
\eqref{rev:low:spatial} give
\[
 |DG(x)|
 =\frac{|D_xH(x,G(x))|}{\partial_tH(x,G(x))}
 \le \frac{c_{T_0}(1+\Lambda_0)}
           {\underline c\Lambda_0/2}
 \le c
\]
for any $x\in B_7$.
Although $G$ depends on the exterior values of $v$, both its
supremum norm and its Lipschitz constant are bounded independently
of $\Lambda_0$. By McShane's extension theorem~\cite{McShane}, we extend $G$ to
$B_8$ with the same Lipschitz
constant and truncate the extension to $[-T_0,T_0]$. This makes the regional integral over $B_8$ well-defined and preserves
$H(x,G(x))=0$ on $B_7$.

\smallskip\noindent\emph{Construction of the barriers.}
Choose a fixed smooth function $0\le\psi\le1$ such that $\psi=0$
on $B_5$ and $\psi=1$ outside $B_{11/2}$. We set $M_1=T_0+2$ and,
for a constant $c_b>0$ to be fixed below,
\[
 W_+=G+M_1\psi+\frac{c_b}{\Lambda_0},
 \qquad
 W_-=G-M_1\psi-\frac{c_b}{\Lambda_0}.
\]
On $B_8\setminus B_{11/2}$, we have $\psi=1$, $|G|\le T_0$, and
$|v|\le1$, so that
\[
 W_-\le T_0-M_1=-2\le v\le2=-T_0+M_1\le W_+ .
\]
On $B_5$, we have $\psi=0$, and hence $W_\pm=G\pm c_b/\Lambda_0$.

For a Lipschitz function $W$ on $B_8$, we write
\[
 \mathcal L_{B_8}W(x):=\int_{B_8}
       \frac{A_p(W(x)-W(y))}{|x-y|^{n+sp}}\,dy .
\]
For the two barriers, we have
\[
 \begin{aligned}
 W_\pm(x)-W_\pm(y)
 &=\bigl(G(x)\pm M_1\psi(x)\pm c_b/\Lambda_0\bigr)
   -\bigl(G(y)\pm M_1\psi(y)\pm c_b/\Lambda_0\bigr)\\
 &=G(x)-G(y)\pm M_1\bigl(\psi(x)-\psi(y)\bigr),
 \end{aligned}
\]
i.e., $\mathcal L_{B_8}W_\pm=\mathcal L_{B_8}(G\pm M_1\psi)$.
By the Lipschitz bound for $G$, for all $x,y\in B_8$, we have
\[
 \begin{aligned}
 |W_\pm(x)-W_\pm(y)|
 &\le |G(x)-G(y)|+M_1|\psi(x)-\psi(y)|\le c|x-y|
 \end{aligned}
\]
for $c=c(n,p,s,N,M)$. Thus, for $x\in B_6$,
\[
 \begin{aligned}
 |\mathcal L_{B_8}W_\pm(x)|
 &\le c\int_{B_8}|x-y|^{p-1-n-sp}\,dy\\
 &\le c\int_0^{16} r^{p-2-sp}\,dr\le c_1 .
 \end{aligned}
\]
Since $sp<p-1$, the last integral is finite and
$c_1=c_1(n,p,s,N,M)$ is independent of $c_b$ and $\Lambda_0$.

We choose $c_b:=2(c_1+2)/\underline c$, so that
$\underline c c_b/2=c_1+2$, and set
\[
 T_1:=T_0+M_1+1,\qquad
 \Lambda_{\mathrm{crit}}:=
 \max\left\{c_b,\frac{2d_{T_1}}{\underline c}\right\}.
\]
This threshold depends only on $n$, $p$, $s$, $N$, and $M$.
Since $c_b>1$ and $d_{T_1}\ge d_{T_0}$, the condition
$\Lambda_0\ge\Lambda_{\mathrm{crit}}$ ensures that the bounds
used to construct $G$ hold. Under this condition,
\[
 |W_\pm(x)|\le T_0+M_1+\frac{c_b}{\Lambda_0}\le T_1
\]
for any $x\in B_8$
and, by \eqref{rev:low:ht},
\[
 \partial_tH(x,t)\ge\underline c\Lambda_0-d_{T_1}
            \ge\tfrac12\underline c\Lambda_0
\]
for any $x\in B_7$ and $|t|\le T_1$.
For $x\in B_6$, we have $H(x,G(x))=0$ and
$W_+(x)-G(x)=G(x)-W_-(x)=M_1\psi(x)+c_b/\Lambda_0$. Thus
\[
 \begin{aligned}
 H(x,W_+(x))
 &=\int_{G(x)}^{W_+(x)}\partial_tH(x,t)\,dt
 \ge \tfrac12\underline c\Lambda_0\,\frac{c_b}{\Lambda_0}
 =c_1+2,\\
 H(x,W_-(x))
 &=-\int_{W_-(x)}^{G(x)}\partial_tH(x,t)\,dt
 \le -\tfrac12\underline c\Lambda_0\,\frac{c_b}{\Lambda_0}
 =-c_1-2.
 \end{aligned}
\]
Combining these inequalities with $|\mathcal L_{B_8}W_\pm|\le c_1$,
we obtain the following pointwise inequalities on $B_6$:
\[
 \mathcal L_{B_8}W_+(x)+H(x,W_+(x))\ge 2,\qquad
 \mathcal L_{B_8}W_-(x)+H(x,W_-(x))\le-2.
\]

Let $0\le\varphi\in C_c^\infty(B_6)$, extended by zero to $B_8$. Since $A_p$ is odd, symmetry in $x$ and $y$ gives
\[
 \int_{B_6}\mathcal L_{B_8}W(x)\varphi(x)\,dx
 =\frac12\iint_{B_8\times B_8}
 \frac{A_p(W(x)-W(y))(\varphi(x)-\varphi(y))}
 {|x-y|^{n+sp}}\,dx\,dy .
\]
Multiplying the pointwise inequalities by $\varphi$ and integrating,
we obtain
\[
 \begin{aligned}
 &\frac12\iint_{B_8\times B_8}
 \frac{A_p(W(x)-W(y))(\varphi(x)-\varphi(y))}
 {|x-y|^{n+sp}}\,dx\,dy+\int_{B_6}H(x,W(x))\varphi(x)\,dx\\
 &\hspace{3em}
 \begin{cases}
 \displaystyle\ge 2\int_{B_6}\varphi\,dx\ge0,& W=W_+,\\[3pt]
 \displaystyle\le-2\int_{B_6}\varphi\,dx\le0,& W=W_- .
 \end{cases}
 \end{aligned}
\]
These are the weak supersolution and subsolution inequalities for
\eqref{rev:low:regional} in $B_6$.

\smallskip\noindent\emph{Comparison and the bound for the exterior term.}
Since $v,W_+\in W^{s,p}(B_8)$ and $v\le W_+$
on $B_8\setminus B_{11/2}$, we have
\[
 \varphi:=(v-W_+)_+\in W^{s,p}_0(B_6),
 \qquad
 \supp\varphi\subset\overline B_{11/2}\Subset B_6.
\]

Testing \eqref{rev:low:regional} with $\varphi$ and subtracting the weak
supersolution inequality for $W_+$, we obtain
\[
 \begin{aligned}
 0\ge{}&
 \frac12\iint_{B_8\times B_8}
 \frac{\bigl[A_p(v(x)-v(y))-A_p(W_+(x)-W_+(y))\bigr]
       (\varphi(x)-\varphi(y))}{|x-y|^{n+sp}}\,dx\,dy\\
 &+\int_{B_6}\bigl[H(x,v(x))-H(x,W_+(x))\bigr]\varphi(x)\,dx .
 \end{aligned}
\]
By the monotonicity of $A_p$ and $t\mapsto t_+$, we have
\[
 \begin{aligned}
 &\bigl[A_p(v(x)-v(y))-A_p(W_+(x)-W_+(y))\bigr](\varphi(x)-\varphi(y))\ge0.
 \end{aligned}
\]
Moreover, since $|v|\le T_1$ and $|W_+|\le T_1$, we obtain
\[
 \begin{aligned}
 &[H(x,v(x))-H(x,W_+(x))]\varphi(x)\\
 &\quad=\varphi(x)\int_{W_+(x)}^{v(x)}\partial_tH(x,t)\,dt\ge\tfrac12\underline c\Lambda_0
             (v(x)-W_+(x))_+^2.
 \end{aligned}
\]
It follows that
\[
 0\ge\frac{\underline c\Lambda_0}{2}\int_{B_6}(v-W_+)_+^2\,dx,
\]
and hence $v\le W_+$ a.e.\ in $B_6$.

For the lower bound, we subtract \eqref{rev:low:regional} from the
weak subsolution inequality for $W_-$, both tested with $\varphi=(W_--v)_+$.
As above, the double
integral is nonnegative, and on $\{W_->v\}$ we have
\[
 \bigl[H(x,W_-(x))-H(x,v(x))\bigr]\varphi(x)
 =\varphi(x)\int_{v(x)}^{W_-(x)}\partial_tH(x,t)\,dt
 \ge\tfrac12\underline c\Lambda_0\,\varphi(x)^2 .
\]
Thus $(W_--v)_+=0$ a.e.\ in $B_6$. Since $\psi=0$ on $B_5$, the
two comparisons give
\[
 |v(x)-G(x)|\le\frac{c_b}{\Lambda_0}
\]
for almost every $x\in B_5$.
We now use the upper bound for $\partial_tH$ in \eqref{rev:low:ht}.
Since $H(x,G(x))=0$, we have
\[
 \begin{aligned}
 |H(x,v(x))|
 &\le \sup_{|t|\le T_1}|\partial_tH(x,t)|\,|v(x)-G(x)|\le c_{T_1}(1+\Lambda_0)\frac{c_b}{\Lambda_0}
 \le c
 \end{aligned}
\]
for almost every $x\in B_5$.
This proves the desired bound for
$\Lambda_0\ge\Lambda_{\mathrm{crit}}$. For
$0\le\Lambda_0<\Lambda_{\mathrm{crit}}$, we use $|v|\le1$ and
\eqref{rev:low:spatial} directly to obtain
\[
 \|H(\cdot,v(\cdot))\|_{L^\infty(B_5)}
 \le c(1+\Lambda_{\mathrm{crit}}).
\]
Thus the bound is uniform over all $\Lambda_0\ge0$.

\smallskip\noindent\emph{The H\"older estimate.}
We have shown that the right-hand side of the equation for $v_{\mathrm{ext}}$ at the beginning of this step
satisfies $\|f\|_{L^\infty(B_5)}\le c(n,p,s,N,M)$.
Since $v_{\mathrm{ext}}=v$ on $B_4$, \eqref{eq:initial-forced} of
Lemma~\ref{lem:weak-holder} gives
\[
 [v]_{C^{0,\xi}(B_4)}
 \le c(n,p,s,\xi)\bigl(\|v_{\mathrm{ext}}\|_{L^\infty(\R^n)}
                  +\|f\|_{L^\infty(B_5)}^{1/(p-1)}\bigr).
\]
Therefore, for any $0<\xi<sp/(p-1)$,
\begin{equation}\label{rev:low:values}
 [v]_{C^{0,\xi}(B_4)}\le c_\xi,
\end{equation}
where $c_\xi$ depends only on $n$, $p$, $s$, $N$, $M$, and $\xi$.
For the application of Lemma~\ref{lem:regional-lip} in Step~3,
we fix an exponent $\xi$ satisfying
\begin{equation*}
 s<\xi<\frac{sp}{p-1}<1.
\end{equation*}
Such a choice is possible because $sp/(p-1)-s=s/(p-1)>0$
and $sp<p-1$.

\medskip\noindent\textit{Step 3. An interior Lipschitz estimate.}
By \eqref{rev:low:state}, we can choose $z\in B_{1/4}$ with $|v(z)|>b_0$. We take
$\rho_b\in(0,1/16)$ so small that
\[
 c_\xi \rho_b^\xi\le b_0/8,
\]
where $c_\xi$ is the constant in \eqref{rev:low:values}.
The sets $E_0=B_{\rho_b}$ and $E_1=B_{\rho_b}(z)$ are contained in $B_1$.
For any $y_0\in E_0$ and $y_1\in E_1$, we have
\[
 |v(y_0)|\le\frac{b_0}{8}\qquad\text{and}\qquad
 |v(y_1)-v(z)|\le\frac{b_0}{8}.
\]
It follows that
\[
 |v(y_1)-v(y_0)|
 \ge |v(z)|-|v(y_1)-v(z)|-|v(y_0)|
 > b_0-2\cdot\frac{b_0}{8}=\frac{3b_0}{4}.
\]
Set $\varrho_0=\rho_b/8$. Then
$|B_{4\varrho_0}|=2^{-n}|B_{\rho_b}|\le |B_{\rho_b}|/2$.
Fix $x_*\in B_2$. For $x\in B_{2\varrho_0}(x_*)$ and $t\in\R$, define
\[
 F(x,t)=H(x,t)+\int_{B_8\setminus B_{4\varrho_0}(x_*)}
 \frac{A_p(t-v(y))}{|x-y|^{n+sp}}\,dy.
\]
For each $t\in\R$, there exists $i\in\{0,1\}$ such that
\[
 |t-v(y)|\ge\frac{3b_0}{8}
\]
for any $y\in E_i$.
Indeed, if $|t-v(y_0)|<3b_0/8$ for some $y_0\in E_0$, then, for every
$y_1\in E_1$,
\[
 |t-v(y_1)|\ge |v(y_1)-v(y_0)|-|t-v(y_0)|
 >\frac{3b_0}{4}-\frac{3b_0}{8}=\frac{3b_0}{8}.
\]
For this choice of $i$, we have
\[
 |E_i\setminus B_{4\varrho_0}(x_*)|\ge |B_{\rho_b}|/2.
\]
Since $|x-y|\le4$ for $x\in B_{2\varrho_0}(x_*)$ and $y\in E_i$,
restricting the integral for $\partial_tF$ to $E_i\setminus B_{4\varrho_0}(x_*)$ gives
\begin{equation}\label{rev:low:separated-coercivity}
 \partial_tF(x,t)
 \ge(p-1)(3b_0/8)^{p-2}4^{-n-sp}|B_{\rho_b}|/2=:\kappa>0.
\end{equation}
For $x\in B_{2\varrho_0}(x_*)$ and $y\notin B_{4\varrho_0}(x_*)$,
we have $|x-y|\ge2\varrho_0$. Thus $F$ and $D_xF$ are continuous
on $B_{2\varrho_0}(x_*)\times[-2,2]$, and
\eqref{rev:low:ht} and \eqref{rev:low:spatial} give there
\[
 \partial_tF(x,t)\ge\underline c\Lambda_0-d_2,\qquad
 |F(x,t)|+|D_xF(x,t)|\le c_{\varrho_0}(1+\Lambda_0).
\]
Set
\[
 \Lambda_*=\max\{1,2d_2/\underline c\},\qquad
 \lambda_*=\min\{\underline c/4,\kappa/(1+\Lambda_*)\}.
\]
For $\Lambda_0\ge\Lambda_*$, we have
$\underline c\Lambda_0-d_2\ge\underline c\Lambda_0/2
\ge\underline c(1+\Lambda_0)/4$.
For $\Lambda_0<\Lambda_*$, we use \eqref{rev:low:separated-coercivity}.
Thus, for every $\Lambda_0\ge0$, on $B_{2\varrho_0}(x_*)\times[-2,2]$
we have
\begin{equation}\label{rev:low:localF}
 \left\{
 \begin{aligned}
 &|F(x,t)|+|D_xF(x,t)|\le c_{\varrho_0}(1+\Lambda_0),\\
 &\partial_tF(x,t)\ge\max\{\lambda_*(1+\Lambda_0),\kappa\}.
 \end{aligned}
 \right.
\end{equation}

For $\varphi\in W^{s,p}_0(B_{2\varrho_0}(x_*))$, splitting
\eqref{rev:low:regional} at $B_{4\varrho_0}(x_*)$ gives
\eqref{reglip:weak} with $B_{4\varrho_0}(x_*)$ and $B_{2\varrho_0}(x_*)$ in place of $B_{4r}$ and $B_{2r}$. Integrating the lower bound in
\eqref{rev:low:localF} between $t$ and $t'$ yields
\[
 (F(x,t)-F(x,t'))(t-t')
 \ge\lambda_*(1+\Lambda_0)|t-t'|^2
\]
for any $t,t'\in[-1,1]$.
Since $B_{4\varrho_0}(x_*)\subset B_4$, we have
$\|v\|_{L^\infty(B_{4\varrho_0}(x_*))}\le1$ and, by
\eqref{rev:low:values},
\[
 [v]_{C^{0,\xi}(B_{4\varrho_0}(x_*))}
 \le [v]_{C^{0,\xi}(B_4)}\le c_\xi
\]
uniformly in $x_*$ and $\Lambda_0$.
Taking $c_{\varrho_0}\ge1$, we apply Lemma~\ref{lem:regional-lip}
at $x_*$ with
\[
 r=\varrho_0,\qquad
 \Lambda=c_{\varrho_0}(1+\Lambda_0),\qquad\text{and}\qquad
 \lambda=\lambda_*/c_{\varrho_0}.
\]
As the constant in Lemma~\ref{lem:regional-lip} is independent of
$\Lambda$, we obtain $\|Dv\|_{L^\infty(B_{\varrho_0}(x_*))}\le c$
uniformly in $x_*$ and $\Lambda_0$. A finite covering of $\overline B_{3/2}$
by these balls yields
\begin{equation*}\label{rev:low:lip}
 \|Dv\|_{L^\infty(B_{3/2})}\le L
\end{equation*}
for some $L=L(n,p,s,N,M,b_0)$.
\end{proof}

\begin{proof}[Proof of Theorem~\ref{thm:thm:main-lip} when $n\ge2$ and $sp\le p-2$]
We apply Theorem~\ref{common:iteration} with $\alpha=0$.
Choose the least integer $N\ge2$ such that
\[
 N-1+sp-p+2>0.
\]
Let $M=M_0(n,p,s,N,0)$ be the constant from that theorem, and let
$v\in W^{s,p}_{\rm loc}(B_{16})\cap L^{p-1}_{sp}(\R^n)$
be a local weak solution of \eqref{eq:equation} in $B_{16}$
satisfying \eqref{common:unit}. If $\sup_{B_{1/4}}|v|>1/64$, then
Lemma~\ref{low:lip-stop} with $b_0=1/64$ gives
\[
 \|Dv\|_{L^\infty(B_{3/2})}\le c(n,p,s).
\]
Since $v(0)=0$, we obtain
\[
 |v(y)|\le\|Dv\|_{L^\infty(B_{3/2})}|y|
 \le c(n,p,s)|y|
\]
for any $y\in B_1$.
Thus \eqref{common:test} holds with $\alpha=0$ and $P=0$, and
Theorem~\ref{common:iteration} yields \eqref{pl:eq:main-lip}.
\end{proof}

\subsection{Towards the H\"older estimate for the gradient}\label{subsec:nonpositive-weak-c1}

To prove Theorem~\ref{thm:uniform}, we seek a H\"older estimate for
$D_hu$ that is independent of $h$. We use the translation formula
in Subsection~\ref{subsec:weak-finite-differences}. The short-range
interaction gives a linear nonlocal operator, and the exterior
integral gives both a source term and a zeroth-order coefficient.

Fix $x_*\in\Omega$, $0<r<R$, and $\ell>0$ such that
$B_{R+2\ell}(x_*)\Subset\Omega$. Let
$u\in W^{s,p}_{\rm loc}(\Omega)\cap L^{p-1}_{sp}(\R^n)$ be a local
weak solution of \eqref{eq:equation} in $\Omega$.
Suppose that $u$ is $L$-Lipschitz on $B_{R+2\ell}(x_*)$.
Choose a radial $\chi\in C_c^\infty(B_\ell)$ with $0\le\chi\le1$
and $\chi=1$ near the origin. For $x\in B_R(x_*)$ and $t\in\R$, set
\begin{equation}\label{lowfd:exterior}
 F(x,t):=\int_{\R^n}
 \frac{A_p(t-u(y))(1-\chi(x-y))}{|x-y|^{n+sp}}\,dy .
\end{equation}
By symmetry, for every $\varphi\in W^{s,p}_0(B_R(x_*))$, \eqref{eq:weak} becomes
\[
 \frac12\iint
 \frac{\chi(x-y)A_p(u(x)-u(y))}{|x-y|^{n+sp}}
 (\varphi(x)-\varphi(y))\,dx\,dy
 +\int_{B_R(x_*)}F(x,u(x))\varphi(x)\,dx=0 .
\]

Fix a coordinate direction $e_i$ and choose $h$ such that
\[
 0<|h|<\min\{\ell,R-r\}.
\]
Then $B_r(x_*)+t h e_i\subset B_R(x_*)$ for any $t\in[0,1]$.
As in \eqref{def:Dhu} and \eqref{def:uh}, we write $w_h(x)=w(x+he_i)$ and $D_hw=(w_h-w)/h$.
By McShane's extension theorem~\cite{McShane}, the function $U$ defined for any $x\in\R^n$ by
\[
 U(x)=\inf_{y\in B_{R+2\ell}(x_*)}\bigl(u(y)+L|x-y|\bigr)
\]
is $L$-Lipschitz and agrees with $u$ on $B_{R+2\ell}(x_*)$.
For $0\le t\le1$, we write
$U_{t,h}=(1-t)U+t U_h$.
For $\varphi\in W^{s,p}_0(B_r(x_*))$, the integrand of the short-range term vanishes unless $|x-y|<\ell$ and at least one
of $x,y$ belongs to $\overline{B_r(x_*)}$. Thus $U=u$ at $x$, $y$,
$x+he_i$, and $y+he_i$ in that term. In \eqref{lowfd:exterior},
we keep the original $u(y)$.

The coefficients in
\eqref{fd:translation-coefficients} take the form
\begin{equation}\label{lowfd:kernel}
\begin{aligned}
 \mathcal L_{\chi,h}(x,y)
 &:=\chi(x-y)\mathcal A_h(x,y)K(x,y),\\
 \mathcal A_h(x,y)
 &:=(p-1)\int_0^1|U_{t,h}(x)-U_{t,h}(y)|^{p-2}\,dt,\\
 \mathcal B_h(x)
 &:=\int_0^1\partial_tF(x+he_i,U_{t,h}(x))\,dt,\qquad\text{and}\\
 \mathcal F_h(x)
 &:=\int_0^1D_xF(x+the_i,u(x))\cdot e_i\,dt .
\end{aligned}
\end{equation}
Indeed, splitting the difference at $F(x+he_i,u(x))$ gives
\[
 \frac{F(x+he_i,u_h(x))-F(x,u(x))}{h}
 =\mathcal B_h(x)D_hu(x)+\mathcal F_h(x).
\]
Using the bilinear form $\mathcal E_{\mathcal K}$ defined in
Subsection~\ref{subsec:weak-linear-inputs} with $\mathcal K=\mathcal L_{\chi,h}$,
we can write \eqref{fd:translation-linear} as
\begin{equation}\label{lowfd:equation}
 \mathcal E_{\mathcal L_{\chi,h}}(D_hU,\varphi)
 +\int_{B_r(x_*)}\mathcal B_h D_hU\,\varphi\,dx
 =-\int_{B_r(x_*)}\mathcal F_h\varphi\,dx
\end{equation}
for every $\varphi\in W^{s,p}_0(B_r(x_*))$. For fixed $h\ne0$,
$D_hU$ is bounded and Lipschitz.

For the regional equation \eqref{rev:low:regional} on $B_8$, we keep
the term $H$ already present there and add the part of the integral
over $B_8$ with weight $1-\chi$. Thus the same calculation applies with
\[
 F(x,t)=H(x,t)+\int_{B_8}
 \frac{A_p(t-v(y))(1-\chi(x-y))}{|x-y|^{n+sp}}\,dy ,
\]
provided the test function and its translate are supported in
$B_{8-\ell}$ and $0<\ell<8$.

In the rest of this subsection, let $U$ be any $L$-Lipschitz function on $\R^n$,
and fix $h\ne0$ and a coordinate direction $e_i$.
For a cutoff function $\chi$ as above, each $U_{t,h}$ is
$L$-Lipschitz, so \eqref{lowfd:kernel} gives, for $x\ne y$,
\begin{equation}\label{eq:reaction-kernel-upper}
 0\le\mathcal L_{\chi,h}(x,y)
 \le(p-1)L^{p-2}\chi(x-y)|x-y|^{-n+\beta}.
\end{equation}
For any Lipschitz function $w$ on $\R^n$, symmetry gives
\[
 \begin{aligned}
 |\mathcal E_{\mathcal L_{\chi,h}}(w,\varphi)|
 &\le (p-1)L^{p-2}[w]_{\Lip(\R^n)}
 \|\varphi\|_{L^1(\R^n)}
 \int_{B_\ell}|z|^{1-n+\beta}\,dz\\
 &\le c(n,p)L^{p-2}\ell^{1+\beta}[w]_{\Lip(\R^n)}
 \|\varphi\|_{L^1(\R^n)}.
 \end{aligned}
\]
Thus, by continuity in $L^1$, the weak identities below with locally
bounded lower-order terms hold for compactly supported Lipschitz
test functions in the same open set.
We also use, for $a,b\in\R$ with $|a|+|b|>0$,
\begin{equation}\label{eq:reaction-scalar-power}
 \bigl||a|^{p-2}-|b|^{p-2}\bigr|
 \le c(p)(|a|+|b|)^{p-2-\nu}|a-b|^\nu.
\end{equation}
This follows from subadditivity for $2<p\le3$ and from the mean
value theorem for $p>3$. For $a=b=0$, both sides are understood to be zero.

\begin{lemma}\label{lem:reaction-global}
Let $n\ge2$, $p>2$, $0<s<1$, $sp\le p-2$, and $0<\alpha<\nu$.
Let $\ell>0$, and let $\chi\in C_c^\infty(B_\ell)$ be radial,
with $0\le\chi\le1$ and $\chi=1$ near the origin.
For a fixed coordinate direction $e_i$, a scalar $h\ne0$, and an
$L$-Lipschitz function $U$ on $\R^n$, define $\mathcal L_{\chi,h}$
by \eqref{lowfd:kernel}.
There exists $c_*=c_*(n,p,\alpha)>0$, independent of $h$ and $\ell$,
with the following property. Suppose that
$\mathcal B,g\in C^{0,\alpha}(\R^n)\cap L^\infty(\R^n)$ and
\begin{equation}\label{eq:reaction-domination}
 \mathcal B\ge \kappa_0>0,\qquad \kappa_0\ge2c_*L^{p-2}\ell^\beta.
\end{equation}
Let $w\in C^{0,1}_c(\R^n)$ be a weak solution of
\begin{equation}\label{eq:reaction-global-equation}
 \mathcal E_{\mathcal L_{\chi,h}}(w,\varphi)
 +\int_{\R^n}\mathcal B w\varphi\,dx=\int_{\R^n}g\varphi\,dx
\end{equation}
for every $\varphi\in C_c^\infty(\R^n)$. Then
\begin{equation}\label{eq:reaction-global-sup}
 \|w\|_{L^\infty(\R^n)}
 \le\kappa_0^{-1}\|g\|_{L^\infty(\R^n)},
\end{equation}
\begin{equation}\label{eq:reaction-global-holder}
 [w]_{C^{0,\alpha}(\R^n)}
 \le\frac2{\kappa_0}
 \left([g]_{C^{0,\alpha}(\R^n)}
       +[\mathcal B]_{C^{0,\alpha}(\R^n)}
                     \|w\|_{L^\infty(\R^n)}\right).
\end{equation}
In particular, these bounds do not depend on the Lipschitz constant
of $w$.
\end{lemma}

\begin{proof}
\noindent\textit{Step 1. The supremum estimate.}
Set
\[
 k=\frac{\|g\|_{L^\infty(\R^n)}}{\kappa_0},
 \qquad \varphi=(w-k)_+\in C_c^{0,1}(\R^n)\cap W^{s,p}_0(B_R),
\]
where $R>0$ is chosen so that $\supp w\Subset B_R$.
Since $k\ge0$, we have $\supp\varphi\subset\supp w$.

By monotonicity of $t\mapsto(t-k)_+$, we have
\[
 (w(x)-w(y))
 \bigl((w(x)-k)_+-(w(y)-k)_+\bigr)\ge0
\]
for any $x,y\in\R^n$.
Since $\mathcal L_{\chi,h}\ge0$, it follows that
$\mathcal E_{\mathcal L_{\chi,h}}(w,\varphi)\ge0$. On the set
$\{\varphi>0\}$, we have $w=k+\varphi>0$, and hence
\[
 \mathcal B(x)w(x)-g(x)
 \ge \kappa_0(k+\varphi(x))-\|g\|_\infty
 =\kappa_0\varphi(x).
\]
Testing \eqref{eq:reaction-global-equation} with $\varphi$ thus gives
\[
 0=\mathcal E_{\mathcal L_{\chi,h}}(w,\varphi)
   +\int_{\R^n}(\mathcal B w-g)\varphi\,dx
 \ge \kappa_0\int_{\R^n}\varphi^2\,dx.
\]
Consequently, $w\le k$. Applying the same argument to $-w$, which
satisfies \eqref{eq:reaction-global-equation} with $-g$ in place of $g$, we obtain $-w\le k$. This proves
\eqref{eq:reaction-global-sup}. Note that this argument uses only the boundedness of $g$.

\medskip\noindent\textit{Step 2. Translation of the kernel.}
Let $z\in\R^n$. For $x,y\in\R^n$ and $t\in[0,1]$, we have
\[
 |U_{t,h}(x+z)-U_{t,h}(y+z)-U_{t,h}(x)+U_{t,h}(y)|
 \le2L\min\{|z|,|x-y|\}.
\]
Since both $|U_{t,h}(x+z)-U_{t,h}(y+z)|$ and $|U_{t,h}(x)-U_{t,h}(y)|$ are at most
$L|x-y|$, \eqref{eq:reaction-scalar-power} gives, for $x\ne y$,
\[
\begin{aligned}
 &\bigl||U_{t,h}(x+z)-U_{t,h}(y+z)|^{p-2}
             -|U_{t,h}(x)-U_{t,h}(y)|^{p-2}\bigr|\\
 &\qquad\le c(p)(L|x-y|)^{p-2-\nu}
                     \bigl(L\min\{|z|,|x-y|\}\bigr)^\nu\\
 &\qquad=c(p)L^{p-2}|x-y|^{p-2}
                     \min\{1,(|z|/|x-y|)^\nu\}.
\end{aligned}
\]
Integrating in $t$, multiplying by
$(p-1)\chi(x-y)|x-y|^{-n-sp}$, and using $|x-y|^\beta\le\ell^\beta$
on the support of $\chi$, we obtain
\begin{equation}\label{eq:reaction-coefficient-translation}
 |\mathcal L_{\chi,h}(x+z,y+z)-\mathcal L_{\chi,h}(x,y)|
 \le cL^{p-2}\ell^\beta
 \frac{\min\{1,(|z|/|x-y|)^\nu\}\chi(x-y)}{|x-y|^n}.
\end{equation}
Testing \eqref{eq:reaction-global-equation} with
$\varphi(\cdot-z)$, translating both integration variables, and
subtracting \eqref{eq:reaction-global-equation}, we see that
$w(\cdot+z)-w$ satisfies
\begin{equation}\label{eq:reaction-difference-source}
 \mathcal E_{\mathcal L_{\chi,h}}(w(\cdot+z)-w,\varphi)
 +\int_{\R^n}\mathcal B\, (w(\cdot+z)-w)\varphi\,dx
 =\int_{\R^n}f_z\varphi\,dx
\end{equation}
for every $\varphi\in C_c^\infty(\R^n)$, where
\[
\begin{aligned}
 f_z(x)&:=g(x+z)-g(x)-[\mathcal B(x+z)-\mathcal B(x)]w(x+z)-\mathcal K_z(x),\\
 \mathcal K_z(x)&:=\int
 [\mathcal L_{\chi,h}(x+z,y+z)-\mathcal L_{\chi,h}(x,y)][w(x+z)-w(y+z)]\,dy.
\end{aligned}
\]
These integrals converge absolutely by \eqref{eq:reaction-kernel-upper}.
Note that $[w]_{C^{0,\alpha}(\R^n)}<\infty$, since $w$ is bounded and Lipschitz. For $0<|z|<\ell$, splitting
the radial integral at $|z|$, we have
\[
\begin{aligned}
 \int_0^\ell\min\{1,(|z|/\varrho)^\nu\}\varrho^{\alpha-1}\,d\varrho
 &=\int_0^{|z|}\varrho^{\alpha-1}\,d\varrho
       +|z|^\nu\int_{|z|}^\ell\varrho^{\alpha-\nu-1}\,d\varrho\\
 &=|z|^\alpha\left(\frac1\alpha+
           \frac{1-(|z|/\ell)^{\nu-\alpha}}{\nu-\alpha}\right)
 \le |z|^\alpha\left(\frac1\alpha+\frac1{\nu-\alpha}\right).
\end{aligned}
\]
For $|z|\ge\ell$, the integral equals $\ell^\alpha/\alpha
\le |z|^\alpha/\alpha$. Thus \eqref{eq:reaction-coefficient-translation}
and $|w(x+z)-w(y+z)|\le[w]_{C^{0,\alpha}}|x-y|^\alpha$ give, for all $z\ne0$,
\begin{equation}\label{eq:reaction-commutator}
\begin{aligned}
 \|\mathcal K_z\|_\infty
 &\le c(n,p)L^{p-2}\ell^\beta[w]_{C^{0,\alpha}}
       \int_0^\ell\min\{1,(|z|/\varrho)^\nu\}
                          \varrho^{\alpha-1}\,d\varrho\\
 &\le c_*L^{p-2}\ell^\beta[w]_{C^{0,\alpha}}|z|^\alpha.
\end{aligned}
\end{equation}
where the norm and the seminorm are taken on $\R^n$ and
\[
 c_*=c(n,p)\left(\frac1\alpha+\frac1{\nu-\alpha}\right).
\]

\medskip\noindent\textit{Step 3. Absorption.}
Fix $z\in\R^n\setminus\{0\}$. The function $w(\cdot+z)-w$ is Lipschitz with compact support, and it satisfies \eqref{eq:reaction-difference-source}.
The H\"older bounds for $g$ and $\mathcal B$, together with
\eqref{eq:reaction-commutator}, give
\[
 \|f_z\|_\infty
 \le \left([g]_{C^{0,\alpha}}
       +[\mathcal B]_{C^{0,\alpha}}\|w\|_\infty
       +c_*L^{p-2}\ell^\beta
          [w]_{C^{0,\alpha}(\R^n)}\right)|z|^\alpha.
\]

Applying the argument in Step~1 to \eqref{eq:reaction-difference-source}, we obtain
\[
 \begin{aligned}
 \kappa_0\|w(\cdot+z)-w\|_\infty
 &\le \|f_z\|_\infty\\
 &\le \left([g]_{C^{0,\alpha}}
       +[\mathcal B]_{C^{0,\alpha}}\|w\|_\infty
       +c_*L^{p-2}\ell^\beta
          [w]_{C^{0,\alpha}(\R^n)}\right)|z|^\alpha.
 \end{aligned}
\]
We divide by $|z|^\alpha$ and take the supremum over $z\ne0$.
Moving the last term to the left-hand side and using \eqref{eq:reaction-domination}, we obtain
\[
\begin{aligned}
 \frac{\kappa_0}{2}[w]_{C^{0,\alpha}}
 &\le(\kappa_0-c_*L^{p-2}\ell^\beta)[w]_{C^{0,\alpha}}\le [g]_{C^{0,\alpha}}+[\mathcal B]_{C^{0,\alpha}}\|w\|_\infty.
\end{aligned}
\]
This proves \eqref{eq:reaction-global-holder}.
\end{proof}

\begin{remark}
At $\beta=0$ and $\alpha=\nu$, the same radial integral equals
$|z|^\nu(\nu^{-1}+\log(\ell/|z|))$ for $0<|z|<\ell$.
After division by $|z|^\nu$, this bound is unbounded as $|z|\to0$.
Lemma~\ref{low:endpoint} will use the continuity of the gradient
obtained in Lemma~\ref{low:stop} to estimate this kernel variation. 
\end{remark}

To obtain an interior estimate, we apply Lemma~\ref{lem:reaction-global}
to the solution multiplied by a cutoff function.

\begin{lemma}\label{lem:reaction-local}
Let $n\ge2$, $p>2$, $0<s<1$, $sp\le p-2$, and $0<\alpha<\nu$.
Let $\mathcal L_{\chi,h}$ and $c_*$ be as in
Lemma~\ref{lem:reaction-global}, with $0<\ell\le1$.
Fix $x_*\in\R^n$ and $R>0$, and write $B_r=B_r(x_*)$.
Suppose that $\mathcal B,F\in C^{0,\alpha}_{\rm loc}(B_{3R})$ satisfy
\[
 \mathcal B\ge\kappa_0>0\quad\text{in }B_{3R}
 \qquad\text{and}\qquad
 \kappa_0\ge2c_*L^{p-2}\ell^\beta.
\]
Let
\[
 v\in L^\infty(B_{3R+\ell})\cap C^{0,1}_{\rm loc}(B_{3R+\ell})
\]
be a weak solution of
\[
 \mathcal E_{\mathcal L_{\chi,h}}(v,\varphi)
 +\int_{B_{3R}}\mathcal B v\varphi\,dx
 =\int_{B_{3R}}F\varphi\,dx
\]
for any $\varphi\in C_c^\infty(B_{3R})$.
Then
\[
 [v]_{C^{0,\alpha}(B_R)}\le \frac{c}{\kappa_0}\left(
 \|F\|_{C^{0,\alpha}(B_{2R})}
 +\bigl(\|\mathcal B\|_{C^{0,\alpha}(B_{2R})}+L^{p-2}\bigr)
 \|v\|_{L^\infty(B_{3R+\ell})}\right),
\]
where $c=c(n,p,s,\alpha,R,\chi)$.
\end{lemma}

\begin{proof}
\noindent\textit{Step 1. Localization.}
Choose $\eta\in C_c^\infty(B_{3R/2})$ with $0\le\eta\le1$,
$\eta=1$ on $B_R$, and $\|D\eta\|_\infty\le c(n)/R$.
Extending $v$ by zero outside $B_{3R+\ell}$, we set
\[
 w=\eta v\in C_c^{0,1}(\R^n).
\]
Note that
\[
 \supp\eta+B_\ell(0)\subset B_{3R/2+\ell}\subset B_{3R+\ell}.
\]

To extend the zeroth-order coefficient, we choose
$\zeta\in C_c^\infty(B_{2R})$ with $0\le\zeta\le1$,
$\zeta=1$ on $B_{3R/2}$, and $\|D\zeta\|_\infty\le c(n)/R$, and define
\[
 \mathcal B_{\rm ext}(x)=
 \begin{cases}
  \kappa_0+\zeta(x)\bigl(\mathcal B(x)-\kappa_0\bigr),
       &x\in B_{2R},\\
  \kappa_0, &x\notin B_{2R}.
 \end{cases}
\]
Then $\mathcal B_{\rm ext}=\mathcal B$ on $\supp\eta$,
$\mathcal B_{\rm ext}\ge\kappa_0$ on $\R^n$, and
\[
 [\mathcal B_{\rm ext}]_{C^{0,\alpha}(\R^n)}
 \le c(n,\alpha,R)\|\mathcal B\|_{C^{0,\alpha}(B_{2R})},
\]
since $0\le\mathcal B-\kappa_0\le\mathcal B$ on $B_{2R}$.

Fix $\varphi\in C_c^\infty(\R^n)$. Since
$\eta\varphi\in C_c^\infty(B_{2R})$, the weak equation for
$v$ gives
\[
 \mathcal E_{\mathcal L_{\chi,h}}(v,\eta\varphi)
 +\int_{\R^n}\mathcal B_{\rm ext}w\varphi\,dx
 =\int_{\R^n}\eta F\varphi\,dx,
\]
where $\eta F$ is extended by zero outside $B_{2R}$.
To replace $\mathcal E_{\mathcal L_{\chi,h}}(v,\eta\varphi)$ by
$\mathcal E_{\mathcal L_{\chi,h}}(w,\varphi)$, we observe that
\[
\begin{aligned}
 &\bigl(\eta(x)v(x)-\eta(y)v(y)\bigr)
                         \bigl(\varphi(x)-\varphi(y)\bigr)
 -\bigl(v(x)-v(y)\bigr)
              \bigl(\eta(x)\varphi(x)-\eta(y)\varphi(y)\bigr)\\
 &=\bigl(\eta(x)-\eta(y)\bigr)
              \bigl(v(y)\varphi(x)-v(x)\varphi(y)\bigr).
\end{aligned}
\]
Multiplying this identity by $\tfrac12\mathcal L_{\chi,h}(x,y)$,
integrating over $\R^n\times\R^n$, and using the symmetry
of $\mathcal L_{\chi,h}$, we obtain
\[
\begin{aligned}
 \mathcal E_{\mathcal L_{\chi,h}}(w,\varphi)
       -\mathcal E_{\mathcal L_{\chi,h}}(v,\eta\varphi)
  =\int_{\R^n}\varphi(x)
    \int_{\R^n}
       \bigl(\eta(x)-\eta(y)\bigr)v(y)
       \mathcal L_{\chi,h}(x,y)\,dy\,dx .
\end{aligned}
\]
Since $|U_{t,h}(x)-U_{t,h}(y)|\le L|x-y|$ and $p-2-sp=\beta$, \eqref{eq:reaction-kernel-upper} gives
\[
 |\eta(x)-\eta(y)|\mathcal L_{\chi,h}(x,y)
 \le (p-1)L^{p-2}\|D\eta\|_\infty
      |x-y|^{1-n+\beta}\mathbf 1_{\{|x-y|<\ell\}} .
\]
The right-hand side is integrable in $y$ uniformly in $x$. As $v$ is bounded and $\varphi$
has compact support, the integrals above converge absolutely.
Therefore, for every $\varphi\in C_c^\infty(\R^n)$, we obtain
\begin{equation}\label{eq:reaction-localized}
\begin{aligned}
 \mathcal E_{\mathcal L_{\chi,h}}(w,\varphi)
 +\int_{\R^n}\mathcal B_{\rm ext}w\varphi\,dx
 &=\int_{\R^n}(\eta F+\mathcal R)\varphi\,dx,\\
 \mathcal R(x)
 &:=\int_{\R^n}
       \bigl(\eta(x)-\eta(y)\bigr)v(y)
       \mathcal L_{\chi,h}(x,y)\,dy .
\end{aligned}
\end{equation}

\medskip\noindent\textit{Step 2. The cutoff term.}
The preceding bound gives
\[
 \|\mathcal R\|_{L^\infty(\R^n)}
 \le cL^{p-2}\|v\|_{L^\infty(B_{3R+\ell})}
       \|D\eta\|_\infty\int_0^\ell \rho^\beta\,d\rho
 \le cL^{p-2}\|v\|_{L^\infty(B_{3R+\ell})}\ell,
\]
where we used $\ell\le1$. We next estimate the H\"older seminorm of $\mathcal R$. Fix $x,x'\in\R^n$ with
$0<|x-x'|<\ell/4$. The absolute values of the contributions of the set
$B_{2|x-x'|}(x)\cup B_{2|x-x'|}(x')$ to $\mathcal R(x)$ and $\mathcal R(x')$ are at most
\begin{equation}\label{eq:reaction-cutoff-near}
 cL^{p-2}\|v\|_{L^\infty(B_{3R+\ell})}
       \|D\eta\|_\infty\int_0^{3|x-x'|}\rho^\beta\,d\rho
 \le cL^{p-2}\|v\|_{L^\infty(B_{3R+\ell})}|x-x'|^\alpha .
\end{equation}

Let $y\notin B_{2|x-x'|}(x)\cup B_{2|x-x'|}(x')$. Then
$|x-y|/2\le|x'-y|\le3|x-y|/2$, and we may assume $|x-y|<2\ell$, since otherwise
$\chi(x-y)=\chi(x'-y)=0$.
Recall that $\mathcal L_{\chi,h}(x,y)=\chi(x-y)\mathcal A_h(x,y)K(x,y)$ and $\mathcal A_h(x,y)\le (p-1)(L|x-y|)^{p-2}$.
We apply \eqref{eq:reaction-scalar-power} with $a=U_{t,h}(x')-U_{t,h}(y)$ and $b=U_{t,h}(x)-U_{t,h}(y)$, for which
$|a|+|b|\le 3L|x-y|$ and $|a-b|\le L|x-x'|$. Integrating in $t$, we obtain
\[
 |\mathcal A_h(x',y)-\mathcal A_h(x,y)|\le cL^{p-2}|x-y|^{p-2-\nu}|x-x'|^\nu .
\]
Moreover, since $|z|\ge|x-y|/2$ for every $z$ on the
segment from $x-y$ to $x'-y$ and $|x-y|<2\ell\le2$, the mean value theorem gives
\[
\begin{aligned}
 |\chi(x'-y)K(x',y)-\chi(x-y)K(x,y)|
 &\le c\left(\frac{\|D\chi\|_\infty}{|x-y|^{n+sp}}
       +\frac{1}{|x-y|^{n+sp+1}}\right)|x-x'|\\
 &\le \frac{c_\chi|x-x'|}{|x-y|^{n+sp+1}}.
\end{aligned}
\]
Combining these two estimates and using $\beta=p-2-sp$, we obtain
\begin{equation*}
\begin{aligned}
 |\mathcal L_{\chi,h}(x',y)-\mathcal L_{\chi,h}(x,y)|
 &\le \frac{c_\chi L^{p-2}}{|x-y|^{n-\beta}}
       \left(\left(\frac{|x-x'|}{|x-y|}\right)^\nu
                        +\frac{|x-x'|}{|x-y|}\right)\\
 &\le \frac{c_\chi L^{p-2}|x-x'|^\alpha}{|x-y|^{n+\alpha}}.
\end{aligned}
\end{equation*}
In the last inequality, we used $|x-x'|/|x-y|\le1/2$, $\alpha<\nu\le1$,
and $|x-y|^\beta\le2^{p-2}$. It follows that
\[
\begin{aligned}
 &\left|(\eta(x')-\eta(y))\mathcal L_{\chi,h}(x',y)
         -(\eta(x)-\eta(y))\mathcal L_{\chi,h}(x,y)\right|\\
 &\quad\le |\eta(x')-\eta(x)|\mathcal L_{\chi,h}(x',y)
      +|\eta(x)-\eta(y)|
         |\mathcal L_{\chi,h}(x',y)-\mathcal L_{\chi,h}(x,y)|\\
 &\quad\le cL^{p-2}\|D\eta\|_\infty
                 |x-x'|^\alpha |x-y|^{1-n-\alpha},
\end{aligned}
\]
where we used $|x-x'|\le|x-x'|^\alpha |x-y|^{1-\alpha}$
in the first term. Integrating in $y$ and adding
\eqref{eq:reaction-cutoff-near}, we have
\begin{equation*}
\begin{aligned}
 |\mathcal R(x')-\mathcal R(x)|
 &\le cL^{p-2}\|v\|_{L^\infty(B_{3R+\ell})}
       |x-x'|^\alpha
       \left(1+\int_{2|x-x'|}^{2\ell}\rho^{-\alpha}\,d\rho\right)\\
 &\le cL^{p-2}\|v\|_{L^\infty(B_{3R+\ell})}
       |x-x'|^\alpha,
\end{aligned}
\end{equation*}
since $\alpha<1$ and $\ell\le1$. For $|x-x'|\ge\ell/4$, the
same bound follows from the supremum estimate and
$\ell\le\ell^\alpha\le4^\alpha|x-x'|^\alpha$. Thus
\[
 \|\mathcal R\|_{C^{0,\alpha}(\R^n)}
 \le cL^{p-2}\|v\|_{L^\infty(B_{3R+\ell})}.
\]

\medskip\noindent\textit{Step 3. The interior estimate.}
Since $\supp\eta\Subset B_{2R}$, the zero extension
of $\eta F$ satisfies
\[
 \|\eta F\|_{C^{0,\alpha}(\R^n)}
 \le c\|F\|_{C^{0,\alpha}(B_{2R})}.
\]
Hence $\eta F+\mathcal R\in C^{0,\alpha}(\R^n)\cap L^\infty(\R^n)$. Moreover,
$\mathcal B_{\rm ext}\ge\kappa_0\ge2c_*L^{p-2}\ell^\beta$.
Applying \eqref{eq:reaction-global-holder} to \eqref{eq:reaction-localized}
and using $w=v$ on $B_R$, we obtain
\[
 \begin{aligned}
 [v]_{C^{0,\alpha}(B_R)}
 &\le \frac{2}{\kappa_0}\left(
 [\eta F+\mathcal R]_{C^{0,\alpha}(\R^n)}
 +[\mathcal B_{\rm ext}]_{C^{0,\alpha}(\R^n)}
 \|w\|_{L^\infty(\R^n)}\right)\\
 &\le \frac{c}{\kappa_0}\left(
 \|F\|_{C^{0,\alpha}(B_{2R})}
 +\bigl(\|\mathcal B\|_{C^{0,\alpha}(B_{2R})}+L^{p-2}\bigr)
 \|v\|_{L^\infty(B_{3R+\ell})}\right).
 \end{aligned}
\]
\end{proof}

\subsection{A uniform choice of an interior radius}
Throughout this subsection, we fix $0<\alpha<\nu$ and a radial cutoff function $\chi\in C_c^\infty(B_2)$ with $0\le\chi\le1$
and $\chi=1$ on $B_1$.

Let $R>0$, $v\in W^{s,p}(B_R)\cap
L^\infty(B_R)$ and $H\in C^1_{\rm loc}(B_R\times\R)$.
We consider the regional weak equation
\begin{equation}\label{eq:regional-weak}
\begin{aligned}
 &\frac12\iint_{B_R\times B_R}
 \frac{A_p(v(x)-v(y))
       (\varphi(x)-\varphi(y))}{|x-y|^{n+sp}}\,dx\,dy\\
 &\qquad+\int_{B_R} H(x,v(x))\varphi(x)\,dx=0
\end{aligned}
\end{equation}
for any $0<r<R$ and $\varphi\in W^{s,p}_0(B_r)$.
For any $\varrho>0$, $x\in B_R$, and $t\in\R$, we define
\begin{equation}\label{eq:regional-exterior-cutoff}
 F_\varrho(x,t)=H(x,t)+\int_{B_R}
 \left(1-\chi\left(\frac{x-y}{\varrho}\right)\right)
 \frac{A_p(t-v(y))}{|x-y|^{n+sp}}\,dy.
\end{equation}
Lemma~\ref{low:lip-stop} provides a fixed Lipschitz constant $L$.
When $sp=p-2$, the factor $(2\varrho)^\beta$ in
\eqref{rev:low:dom} equals one at every radius. If the lower bound
for the exterior coefficient is insufficient, we need a smaller
local Lipschitz constant.
The next lemma gives this improvement
when the amplitude and the spatial derivative of the exterior
integral are small. We apply it to a rescaled solution in Step~3
of Lemma~\ref{low:stop}.

\begin{lemma}[Smallness of the interior gradient]\label{lem:regional-small-gradient}
Let $n\ge2$, $p>2$, $0<s<1$, and $sp\le p-2$.
Set $\gamma=\min\{1,p-2\}/2$. Let $H\in C^1_{\rm loc}(B_{32}\times\R)$
satisfy $\partial_tH\ge0$, and let
$v\in W^{s,p}(B_{32})\cap C^{0,1}(B_{32})$
be a weak solution of \eqref{eq:regional-weak} with
$R=32$. Suppose that
\[
 [v]_{\Lip(B_{32})}\le L\qquad\text{and}\qquad
 \|v\|_{L^\infty(B_{32})}\le E
\]
for some $L,E\ge0$. Let $F=F_1$ be given by
\eqref{eq:regional-exterior-cutoff} with the fixed cutoff $\chi$.
If, for some $\kappa>0$ and $b_F\ge0$,
\[
 \partial_tF(x,t)\ge\kappa\qquad\text{and}\qquad |D_xF(x,t)|\le b_F
\]
for any $(x,t)\in B_5\times[-E,E]$,
then
\begin{equation}\label{eq:regional-small-gradient}
 \|Dv\|_{L^\infty(B_2)}
 \le\frac c\kappa
       \bigl(b_F+L^{p-1-\gamma}E^\gamma\bigr),
\end{equation}
where $c$ depends only on $n$, $p$, $s$, and the fixed cutoffs.
\end{lemma}
\begin{proof}
The assertion is immediate if $L=0$ or $E=0$. Otherwise, by
McShane's extension theorem~\cite{McShane}, we extend $v$ from $B_{32}$ to an $L$-Lipschitz function on $\R^n$
and truncate the extension to $[-E,E]$. Fix a coordinate direction
$e_i$ and $0<|h|<1/4$, and consider the difference quotient $D_hv$ in direction $e_i$.
Then $|D_hv|\le L$ on $\R^n$. By
\eqref{lowfd:equation} with $x_*=0$, $r=4$, $R=5$,
and $\ell=2$, we have
\[
 \mathcal E_{\mathcal L_{\chi,h}}(D_hv,\varphi)
 +\int_{B_4}\mathcal B_h D_hv\,\varphi\,dx
 =-\int_{B_4}\mathcal F_h\varphi\,dx
\]
for any $\varphi\in C_c^\infty(B_4)$.
For $x\in B_4$, the segment from $x$ to $x+he_i$ lies in $B_5$,
and the segment between $v(x)$ and $v(x+he_i)$ lies in $[-E,E]$.
Thus the formulas in \eqref{lowfd:kernel} and the assumptions on
$F$ give
\[
 \mathcal B_h\ge\kappa,\qquad |\mathcal F_h|\le b_F
\]
on $B_4$.

Choose $\eta\in C_c^\infty(B_{7/2})$ with $0\le\eta\le1$ and $\eta=1$
on $B_2$. We extend $\mathcal B_h$ by
$\kappa$ outside $B_4$ and denote the resulting coefficient by
$\mathcal B_{\rm ext}$. As in Step~1 of the proof of Lemma~\ref{lem:reaction-local}, for any $\varphi\in C_c^\infty(\R^n)$, we obtain
\[
 \mathcal E_{\mathcal L_{\chi,h}}(\eta D_hv,\varphi)
 +\int_{\R^n}\mathcal B_{\rm ext}\,\eta D_hv\,\varphi\,dx
 =\int_{\R^n}(-\eta\mathcal F_h+\mathcal R_h)\varphi\,dx,
\]
where $\eta\mathcal F_h$ is extended by zero and
\[
 \mathcal R_h(x):=\int_{\R^n}
  (\eta(x)-\eta(y))D_hv(y)\mathcal L_{\chi,h}(x,y)\,dy.
\]
Whenever the integrand is nonzero, at least one of $x,y$ lies in
$B_{7/2}$ and $|x-y|<2$. Hence both points and their $he_i$-translates
lie in $B_6$, where the extension agrees with the original $v$.

To estimate $\mathcal R_h$, we recall that, for any $0\le t\le1$, the function
$v_{t,h}=(1-t)v+tv_h$
is $L$-Lipschitz and bounded in absolute value by $E$. Consequently,
\[
 |v_{t,h}(x)-v_{t,h}(y)|
 \le \min\{L|x-y|,2E\},
\]
and \eqref{lowfd:kernel} gives
\begin{equation*}
 0\le\mathcal L_{\chi,h}(x,y)
 \le c\chi(x-y)
       \frac{\min\{L|x-y|,2E\}^{p-2}}{|x-y|^{n+sp}}.
\end{equation*}
Using $|D_hv(y)|\le L$ and
$|\eta(x)-\eta(y)|\le\|D\eta\|_\infty|x-y|$, we obtain
\[
\begin{aligned}
 |\mathcal R_h(x)|
 &\le cL\|D\eta\|_\infty
      \int_{B_2(x)}
      |x-y|\frac{\min\{L|x-y|,2E\}^{p-2}}
                     {|x-y|^{n+sp}}\,dy\\
 &\le cL\int_0^2
       \min\{L\tau,2E\}^{p-2}\tau^{-sp}\,d\tau .
\end{aligned}
\]
Since $0<\gamma=\nu/2\le p-2$, we have
\[
 \min\{L\tau,2E\}^{p-2}
 \le (L\tau)^{p-2-\gamma}(2E)^\gamma.
\]
Since $\beta=p-2-sp\ge0$, it follows that
\[
 \|\mathcal R_h\|_{L^\infty(\R^n)}
 \le cL^{p-1-\gamma}E^\gamma
       \int_0^2\tau^{\beta-\gamma}\,d\tau
 \le cL^{p-1-\gamma}E^\gamma,
\]
where the integral is finite since $\gamma\le1/2$.

We now argue as in the proof of
\eqref{eq:reaction-global-sup}. Set
\[
 k=\frac{b_F+\|\mathcal R_h\|_{L^\infty(\R^n)}}{\kappa}
 \qquad\text{and}\qquad \varphi=(\eta D_hv-k)_+.
\]
Since $k\ge0$ and $\eta D_hv$ is Lipschitz for fixed $h\ne0$, we have
\[
 \varphi\in C_c^{0,1}(\R^n)\cap W^{s,p}_0(B_4)
 \qquad\text{and}\qquad \supp\varphi\subset\supp\eta.
\]
The monotonicity of $t\mapsto(t-k)_+$ gives
$\mathcal E_{\mathcal L_{\chi,h}}(\eta D_hv,\varphi)\ge0$.
On $\{\varphi>0\}$, we have $\eta D_hv=k+\varphi$, and hence
\[
 \mathcal B_{\rm ext}\,\eta D_hv-(-\eta\mathcal F_h+\mathcal R_h)
 \ge \kappa(k+\varphi)-b_F-\|\mathcal R_h\|_{L^\infty(\R^n)}
 =\kappa\varphi.
\]
Testing the preceding equation with $\varphi$ therefore yields
\[
 0\ge\kappa\int_{\R^n}\varphi^2\,dx.
\]
Thus $\eta D_hv\le k$. Applying the same argument to $-\eta D_hv$, we also have $-\eta D_hv\le k$.
Since $\eta=1$ on $B_2$, we conclude that
\[
 \|D_hv\|_{L^\infty(B_2)}
 \le \frac{1}{\kappa}
      \left(b_F+\|\mathcal R_h\|_{L^\infty(\R^n)}\right)
 \le \frac{c}{\kappa}
      \left(b_F+L^{p-1-\gamma}E^\gamma\right).
\]
This bound is independent of $h$ and $i$.
Letting $h\to0$ at points of differentiability of $v$, we obtain
\eqref{eq:regional-small-gradient}.
\end{proof}

We next choose an interior radius. When $sp<p-2$, a direct choice
suffices. The argument with finitely many disjoint annuli also
covers $sp=p-2$.

\begin{lemma}\label{low:stop}
Let $n\ge2$, $p>2$, $0<s<1$, $sp\le p-2$, and
$0<\alpha<\nu=\min\{1,p-2\}$.
Fix $0<b_0<1$, $M>0$, and an integer $N\ge2$.
Let $v\in W^{s,p}_{\rm loc}(B_{16})\cap L^{p-1}_{sp}(\R^n)$
be a local weak solution of $(-\Delta_p)^s v=0$ in $B_{16}$
in the sense of \eqref{eq:weak}. Suppose that its continuous
representative satisfies
\[
 v(0)=0,\quad \|v\|_{L^\infty(B_{16})}\le1,\quad
 \mathcal T_N(v;16)\le M,\quad\text{and}\quad \sup_{B_{1/4}}|v|>b_0 .
\]
Then $v\in C^{1,\alpha}(B_1)$ and
\[
 [Dv]_{C^{0,\alpha}(B_1)}\le c(n,p,s,N,M,b_0,\alpha).
\]
\end{lemma}
\begin{proof}
We use the notation in the proof
of Lemma~\ref{low:lip-stop}. In particular,
\[
 \Lambda_0=\partial_tH(0,0),\qquad
 \|Dv\|_{L^\infty(B_{3/2})}\le L,
 \qquad\text{and}\qquad L=L(n,p,s,N,M,b_0)\ge1.
\]
Let $\kappa,\lambda_*>0$ be as in
\eqref{rev:low:separated-coercivity} and \eqref{rev:low:localF}.
Recall that $\varrho_0=\rho_b/8$ with $\rho_b<1/16$. We set
\[
 \varrho_{\max}=\varrho_0/8<1/1024
\]
and let $c_*=c_*(n,p,\alpha)$ be the constant in
Lemma~\ref{lem:reaction-global}.

\medskip\noindent\textit{Step 1. The estimate at a radius satisfying
the reaction condition.}
Fix $x_*\in\overline B_1$. For $0<\varrho\le\varrho_{\max}$,
let $F_\varrho$ be the exterior function in
\eqref{eq:regional-exterior-cutoff} with $R=8$, and set
\[
 \kappa_\varrho
 :=\inf_{x\in B_{4\varrho}(x_*)}
       \partial_tF_\varrho(x,v(x)),
 \qquad
 L_\varrho
 :=\|Dv\|_{L^\infty(B_{8\varrho}(x_*))}.
\]
Since $B_{8\varrho}(x_*)\subset B_{3/2}$, we have $L_\varrho\le L$.
For $x\in B_{6\varrho}(x_*)$, we have $x\in B_{2\varrho_0}(x_*)$ and
\[
 \supp\bigl[\chi((x-\cdot)/\varrho)\bigr]
 \subset B_{8\varrho}(x_*)\subset B_{4\varrho_0}(x_*).
\]
Thus $F_\varrho$ contains the entire exterior integral defining $F$
in Step~3 of the proof of Lemma~\ref{low:lip-stop}. Since $0\le\chi\le1$ and
$A_p'\ge0$, \eqref{rev:low:localF} gives, for every $|t|\le2$,
\[
 \partial_tF_\varrho(x,t)\ge\partial_tF(x,t)
 \ge\max\{\lambda_*(1+\Lambda_0),\kappa\}.
\]
In particular,
\[
 \kappa_\varrho\ge\max\{\lambda_*(1+\Lambda_0),\kappa\}.
\]
Since $|v|\le1$ on $B_8$, \eqref{eq:reaction-scalar-power} gives
\[
 \bigl||t-v(y)|^{p-2}-|t'-v(y)|^{p-2}\bigr|
 \le c(p)|t-t'|^\nu
\]
for any $t,t'\in[-2,2]$ and $y\in B_8$.
As $\chi=1$ on $B_1$, differentiating under the integral sign
in \eqref{eq:regional-exterior-cutoff} yields
\[
 \|\partial_t(F_\varrho-H)\|_{C^{0,\nu}}
 +\|D_x(F_\varrho-H)\|_{C^{0,1}}
 \le c_\varrho
\]
on $B_{4\varrho}(x_*)\times[-2,2]$.
Combining this with \eqref{rev:low:ht}, \eqref{rev:low:spatial},
and the H\"older estimate for $\partial_tH$ in Step~1 of the proof of
Lemma~\ref{low:lip-stop}, we obtain on the same set
\begin{equation}\label{eq:low-common-coefficients}
 \|\partial_tF_\varrho\|_{C^{0,\nu}}
 +\|D_xF_\varrho\|_{C^{0,1}}
 \le c_\varrho(1+\Lambda_0).
\end{equation}
Here $c_\varrho$ is independent of $x_*$ and $v$.

Suppose first that
\begin{equation}\label{rev:low:dom}
 \kappa_\varrho
 \ge 4c_*(2\varrho)^\beta L_\varrho^{p-2}.
\end{equation}
We show that this gives a $C^{0,\alpha}$ estimate for $Dv$
on $B_\varrho(x_*)$. We apply \eqref{lowfd:equation} with
\[
 r=3\varrho,\qquad R=4\varrho,\qquad
 \ell=2\varrho,\qquad\text{and}\qquad
 \chi_\varrho(z)=\chi(z/\varrho).
\]
As in the derivation of \eqref{lowfd:equation}, we use an
$L_\varrho$-Lipschitz extension of $v|_{B_{8\varrho}(x_*)}$
only in the short-range term.
Fix a coordinate direction $e_i$ and $0<|h|<\varrho$.
For any $x\in B_{3\varrho}(x_*)$ and $t\in[0,1]$, set
$v_{t,h}(x)=(1-t)v(x)+t v_h(x)$.
Since $x+he_i\in B_{4\varrho}(x_*)$, we have
\[
 |v_{t,h}(x)-v(x)|
 =t|v(x+he_i)-v(x)|
 \le L_\varrho|h|.
\]
By the formula
for $\mathcal B_h$ in \eqref{lowfd:kernel} and the estimate
\eqref{eq:low-common-coefficients},
\begin{equation*}
\begin{aligned}
 |\mathcal B_h(x)-\partial_tF_\varrho(x,v(x))|
 &\le\int_0^1
 \bigl|\partial_tF_\varrho(x+he_i,v_{t,h}(x))
          -\partial_tF_\varrho(x,v(x))\bigr|\,dt\\
 &\le c_\varrho(1+\Lambda_0)(1+L_\varrho)^\nu|h|^\nu .
\end{aligned}
\end{equation*}
For sufficiently small $|h|$, the right-hand side is at most
$\kappa_\varrho/2$, uniformly in $x$. Since
$\partial_tF_\varrho(x,v(x))\ge\kappa_\varrho$, this gives
$\mathcal B_h(x)\ge\kappa_\varrho/2$. Moreover, the map
$x\mapsto v_{t,h}(x)$ is $L_\varrho$-Lipschitz for every
$t\in[0,1]$. Applying \eqref{eq:low-common-coefficients} in the two
coefficient formulas of \eqref{lowfd:kernel}, we conclude that
\[
 \mathcal B_h\ge\frac{\kappa_\varrho}{2}
 \ge 2c_*(2\varrho)^\beta L_\varrho^{p-2},
 \qquad
 \|\mathcal B_h\|_{C^{0,\nu}}
 +\|\mathcal F_h\|_{C^{0,1}}
 \le c_\varrho(1+\Lambda_0)
\]
on $B_{3\varrho}(x_*)$.
We apply Lemma~\ref{lem:reaction-local} to \eqref{lowfd:equation}
on $B_{3\varrho}(x_*)$ with $R=\varrho$, $\ell=2\varrho$,
$\kappa_0=\kappa_\varrho/2$, and with $D_hv$, $\mathcal B_h$ and $-\mathcal F_h$ in place of $v$, $\mathcal B$ and $F$,
respectively. Since $|D_hv|\le L_\varrho$ on
$B_{3\varrho+\ell}(x_*)=B_{5\varrho}(x_*)$, we obtain
\begin{equation}\label{eq:low-fixed-radius-holder}
\begin{aligned}
 [D_hv]_{C^{0,\alpha}(B_\varrho(x_*))}
 &\le \frac{c_\varrho}{\kappa_\varrho}
 \Bigl(\|\mathcal F_h\|_{C^{0,\alpha}(B_{2\varrho}(x_*))}+\bigl(\|\mathcal B_h\|_{C^{0,\alpha}(B_{2\varrho}(x_*))}
       +L_\varrho^{p-2}\bigr)L_\varrho\Bigr)\\
 &\le \frac{c_\varrho}{\kappa_\varrho}
       \left((1+\Lambda_0)(1+L)+L^{p-1}\right)
 \le c_\varrho .
\end{aligned}
\end{equation}
In the last inequality, $\kappa_\varrho\ge\lambda_*(1+\Lambda_0)$
controls the term containing $\Lambda_0$, and
$\kappa_\varrho\ge\kappa$ controls the remaining term.

This bound is independent of $h$. Since $D_hv\to \partial_iv$ in
$L^2_{\rm loc}$ as $h\to0$, the same estimate holds for a
continuous representative of $\partial_iv$.
Since $i$ is arbitrary, we obtain
\[
 [Dv]_{C^{0,\alpha}(B_\varrho(x_*))}\le c_\varrho.
\]
It remains to find, for every $x_*$, a radius satisfying
\eqref{rev:low:dom} with a positive lower bound depending only on
$n,p,s,N,M,b_0,\alpha$. When $\beta>0$, this already follows by taking
$\varrho$ so small that
$4c_*(2\varrho)^\beta L^{p-2}\le\kappa$. When $\beta=0$, the
factor $(2\varrho)^\beta$ equals one. The following argument gives
the required radius in both cases.

\medskip\noindent\textit{Step 2. Failure of the reaction condition
forces small oscillation at some scale.}
Suppose that \eqref{rev:low:dom} fails for every
$\varrho\in[\varrho_*,\varrho_{\max}]$, where $\varrho_*>0$ will
be fixed below in terms of $n,p,s,N,M,b_0,\alpha$. Then, for any such $\varrho$,
\begin{equation}\label{eq:low-failure-bound}
 \lambda_*(1+\Lambda_0)\le\kappa_\varrho
 <4c_*(2\varrho)^\beta L^{p-2}.
\end{equation}
In particular, $\Lambda_0\le c(n,p,s,N,M,b_0,\alpha)$.

We translate $x_*$ to the origin and subtract the value at the center, that is, we set
\[
 U(x)=v(x_*+x)-v(x_*),\qquad\text{so that}\qquad U(0)=0.
\]
We have $[U]_{\Lip(B_{1/4})}\le L$. The exterior
function in the regional equation for $U$ on $B_{1/4}$ is
\[
 H_{1/4}(x,t)
 =H(x_*+x,t+v(x_*))
 +\int_{B_8\setminus B_{1/4}(x_*)}
   \frac{A_p(t+v(x_*)-v(y))}{|x_*+x-y|^{n+sp}}\,dy.
\]
For $x\in B_{1/8}$ and $y\notin B_{1/4}(x_*)$, we have $|x_*+x-y|\ge1/8$. Hence \eqref{rev:low:ht}, \eqref{rev:low:spatial},
and the bound for $\Lambda_0$ give
\begin{equation}\label{eq:annuli-exterior-bounds}
 \partial_t H_{1/4}\ge0,\qquad
 \|\partial_t H_{1/4}\|_{L^\infty(B_{1/8}\times[-1,1])}
 +\|D_xH_{1/4}\|_{C^{0,1}(B_{1/8}\times[-1,1])}\le c.
\end{equation}
We continue to write $F_\varrho$ for the function in \eqref{eq:regional-exterior-cutoff} associated with $U$ and $H_{1/4}$ on $B_{1/4}$. This is the previous $F_\varrho$ evaluated at
$(x_*+x,t+v(x_*))$. In particular,
\begin{equation}\label{eq:annuli-reaction-lower}
 \partial_tF_\varrho(x,t)\ge\kappa
\end{equation}
for any $|x|\le6\varrho$ and $|t|\le1$.

We first use the failure of \eqref{rev:low:dom} at the smallest
radius $\varrho_*$. Set
\[
 Q:=\int_{B_{1/4}\setminus B_{8\varrho_*}}
       \frac{|U(y)|^{p-2}}{|y|^{n+sp}}\,dy.
\]
If $|x|<4\varrho_*$ and $|y|>8\varrho_*$, then
$|x-y|\approx|y|$ and $\chi((x-y)/\varrho_*)=0$.
Using $\partial_t H_{1/4}\ge0$ and
\[
 |U(y)|^{p-2}
 \le c\bigl(|U(y)-U(x)|^{p-2}+|U(x)|^{p-2}\bigr),
\]
we obtain
\[
\begin{aligned}
 Q
 &\le c\,\partial_tF_{\varrho_*}(x,U(x))
   +c|U(x)|^{p-2}
      \int_{|y|>8\varrho_*}|y|^{-n-sp}\,dy\\
 &\le c\,\partial_tF_{\varrho_*}(x,U(x))
   +cL^{p-2}\varrho_*^\beta,
\end{aligned}
\]
where the last inequality follows from $U(0)=0$ and
$|U(x)|\le4L\varrho_*$. Taking the infimum over $x\in B_{4\varrho_*}$ and using
\eqref{eq:low-failure-bound} with $\varrho=\varrho_*$, we obtain
\begin{equation}\label{eq:annuli-truncated-potential}
 Q\le Q_0\varrho_*^\beta,
\end{equation}
where $Q_0$ depends only on $n,p,s,N,M,b_0,\alpha$.

We now distribute this bound over finitely many disjoint annuli.
For $0<\varepsilon<1$ and a positive integer $J$, put
\[
 \theta=\frac{\varepsilon}{256L},\qquad
 \varrho_j=\frac{\varrho_{\max}}{2}\theta^{j-1}\quad(1\le j\le J+1),
 \quad\text{and}\quad \varrho_*=16\varrho_{J+1}.
\]
The values of $\varepsilon$ and $J$ will be fixed in Step~3.
The annuli
$B_{128\varrho_j}\setminus B_{128\varrho_{j+1}}$ are disjoint,
and they are contained in $B_{1/4}\setminus B_{8\varrho_*}$, since
$128\varrho_{J+1}=8\varrho_*$. Therefore
\[
 a_j:=\varrho_j^{-\beta}
 \int_{B_{128\varrho_j}\setminus B_{128\varrho_{j+1}}}
 \frac{|U(y)|^{p-2}}{|y|^{n+sp}}\,dy
\]
satisfies
\begin{equation}\label{eq:annuli-sums}
 \sum_{j=1}^J a_j
 \le\varrho_J^{-\beta}Q
 \le Q_0(16\theta)^\beta\le Q_0.
\end{equation}

Suppose that $|U(y)|>\varepsilon\varrho_j$ at some
$y\in B_{64\varrho_j}$, and put $d=|U(y)|/(2L)$. The Lipschitz
bound gives $|U(z)|\ge|U(y)|/2$ throughout $B_d(y)$. Moreover,
$|U(y)|\le L|y|$, so $d\le|y|/2$. Hence every $z\in B_d(y)$
satisfies
\[
 |z|\ge |y|-d\ge d
 >\frac{\varepsilon\varrho_j}{2L}
 =128\varrho_{j+1},
 \qquad
 |z|\le |y|+d\le\tfrac32|y|<128\varrho_j.
\]
Thus $B_d(y)\subset B_{128\varrho_j}\setminus B_{128\varrho_{j+1}}$. Integrating over this
ball, we obtain
\[
\begin{aligned}
 a_j
 &\ge c^{-1}\varrho_j^{-\beta-n-sp}
           |U(y)|^{p-2}\left(\frac{|U(y)|}{L}\right)^n\ge c^{-1}L^{-n}\varepsilon^{n+p-2},
\end{aligned}
\]
since $p-2-sp=\beta$. If such a point $y$ existed for every $j$, then
the sum in \eqref{eq:annuli-sums} would be at least
$c^{-1}JL^{-n}\varepsilon^{n+p-2}$. Consequently, whenever
$J>cQ_0L^n\varepsilon^{-(n+p-2)}$, there is an index $j$ such
that, with $\varrho=\varrho_j$,
\begin{equation}\label{eq:annuli-good-radius}
 \sup_{B_{64\varrho}}|U|\le\varepsilon\varrho,
 \qquad \varrho/4>\varrho_*.
\end{equation}
The second inequality follows from
$\varrho_*=16\theta\varrho_J<\varrho_J/4\le\varrho_j/4$.

\medskip\noindent\textit{Step 3. Small oscillation gives a small
gradient on a smaller ball.}
We now use Lemma~\ref{lem:regional-small-gradient} at the radius
selected in \eqref{eq:annuli-good-radius}. 

We first estimate $F_\varrho(x,U(x))$. Since $U$ is
Lipschitz and $p-1-sp=1+\beta>0$, the short-range integral is
absolutely convergent. By symmetry and Fubini's theorem, the weak
equation gives, for almost every $x\in B_{6\varrho}$,
\[
 F_\varrho(x,U(x))
 =-\int_{B_{1/4}}\chi\left(\frac{x-y}{\varrho}\right)
     \frac{A_p(U(x)-U(y))}{|x-y|^{n+sp}}\,dy.
\]
If the integrand is nonzero, then $|x-y|<2\varrho$ and
$y\in B_{8\varrho}$. Hence
\[
 |U(x)-U(y)|\le\min\{L|x-y|,2\varepsilon\varrho\}.
\]
Thus
\[
\begin{aligned}
 |F_\varrho(x,U(x))|
 &\le c(\varepsilon\varrho)^{1/2}L^{p-3/2}
        \int_0^{2\varrho}r^{\beta-1/2}\,dr\le c\varepsilon^{1/2}\varrho^{1+\beta}.
\end{aligned}
\]
By the continuity of $x\mapsto F_\varrho(x,U(x))$, this bound holds
for every $x\in B_{6\varrho}$.

Let
$|x|\le6\varrho$ and $|t|\le\varepsilon\varrho$. In the integral
defining $\partial_tF_\varrho(x,t)$, we split the integration in $y$ at
$|y|=32\varrho$. On the inner part,
$|t-U(y)|\le2\varepsilon\varrho$ by
\eqref{eq:annuli-good-radius}, and the integrand vanishes for
$|x-y|<\varrho$. The contribution is therefore bounded by
\[
 c(\varepsilon\varrho)^{p-2}
       \int_{|x-y|\ge\varrho}|x-y|^{-n-sp}\,dy
 \le c\varepsilon^{p-2}\varrho^\beta.
\]
On the outer part, $|x-y|\approx|y|$ and
$|t-U(y)|^{p-2}\le c(|t|^{p-2}+|U(y)|^{p-2})$.
The term containing $|t|^{p-2}$ satisfies the same bound.
The term containing $|U(y)|^{p-2}$ is bounded by $cQ$, since
$32\varrho>8\varrho_*$. Thus \eqref{eq:annuli-exterior-bounds}
and \eqref{eq:annuli-truncated-potential} give
\begin{equation}\label{eq:annuli-scalar-upper}
 0\le\partial_tF_\varrho(x,t)
 \le c\bigl(1+\varepsilon^{p-2}\varrho^\beta+Q\bigr)\le c.
\end{equation}
Since $|U(x)|\le\varepsilon\varrho$, integrating between $U(x)$
and $t$, we obtain
\[
 |F_\varrho(x,t)|
 \le |F_\varrho(x,U(x))|+c|t-U(x)|
 \le c\varrho\varepsilon^{1/2}
\]
for any $|x|\le6\varrho$ and $|t|\le\varepsilon\varrho$.

We next estimate $D_xF_\varrho(x,t)$ for fixed $t$.
Differentiating the kernel, we have
\[
 \left|D_x^2\left[
    \frac{1-\chi((x-y)/\varrho)}{|x-y|^{n+sp}}
 \right]\right|
 \le c\,\mathbf1_{\{|x-y|\ge\varrho\}}
          |x-y|^{-n-sp-2}.
\]
On this set,
\[
 |t-U(y)|
 \le |t-U(x)|+|U(x)-U(y)|
 \le 2\varepsilon\varrho+L|x-y|
 \le (2+L)|x-y|.
\]
Using \eqref{eq:annuli-exterior-bounds} for $H_{1/4}$,
we obtain
\[
 [D_xF_\varrho(\cdot,t)]_{\Lip(B_{6\varrho})}
 \le c+c\int_\varrho^1 r^{\beta-2}\,dr
 \le \frac c\varrho.
\]
For $x\in B_{5\varrho}$ and a unit vector $e$, take
$h=\varrho\varepsilon^{1/4}$. Then the segment from $x$ to
$x+he$ lies in $B_{6\varrho}$. Taylor's formula, together with
the preceding bound for $F_\varrho(\cdot,t)$, gives
\begin{equation}\label{eq:annuli-spatial-small}
\begin{aligned}
 |D_eF_\varrho(x,t)|
 &\le \frac{|F_\varrho(x+he,t)-F_\varrho(x,t)|}{h}
        +\frac{ch}{\varrho}\le c\frac{\varrho\varepsilon^{1/2}}{h}
        +\frac{ch}{\varrho}
 \le c\varepsilon^{1/4}.
\end{aligned}
\end{equation}

We can now apply Lemma~\ref{lem:regional-small-gradient} to the function
\[
 v_\varrho(x)=\frac{U(\varrho x)}{\varrho}.
\]
By \eqref{eq:annuli-good-radius},
\[
 \|v_\varrho\|_{L^\infty(B_{32})}\le\varepsilon
 \qquad\text{and}\qquad [v_\varrho]_{\Lip(B_{32})}\le L.
\]
In particular, $v_\varrho\in W^{s,p}(B_{32})\cap C^{0,1}(B_{32})$.
Splitting the equation for $U$ at $B_{32\varrho}$ and changing
variables, we obtain \eqref{eq:regional-weak} on $B_{32}$ with
\[
 \begin{aligned}
 H_{\rm sc}(x,t)=\varrho^{-1-\beta}\bigg(
 &H_{1/4}(\varrho x,\varrho t)\\
 &+\int_{B_{1/4}\setminus B_{32\varrho}}
 \frac{A_p(\varrho t-U(y))}{|\varrho x-y|^{n+sp}}\,dy\bigg).
 \end{aligned}
\]
Note that $H_{\rm sc}\in C^1_{\rm loc}
(B_{32}\times\R)$ and $\partial_tH_{\rm sc}\ge0$.
Moreover, the function in
\eqref{eq:regional-exterior-cutoff} with $\varrho=1$, associated with $v_\varrho$ and $H_{\rm sc}$ on $B_{32}$, is
\[
 F_{\mathrm{sc}}(x,t)
 =\varrho^{sp-(p-1)}F_\varrho(\varrho x,\varrho t)
 =\varrho^{-1-\beta}F_\varrho(\varrho x,\varrho t).
\]
It follows from \eqref{eq:annuli-reaction-lower} and
\eqref{eq:annuli-spatial-small} that, on
$B_5\times[-\varepsilon,\varepsilon]$,
\[
 \partial_tF_{\mathrm{sc}}\ge\varrho^{-\beta}\kappa
 \qquad\text{and}\qquad
 |D_xF_{\mathrm{sc}}|
 \le c\varrho^{-\beta}\varepsilon^{1/4}.
\]
Thus Lemma~\ref{lem:regional-small-gradient}, with
$E=\varepsilon$ and $\gamma=\nu/2$, gives
\begin{equation}\label{eq:annuli-gradient-small}
\begin{aligned}
 \|DU\|_{L^\infty(B_{2\varrho})}
 =\|Dv_\varrho\|_{L^\infty(B_2)}
 &\le\frac{c}{\varrho^{-\beta}\kappa}
      \left(\varrho^{-\beta}\varepsilon^{1/4}
                    +L^{p-1-\gamma}\varepsilon^\gamma\right)\\
 &=\frac c\kappa
      \left(\varepsilon^{1/4}
                    +\varrho^\beta L^{p-1-\gamma}\varepsilon^\gamma\right)\\
 &\le\frac c\kappa
      \left(\varepsilon^{1/4}
                    +L^{p-1-\gamma}\varepsilon^\gamma\right),
\end{aligned}
\end{equation}
where we used $\varrho^\beta\le1$.

We now fix the parameters. Let
\[
 m_*=\left(\frac{\kappa}{8c_*}\right)^{1/(p-2)}.
\]
We first choose $0<\varepsilon<1$, depending only on $n,p,s,N,M,b_0,\alpha$, so
that the right-hand side of \eqref{eq:annuli-gradient-small} is less
than $m_*$. We next choose an integer
$J>cQ_0L^n\varepsilon^{-(n+p-2)}$ as in Step~2. These choices determine
\[
 \varrho_*=8\varrho_{\max}\left(\frac{\varepsilon}{256L}\right)^J>0
\]
independently of $x_*$ and $v$.

For the radius $\varrho$ in \eqref{eq:annuli-good-radius}, set
$r=\varrho/4$. Then $B_{8r}=B_{2\varrho}$ in the translated
coordinates, so that
\[
 L_r=\|DU\|_{L^\infty(B_{2\varrho})}<m_*.
\]
Since $2r=\varrho/2<1$ and $\beta\ge0$, we conclude that
\[
 4c_*(2r)^\beta L_r^{p-2}
 <4c_*m_*^{p-2}
 =\frac{\kappa}{2}
 <\kappa_r.
\]
Thus \eqref{rev:low:dom} holds with $\varrho=r$. Since
$\varrho_*<r\le\varrho_{\max}$ by \eqref{eq:annuli-good-radius}, this
contradicts the assumption in Step~2. Therefore, for every $x_*\in\overline B_1$, there is a radius
$r\in[\varrho_*,\varrho_{\max}]$ satisfying \eqref{rev:low:dom}.

\medskip\noindent\textit{Step 4. The uniform estimate on $B_1$.}
For each $x_*\in\overline B_1$, we apply Step~1 with the radius $r$ obtained in Step~3. The constants
$c_r$ in \eqref{eq:low-fixed-radius-holder} are uniformly bounded
for $\varrho_*\le r\le\varrho_{\max}$, since the cutoff functions
are rescalings of fixed functions and the kernels in the exterior integrals are supported in $\{|x-y|\ge r\}$.
Consequently,
\[
 [Dv]_{C^{0,\alpha}(B_{\varrho_*}(x_*))}
 \le c(n,p,s,N,M,b_0,\alpha)
\]
for any $x_*\in\overline B_1$.
If $x,z\in B_1$
and $|x-z|<\varrho_*$, then this estimate with $x_*=x$ gives the
desired bound for $|Dv(x)-Dv(z)|$. If $|x-z|\ge\varrho_*$, then
\[
 |Dv(x)-Dv(z)|
 \le 2L
 \le 2L\varrho_*^{-\alpha}|x-z|^\alpha.
\]
This completes the proof.
\end{proof}

\subsection{The endpoint estimate at the stopping scale}

\begin{lemma}\label{low:endpoint}
Let $n\ge2$, $p>2$, $0<s<1$, and $sp\le p-2$.
Set $\nu=\min\{1,p-2\}$.
Fix $0<b_0<1$, $M>0$, and an integer $N\ge2$.
Let $v\in W^{s,p}_{\rm loc}(B_{16})\cap L^{p-1}_{sp}(\R^n)$
be a local weak solution of $(-\Delta_p)^s v=0$ in $B_{16}$
in the sense of \eqref{eq:weak}. Suppose that its continuous
representative satisfies
\[
 v(0)=0,\quad \|v\|_{L^\infty(B_{16})}\le1,\quad
 \mathcal T_N(v;16)\le M,\quad\text{and}\quad \sup_{B_{1/4}}|v|>b_0 .
\]
Then $v\in C^{1,\nu}(B_{1/2})$ and
\[
 [Dv]_{C^{0,\nu}(B_{1/2})}\le c(n,p,s,N,M,b_0).
\]
\end{lemma}
\begin{proof}
When $\beta=0$, the kernel estimate used in
Lemma~\ref{lem:reaction-global} gives a logarithmic factor at the
endpoint $\alpha=\nu$. We use the regularity from
Lemma~\ref{low:stop} both to estimate the change in the kernel
and to control the difference of the functions multiplying that change.

\medskip\noindent\textit{Step 1. Uniform estimates for the first
difference quotient.}
Choose
\[
 \xi=\frac12\left(\nu+\frac{\nu}{1+\nu}\right),
 \qquad\text{so that}\qquad
 \frac{\nu}{1+\nu}<\xi<\nu
 \quad\text{and}\quad (1+\nu)\xi-\nu=\frac{\nu^2}{2}>0.
\]
Since $\xi<\nu$, Lemmas~\ref{low:lip-stop} and~\ref{low:stop} give
\[
 \|Dv\|_{L^\infty(B_1)}+[Dv]_{C^{0,\xi}(B_1)}
 \le c(n,p,s,N,M,b_0).
\]
Choose $\psi\in C_c^\infty(B_1)$ with $\psi=1$ on $B_{3/4}$, and
set $U=\psi v$, extended by zero outside $B_1$. Since $|v|\le1$ on
$B_1$, we have
\[
 \|DU\|_{L^\infty(\R^n)}
 +[DU]_{C^{0,\xi}(\R^n)}\le c.
\]
Here and below, $c$ depends only on $n$, $p$, $s$, $N$, $M$, and $b_0$.

Fix a coordinate direction $e_i$ and $h\ne0$, and consider $D_hU$ and $U_{t,h}=(1-t)U+tU_h$, $0\le t\le1$, in direction $e_i$.
Since
\[
 D_hU(x)=\int_0^1\partial_iU(x+\tau he_i)\,d\tau,
\]
we have, uniformly in $h$ and $t$,
\[
 \|D_hU\|_{L^\infty(\R^n)}+[D_hU]_{C^{0,\xi}(\R^n)}\le c\qquad\text{and}\qquad
 \|DU_{t,h}\|_{L^\infty(\R^n)}+[DU_{t,h}]_{C^{0,\xi}(\R^n)}\le c.
\]

Fix $x_*\in\overline B_{1/2}$ and take
$\varrho=\varrho_{\max}=\varrho_0/8$
as in the proof of Lemma~\ref{low:stop}.
We use the cutoff function $\chi((x-y)/\varrho)$ in
$\mathcal L_{\chi,h}$ and take $0<|h|<\varrho/4$. If $x\in B_{3\varrho}(x_*)$ and $|x-y|<2\varrho$, then $x$, $y$, $x+he_i$ and $y+he_i$
belong to $B_{3/4}$, where $U=v$. Keeping the original $v$ in the
function $F_\varrho$, we therefore have
\begin{equation}\label{eq:endpoint-equation}
 \mathcal E_{\mathcal L_{\chi,h}}(D_hU,\varphi)
 +\int\mathcal B_h D_hU\varphi\,dx
 =-\int\mathcal F_h\varphi\,dx
\end{equation}
for any $\varphi\in C_c^\infty(B_{3\varrho}(x_*))$.
By \eqref{lowfd:kernel}, \eqref{eq:low-common-coefficients} and the lower bound for $\partial_tF_\varrho$ in Step~1 of the proof of
Lemma~\ref{low:stop},
\[
 \mathcal B_h\ge\lambda_*(1+\Lambda_0)\qquad\text{and}\qquad
 \|\mathcal B_h\|_{C^{0,\nu}(B_{3\varrho}(x_*))}
 +\|\mathcal F_h\|_{C^{0,1}(B_{3\varrho}(x_*))}
 \le c(1+\Lambda_0).
\]

\medskip\noindent\textit{Step 2. The change in the kernel.}
Fix $e\in\mathbb S^{n-1}$ and choose $\eta\in C_c^\infty(B_{2\varrho}(x_*))$ with $0\le\eta\le1$, $\eta=1$ on
$B_\varrho(x_*)$ and $\|D\eta\|_\infty\le c/\varrho$. For $0<|k|<\varrho/4$ with
$|k|\|D\eta\|_\infty\le1/2$, we use the localized translation in \eqref{def:hatDhu} and \eqref{fd:notation} with step $k$, that is,
\[
 T_k(x)=x+k\eta(x)e\qquad\text{and}\qquad J_k(x)=1+kD_e\eta(x).
\]
The map $T_k$ is the translation by
$ke$ on $B_\varrho(x_*)$ and the identity outside
$\supp\eta$. In particular, $D_hU\circ T_k-D_hU$ has
compact support in $B_{2\varrho}(x_*)$. Moreover, for $0\le\tau\le1$,
\[
 \tfrac12|x-y|\le |T_{\tau k}(x)-T_{\tau k}(y)|
                    \le\tfrac32|x-y|.
\]
In particular, if $\mathcal L_{\chi,h}(x,y)\ne0$ or $\mathcal L_{\chi,h}(T_k(x),T_k(y))\ne0$,
then $|x-y|<4\varrho\le1$.

We first estimate the change in the difference of $U_{t,h}$.
Integrating along the segments from $x$ to $T_k(x)$ and from
$y$ to $T_k(y)$, we have
\[
\begin{aligned}
 &\bigl(U_{t,h}(T_k(x))-U_{t,h}(T_k(y))\bigr)
       -\bigl(U_{t,h}(x)-U_{t,h}(y)\bigr)\\
 &\quad=k\int_0^1
 \bigl(\eta(x)DU_{t,h}(T_{\tau k}(x))
       -\eta(y)DU_{t,h}(T_{\tau k}(y))\bigr)\cdot e\,d\tau .
\end{aligned}
\]
Since $|\eta(x)-\eta(y)|\le c|x-y|$ and $|DU_{t,h}(T_{\tau k}(x))-DU_{t,h}(T_{\tau k}(y))|\le c|x-y|^\xi$ by Step~1, we obtain, for $|x-y|\le1$,
\[
 \left|
 \bigl(U_{t,h}(T_k(x))-U_{t,h}(T_k(y))\bigr)
 -\bigl(U_{t,h}(x)-U_{t,h}(y)\bigr)
 \right|\le c|k||x-y|^\xi.
\]
Since both differences have absolute value at most $c|x-y|$,
\eqref{eq:reaction-scalar-power} yields
\[
\begin{aligned}
 &\left|
 |U_{t,h}(T_k(x))-U_{t,h}(T_k(y))|^{p-2}
 -|U_{t,h}(x)-U_{t,h}(y)|^{p-2}
 \right|\\
 &\qquad\le c |x-y|^{p-2-\nu}(|k||x-y|^\xi)^\nu
 =c|k|^\nu |x-y|^{p-2-\nu+\xi\nu}.
\end{aligned}
\]
On the other hand, we have $|J_k-1|\le c|k|$ and
\[
 |(T_k(x)-T_k(y))-(x-y)|
 \le |k|\|D\eta\|_\infty |x-y|.
\]
Hence the mean value theorem gives, for $0<|x-y|<4\varrho$,
\[
 \left|
 J_k(x)J_k(y)
 \frac{\chi((T_k(x)-T_k(y))/\varrho)}{|T_k(x)-T_k(y)|^{n+sp}}
 -\frac{\chi((x-y)/\varrho)}{|x-y|^{n+sp}}
 \right|
 \le \frac{c|k|}{|x-y|^{n+sp}}.
\]
Combining the last two estimates with
\eqref{lowfd:kernel} and recalling $\beta=p-2-sp$, we obtain
\[
\begin{aligned}
 &\left|J_k(x)J_k(y)\mathcal L_{\chi,h}(T_k(x),T_k(y))
                   -\mathcal L_{\chi,h}(x,y)\right|\\
 &\quad\le c\mathbf1_{\{|x-y|<4\varrho\}}
   \left(|k|^\nu |x-y|^{-n+\beta-\nu+\xi\nu}
                      +|k||x-y|^{-n+\beta}\right)\\
 &\quad\le c\mathbf1_{\{|x-y|<4\varrho\}}
                  |k|^\nu |x-y|^{-n+\beta-\nu+\xi\nu},
\end{aligned}
\]
where the last inequality follows from $|k|\le1$, $|x-y|\le1$, and $\xi<\nu\le1$.
Moreover, since $[D_hU]_{C^{0,\xi}(\R^n)}\le c$
uniformly in $h$, we have
\[
 |D_hU(T_k(x))-D_hU(T_k(y))|\le c|x-y|^\xi.
\]
Consequently, uniformly in $x$,
\begin{equation}\label{eq:endpoint-kernel-change}
\begin{aligned}
 &\int_{\R^n}
 \left|J_k(x)J_k(y)\mathcal L_{\chi,h}(T_k(x),T_k(y))
                    -\mathcal L_{\chi,h}(x,y)\right|
 |D_hU(T_k(x))-D_hU(T_k(y))|\,dy\\
 &\quad\le c|k|^\nu
       \int_0^{4\varrho}\rho^{\beta+(1+\nu)\xi-\nu-1}\,d\rho
 =c|k|^\nu
       \frac{(4\varrho)^{\beta+\nu^2/2}}{\beta+\nu^2/2}
 \le c|k|^\nu.
\end{aligned}
\end{equation}
Note that the integral is finite even when $\beta=0$, by the choice of $\xi$.

\medskip\noindent\textit{Step 3. The endpoint estimate for the
localized difference.}
Let $\varphi\in C_c^\infty(B_{3\varrho}(x_*))$. We test \eqref{eq:endpoint-equation} with
$\varphi\circ T_k^{-1}$, change variables, and
subtract \eqref{eq:endpoint-equation} tested with $\varphi$. This gives
\[
\begin{aligned}
 &\mathcal E_{\mathcal L_{\chi,h}}(D_hU\circ T_k-D_hU,\varphi)
        +\int\mathcal B_h (D_hU\circ T_k-D_hU)\varphi\,dx\\
 &=\frac12\iint
   \bigl(\mathcal L_{\chi,h}(x,y)
      -J_k(x)J_k(y)\mathcal L_{\chi,h}(T_k(x),T_k(y))\bigr)\\
 &\qquad\qquad{}\times\bigl(D_hU(T_k(x))-D_hU(T_k(y))\bigr)
   \bigl(\varphi(x)-\varphi(y)\bigr)\,dx\,dy\\
 &\quad+\int
   \bigl(\mathcal B_h(x)-J_k(x)\mathcal B_h(T_k(x))\bigr)
       D_hU(T_k(x))\varphi(x)\,dx\\
 &\quad+\int
   \bigl(\mathcal F_h(x)-J_k(x)\mathcal F_h(T_k(x))\bigr)
       \varphi(x)\,dx.
\end{aligned}
\]
By symmetry and \eqref{eq:endpoint-kernel-change}, the absolute value of the double integral is at most
$c|k|^\nu\int|\varphi|\,dx$. For the remaining terms,
the estimates in Step~1, $|T_k(x)-x|\le|k|$, and $|J_k-1|\le c|k|$ give
\[
\begin{aligned}
 |\mathcal B_h(x)-J_k(x)\mathcal B_h(T_k(x))|
 &\le c(1+\Lambda_0)(|k|^\nu+|k|),\\
 |\mathcal F_h(x)-J_k(x)\mathcal F_h(T_k(x))|
 &\le c(1+\Lambda_0)|k|.
\end{aligned}
\]
Since $\|D_hU\|_{L^\infty(\R^n)}\le c$ and $|k|\le|k|^\nu$, we obtain
\[
\begin{aligned}
 &\left|
 \mathcal E_{\mathcal L_{\chi,h}}(D_hU\circ T_k-D_hU,\varphi)
       +\int\mathcal B_h(D_hU\circ T_k-D_hU)\varphi\,dx
 \right|\\
 &\qquad\le c(1+\Lambda_0)|k|^\nu\int|\varphi|\,dx.
\end{aligned}
\]
This inequality also holds for Lipschitz functions $\varphi$ with compact support in $B_{3\varrho}(x_*)$.

For $a>0$, we take
\[
 \varphi=(D_hU\circ T_k-D_hU-a)_+,\qquad\text{for which}\qquad
 \supp\varphi\subset\supp\eta\Subset B_{2\varrho}(x_*).
\]
Then $\mathcal E_{\mathcal L_{\chi,h}}(D_hU\circ T_k-D_hU,\varphi)\ge0$, and $D_hU\circ T_k-D_hU\ge a$ on $\{\varphi>0\}$. Using
$\mathcal B_h\ge\lambda_*(1+\Lambda_0)$, we obtain
\[
 \lambda_*(1+\Lambda_0)a\int(D_hU\circ T_k-D_hU-a)_+\,dx
 \le c(1+\Lambda_0)|k|^\nu\int(D_hU\circ T_k-D_hU-a)_+\,dx.
\]
Thus $D_hU\circ T_k-D_hU\le a$ whenever $a>c|k|^\nu/\lambda_*$. Applying
the same argument to $D_hU-D_hU\circ T_k$, we obtain $\|D_hU\circ T_k-D_hU\|_{L^\infty(\R^n)}\le c|k|^\nu$.
Since $\eta=1$ on $B_\varrho(x_*)$, this means that
\[
 |D_hU(x+ke)-D_hU(x)|\le c|k|^\nu
 \qquad\text{for any }x\in B_\varrho(x_*),
\]
uniformly in $h$, $e$, and $x_*$.

Finally, the representation of $D_hU$ in Step~1 gives
\[
 \|D_hU-\partial_iU\|_{L^\infty(\R^n)}
 \le [DU]_{C^{0,\xi}(\R^n)}
       |h|^\xi\int_0^1\tau^\xi\,d\tau
 \le c|h|^\xi.
\]
Letting $h\to0$, we obtain the same estimate for $\partial_iU$.
For distinct $x,z\in B_{1/2}$ with $|z-x|$ sufficiently small, we
take $x_*=x$, $k=|z-x|$, and $e=(z-x)/|z-x|$. Since $U=v$
on $B_{3/4}$, we obtain
\[
 |\partial_iv(z)-\partial_iv(x)|\le c|z-x|^\nu.
\]
For larger distances, the same estimate follows from
$\|Dv\|_{L^\infty(B_1)}\le c$. Since $i$ is arbitrary, we conclude that
\[
 [Dv]_{C^{0,\nu}(B_{1/2})}\le c(n,p,s,N,M,b_0).
\]
\end{proof}

\subsection{Proof of the interior estimate}
\begin{proof}[Proof of Theorem~\ref{thm:uniform} when $n\ge2$ and $sp\le p-2$]
We apply Theorem~\ref{common:iteration} with $\alpha=\nu=\min\{1,p-2\}$.
Choose the least integer $N\ge2$ such that
\[
 N>1+\beta+(p-1)\nu.
\]
Since $\sigma=sp-p+2=-\beta$, this gives
$N-1+\sigma-(p-1)\nu>0$. Let $M=M_0(n,p,s,N,\nu)$ be the constant
from Theorem~\ref{common:iteration}, and
let $v\in W^{s,p}_{\rm loc}(B_{16})\cap L^{p-1}_{sp}(\R^n)$
be a local weak solution of \eqref{eq:equation} in $B_{16}$
satisfying \eqref{common:unit}. Suppose that
\[
 \sup_{B_{1/4}}|v|>(1/64)^{1+\nu}.
\]
Then Lemmas~\ref{low:lip-stop} and~\ref{low:endpoint} with
$b_0=(1/64)^{1+\nu}$ give
\[
 \|Dv\|_{L^\infty(B_{3/2})}
       +[Dv]_{C^{0,\nu}(B_{1/2})}\le c(n,p,s).
\]
Put $P=Dv(0)$.
Then $|P|\le c(n,p,s)$ and, since $v(0)=0$, for every $y\in B_{1/2}$,
\[
\begin{aligned}
 |v(y)-P\cdot y|
 &=\left|\int_0^1(Dv(ty)-Dv(0))\cdot y\,dt\right|\\
 &\le [Dv]_{C^{0,\nu}(B_{1/2})}
       |y|^{1+\nu}\int_0^1t^\nu\,dt
 \le c(n,p,s)|y|^{1+\nu}.
\end{aligned}
\]
For $1/2\le|y|<1$, the bound $|v|\le1$ in \eqref{common:unit} gives
$|v(y)-P\cdot y|\le1+|P|\le 2^{1+\nu}(1+|P|)|y|^{1+\nu}$.
This proves \eqref{common:test} with $\alpha=\nu$ and $c_0=c(n,p,s)$.
Therefore, Theorem~\ref{common:iteration} gives \eqref{eq:main-structural}
with $\alpha=\nu$.
\end{proof}

\section{The one-dimensional case}\label{sec:dimension-one}

In this section we prove Theorems~\ref{thm:uniform}
and~\ref{thm:thm:main-lip} when $n=1$, for every $1<p<\infty$ and $0<s<1$. 
Several arguments in Sections~\ref{sec:positive} and~\ref{sec:nonpositive} use $n\ge2$, for instance the averages over directions in Lemma~\ref{lem:spherical-integrals}, the estimates for kernels which are nondegenerate on cones in Subsection~\ref{subsec:weak-linear-inputs}, and the gradient integrability from~\cite{BDLMS}. 
We therefore extend a one-dimensional solution to a function of two variables which is constant in the added variable.

We write points of $\R^2=\R\times\R$ as
$X=(x,z)$ and $Y=(y,w)$, and for a function $u$
defined on $\R$ we set $\overline{u}(x,z):=u(x)$.
$ \overline{\Tail}$ indicates that it is computed in
$\R^2$.

\begin{lemma}\label{subsec:dimension-lift}
Let  $I\subset\R$ be open, and let $u$ be a local
weak solution of~\eqref{eq:equation} in $I$ with $n=1$. 
Then $\overline{u}$ is a local weak solution of~\eqref{eq:equation} in $I\times\R$.
Moreover, for every $(x_0-r,x_0+r)\subset I$ and $u_0\in\R$,
\[
\fint_{B_r((x_0,0))}  |\overline{u}-u_0|^p\,dX
\le c\fint_{x_0-r}^{x_0+r} \!\! |u-u_0|^p\,dx
\]
and
\[\overline{\Tail}(\overline{u}-u_0;(x_0,0),r)^{p-1}
\le c\fint_{x_0-r}^{x_0+r} \!\! |u-u_0|^{p-1}\,dx+c\Tail(u-u_0;x_0,r)^{p-1},
\]
where $c$ depends only on $p$ and $s$.
\end{lemma}

\begin{proof}
Let $X=(x,z)$ and $Y=(y,w)$. We first show that $\overline{u}$ belongs to the natural solution space $W^{s,p}_{\rm loc}(I\times\R)\cap L^{p-1}_{sp}(\R^2)$.
For $x\ne y$,  by substituting $z-w=|x-y|t$,  we have 
\begin{equation}\label{eq:lift-kernel}
 \int_{\mathbb R}
 \frac{dw}{((x-y)^2+(z-w)^2)^{(2+sp)/2}}
 =  \frac{1}{|x-y|^{1+sp}} \underbrace{\int_{\mathbb R}(1+t^2)^{-(2+sp)/2}\,dt}_{=: c_1(p,s)}.
\end{equation}
Using this, we obtain that  for any  bounded rectangle $Q=I_0\times(-r_0,r_0)\Subset I\times\mathbb R$,
\[
\begin{aligned}
 \iint_{Q\times Q}
 \frac{|\overline{u}(X)-\overline{u}(Y)|^p}{|X-Y|^{2+sp}}\,dX\,dY
 &\le 2r_0 c_1(p,s)
 \iint_{I_0\times I_0}
 \frac{|u(x)-u(y)|^p}{|x-y|^{1+sp}}\,dx\,dy<\infty.
\end{aligned}
\]
Together with local $L^p$ integrability of $u$, this proves $\overline{u}\in W^{s,p}_{\mathrm{loc}}(I\times\mathbb R)$.
 As for the tail, since $1+|Y|\ge\frac12(1+|y|+|w|)$ and
\[
 \int_{\R}\frac{dw}{(b+|w|)^{2+sp}}
=b^{-1-sp}\int_{\R}\frac{dt}{(1+|t|)^{2+sp}}=: c_2(p,s) b^{-1-sp}
 \qquad  \text{for }\ b>0,
\]
applying the last identity with $b=1+|y|$, we obtain
\[\begin{aligned}
 \int_{\R^2}\frac{|\overline{u}(Y)|^{p-1}}{(1+|Y|)^{2+sp}}\,dY 
 &\le 2^{2+sp} \int_{\R}\int_{\R}\frac{|u(y)|^{p-1}}{(1+|y|+|w|)^{2+sp}}\,dw\,dy\\
& \le 2^{2+sp}c_2(p,s) \int_{\R}\frac{|u(y)|^{p-1}}{(1+|y|)^{1+sp}}\,dy .
\end{aligned}\]
Thus $\overline{u}\in L^{p-1}_{sp}(\R^2)$.

We next show that $\overline u$ is a local weak solution of ~\eqref{eq:equation} in $I\times\R$.
For $\varphi\in C_c^\infty(I\times\mathbb R)$, put
$\psi(x)=\int_{\mathbb R}\varphi(x,z)\,dz\in C_c^\infty(I)$.
Writing $E_\varepsilon =\{(X,Y)\in \R^2 \times \R^2:|x-y|>\varepsilon \}$ for any small $\varepsilon>0$, we have from Fubini's theorem and \eqref{eq:lift-kernel} that
\[
\begin{aligned}
&\iint_{E_\epsilon}\frac{A_p(\overline{u}(X)-\overline{u}(Y))(\varphi(X)-\varphi(Y))}{|X-Y|^{2+sp}}\,dX\,dY\\
&=\iint_{|x-y|>\varepsilon}A_p(u(x)-u(y))\left(\int_{\R}\int_{\R}\frac{\varphi(x,z)-\varphi(y,w)}{((x-y)^2+(z-w)^2)^{(2+sp)/2}}\,dw\,dz\right)\,dx\,dy\\
&=\iint_{|x-y|>\varepsilon}A_p(u(x)-u(y))\left(\frac{c_1(p,s)}{|x-y|^{1+sp}}\left(\int_{\R}\varphi(x,z)\,dz-\int_{\R}\varphi(y,w)\,dw\right)\right)\,dx\,dy\\
&=c_1(p,s)\iint_{|x-y|>\varepsilon}\frac{A_p(u(x)-u(y))(\psi(x)-\psi(y))}{|x-y|^{1+sp}}\,dx\,dy.
\end{aligned}
\]
By the local fractional Sobolev regularity and the tail integrability of $u$ and $\overline{u}$ established above, the integrands on both sides are absolutely integrable.
Hence, by the dominated convergence theorem, letting $\varepsilon\to0^+$ and using the fact that $u$ is a local weak solution in $I$, we conclude that
\[
\begin{aligned}
&\iint_{\R^2\times\R^2} \frac{A_p(\overline{u}(X)-\overline{u}(Y))(\varphi(X)-\varphi(Y))}{|X-Y|^{2+sp}}\,dX\,dY\\
&=c_1(p,s)\iint_{\R\times\R}\frac{A_p(u(x)-u(y))(\psi(x)-\psi(y))}{|x-y|^{1+sp}}\,dx\,dy=0.
\end{aligned}
\]
Since $\varphi\in C_c^\infty(I\times\R)$ was arbitrary, this proves that $\overline{u}$ is a local weak solution in $I\times\R$.

We finally prove the estimates in the lemma. The first one is trivial since $\overline{u}(X)=u(x)$. For the tail estimate, by translation invariance, we may assume that $x_0=0$.
By Fubini's theorem, we have 
\[
\overline{\Tail}(\overline{u}-u_0;(0,0),r)^{p-1} 
= r^{sp}\int_{\R}\int_{\{w:y^2+w^2>r^2\}}\frac{|u(y)-u_0|^{p-1}}{(y^2+w^2)^{(2+sp)/2}}\,dw\,dy
\]
For $|y|\ge r$, \eqref{eq:lift-kernel} with $x=z=0$ implies
\[
\int_{\{w:\,y^2+w^2>r^2\}} \frac{dw}{(y^2+w^2)^{(2+sp)/2}} \le \int_{\R}\frac{dw}{(y^2+w^2)^{(2+sp)/2}} =c_1(p,s)|y|^{-1-sp}.
\]
For $r/\sqrt{2}\le |y|<r$, \eqref{eq:lift-kernel} with $x=z=0$ implies
\[\begin{aligned}
\int_{\{w:\,y^2+w^2>r^2\}} \frac{dw}{(y^2+w^2)^{(2+sp)/2}} 
\le c_1(p,s)|y|^{-1-sp} \le cr^{-1-sp}.
\end{aligned}\]
For $|y| <r/\sqrt{2} $, one has
\[\begin{aligned}
\int_{\{w:\,y^2+w^2>r^2\}} \frac{dw}{(y^2+w^2)^{(2+sp)/2}} 
\le  \int_{\{|w|>r/\sqrt 2\}} \frac{dw}{|w|^{2+sp}}  \le cr^{-1-sp}.
\end{aligned}\]
Consequently, we obtain
\[
\overline{\Tail}(\overline{u}-u_0;(0,0),r)^{p-1}  \le\frac c r\int_{-r}^r|u(y)-u_0|^{p-1}\,dy +cr^{sp}\int_{|y|\ge r} \frac{|u(y)-u_0|^{p-1}}{|y|^{1+sp}}\,dy.
\]
This implies the second estimate and completes the proof.
\end{proof}

Now, we prove our main results in the one-dimensional case.

\begin{proof}[Proof of Theorems~\ref{thm:thm:main-lip} and~\ref{thm:uniform} when $n=1$]
Let $(x_0-8r,x_0+8r)\Subset\Omega$, and put
$\overline{u}(x,z)=u(x)$. 
By Lemma~\ref{subsec:dimension-lift}, $\overline{u}$ is a local weak solution in $\Omega\times \R$.
We shall directly establish the estimate \eqref{eq:main-structural}
in the one-dimensional case, which suffices to prove both theorems. By Theorem~\ref{thm:uniform}, $\overline{u}\in C^{1,\alpha}_{\mathrm{loc}}(\Omega\times \R)$ with the exponent $\alpha\in(0,1]$ specified therein. Moreover, applying the two-dimensional estimate of Theorem~\ref{thm:uniform} and using the estimates  in Lemma~\ref{subsec:dimension-lift}, we obtain
\[
\begin{aligned}
 &r\|D\overline{u}\|_{L^\infty(B_r((x_0,0)))}
   +r^{1+\alpha}[D\overline{u}]_{C^{0,\alpha}(B_r((x_0,0)))}\\
 &\quad\le c \left[
 \left(\fint_{x_0-8r}^{x_0+8r}|u-u_0|^p\,dx\right)^{1/p}
 +\Tail(u-u_0;x_0,8r)\right].
\end{aligned}
\]
Since $\overline{u}(x,z)=u(x)$, we have $D\overline{u}(x,z)=(u'(x),0)$.
Restricting the preceding estimate to $z=0$ yields \eqref{eq:main-structural} with the same exponent $\alpha$.
This completes the proof of both theorems in the one-dimensional case.
\end{proof}

\appendix
\section{Technical lemmas}\label{subsec:technical}

We collect two elementary lemmas used in Sections~\ref{sec:prelim}--\ref{sec:dimension-one}.

\begin{lemma}\label{lem:difference}
Let $p>1$, and recall that $\mathcal D_p(a,b)=A_p(a)-A_p(b)$ for $a,b\in\R$. If $a\ne b$, then
\begin{equation}\label{eq:deiffernece}
 \mathcal D_p(a,b)
 =(p-1)(a-b)\int_0^1|(1-t)b+ta|^{p-2}\,dt.
\end{equation}
There are positive constants $\underline c_p$ and $c_p$, depending only on $p$, such that
\begin{align}
 \underline c_p(|a|+|b|)^{p-2}|a-b|^2
 &\le \mathcal D_p(a,b)(a-b)
 \le c_p(|a|+|b|)^{p-2}|a-b|^2,
 \label{eq:deiffernece-comparison}\\
 \frac{|a|^{2p-2}(a-b)}{\mathcal D_p(a,b)}
 &\le c_p(|a|+|b|)^p.
 \label{eq:deiffernece-young}
\end{align}
If $a\ne b$ and $(a-b)(\lambda-\mu)\ge0$, then, for every $\omega\ge0$ and $\varepsilon>0$,
\begin{equation}\label{eq:difference-test-young}
 \omega |A_p(a)|\,|\lambda-\mu|
 \le \varepsilon\,\mathcal D_p(a,b)(\lambda-\mu)
 +\frac{c_p\omega^2}{\varepsilon}(|a|+|b|)^p
       \frac{\lambda-\mu}{a-b}.
\end{equation}
Moreover, for every $q\ge2$ and $a,b\in\R$,
\begin{equation}\label{eq:power-difference}
(a-b)\mathcal D_q(a,b) \ge
 \frac{4(q-1)}{q^2}
 \left||a|^{q/2-1}a-|b|^{q/2-1}b\right|^2.
\end{equation}
Furthermore, for every $q\ge2$ and $a,b,\lambda,\mu\in\R$,
\begin{equation}\label{eq:power-difference-cutoff}
 \begin{aligned}
 &(a-b)\bigl(\lambda^2A_q(a)
                   -\mu^2A_q(b)\bigr)\\
 &\quad\ge
 \frac18(\lambda^2+\mu^2)
       (|a|^{q-2}+|b|^{q-2})|a-b|^2
 -|\lambda-\mu|^2(|a|^q+|b|^q).
 \end{aligned}
\end{equation}
\end{lemma}

\begin{proof}
Since $t\mapsto A_p(t)$ is locally absolutely continuous for $p>1$, \eqref{eq:deiffernece} follows from the fundamental theorem of calculus.
By homogeneity, it suffices to estimate
\[
 (p-1)\int_0^1|(1-t)b+ta|^{p-2}\,dt
 \qquad\text{when }|a|+|b|=1.
\]
For $a\ne b$, this integral equals $\mathcal D_p(a,b)/(a-b)$. It extends continuously to the two points $a=b=\pm1/2$, where its value is $(p-1)|a|^{p-2}$.
The extension is positive on the compact set $\{|a|+|b|=1\}$, and hence it has positive lower and finite upper bounds depending only on $p$.
Rescaling gives~\eqref{eq:deiffernece-comparison}.
Consequently,
\[
 \frac{|a|^{2p-2}(a-b)}{\mathcal D_p(a,b)}
 \le
 \frac{|a|^{2p-2}}
      {\underline c_p(|a|+|b|)^{p-2}}
 \le c_p(|a|+|b|)^p,
\]
which proves~\eqref{eq:deiffernece-young}.

For~\eqref{eq:difference-test-young}, Young's inequality gives
\[
 \omega|A_p(a)|\le\varepsilon|\mathcal D_p(a,b)|
 +\frac{\omega^2|a|^{2p-2}}{4\varepsilon|\mathcal D_p(a,b)|}.
\]
We multiply by $|\lambda-\mu|$ and use~\eqref{eq:deiffernece-young} and $(a-b)(\lambda-\mu)\ge0$.

To prove~\eqref{eq:power-difference}, by symmetry we may assume $a>b$, since the assertion is immediate when $a=b$.
The fundamental theorem of calculus and the Cauchy--Schwarz inequality yield
\[
\begin{aligned}
 \left||a|^{q/2-1}a-|b|^{q/2-1}b\right|^2
 &=\frac{q^2}{4}
   \left(\int_b^a|t|^{q/2-1}\,dt\right)^2
 \le\frac{q^2}{4}(a-b)\int_b^a|t|^{q-2}\,dt\\
 &=\frac{q^2}{4(q-1)}
   (a-b)\mathcal D_q(a,b).
\end{aligned}
\]

To prove~\eqref{eq:power-difference-cutoff}, we first note that
\[
 \begin{aligned}
 &(a-b)\mathcal D_q(a,b)
 -\frac12(|a|^{q-2}+|b|^{q-2})|a-b|^2\\
 &\qquad=
 \frac12(|a|^{q-2}-|b|^{q-2})(a^2-b^2)
 \ge0.
 \end{aligned}
\]
Moreover, Cauchy's inequality gives $(|a|^{q-1}+|b|^{q-1})^2\le (|a|^{q-2}+|b|^{q-2})(|a|^q+|b|^q)$.
Since $|\lambda+\mu|^2\le2(\lambda^2+\mu^2)$, Young's inequality yields
\[
 \begin{aligned}
 &\frac12|\lambda^2-\mu^2|\,|a-b|
                    (|a|^{q-1}+|b|^{q-1})\\
 &\quad\le
 \frac18(\lambda^2+\mu^2)
       (|a|^{q-2}+|b|^{q-2})|a-b|^2
 +|\lambda-\mu|^2(|a|^q+|b|^q).
 \end{aligned}
\]
Combining these inequalities with the identity
\[
 \begin{aligned}
 (a-b)\bigl(\lambda^2A_q(a)-\mu^2A_q(b)\bigr)
 &=\frac{\lambda^2+\mu^2}{2}(a-b)\mathcal D_q(a,b)\\
 &\quad+\frac{\lambda^2-\mu^2}{2}(a-b)(A_q(a)+A_q(b))
 \end{aligned}
\]
proves~\eqref{eq:power-difference-cutoff}.
\end{proof}

\begin{lemma}[Integration over the sphere]\label{lem:spherical-integrals}
Let $n\ge2$ and $m\ge3$, and set
\begin{equation*}
 \kappa_{n,m}
 :=\int_{\mathbb S^{n-1}}|\omega\cdot e_1|^m\,d\omega.
\end{equation*}
Then
\begin{equation}\label{eq:spherical-cap-bound}
 \kappa_{n,m}\ge c(n)^{-1}m^{-(n-1)/2}.
\end{equation}
Writing $\omega=(\omega_1,\ldots,\omega_n)$, we also have
\begin{equation}\label{eq:spherical-moments}
 \begin{aligned}
 \int_{\mathbb S^{n-1}}|\omega_1|^{m-2}\omega_j^2\,d\omega
 &=\frac{\kappa_{n,m}}{m-1}
 &&(j=2,\ldots,n),\\
 \int_{\mathbb S^{n-1}}
       |\omega_1|^{m-2}\omega_i\omega_j\,d\omega
 &=0
 &&(i\ne j).
 \end{aligned}
\end{equation}
Consequently, for every $v,w\in\R^n$,
\begin{equation}\label{eq:spherical-directional-bound}
 \int_{\mathbb S^{n-1}}
       |v\cdot\omega|^{m-2}|w\cdot\omega|^2\,d\omega
 \ge c(n)^{-1}m^{-(n+1)/2}|v|^{m-2}|w|^2.
\end{equation}
\end{lemma}

\begin{proof}
On the spherical cap $\{|\omega-e_1|\le m^{-1/2}\}$, we have $\omega\cdot e_1=1-|\omega-e_1|^2/2\ge1-1/(2m)$, and the measure of this cap is bounded below by $c(n)^{-1}m^{-(n-1)/2}$.
Since $(1-1/(2m))^m\ge1/2$, this proves~\eqref{eq:spherical-cap-bound}.

By symmetry and $\sum_{i=2}^n\omega_i^2=1-\omega_1^2$, for $j=2,\ldots,n$ we have
\[
 \begin{aligned}
 \int_{\mathbb S^{n-1}}|\omega_1|^{m-2}\omega_j^2\,d\omega
 &=\frac1{n-1}\int_{\mathbb S^{n-1}}
       |\omega_1|^{m-2}(1-\omega_1^2)\,d\omega\\
 &=\frac{2|\mathbb S^{n-2}|}{n-1}
       \int_0^1t^{m-2}(1-t^2)^{(n-1)/2}\,dt\\
 &=\frac{2|\mathbb S^{n-2}|}{m-1}
       \int_0^1t^m(1-t^2)^{(n-3)/2}\,dt\\
 &=\frac1{m-1}\int_{\mathbb S^{n-1}}
       |\omega_1|^m\,d\omega
 =\frac{\kappa_{n,m}}{m-1}.
 \end{aligned}
\]
The third equality follows by integration by parts; the boundary terms vanish since $n\ge2$ and $m\ge3$.
For $i\ne j$, reflection in the $i$th coordinate shows that $\int_{\mathbb S^{n-1}}|\omega_1|^{m-2}\omega_i\omega_j\,d\omega=0$.
This proves~\eqref{eq:spherical-moments}.

For $v\ne0$, we choose orthonormal coordinates in which $v=|v|e_1$. By~\eqref{eq:spherical-moments},
\[
 \int_{\mathbb S^{n-1}}
       |v\cdot\omega|^{m-2}|w\cdot\omega|^2\,d\omega
 =\kappa_{n,m}|v|^{m-2}
       \left(w_1^2+\frac1{m-1}\sum_{j=2}^n w_j^2\right)
 \ge\frac{\kappa_{n,m}}{m-1}|v|^{m-2}|w|^2.
\]
Together with~\eqref{eq:spherical-cap-bound}, this proves~\eqref{eq:spherical-directional-bound}.
\end{proof}

\section{A sharpness example for $sp\le p-2$}\label{app:sharpness}

\begin{lemma}[Sharpness for $2<p<3$]\label{rem:sharpness}
Let $2<p<3$, $0<s<1$, and $sp\le p-2$. There exist a local weak
solution $u\in W^{s,p}(\R)\cap L^{p-1}_{sp}(\R)\cap L^\infty(\R)$
of \eqref{eq:equation} in $(-1,1)$ and a point $x_0\in(-1,1)$
such that $u\in C^{1,p-2}_{\rm loc}((-1,1))$, $u'(x_0)\ne0$, and
\[
 u'\notin C^{0,\alpha}(B_r(x_0))
\]
for any $p-2<\alpha\le1$ and $B_r(x_0)\Subset(-1,1)$.
For $n\ge2$ and $\Omega=(-1,1)\times\R^{n-1}$, the function
$v(x_1,z)=u(x_1)$ belongs to
\[
 W^{s,p}_{\rm loc}(\Omega)\cap L^{p-1}_{sp}(\R^n)
 \cap L^\infty(\R^n)
\]
and is a local weak solution of \eqref{eq:equation} in $\Omega$.
Its gradient has the same failure of H\"older continuity at $(x_0,0)$.
\end{lemma}

\begin{proof}
Put $\nu=p-2\in(0,1)$. We prescribe the exterior datum so that
$u$ takes the same value on an exterior interval and at a
noncritical interior point.

\medskip\noindent\textit{Step 1. Construction.}
We enumerate $\mathbb Q\cap(0,1)$ as $(a_j)_{j\ge1}$ and set
\[
 I_j=(2+2^{-j},2+2^{1-j}),\qquad
 g=\sum_{j\ge1}a_j\mathbf1_{I_j}.
\]
Since $sp\le\nu<1$, direct integration gives
\[
 [\mathbf1_{I_j}]_{W^{s,p}(\R)}^p
 =2\int_{I_j}\int_{\R\setminus I_j}|x-y|^{-1-sp}\,dy\,dx
 =\frac{4\,2^{-j(1-sp)}}{sp(1-sp)}.
\]
Thus $\sum_j\|\mathbf1_{I_j}\|_{W^{s,p}(\R)}<\infty$ and
$g\in W^{s,p}(\R)$. Let $u$ minimize $[u]_{W^{s,p}(\R)}^p$
with $u=g$ outside $(-1,1)$. By \cite[Theorem~2.3]{DKP} and
truncation to $[0,1]$, $u$ is a weak solution with $0\le u\le1$.

We claim that $u$ is not constant in $(-1,1)$. Indeed, if $u=b$ in $(-1,1)$, then the weak equation and continuity give
\[
 0=\frac{A_p(b)}{sp}(1+x)^{-sp}
   +\int_1^\infty\frac{A_p(b-g(y))}{|x-y|^{1+sp}}\,dy
\]
for any $-1<x<1$. Since the integral stays bounded as $x\to-1$,
we have $b=0$. But then the right-hand side is strictly negative, which is a contradiction.

By Lemma~\ref{subsec:dimension-lift} and the two-dimensional
estimate just proved, $u\in C^{1,\nu}_{\rm loc}((-1,1))$.
Since $u$ is nonconstant, there is an interval $J\Subset(-1,1)$
on which $|u'|\ge c_0>0$. The open interval $u(J)\subset(0,1)$
contains some $a_j$. Fix $x_0\in J$ with $u(x_0)=a_j=:a$.
Then $u=a$ almost everywhere on $I_j$.

\medskip\noindent\textit{Step 2. The near integral.}
Suppose, to the contrary, that $u'\in C^{0,\alpha}(B_{3\ell}(x_0))$ for some $\nu<\alpha\le1$ and $0<\ell<1$ with $B_{3\ell}(x_0)\Subset J$.
Let $F$ be as in \eqref{lowfd:exterior} with an even cutoff function
$\chi\in C_c^\infty(B_\ell)$ such that $0\le\chi\le1$ and $\chi=1$ near zero.
Writing $d_z u(x)=u(x+z)-u(x)$, we have, for any $x\in B_\ell(x_0)$,
\[
 \begin{aligned}
 W(x):=F(x,u(x))
 &=\int_\R\frac{\chi(z)A_p(d_z u(x))}{|z|^{1+sp}}\,dz,\\
 W'(x)&=(p-1)\int_\R
 \frac{\chi(z)|d_z u(x)|^\nu d_z u'(x)}{|z|^{1+sp}}\,dz .
 \end{aligned}
\]
Indeed, the integrand and its derivative in $x$ are bounded by
$c\chi(z)|z|^{\nu-sp}$ and $c\chi(z)|z|^{\nu+\alpha-1-sp}$,
respectively, which justifies the pointwise identity and the differentiation.

Fix $\nu<\gamma<\alpha$ and $0<|h|,|z|<\ell$.
Since $u'$ has fixed sign on $J$, we have
$c_0|z|\le|d_z u(x)|\le c|z|$ for $x=x_0,x_0+h$.
The mean value theorem and the H\"older continuity of $u'$ give
\[
 \begin{aligned}
 \bigl||d_z u(x_0+h)|^\nu-|d_z u(x_0)|^\nu\bigr|
 &\le c|z|^{\nu-1}|d_z u(x_0+h)-d_z u(x_0)|\le c|z|^\nu |h|^\alpha,\\
 |d_z u'(x_0+h)-d_z u'(x_0)|
 &\le c\min\{|h|^\alpha,|z|^\alpha\}\le c|h|^\gamma |z|^{\alpha-\gamma}.
 \end{aligned}
\]
Subtracting the two integrals for $W'$ and using $sp\le\nu$, we obtain
\[
 |W'(x_0+h)-W'(x_0)|
 \le c|h|^\gamma\int_0^\ell r^{\nu-sp+\alpha-\gamma-1}\,dr
 =o(|h|^\nu).
\]

\medskip\noindent\textit{Step 3. The exterior integral.}
Since $1-\chi$ vanishes near zero, $D_xF$ is locally Lipschitz
in $(x,t)$ and $\partial_tF$ is locally Lipschitz in $x$, uniformly for
$|t|\le1$. Hence the chain rule gives
\[
 \begin{aligned}
 W'(x_0+h)-W'(x_0)
 &=u'(x_0)\bigl(\partial_tF(x_0,u(x_0+h))-\partial_tF(x_0,a)\bigr)\\
 &\quad+O(|h|+|h|^\alpha).
 \end{aligned}
\]
For each $y$, the quotient
\[
 \frac{|t-u(y)|^\nu-|a-u(y)|^\nu}{|t-a|^\nu}
\]
is bounded in absolute value by one and converges to
$\mathbf1_{\{u=a\}}(y)$ as $t\to a$, by differentiability away
from zero and $\nu<1$. Since $u'(x_0)\ne0$, taking $t=u(x_0+h)$
and applying the dominated convergence theorem to $\partial_tF$, we obtain
\[
 \begin{aligned}
 \lim_{h\to0}\frac{W'(x_0+h)-W'(x_0)}{|h|^\nu}
 &=(p-1)u'(x_0)|u'(x_0)|^\nu
 \int_{\{u=a\}}\frac{1-\chi(x_0-y)}{|x_0-y|^{1+sp}}\,dy
 \ne0.
 \end{aligned}
\]
Indeed, the kernel is integrable and strictly positive
on $I_j$, where $u=a$ almost everywhere. This contradicts the estimate in Step~2.

Finally, the proof of Lemma~\ref{subsec:dimension-lift} applies
in dimension $n$ since, for any $x_1\ne y_1$ and $z\in\R^{n-1}$,
\[
 \int_{\R^{n-1}}
 \frac{dw}{(|x_1-y_1|^2+|z-w|^2)^{(n+sp)/2}}
 =c(n,p,s)|x_1-y_1|^{-1-sp}.
\]
Restricting $\partial_1v$ to $z=0$ gives the assertion for $Dv$.
\end{proof}

\section*{Acknowledgements}

H.-S. Lee was supported by a KIAS Individual Grant (HP112201) via the June E Huh Center for Mathematical Challenges at Korea Institute for Advanced Study. J. Ok was supported by the National Research Foundation of Korea (NRF) grants funded by the Korean government (MSIT) (RS-2025-24533680). K. Song was supported by a KIAS individual grant (MG091702) at Korea Institute for Advanced Study.

\subsection*{Data availability} No datasets were generated or analyzed during this study.

\subsection*{Conflict of interest} The authors declare no conflicts of interest.

\subsection*{AI statement} ChatGPT and Claude were used to improve the proofs, check intermediate calculations, and polish the language.

\end{document}